\documentclass[11pt,a4paper]{amsart}

\usepackage{iftex}
\ifPDFTeX
  \usepackage[utf8]{inputenc}
\fi
\usepackage[T1]{fontenc}
\usepackage{lmodern}
\usepackage[margin=2.6cm]{geometry}
\usepackage{amsmath,amssymb,amsthm,mathrsfs}
\usepackage{longtable,array,booktabs,mathtools}
\usepackage{enumitem,xcolor,microtype}
\usepackage[unicode=true,colorlinks=true,
  linkcolor=blue!55!black,citecolor=green!40!black,
  urlcolor=blue!55!black]{hyperref}

\theoremstyle{plain}
\newtheorem{thm}{Theorem}[section]
\newtheorem{lem}[thm]{Lemma}
\newtheorem{prop}[thm]{Proposition}
\theoremstyle{definition}
\newtheorem{defn}[thm]{Definition}
\numberwithin{equation}{section}
\setlist[enumerate]{label=(\roman*),leftmargin=2.1em,itemsep=2pt,topsep=4pt}
\allowdisplaybreaks
\newcommand{\C}{\mathbb C}
\newcommand{\Z}{\mathbb Z}
\newcommand{\g}{\mathfrak g}
\newcommand{\gh}{\widehat{\g}}
\newcommand{\frakh}{\mathfrak h}
\newcommand{\hh}{\widehat{\frakh}}
\newcommand{\uminus}{\mathfrak u_-}
\renewcommand{\uplus}{\mathfrak u_+}
\newcommand{\cH}{\mathcal H}
\newcommand{\cJ}{\mathcal J}
\newcommand{\OO}{\mathcal O}
\newcommand{\NN}{\mathcal N}
\newcommand{\vac}{\mathbf 1}
\newcommand{\one}{\mathbf 1}
\newcommand{\indic}[1]{\mathbf 1_{\{#1\}}}
\newcommand{\Dalg}{\mathscr D}
\newcommand{\Fl}{\mathcal F\!l}
\DeclareMathOperator{\Perv}{Perv}
\DeclareMathOperator{\IC}{IC}
\DeclareMathOperator{\Hom}{Hom}
\DeclareMathOperator{\Ext}{Ext}
\DeclareMathOperator{\End}{End}
\DeclareMathOperator{\rad}{rad}
\DeclareMathOperator{\id}{id}
\DeclareMathOperator{\rank}{rank}
\DeclareMathOperator{\dom}{dom}

\theoremstyle{plain}
\newtheorem{cor}[thm]{Corollary}
\theoremstyle{definition}

\theoremstyle{remark}
\newtheorem{remark}[thm]{Remark}
\newcommand{\gdual}{{\mathfrak g^\vee}}
\newcommand{\R}{\mathbb R}
\newcommand{\Qnum}{\mathbb Q}
\DeclareMathOperator{\Ind}{Ind}
\DeclareMathOperator{\ad}{ad}
\DeclareMathOperator{\Ad}{Ad}

\DeclareMathOperator{\Supp}{Supp}

\makeatletter
\renewcommand{\part}{\@startsection{part}{0}{\z@}%
  {\linespacing\@plus\linespacing}{.5\linespacing}%
  {\normalfont\bfseries\centering}}
\makeatother
\title[Maximal ideals of universal affine vertex algebras*]
{Maximal ideals of universal affine vertex algebras*}
\author{Cuipo Jiang}
\author{Jingtian Song}
\author[Tong Wu]{Tong Wu\textsuperscript{**}}
\thanks{\textsuperscript{*}This work was supported by the National Natural Science Foundation of China
(grant number 12571028).}
\thanks{\textsuperscript{**}Corresponding author.}
\date{}
\hypersetup{pdftitle={Maximal ideals of universal affine vertex algebras},pdfauthor={Cuipo Jiang, Jingtian Song, Tong Wu}}
\begin{document}
\begin{abstract}
Let $\mathfrak{g}$ be a finite-dimensional complex simple Lie algebra and $N$ the maximal
proper ideal of the universal affine vertex algebra $V^k(\mathfrak{g})$
at a noncritical level $k\neq -h^\vee$. We determine the maximal
proper ideal $N$ of $V^k(\mathfrak{g})$. More specifically, we prove that the graded $\mathfrak{g}$-module
$H(N)=N/\mathfrak{u}_-N$ is finite-dimensional and determine its
decomposition into irreducible $\mathfrak{g}$-modules explicitly $H(N)=\bigoplus_{y\in S}L_{\mu_y}[qd_y]^{\oplus m_y}$. As a
consequence, $N$ always admits a finite primitive filtration, and we
obtain the minimum filtration length together with the
$\mathfrak{g}$-highest weights, conformal weights in any shortest filtration.

When $N\neq 0$, write $r^\vee(k+h^\vee)=p/q$ with coprime integers
$p\ge 2$ and $q\ge 1$. The $\mathfrak{g}$-highest weights and
multiplicities depend only on $p$, while $q$ scales the conformal
weights. 
The multiplicity $m_y$ is 1 for all cases, except in type
$D_n$ ($n\ge 4$) whenever $p$ is even, $p<n$, and $p\mid n$, where a
$m_y$ equals 2. 
To prove completeness, we
identify the multiplicities with leading Kazhdan--Lusztig coefficients
$\mu(x,y)$ for the integral affine Weyl group and establish matching
lower and upper bounds on $\sum_y m_y^2$. 
\end{abstract}

\maketitle
\tableofcontents

\section{Introduction}\label{sec:introduction}

Let $\g$ be a complex simple Lie algebra. At a noncritical level
$k\ne-h^\vee$, the universal affine vertex algebra $V^k(\g)$ has a
unique maximal proper ideal $N$ and simple quotient
\[
 L_k(\g)=V^k(\g)/N.
\]
As the maximal proper graded $\gh$-submodule of $V^k(\g)$, the ideal $N$
encodes the defining relations of $L_k(\g)$: its image in the Zhu
algebra $A(V^k(\g))\cong U(\g)$ defines $A(L_k(\g))$ and classifies
irreducible positive-energy $L_k(\g)$-modules
\cite{frenkelzhu1992,zhu1996}, while its image in the $C_2$-algebra
$R_{V^k(\g)}\cong\C[\g^*]$ defines the associated variety
$X_{L_k(\g)}\subseteq\g^*$ \cite{zhu1996,arakawa2012,arakawa2015}.

At nonnegative integer levels $k\in\Z_{\ge0}$, $L_k(\g)$ is integrable
and $N$ is generated by the single singular vector
$e_\theta(-1)^{k+1}\vac$ \cite{kac1990,frenkelzhu1992}. Kac and Wakimoto
\cite{kacwakimoto1988} introduced admissible levels and obtained
modular-invariant character formulas, and Kashiwara and Tanisaki
\cite{kashiwara1998} proved the Kazhdan--Lusztig character formula at
positive rational shifted levels. In full generality, Gorelik and Kac
\cite[Theorem~0.2.1]{gorelik2007} proved that $N\ne0$ at $k\ne-h^\vee$
if and only if
\begin{equation}\label{eq:intro-parameters}
 r^\vee(k+h^\vee)=\frac pq,\qquad
 p,q\in\Z_{>0},\quad \gcd(p,q)=1,\quad p\ge2,
\end{equation}
where $h^\vee$ and $r^\vee$ are the dual Coxeter number and lacing
number of $\g$. Put $\vartheta_p=\theta$ if $r^\vee\mid p$ and
$\vartheta_p=\theta_s$ if $r^\vee\nmid p$, with $(\theta,\theta)=2$.
Admissible levels correspond to $(\rho,\vartheta_p)<p/r^\vee$, where $N$
is still generated by a single singular vector
(Proposition~\ref{prop:regular-alcove}). In the nonadmissible range
$2\le p\le r^\vee(\rho,\vartheta_p)$, explicit generators and associated
varieties have been studied in special families via
Malikov--Feigin--Fuks monomials \cite{malikov1986}, conformal embeddings
and free-field realizations
\cite{adamovic2003,perse2007,adamovicperse2012,axtell2011,axtell2014},
and nilpotent sheets and Joseph ideals
\cite{arakawamoreau2017,arakawamoreau2018}; see also
\cite[Theorems~1.1 and~1.2]{arakawa2021} for the nonvanishing of
singular vectors in $R_{V^k(\g)}$. The lowest positive conformal weight of $N$ and
the highest weights of the singular vectors at that conformal weight
were determined by Jiang and Song~\cite{jiangsong2026} in simply laced
types, by Jiang and Wu~\cite{jiangwu2026} in types $B$ and $C$, and by
Jiang and Zhang~\cite{jiangzhang2026}
in types $F_4$ and $G_2$. These papers also identified the longest Weyl elements
that label these highest weights in the Kashiwara--Tanisaki character
formula. Beyond the lowest conformal weight, however,
no uniform description of the generators of $N$ was known. This paper is a continuation of the above works, and we will give the asscociated varieties in the subsequent papers. 

Determining the minimal generating structure of $N$ throughout
\eqref{eq:intro-parameters} involves three main difficulties. First, at
nonadmissible levels $N$ need not be generated by singular vectors of
$V^k(\g)$.
One must therefore work with \emph{primitive filtrations}---filtrations
by graded $\gh$-submodules whose successive quotients are generated by
singular $\g$-highest weight vectors---and pass to the graded
$\g$-module of $\uminus$-coinvariants
\[
 H(M)=M/\uminus M,\qquad \uminus=\g\otimes t^{-1}\C[t^{-1}],
\]
where even $\dim H(N)<\infty$ is not evident a priori. Second, Fiebig's
block equivalence \cite{fiebig2006} and Gruber's singular parabolic
extension formula \cite{gruber2023} identify the constituent
multiplicities in $H(N)$ with leading Kazhdan--Lusztig coefficients
\[
 m_y=\dim\Ext^1_{\mathcal O^{\mathfrak p_J}}(L_x,\nabla_y)=\mu(x,y)
 \qquad(y\in X\setminus\{x\}),
\]
where $x\in X$ labels $V^k(\g)$. Let $\widehat W$ be the integral Weyl
group of $k\Lambda_0$. Let $\Lambda$ be the unique weight in
$\widehat W(k\Lambda_0+\widehat\rho)$ dominant for the integral simple roots.
When $2\le p\le r^\vee(\rho,\vartheta_p)$, the stabilizer $W_I$ of
$\Lambda$ is nontrivial, and its longest element
$w_I$ has length $a_I=\ell(w_I)>0$. Explicit monomial formulas do not detect nonsingular
primitive generators, while recursive calculation of $\mu(x,y)$ across
the infinite set $X$ is combinatorially intractable. Third, ruling out
further generators in arbitrarily high conformal weights requires a
global upper bound on $\sum_{y\in X}m_y^2$, and passing to nilpotent
orbit closures in $\gdual$ introduces disconnected reductive
centralizers, central extensions, and singular boundary orbits of
codimension two.

In this paper we solve this problem for every simple Lie algebra $\g$
and every noncritical level $k$. Proposition~\ref{prop:primitive-filtration-length}
shows that a lower-bounded graded $\gh$-module $M$ admits a finite
primitive filtration if and only if $\dim H(M)<\infty$, and that $H(M)$
determines the minimum filtration length and the generator data of every
shortest filtration. When $k$ satisfies \eqref{eq:intro-parameters}, we
prove that $\dim H(N)<\infty$ and determine $H(N)$ explicitly in
Theorems~\ref{thm:type-a}--\ref{thm:type-g}: there exist a nonempty
finite set $S\subset X\setminus\{x\}$ and positive integers
$(m_y)_{y\in S}$ such that every shortest primitive filtration of $N$
has length $\sum_{y\in S}m_y$ and $m_y$ generators of affine highest
weight
\[
 k\Lambda_0+\mu_y-qd_y\delta,\qquad
 d_y=\frac{r^\vee}{2p}(\mu_y,\mu_y+2\rho)\in\Z_{>0},\qquad y\in S,
\]
or equivalently, as graded $\g$-modules,
\[
 H(N)\cong\bigoplus_{y\in S}L_{\mu_y}[qd_y]^{\oplus m_y}.
\]
The set $S$ and the triples $(\mu_y,d_y,m_y)$ depend only on $p$, while
$q$ scales the conformal weights
(Theorem~\ref{thm:generator-multiplicities} and the reduction following Theorem~\ref{thm:fiebig-blocks}). Moreover, $m_y=1$ for all
$y\in S$, except in two families of type $D_n$ ($p=2$ with $2\mid n$,
and $4\le p<n$ with $2\mid p$ and $p\mid n$; Theorem~\ref{thm:type-d}),
where only one summand has $m_y=2$. 

Our proof combines Hecke lower bounds on $m_y$ with a matching geometric
upper bound on $\sum_{y\in X}m_y^2$. On the Hecke side, parabolic
factorization with respect to $W_I$ gives $a(x)=a_I$ and restricts
$m_y>0$ to $a(y)\in\{a_I,a_I+1\}$ (Proposition~\ref{prop:two-a-values}), so
every $y\in S$ lies either in the two-sided cell $\mathbf c_0$ of $w_I$
or in a cell $\mathbf c_\beta$ whose orbit $\OO_{\mathbf c_\beta}$ has
codimension two in $Y=\overline{\OO_{\mathbf c_0}}_{\mathrm{red}}$.
The derivative of bar invariance in the antispherical module at $z=1$
produces a linear reflection operator $\mathsf R$ relating the
antispherical Kazhdan--Lusztig polynomials at $z=1$ to their derivatives
(Proposition~\ref{prop:reflection-identity}). Together with
coefficientwise positivity \cite{kashiwara2002,lusztig2014} and the
Kazhdan--Lusztig inversion formula \cite{gruber2023}, this yields the
lower bounds on $m_y$.

On the geometric side, Whittaker averaging, parabolic pullback, and the
coherent realization on the Springer resolution
\cite{arkhipov2009,bezrukavnikov2013a,bezrukavnikov2016} translate $m_y$
into weight-one extensions over a coherent $\mathcal O_Y$-algebra
$\Dalg_Y$ on $Y$ (Section~\ref{sec:geometric-realization}). We use this realization to treat the cases
$a(y)=a_I$ and $a(y)=a_I+1$ separately.
Fix an
$\mathfrak{sl}_2$-triple $(e,h,f)$ with $e\in\OO_{\mathbf c_0}$.
In the nonadmissible range we show in each type that the fiber algebra
$\Dalg_e$ has a unique simple right module up to isomorphism and that
it occurs with multiplicity one in the vacuum fiber $M_{x,e}$.
Thus $|\Omega|=\dim V_x=1$ in the notation of
Section~\ref{sec:equivariant-descent}. The central extension of
$F=Z_{G^\vee}(e,h,f)$ then splits, and equivariant descent on
$\OO_{\mathbf c_0}$ gives
\[
 \sum_{y\in X\cap\mathbf c_0}m_y^2
 =\dim\End_F(\gdual^e(1))-\bigl(\dim(\gdual^e(1))^F\bigr)^2
\]
by Proposition~\ref{prop:orbit-multiplicities}(iii), where $\gdual^e(1)$
is the $1$-eigenspace of $\ad h$ on $\gdual^e$. When $a(y)=a_I+1$
($y\in X\cap\mathbf c_\beta$), local projectivity over $\Dalg_Y$ and
geometric unibranchness yield $\sum_{y\in X\cap\mathbf c_\beta}m_y^2\le1$
on each of the $R$ codimension-two boundary orbits
(Theorem~\ref{thm:boundary-multiplicities}). Across types $A$--$G$, the
combined bound on $\sum_{y\in X}m_y^2$ matches the sum of squares of
the lower bounds, proving completeness and that $\dim H(N)<\infty$.

The paper is organized as follows: Sections~\ref{sec:02-notation}--\ref{sec:root-identities} establish the
homological and Hecke reductions,
Sections~\ref{sec:geometric-realization}--\ref{sec:vacuum-boundary}
prove the geometric upper bounds, and
Sections~\ref{sec:type-a}--\ref{sec:type-g} carry out the classification
type by type. Appendices~\ref{app:classical-calculations}
and~\ref{sec:exceptional-finite-levi-certificates} collect the required
classical coordinate calculations and exceptional Levi data.

{\bf Acknowledgement} \  The first author thanks Drazen Adamovic, Tomoyuki Arakawa, David Ridout, Libor Krizka, and Peter Fiebig for valuable discussions and comments, especially during the period of the conference ``Vertex algebras and related topics'' RIMS, Kyoto University, March, 2026. She would like to take this opportunity to thank also the organizers for their invitation and hospitality.  The third author thanks Xiping Zhang for helpful discussions and advice. Results in this paper were presented  in ``Algebraic conference in Shanghai University'',  November,  2026,  and part of the paper was presented in ``Workshop on Lie theory at Hefei University of Technology and   the 13th regional algebra conference'', Hefei, September, 2026.  We thank the organizers  for their invitation, and hospitality.

\part{Homological and Hecke reductions}

\section{Preliminaries}\label{sec:02-notation}

\subsection{Affine Lie algebras and vacuum modules}\label{sec:affine-vacuum}

Let $\g$ be a finite-dimensional complex simple Lie algebra of rank $n$,
with Cartan subalgebra $\frakh$ and root system $\Phi$. Choose positive
roots $\Phi^+$ and write $\Phi^-=-\Phi^+$. Then
\[
 \g=\mathfrak n_-\oplus\frakh\oplus\mathfrak n_+,
 \qquad
 \mathfrak n_\pm=\bigoplus_{\alpha\in\Phi^\pm}\g_\alpha.
\]
Index the simple roots $\alpha_i$ by \[J=\{1,\ldots,n\}.\]
Write $\theta$ for the highest root, $\theta_s$ for the highest short root
($\theta_s=\theta$ in simply laced types), $h^\vee$ for the dual Coxeter
number, and $r^\vee$ for the lacing number.

Normalize the invariant bilinear form $(\cdot,\cdot)$ on $\g$ by
$(\alpha,\alpha)=2$ for long roots $\alpha$, and use it to identify
$\frakh$ with $\frakh^*$.
Put
\[
 \alpha^\vee=\frac{2\alpha}{(\alpha,\alpha)},\qquad
 \rho=\frac12\sum_{\alpha\in\Phi^+}\alpha,\qquad
 \|\xi\|^2=(\xi,\xi).
\]
In $\R\Phi$, set
\[
 Q=\sum_i\Z\alpha_i,\enspace Q^\vee=\sum_i\Z\alpha_i^\vee,\enspace
 P=\{\mu:(\mu,Q^\vee)\subseteq\Z\},\enspace
 P_+=\{\mu\in P:(\mu,\alpha_i^\vee)\ge0\ (i\in J)\}.
\]
For $\mu\in P_+$, let $L_\mu$ be the irreducible finite-dimensional
$\g$-module of highest weight $\mu$. For $\mu,\eta\in\frakh^*$,
\[
 \mu\le\eta\quad\Longleftrightarrow\quad
 \eta-\mu\in\sum_i\Z_{\ge0}\alpha_i.
\]
The finite Weyl group is $W=\langle s_i:i\in J\rangle$, with $s_i=s_{\alpha_i}$.
Write $\operatorname{ht}(\sum_i c_i\alpha_i)=\sum_i c_i$.

With $x(m)=x\otimes t^m$ for $x\in\g$ and $m\in\Z$, the affine Lie algebra
\[
 \gh=\g[t,t^{-1}]\oplus\C K\oplus\C D
\]
has brackets
\[
 \begin{aligned}
 [x(m),y(n)]&=[x,y](m+n)+m(x,y)\delta_{m+n,0}K,\\
 [D,x(m)]&=mx(m),\qquad [K,\gh]=0.
 \end{aligned}
\]
Its Cartan subalgebra and triangular decomposition are
\[
 \begin{gathered}
 \hh=\frakh\oplus\C K\oplus\C D,\qquad
 \mathfrak u_\pm=\g\otimes t^{\pm1}\C[t^{\pm1}],\\
 \widehat{\mathfrak n}_\pm=\mathfrak n_\pm\oplus\mathfrak u_\pm,
 \qquad
 \gh=\widehat{\mathfrak n}_-\oplus\hh\oplus\widehat{\mathfrak n}_+.
 \end{gathered}
\]
We regard $\frakh^*$ as the subspace of $\hh^*$ vanishing on $K$ and $D$.
For $\xi\in\hh^*$, write $\bar\xi=\xi|_{\frakh}$.
The weights $\Lambda_0,\delta\in\hh^*$ vanish on $\frakh$ and satisfy
\[
 \Lambda_0(K)=\delta(D)=1,\qquad
 \Lambda_0(D)=\delta(K)=0.
\]
Extend the form by $(\Lambda_0,\delta)=1$,
$(\Lambda_0,\Lambda_0)=(\delta,\delta)=0$, and
$(\frakh^*,\C\Lambda_0+\C\delta)=0$.
Put $\alpha_0=\delta-\theta$,
$\widehat Q_+=\sum_{i=0}^n\Z_{\ge0}\alpha_i$, and
$\widehat\rho=\rho+h^\vee\Lambda_0$.
For a real affine root $\beta=\alpha+j\delta$ $(\alpha\in\Phi,\ j\in\Z)$,
\[
 \beta>0\quad\Longleftrightarrow\quad
 j>0\ \text{or}\ (j=0\ \text{and}\ \alpha\in\Phi^+).
\]
Writing $\langle\cdot,\cdot\rangle$ for the natural pairing between
$\hh^*$ and $\hh$, the corresponding coroot and reflection are
\[
 \beta^\vee=\alpha^\vee+\frac{2j}{(\alpha,\alpha)}K,
 \qquad
 s_\beta(\lambda)=\lambda-\langle\lambda,\beta^\vee\rangle\beta.
\]
The dot action is $w\circ\lambda=w(\lambda+\widehat\rho)-\widehat\rho$.

For $\lambda\in\hh^*$, let $L(\lambda)$ be the irreducible
$\gh$-module of highest weight $\lambda$.
For $k\in\C$, let $\C_k$ be the one-dimensional
$\g[t]\oplus\C K\oplus\C D$-module with
\[
 \g[t]\C_k=D\C_k=0,\qquad K|_{\C_k}=k\,\id_{\C_k}.
\]
The vacuum module is
\[
 V^k(\g)
 =U(\gh)\otimes_{U(\g[t]\oplus\C K\oplus\C D)}\C_k.
\]
Its vacuum vector $\vac=1\otimes1$ has highest weight $k\Lambda_0$, and
\[
 V^k(\g)=\bigoplus_{d\ge0}V^k(\g)[d],\qquad
 V^k(\g)[d]=\{v\in V^k(\g):Dv=-dv\}.
\]

The module $V^k(\g)$ is the universal affine vertex algebra at level $k$.
Assume $k\ne-h^\vee$. Since the Sugawara operator is $L_0=-D$,
$V^k(\g)[d]$ has conformal weight $d$. The graded $\gh$-submodules of
$V^k(\g)$ are precisely its vertex algebra ideals. Let $N$ be its unique
maximal proper ideal and put $L_k(\g)=V^k(\g)/N$.
By \cite[Theorem~0.2.1]{gorelik2007},
\[
 N\ne0\quad\Longleftrightarrow\quad
 r^\vee(k+h^\vee)\in
 \Qnum_{>0}\setminus\{1/m:m\in\Z_{>0}\}.
\]
Henceforth we assume
\begin{equation}\label{eq:parameters}
 r^\vee(k+h^\vee)=\frac pq,\qquad
 p,q\in\Z_{>0},\qquad \gcd(p,q)=1,\qquad p\ge2.
\end{equation}

\subsection{Graded modules and primitive filtrations}\label{sec:primitive-definitions}

By a lower-bounded graded $\gh$-module of level $k$ we mean a module $M$ satisfying
\[
 \begin{gathered}
 M=\bigoplus_{d\in\Z}M[d],\qquad
 M[d]=\{v\in M:Dv=-dv\},\qquad K|_M=k\,\id_M,\\
 \dim M[d]<\infty\quad(d\in\Z),\qquad M[d]=0\quad(d\ll0).
 \end{gathered}
\]
A vector of $\frakh$-weight $\mu$ in $M[d]$ has affine weight
$k\Lambda_0+\mu-d\delta$.
For $\mu\in P_+$ and $d\in\Z$, write $L_\mu[d]$ for the
graded $\g$-module $L_\mu$ concentrated in conformal weight $d$.

A nonzero $\frakh$-weight vector $v\in M[d]$ is a
\emph{$\g$-highest weight vector} if $\mathfrak n_+v=0$, and is
\emph{singular} if $\widehat{\mathfrak n}_+v=0$.
A \emph{finite primitive filtration} of $M$ is a filtration by graded $\gh$-submodules
\[
 0=M_0\subsetneq M_1\subsetneq\cdots\subsetneq M_r=M,
\]
with $\g$-highest weight vectors $v_i\in M_i[d_i]$ satisfying
\[
 \uplus v_i\subseteq M_{i-1},\qquad
 M_i=M_{i-1}+U(\gh)v_i\qquad(1\le i\le r).
\]
The $v_i$  are the \emph{primitive generators} and $r$ is the
filtration length.

\subsection{Integral affine Weyl groups}\label{sec:affine-labels}

The affine Weyl group of $\gh$ is the subgroup of $\mathrm{GL}(\hh^*)$
generated by $s_{\alpha_0},\ldots,s_{\alpha_n}$. It is the semidirect
product of $W$ with the translation group
$\{t_\gamma:\gamma\in Q^\vee\}$ \cite[Chapter~6]{kac1990}, where
\[
 t_\gamma(\xi)=\xi+\xi(K)\gamma
 -\bigl((\bar\xi,\gamma)+\tfrac12\xi(K)\|\gamma\|^2\bigr)\delta.
\]
We write $\widehat W$ for the integral Weyl group of $k\Lambda_0$, the
subgroup generated by the reflections $s_\beta$ for real affine roots
$\beta$ with $\langle k\Lambda_0+\widehat\rho,\beta^\vee\rangle\in\Z$
\cite[Section~5.1]{arakawa2015}. Its simple roots are
$\beta_i=\alpha_i$ for $i\in J$ and $\beta_0=q\delta-\vartheta_p$, where
\[
 \vartheta_p=\begin{cases}
 \theta,&r^\vee\mid p,\\
 \theta_s,&r^\vee\nmid p.
 \end{cases}
\]
Put $s_0=s_{\beta_0}$ and $\mathcal S=\{s_0,s_1,\ldots,s_n\}$.

Write $1$ for the identity of $\widehat W$, $\ell$ for the length function, and
$\le$ for Bruhat order. The left and right descent sets are
\[
 \mathcal L(w)=\{s\in\mathcal S:sw<w\},\qquad
 \mathcal R(w)=\{s\in\mathcal S:ws<w\}.
\]
For $K\subseteq\{0,\ldots,n\}$, set $\mathcal S_K=\{s_i:i\in K\}$ and
$W_K=\langle\mathcal S_K\rangle$. The minimal representatives for
$W_K\backslash\widehat W$ and $\widehat W/W_K$ are, respectively,
\[
 {}^K\widehat W=\{w\in\widehat W:\mathcal L(w)\cap\mathcal S_K=\varnothing\},
 \qquad
 \widehat W^K=\{w\in\widehat W:\mathcal R(w)\cap\mathcal S_K=\varnothing\}.
\]
When $W_K$ is finite, let $w_K$ be its longest element.

Let $\Lambda$ be the unique weight in $\widehat W(k\Lambda_0+\widehat\rho)$
such that $\langle\Lambda,\beta_i^\vee\rangle\ge0$ for $0\le i\le n$.
Equivalently, $\bar\Lambda$ lies in the closed fundamental alcove
\[
 \overline{\mathcal A}_p
 =\{\xi\in\R\Phi:(\xi,\alpha_i)\ge0\ (i\in J),\quad
                   (\xi,\vartheta_p)\le p/r^\vee\}.
\]
Since $\widehat W$ preserves the level and the bilinear form, we have
\begin{equation}\label{eq:affine-alcove-weight}
 \Lambda=\frac{p}{r^\vee q}\Lambda_0
       +\frac{r^\vee q}{2p}
        \bigl(\|\rho\|^2-\|\bar\Lambda\|^2\bigr)\delta+\bar\Lambda.
\end{equation}
Put
\[
 I=\{i\in\{0,\ldots,n\}:s_i\Lambda=\Lambda\},\qquad a_I=\ell(w_I).
\]
Then $\operatorname{Stab}_{\widehat W}(\Lambda)=W_I$.
For the set ${}^J\widehat W^I={}^J\widehat W\cap\widehat W^I$ of minimal
representatives of $W\backslash\widehat W/W_I$, set
\[
 {}^J\widehat W^I_{\mathrm{reg}}
 =\{c\in{}^J\widehat W^I:W\cap cW_Ic^{-1}=\{1\}\},\qquad
 X={}^J\widehat W^I_{\mathrm{reg}}w_I.
\]
The vacuum label $x\in X$ is characterized by
$x\Lambda=k\Lambda_0+\widehat\rho$.
For $\mu\in\frakh^*$, put
$d_p(\mu)=r^\vee(\mu,\mu+2\rho)/(2p)$. For $y\in X$, write
\begin{equation}\label{eq:highest-weights}
 \mu_y=\overline{y\Lambda}-\rho,\qquad
 d_y=d_p(\mu_y)=\frac{r^\vee}{2p}(\|\overline{y\Lambda}\|^2-\|\rho\|^2).
\end{equation}
The label $y$ has affine highest weight
\[
 y\Lambda-\widehat\rho=k\Lambda_0+\mu_y-qd_y\delta
\]
and conformal weight $qd_y$.

\subsection{Hecke algebra and Kazhdan--Lusztig polynomials}\label{sec:hecke}

Let $\cH$ be the Hecke algebra of $\widehat W$ over $\Z[z,z^{-1}]$,
with standard basis $\{H_w:w\in\widehat W\}$ and relations
\[
 (H_s+z)(H_s-z^{-1})=0\quad(s\in\mathcal S),\qquad
 H_uH_w=H_{uw}\quad\text{if }\ell(uw)=\ell(u)+\ell(w).
\]
The bar involution is determined by $\overline{z}=z^{-1}$ and
$\overline{H_w}=H_{w^{-1}}^{-1}$; in particular,
$\overline{H_s}=H_s+z-z^{-1}$ for $s\in\mathcal S$.

\begin{defn}[{\cite{kazhdan1979}}]\label{def:standard-kl}
The Kazhdan--Lusztig polynomials $h_{u,w}(z)\in\Z[z]$ for
$u,w\in\widehat W$ are characterized by the following properties:
\begin{enumerate}
\item $h_{w,w}=1$, and $h_{u,w}=0$ if $u\nleq w$;
\item $h_{u,w}\in z\Z[z]$ if $u<w$;
\item the element
\[
 \underline H_w=\sum_{u\le w}h_{u,w}(z)H_u
\]
satisfies $\overline{\underline H_w}=\underline H_w$.
\end{enumerate}
Writing $[z^m]$ for the coefficient of $z^m$ in $\Z[z,z^{-1}]$, set
\[
 \mu(u,w)=[z]h_{u,w}(z).
\]
\end{defn}
In terms of the polynomials $P_{u,w}$ of \cite{kazhdan1979} (under
$H_w=z^{\ell(w)}T_w$ with $T_s^2=(z^{-2}-1)T_s+z^{-2}$), one has
$h_{u,w}(z)=z^{\ell(w)-\ell(u)}P_{u,w}(z^{-2})$; in particular, for
$u\le w$, $\deg_z h_{u,w}=\ell(w)-\ell(u)$ and $[z^j]h_{u,w}=0$ whenever
$j\not\equiv\ell(w)-\ell(u)\pmod2$.
The elements $\underline H_w$ form the Kazhdan--Lusztig basis of $\cH$,
with
\[
 \underline H_1=1,\qquad
 \underline H_s=H_s+z\quad(s\in\mathcal S),\qquad
 h_{u,w}=h_{u^{-1},w^{-1}}.
\]
Define the structure constants by
\[
 \underline H_u\underline H_w
 =\sum_{y\in\widehat W}h_{u,w,y}(z)\underline H_y;
\]
bar invariance gives $h_{u,w,y}(z^{-1})=h_{u,w,y}(z)$.

\begin{prop}[{\cite{kazhdan1979}}]\label{prop:hecke-multiplication}
For $s\in\mathcal S$ and $w\in\widehat W$,
\begin{equation}\label{eq:hecke-simple-product}
 \underline{H}_s\underline{H}_w=
 \begin{cases}
 (z+z^{-1})\underline{H}_w,&sw<w,\\
 \underline{H}_{sw}+\displaystyle\sum_{\substack{u<w\\su<u}}\mu(u,w)\underline{H}_u,&sw>w.
 \end{cases}
\end{equation}
\end{prop}

In particular, $H_s\underline H_w=z^{-1}\underline H_w$ when $sw<w$, and
$\underline H_wH_s=z^{-1}\underline H_w$ when $ws<w$.
In the affine case with equal parameters,
$h_{u,w}\in\Z_{\ge0}[z]$ and
$h_{u,w,y}\in\Z_{\ge0}[z,z^{-1}]$ \cite{lusztig2014}.
Let $\cH_J\subseteq\cH$ be the Hecke subalgebra of $W$ and
$\operatorname{sgn}_J$ its right sign module of rank one, with
$1\cdot H_s=-z$ for $s\in\mathcal S_J$.
Put $\mathcal M=\operatorname{sgn}_J\otimes_{\cH_J}\cH$ and
$\pi_J(h)=1\otimes h$. For $w\in{}^J\widehat W$, define the
antispherical Kazhdan--Lusztig polynomials $n^J_{u,w}(z)$ by
\[
 \pi_J(\underline{H}_w)=\sum_{u\in{}^J\widehat W}
 n^J_{u,w}(z)\pi_J(H_u).
\]
For $w\notin{}^J\widehat W$, one has $\pi_J(\underline H_w)=0$.
The elements $\pi_J(\underline H_w)$ for $w\in{}^J\widehat W$ form the
canonical basis of $\mathcal M$.

\begin{prop}\label{prop:parabolic-kl}
For $u,w\in{}^J\widehat W$,
\begin{equation}\label{eq:antispherical-alternation}
 n^J_{u,w}(z)=\sum_{j\in W}(-z)^{\ell(j)}h_{ju,w}(z).
\end{equation}
One has $n^J_{w,w}=1$, and $n^J_{u,w}=0$ for $u\nleq w$.
If $u<w$, then $n^J_{u,w}\in z\Z_{\ge0}[z]$
\cite[Corollary~4.5]{kashiwara2002} and
\[
 [z]n^J_{u,w}=\mu(u,w),\qquad
 [z^j]n^J_{u,w}=0\quad\bigl(j\not\equiv\ell(w)-\ell(u)\pmod2\bigr).
\]
The inverse map $w\mapsto w^{-1}$ identifies $n^J_{u,w}$ with
the antispherical polynomial for $\widehat W^J$ indexed by $u^{-1}$ and $w^{-1}$.
\end{prop}

\section{Primitive filtrations}\label{sec:integral-blocks}

\subsection{Minimum length of a primitive filtration}

For a lower-bounded graded $\gh$-module $M$, let
$\pi:M\to H(M)=M/\uminus M$ be the quotient map of graded $\g$-modules.
Since $M$ is lower-bounded, degreewise induction gives, for every
graded $\gh$-submodule $M'\subseteq M$,
\[
 H(M)=0\Longleftrightarrow M=0,\qquad
 \pi(M')=H(M)\Longleftrightarrow M'=M.
\]

\begin{prop}\label{prop:primitive-filtration-length}
Let $M$ be a lower-bounded graded $\gh$-module of level $k$.
Then $M$ admits a finite primitive filtration if and only if
$\dim H(M)<\infty$.

Suppose $H(M)\cong\bigoplus_{i=1}^r L_{\mu_i}[d_i]\ne0$,
where $d_1\le\cdots\le d_r$.
The minimum length of a primitive filtration of $M$ is $r$.
In any primitive filtration of length $r$, the affine weights of the
primitive generators, counted with multiplicity, are
\[
 k\Lambda_0+\mu_i-d_i\delta\qquad(1\le i\le r).
\]
\end{prop}

\begin{proof}
For any finite primitive filtration of length $s$ with generators
$v_1,\ldots,v_s$, applying the PBW theorem inductively and projecting
to $H(M)$ gives
\[
 M=\sum_{i=1}^s U(\uminus)U(\g)v_i,
 \qquad
 \bigoplus_{i=1}^s U(\g)v_i\twoheadrightarrow H(M).
\]
Each $U(\g)v_i$ is a finite-dimensional simple $\g$-module, so $H(M)$
is finite-dimensional of length at most $s$.

Conversely, suppose $\dim H(M)<\infty$ and write
$H(M)\cong\bigoplus_{i=1}^r L_{\mu_i}[d_i]$ with $d_1\le\cdots\le d_r$.
By complete reducibility in each degree, we may lift a highest weight
vector of each summand $L_{\mu_i}[d_i]$ to a $\g$-highest weight
vector $v_i\in M[d_i]$. Since $M$ is lower-bounded and $\uminus$ raises
degree, induction on the degree gives
$M=\sum_{i=1}^r U(\uminus)U(\g)v_i$ (in particular, $M=0$ if $r=0$).
Set $M_0=0$ and $M_i=\sum_{j=1}^i U(\gh)v_j$ for $1\le i\le r$. Since
$\uplus$ lowers degree and $d_1\le\cdots\le d_r$, we have
\[
 \uplus v_i
 \subseteq \sum_{d_j<d_i} U(\uminus)U(\g)v_j
 \subseteq M_{i-1}.
\]
It follows inductively from the PBW theorem that
\[
 M_i=\sum_{j=1}^i U(\uminus)U(\g)v_j,
 \qquad
 \pi(M_i)=\bigoplus_{j=1}^i \pi\bigl(U(\g)v_j\bigr)
 \cong\bigoplus_{j=1}^i L_{\mu_j}[d_j].
\]
In particular, $M_{i-1}\subsetneq M_i$ for each $i$ and $M_r=M$. Thus
$0=M_0\subsetneq M_1\subsetneq\cdots\subsetneq M_r=M$ is a primitive
filtration of length $r$.
\end{proof}

\subsection{The vacuum block}

Let
\[
 \mathfrak l_J=\g\oplus\C K\oplus\C D,\qquad
 \mathfrak p_J=\mathfrak l_J\oplus\uplus
              =\g[t]\oplus\C K\oplus\C D.
\]
Let $\mathcal O$ be the category of $\hh$-weight $\gh$-modules
with finite-dimensional weight spaces and weights contained in
finitely many translates of $-\widehat Q_+$.
Let $\mathcal O^{\mathfrak p_J}$ be the full subcategory of
modules locally finite over $\mathfrak l_J$.

For $\mu\in P_+$ and $d\in\Z$, extend $L_\mu[d]$ to a
$\mathfrak p_J$-module by
\[
 \uplus L_\mu[d]=0,\qquad K|_{L_\mu[d]}=k\,\id,\qquad
 D|_{L_\mu[d]}=-d\,\id.
\]
Put
\[
 \Delta_{\mu,d}=U(\gh)\otimes_{U(\mathfrak p_J)}L_\mu[d],
 \qquad \nabla_{\mu,d}=\Delta_{\mu,d}^{\vee},
\]
where $\vee$ denotes restricted duality with respect to the
Chevalley anti-involution.
The parabolic Verma module $\Delta_{\mu,d}$ has highest weight
$k\Lambda_0+\mu-d\delta$ and unique simple quotient
$L(k\Lambda_0+\mu-d\delta)$; in particular,
$\Delta_{0,0}=V^k(\g)$.

The vacuum block is the block of $\mathcal O^{\mathfrak p_J}$
containing $V^k(\g)$. For $y\in X$, put
\[
 L_y=L(k\Lambda_0+\mu_y-qd_y\delta),\qquad
 \Delta_y=\Delta_{\mu_y,qd_y},\qquad
 \nabla_y=\Delta_y^\vee.
\]
Thus $\Delta_x=V^k(\g)$ and $L_x=L_k(\g)$.

By \eqref{eq:affine-alcove-weight}, the dominant weight of the
$\mathcal O$-block containing $V^k(\g)$ is
\[
 \lambda_q=\Lambda-\widehat\rho=k\Lambda_0+\bar\Lambda-\rho+
 \frac{r^\vee q}{2p}
       (\|\rho\|^2-\|\bar\Lambda\|^2)\delta,
\]
with
\[
 \operatorname{Stab}_{\widehat W}(\lambda_q+\widehat\rho)=W_I,
 \qquad
 y\circ\lambda_q=k\Lambda_0+\mu_y-qd_y\delta
 \quad(y\in X).
\]
In particular, $x\circ\lambda_q=k\Lambda_0$.

\begin{prop}\label{prop:vacuum-labels}
The following hold.
\begin{enumerate}
\item The irreducible modules in the vacuum block are the modules
$L_y$ ($y\in X$), pairwise nonisomorphic.
\item For every $y\in X$, one has $d_y\in\Z_{\ge0}$, and
$d_y=0$ if and only if $y=x$.
\item For every $y\in X$,
$\ell(y)=\ell(x)+\ell(x^{-1}y)$.
\end{enumerate}
\end{prop}

\begin{proof}
\textup{(i)} See \cite[Section~2.3]{fiebig2006} and
\cite[Section~3]{gruber2023}.

\smallskip
\noindent\textup{(ii)}
The integral real roots belong to $Q\oplus q\Z\delta$, so
\[
 \mu_y-qd_y\delta
 =(yx^{-1})\circ(k\Lambda_0)-k\Lambda_0
 \in Q\oplus q\Z\delta.
\]
Thus $d_y\in\Z$. Since $\mu_y\in P_+$,
\[
 \frac{2p}{r^\vee}d_y
 =\|\mu_y\|^2+2(\rho,\mu_y)\ge0,
 \qquad
 d_y=0\Longleftrightarrow\mu_y=0
       \Longleftrightarrow y=x.
\]

\smallskip
\noindent\textup{(iii)}
Since $x$ and $y$ are maximal in their right $W_I$-cosets, for
$w\in\{x,y\}$, we have $w\beta_i<0$ for all $i\in I$. Then for every positive integral real root $\beta$,
\[
 w^{-1}\beta<0
 \quad\Longleftrightarrow\quad
 \langle w(\lambda_q+\widehat\rho),\beta^\vee\rangle\le0.
\]
Suppose $x^{-1}\beta<0$.
As $x(\lambda_q+\widehat\rho)=k\Lambda_0+\widehat\rho$
and $k+h^\vee>0$, one has
$\beta=-\alpha+j\delta$ with $\alpha\in\Phi^+$ and $j>0$.
Since $\mu_y\in P_+$,
\[
 \langle y(\lambda_q+\widehat\rho),\beta^\vee\rangle
 =\langle x(\lambda_q+\widehat\rho),\beta^\vee\rangle
   -\langle\mu_y,\alpha^\vee\rangle
 \le0.
\]
Thus $x^{-1}\beta<0\Rightarrow y^{-1}\beta<0$, and hence
$\ell(x^{-1}y)=\ell(y)-\ell(x)$.
\end{proof}

\subsection{The multiplicity formula}\label{sec:hecke-inversion}

Put
\[
 m_y=\mu(x,y)\quad(y\in X),\qquad S=\{y\in X:m_y>0\}.
\]

\begin{lem}\label{lem:quotient-extensions}
The following hold.
\begin{enumerate}
\item Every irreducible constituent of $H(N)$ is
$L_{\mu_y}[qd_y]$ for a unique $y\in X\setminus\{x\}$.
\item For every $y\in X\setminus\{x\}$,
\[
 [H(N):L_{\mu_y}[qd_y]]
 =\dim\Ext^1_{\mathcal O^{\mathfrak p_J}}(L_x,\nabla_y).
\]
\end{enumerate}
\end{lem}

\begin{proof}
\textup{(i)} Every homogeneous component of $H(N)$ is a finite-dimensional
semisimple $\g$-module.
Restricted duality and Frobenius reciprocity give
\[
 \Hom_{\gh}(N,\nabla_{\mu,d})
 \cong\Hom_\g\bigl(H(N)[d],L_\mu\bigr).
\]
The cyclic module $\Delta_{\mu,d}$ has simple head, so
$\nabla_{\mu,d}$ has essential simple socle
$L(k\Lambda_0+\mu-d\delta)$.
Thus a nonzero map $N\to\nabla_{\mu,d}$ and
Proposition~\ref{prop:vacuum-labels}(i) give
\[
 (\mu,d)=(\mu_y,qd_y)\qquad\text{for some }y\in X.
\]
Here $y\ne x$ because $N[0]=0$, and $y$ is unique by
Section~\ref{sec:affine-labels}.

\smallskip
\noindent\textup{(ii)} For $y\ne x$, Proposition~\ref{prop:vacuum-labels}(ii)
gives $\nabla_y[d]=0$ for all $d\le0$, so every extension of $\Delta_x$
by $\nabla_y$ in $\mathcal O^{\mathfrak p_J}$ splits on conformal
weight~$0$; hence
\[
 \Ext^j_{\mathcal O^{\mathfrak p_J}}(\Delta_x,\nabla_y)=0
 \qquad(j=0,1).
\]
Applying $\Hom_{\gh}(-,\nabla_y)$ to
$0\to N\to\Delta_x\to L_x\to0$ therefore gives
\[
 \Ext^1_{\mathcal O^{\mathfrak p_J}}(L_x,\nabla_y)
 \cong\Hom_{\gh}(N,\nabla_y)
 \cong\Hom_\g\bigl(H(N)[qd_y],L_{\mu_y}\bigr).
\]
\end{proof}

\begin{thm}[{\cite[Theorem~4.1]{fiebig2006}}]
\label{thm:fiebig-blocks}
Let $\mathcal O_\lambda$ and $\mathcal O'_{\lambda'}$ be
noncritical blocks for two symmetrizable Kac--Moody algebras,
with integral Coxeter systems
$(\mathcal W_\lambda,\mathcal S_\lambda)$ and
$(\mathcal W'_{\lambda'},\mathcal S'_{\lambda'})$.
Assume the following:
\begin{enumerate}
\item $\lambda$ and $\lambda'$ are both dominant or both
antidominant in their linkage classes;
\item there is an isomorphism of Coxeter systems
\[
 \sigma:(\mathcal W_\lambda,\mathcal S_\lambda)
 \xrightarrow{\sim}
 (\mathcal W'_{\lambda'},\mathcal S'_{\lambda'});
\]
\item the stabilizers for the dot actions satisfy
\[
 \sigma\bigl(\operatorname{Stab}_{\mathcal W_\lambda}(\lambda)\bigr)
 =\operatorname{Stab}_{\mathcal W'_{\lambda'}}(\lambda'),
 \qquad
 \bigl|\operatorname{Stab}_{\mathcal W_\lambda}(\lambda)\bigr|<\infty.
\]
\end{enumerate}
Then $\mathcal O_\lambda\simeq\mathcal O'_{\lambda'}$.
\end{thm}

\begin{prop}\label{prop:gruber-extensions}
For distinct $u,w\in X$,
\[
 \dim\Ext^1_{\mathcal O^{\mathfrak p_J}}(L_u,\nabla_w)
 =[z]n^J_{u,w}(z)=\mu(u,w).
\]
\end{prop}

\begin{proof}
By the choice of $\Lambda$, the weight $\lambda_q=\Lambda-\widehat\rho$
is dominant for its integral root system, with
\[
 \operatorname{Stab}_{\widehat W}
 (\lambda_q+\widehat\rho)=W_I,\qquad
 (\lambda_q+\widehat\rho)(K)=\frac p{r^\vee q}>0.
\]

Let $\widehat{\g}'$ be the untwisted affine Kac--Moody
algebra associated with $\Phi$ if $r^\vee\mid p$, and
with $\Phi^\vee$ otherwise. Denote its simple reflections
and affine fundamental weights by $s_i'$ and $\Lambda_i'$,
respectively. Set
\[
 \lambda'=-\widehat\rho'+\sum_{i\notin I}\Lambda_i'.
\]
Then
\[
 \begin{gathered}
 \langle\lambda'+\widehat\rho',(\alpha_i')^\vee\rangle
 =\begin{cases}
 0,&i\in I,\\
 1,&i\notin I,
 \end{cases}\\
 \operatorname{Stab}_{\widehat W'}
 (\lambda'+\widehat\rho')=W_I',
 \qquad
 (\lambda'+\widehat\rho')(K')>0.
 \end{gathered}
\]
The assignment $s_i\mapsto s_i'$ induces
\[
 \widehat W\cong\widehat W',\qquad
 W_I\cong W_I',\qquad W\cong W'.
\]
Theorem~\ref{thm:fiebig-blocks} gives an equivalence of the
two $\mathcal O$-blocks. Their parabolic subcategories have simple
objects indexed by $X$, so this equivalence restricts to the parabolic blocks,
preserving simple, standard, and costandard modules.

By \cite[Theorems~3.3 and~A.1]{gruber2023},
\[
 \sum_{v\in X}(-1)^{\ell(u)+\ell(v)}
 \left(
 \sum_{j\ge0}
 \dim\Ext^j_{\mathcal O^{\mathfrak p_J}}
 (L_u,\nabla_v)\,z^j
 \right)n^J_{v,w}(z)=\delta_{u,w}.
\]
Since
$\dim\Hom_{\gh}(L_u,\nabla_v)=\delta_{u,v}$ and
$n^J_{v,w}(0)=\delta_{v,w}$,
comparing the coefficients of $z$ for $u\ne w$
gives
\[
 [z]n^J_{u,w}(z)
 +(-1)^{\ell(u)+\ell(w)}
 \dim\Ext^1_{\mathcal O^{\mathfrak p_J}}
 (L_u,\nabla_w)=0.
\]
By Section~\ref{sec:hecke}, $[z]n^J_{u,w}(z)=\mu(u,w)$ and
\(
 \ell(w)-\ell(u)\in2\Z\) imply \(\mu(u,w)=0.
\)
\end{proof}

In view of Section~\ref{sec:affine-labels} and Proposition~\ref{prop:gruber-extensions},
we henceforth take $q=1$ and write the conformal weights as $qd_y$ in the
classification theorems.
\begin{thm}\label{thm:generator-multiplicities}
Let $p\ge2$.
\begin{enumerate}
\item There is an isomorphism of graded $\g$-modules
\[
 H(N)\cong\bigoplus_{y\in S}L_{\mu_y}[d_y]^{\oplus m_y}.
\]
The set $S$ and the triples $(\mu_y,d_y,m_y)$ ($y\in S$) depend only on $p$.
Every $y\in S$ satisfies $x<y$, $d_y\in\Z_{>0}$, and
$\ell(y)-\ell(x)\in2\Z+1$.
\item One has
\[
 |S|<\infty
 \ \Longleftrightarrow\ \dim H(N)<\infty
 \ \Longleftrightarrow\
 N\text{ admits a finite primitive filtration}.
\]
\item Suppose $S$ is finite.
The minimum length of a primitive filtration of $N$ is
$\sum_{y\in S}m_y$.
\end{enumerate}
\end{thm}

\begin{proof}
\textup{(i)} For $y\in X\setminus\{x\}$,
Lemma~\ref{lem:quotient-extensions} and
Proposition~\ref{prop:gruber-extensions} give
\[
 [H(N):L_{\mu_y}[d_y]]
 =\dim\Ext^1_{\mathcal O^{\mathfrak p_J}}(L_x,\nabla_y)
 =\mu(x,y)=m_y.
\]
Degreewise semisimplicity and Lemma~\ref{lem:quotient-extensions}(i)
give the decomposition. Since $N\ne0$, one has
$H(N)\ne0$ and $S\ne\varnothing$.
The remaining assertions follow from the definition of $\mu(x,y)$
and Proposition~\ref{prop:vacuum-labels}(ii).

\smallskip
\noindent\textup{(ii)} Since $0<\dim L_{\mu_y}<\infty$ for $y\in S$,
\textup{(i)} gives
\[
 |S|<\infty\quad\Longleftrightarrow\quad\dim H(N)<\infty.
\]
The second equivalence holds by
Proposition~\ref{prop:primitive-filtration-length}.

\smallskip
\noindent\textup{(iii)} This follows from \textup{(i)} and
Proposition~\ref{prop:primitive-filtration-length}.
\end{proof}
The following result is the admissible cases, and is also proved in \cite[Section~2, Corollary~1]{kacwakimoto1988}.
\begin{prop}\label{prop:regular-alcove}
Suppose $(\rho,\vartheta_p)<p/r^\vee$, and set
\[
 m=\frac{2\bigl(p/r^\vee-(\rho,\vartheta_p)\bigr)}{(\vartheta_p,\vartheta_p)}
  =\begin{cases}
   p/r^\vee-h^\vee+1,&r^\vee\mid p,\\
   p-r^\vee(\rho,\theta_s),&r^\vee\nmid p.
   \end{cases}
\]
Then $m\in\Z_{>0}$ and
\[
 H(N)\cong L_{m\vartheta_p}[m].
\]
\end{prop}

\begin{proof}
Since $(\theta,\theta)=2$, $(\rho,\theta)=h^\vee-1$, and
$(\theta_s,\theta_s)=2/r^\vee$ when $r^\vee>1$, the two formulas for $m$
agree and give $m\in\Z_{>0}$. Because $(\rho,\alpha_i)>0$ for all
$i\in J$ and $(\rho,\vartheta_p)<p/r^\vee$, one has $\bar\Lambda=\rho$,
$I=\varnothing$, and $x=1$, so $X={}^J\widehat W$.

For $y\in\widehat W$ with $\ell(y)\ge2$, choose $s\in\mathcal L(y)$.
Proposition~\ref{prop:hecke-multiplication} gives
$H_s\underline H_y=z^{-1}\underline H_y$; comparing the coefficients of
$H_1$ yields $h_{1,y}(z)=zh_{s,y}(z)\in z^2\Z[z]$ by
Definition~\ref{def:standard-kl}(ii), so $\mu(1,y)=0$. Hence $m_y=\mu(1,y)>0$ for $y\in{}^J\widehat W$ holds
if and only if $y\in\mathcal S\cap{}^J\widehat W=\{s_0\}$, with
$m_{s_0}=\mu(1,s_0)=1$. Since $\Lambda=k\Lambda_0+\widehat\rho$
and $\langle\Lambda,\beta_0^\vee\rangle=m$, we have
$s_0\Lambda=\Lambda-m(\delta-\vartheta_p)$. Thus
$\mu_{s_0}=m\vartheta_p$ and $d_{s_0}=m$.
Theorem~\ref{thm:generator-multiplicities}(i) then gives the assertion.
\end{proof}

\section{Cells and nilpotent orbits}\label{sec:cells}

\subsection{Cells and the \texorpdfstring{$a$}{a}-function}\label{sec:cell-properties}
\begin{defn}[{\cite[Section~8.1]{lusztig2014}}]\label{def:cell-preorders}
For $u,w\in\widehat W$, write $u\leftarrow_L w$ if $h_{s,w,u}\ne0$
for some $s\in\mathcal S$, and $u\leftarrow_R w$ if $h_{w,s,u}\ne0$
for some $s\in\mathcal S$. The left preorder $u\preceq_L w$ means that
there is a chain
\[
 u=w_0\leftarrow_L w_1\leftarrow_L\cdots\leftarrow_L w_m=w
 \qquad(m\ge0).
\]
Replacing each $\leftarrow_L$ by $\leftarrow_R$ gives $\preceq_R$.
Allowing either $\leftarrow_L$ or $\leftarrow_R$ at each step gives
$\preceq_{LR}$. For $*\in\{L,R,LR\}$, put
\[
 u\sim_*w\quad\Longleftrightarrow\quad
 u\preceq_*w\preceq_*u.
\]
The classes for $\sim_L$, $\sim_R$, and $\sim_{LR}$ are called
respectively left cells, right cells, two-sided cells.
\end{defn}

\begin{defn}\label{def:lusztig-a}
For $0\ne f\in\Z[z,z^{-1}]$, write
$\deg_z f=\max\{m\in\Z:[z^m]f\ne0\}$.
Lusztig's $a$-function on $\widehat W$ is defined by
\[
 a(y)=\min\{d\in\Z_{\ge0}:
 h_{u,w,y}(z)\in z^d\Z[z^{-1}]
 \ \text{for all }u,w\in\widehat W\}.
\]
By \cite[Section~14.2, P1]{lusztig2014},
$h_{1,w}(z)\in z^{a(w)}\Z[z]$ for all $w\in\widehat W$; the set of
distinguished involutions is
\[
 \mathcal D=\{w\in\widehat W:
 [z^{a(w)}]h_{1,w}(z)\ne0\}.
\]
\end{defn}

One has $\sup_{w\in\widehat W}a(w)<\infty$ and
$d^2=1$ for $d\in\mathcal D$.
Each left or right cell contains a unique element of $\mathcal D$
\cite[Sections~13.4, 14.2, and~15.6]{lusztig2014}.

\begin{prop}[{\cite[Lemma~8.6, Proposition~13.9, Sections~14.2 and~15.6]{lusztig2014}}]
\label{prop:cell-properties}
For $u,w\in\widehat W$, the following hold.
\begin{enumerate}
\item One has $a(w)=a(w^{-1})$.
\item If $u\preceq_{LR}w$, then $a(u)\ge a(w)$.
\item For $*\in\{L,R\}$, if $u\preceq_*w$ and $a(u)=a(w)$, then
$u\sim_*w$.
\item If $u\sim_Lw$, then $\mathcal R(u)=\mathcal R(w)$; if
$u\sim_Rw$, then $\mathcal L(u)=\mathcal L(w)$.
\end{enumerate}
\end{prop}

For a two-sided cell $\mathbf c$, write $a(\mathbf c)=a(w)$
for $w\in\mathbf c$.

\begin{prop}[{\cite[Section~14.2, P5 and~P13, Section~15.1]{lusztig2014};
\cite[Sections~1.2(a) and~1.3(b)]{xi2005}}]
\label{prop:springer-coefficient}
Let $w\in\widehat W$, and let $d$ be the distinguished involution
in the left cell of $w^{-1}$.
\begin{enumerate}
\item One has
\[
 \deg_z h_{w,w^{-1},d}(z)=a(w),\qquad
 [z^{a(w)}]h_{w,w^{-1},d}(z)=1.
\]
\item If $u<w$ and $a(u)<a(w)$, then
\[
 \mu(u,w)=[z^{a(w)-1}]h_{u,w^{-1},d}(z).
\]
\end{enumerate}
\end{prop}

\subsection{Nilpotent orbits}\label{sec:cell-orbit}

Let $G$ be the simply connected complex group with root system $\Phi$
if $r^\vee\mid p$, and $\Phi^\vee$ otherwise. Let $G^\vee$ be its
adjoint Langlands dual, put $\gdual=\operatorname{Lie}(G^\vee)$,
and let $\NN\subset\gdual$ be the nilpotent cone.
For $e\in\NN$, write
$(G^\vee)^e=Z_{G^\vee}(e)$ and $\gdual^e=\ker(\ad e)$.

\begin{thm}[{\cite[Theorem~4.8(b),(c)]{lusztig1989};
\cite[Theorem~4(b)]{bezrukavnikov2009}}]
\label{thm:cell-orbit}
There is a bijection between the two-sided cells of $\widehat W$
and the nilpotent $G^\vee$-orbits.
Write $\OO_{\mathbf c}$ for the orbit corresponding to $\mathbf c$.
\begin{enumerate}
\item For $e\in\OO_{\mathbf c}$,
\[
 2a(\mathbf c)=\operatorname{codim}_{\NN}\OO_{\mathbf c}
             =\dim(G^\vee)^e-\rank G^\vee.
\]
\item For two-sided cells $\mathbf c,\mathbf c'$,
\[
 \mathbf c'\preceq_{LR}\mathbf c
 \quad\Longleftrightarrow\quad
 \OO_{\mathbf c'}\subseteq\overline{\OO_{\mathbf c}}.
\]
\end{enumerate}
\end{thm}

The intersection $\mathbf c\cap{}^J\widehat W$ is a right cell
\cite{lusztigxi1988}, and hence contains a unique distinguished
involution $d_{\mathbf c}$, which lies in $\mathbf c\cap{}^J\widehat W^J$;
in particular, $v^{-1}\sim_L d_{\mathbf c}$ for all
$v\in\mathbf c\cap{}^J\widehat W$.

Fix compatible dual maximal tori and Borel subgroups
$B\subset G$ and $B^\vee\subset G^\vee$.
In simply laced types, we identify $\gdual$ with $\g$ so that the simple
root $\alpha_i^\vee$ corresponds to $\alpha_i$ for each $i\in J$.

\subsection{The \texorpdfstring{$a$}{a}-value of the vacuum label}\label{sec:hecke-parabolic}

One has $w_I\in\mathcal D$ and $a(w_I)=a_I$
\cite[Proposition~13.8, Section~14.2, P12]{lusztig2014}.
Put
\[
 P_I(z)=\sum_{j\in W_I}z^{a_I-2\ell(j)}.
\]
Since $h_{j,w_I}(z)=z^{a_I-\ell(j)}$ for all $j\in W_I$ and
$H_j\underline H_w=z^{-\ell(j)}\underline H_w$ whenever
$\mathcal S_I\subseteq\mathcal L(w)$ by \eqref{eq:hecke-simple-product},
we have
\[
 \underline H_{w_I}=\sum_{j\in W_I}z^{a_I-\ell(j)}H_j,
 \qquad
 \underline H_{w_I}\underline H_w=P_I(z)\underline H_w
 \quad(\mathcal S_I\subseteq\mathcal L(w)).
\]
In particular,
\[
 \underline H_{w_I}^2=P_I(z)\underline H_{w_I},\qquad
 \deg_zP_I=a_I,\qquad [z^{a_I}]P_I=1.
\]
For $y\in X$, define
\[
 F_y=\pi_J(H_{yw_I}\underline H_{w_I}).
\]

\begin{lem}\label{lem:parabolic-products}
The following hold.
\begin{enumerate}
\item For $y,u\in X$, the elements $F_y$ satisfy
\[
 F_y=\sum_{r\in W_I}z^{a_I-\ell(r)}\pi_J(H_{yw_Ir}),\qquad
 \pi_J(\underline H_u)
   =\sum_{y\in X}n^J_{y,u}(z)F_y,
\]
and $n^J_{yw_Ir,u}(z)=z^{a_I-\ell(r)}n^J_{y,u}(z)$ for all $r\in W_I$.
\item Suppose that $\mathcal S_I\subseteq\mathcal L(w)$.
For $u\in\widehat W$ with $\ell(u)<\ell(xw_I)$, one has
\[
 \pi_J(\underline H_u\underline H_{w_I})
 =\pi_J(\underline H_u\underline H_w)=0.
\]
Moreover,
\[
 \pi_J(\underline H_x)
 =\pi_J(H_{xw_I}\underline H_{w_I})
 =\pi_J(\underline H_{xw_I}\underline H_{w_I}).
\]
\item If $\mathcal S_I\subseteq\mathcal L(w)$, then
$h_{xw_I,w,y}\in\Z_{\ge0}$ for every $y\in{}^J\widehat W$, and
\[
 \pi_J(\underline H_x)\underline H_w
 =P_I(z)\sum_{y\in{}^J\widehat W}
        h_{xw_I,w,y}\pi_J(\underline H_y).
\]
If $xw_Iw\in{}^J\widehat W$ and
$\ell(xw_Iw)=\ell(xw_I)+\ell(w)$, then
$h_{xw_I,w,xw_Iw}=1$.
\end{enumerate}
\end{lem}

\begin{proof}
\textup{(i)}
The first equality follows from the definition of $F_y$.

For $u\in X$ and $s\in\mathcal S_I$, one has
$\underline H_uH_s=z^{-1}\underline H_u$.
Put $b_d=n^J_{d,u}(z)$ for $d\in{}^J\widehat W$, so that
\[
 \pi_J(\underline H_u)
 =\sum_{d\in{}^J\widehat W}b_d\pi_J(H_d).
\]
Whenever $d,ds\in{}^J\widehat W$ with $d<ds$ and $s\in\mathcal S_I$, the
relations $H_dH_s=H_{ds}$ and $H_{ds}H_s=(z^{-1}-z)H_{ds}+H_d$, together
with $\pi_J(\underline H_u)H_s=z^{-1}\pi_J(\underline H_u)$, give
$b_d+(z^{-1}-z)b_{ds}=z^{-1}b_{ds}$, whence $b_d=zb_{ds}$.

Let $c\in{}^J\widehat W^I\setminus{}^J\widehat W^I_{\mathrm{reg}}$.
There exist $s\in\mathcal S_I$ and
$s'\in\mathcal S_J$ such that $cs=s'c$. Hence
\[
 \pi_J(H_c)H_s
 =\pi_J(H_{s'}H_c)
 =-z\pi_J(H_c),
\]
so $-zb_c=z^{-1}b_c$, which gives $b_c=0$.
Induction on $\ell(d)-\ell(c)$ gives $b_d=0$
throughout $(WcW_I)\cap{}^J\widehat W$.

For $c=yw_I\in{}^J\widehat W^I_{\mathrm{reg}}$ ($y\in X$),
\[
 cW_I\subset{}^J\widehat W,\qquad
 b_{cr}=z^{a_I-\ell(r)}b_{cw_I}=z^{a_I-\ell(r)}n^J_{y,u}(z)
 \quad(r\in W_I).
\]
Summing over each right coset $yw_IW_I$ ($y\in X$) gives the remaining
assertions of~\textup{(i)}.

\smallskip
\noindent\textup{(ii)}
Put $r=\ell(xw_I)$.
For $\ell(u)<r$, write
\[
 u=jcb,\qquad
 \ell(u)=\ell(j)+\ell(c)+\ell(b),
\]
where $j\in W$, $c\in{}^J\widehat W^I$,
and $b\in W_I$.
If $c\in{}^J\widehat W^I_{\mathrm{reg}}$,
Proposition~\ref{prop:vacuum-labels}(iii) would give
\[
 r+a_I=\ell(x)\le\ell(cw_I)=\ell(c)+a_I
 \le\ell(u)+a_I<r+a_I,
\]
a contradiction.
Thus $cs=s'c$ for some
$s\in\mathcal S_I$ and $s'\in\mathcal S_J$.
Using
$H_s\underline H_{w_I}
 =\underline H_{w_I}H_s=z^{-1}\underline H_{w_I}$,
we obtain
\[
 \begin{aligned}
 z^{-1}\pi_J(H_c\underline H_{w_I})
 &=\pi_J(H_cH_s\underline H_{w_I})\\
 &=\pi_J(H_{s'}H_c\underline H_{w_I})\\
 &=-z\pi_J(H_c\underline H_{w_I}).
 \end{aligned}
\]
Since $\mathcal M$ is free over
$\Z[z,z^{-1}]$,
\[
 \pi_J(H_u\underline H_{w_I})
 =(-z)^{\ell(j)}z^{-\ell(b)}
   \pi_J(H_c\underline H_{w_I})=0.
\]
Consequently,
\[
 P_I(z)\pi_J(H_u\underline H_w)
 =\pi_J(H_u\underline H_{w_I}\underline H_w)=0,
\]
and therefore
\[
 \pi_J(H_u\underline H_w)=0
 \qquad(\ell(u)<r).
\]
Proposition~\ref{prop:vacuum-labels}(iii) and
part \textup{(i)} give $\pi_J(\underline H_x)=F_x$.
Since
\[
 \underline H_{xw_I}-H_{xw_I}
 \in\sum_{\ell(u)<r}\Z[z]H_u,
\]
the preceding vanishing gives the remaining
equalities in \textup{(ii)}.

\smallskip
\noindent\textup{(iii)}
By \textup{(ii)},
\[
 \pi_J(\underline H_x)\underline H_w
 =P_I(z)\pi_J(\underline H_{xw_I}\underline H_w).
\]
Let $xw_I=s_{i_1}\cdots s_{i_r}$ be a reduced expression, and set
\[
 C=\underline H_{s_{i_1}}\cdots
   \underline H_{s_{i_r}},\qquad
 C^{(j)}=\underline H_{s_{i_1}}\cdots
   \widehat{\underline H_{s_{i_j}}}\cdots
   \underline H_{s_{i_r}}.
\]
Since $\underline H_s=H_s+z$, the only term of length $r$
in $C$ is $H_{xw_I}$, the leading term of $\underline H_{xw_I}$.
Each $C^{(j)}$ has only $r-1$ factors. Thus
\[
 C-\underline H_{xw_I},\; C^{(j)}
 \in\sum_{\ell(u)<r}\Z[z,z^{-1}]H_u
 \qquad(1\le j\le r).
\]
By \textup{(ii)},
\[
 \pi_J(C\underline H_w)
 =\pi_J(\underline H_{xw_I}\underline H_w),
 \qquad
 \pi_J(C^{(j)}\underline H_w)=0.
\]

Expand $C\underline H_w$ from right to left using
\eqref{eq:hecke-simple-product}. Let $\underline H_v$ be a
Kazhdan--Lusztig basis element occurring in
$\underline H_{s_{i_{j+1}}}\cdots\underline H_{s_{i_r}}\underline H_w$.
If $s_{i_j}v<v$, then
\[
 \underline H_{s_{i_1}}\cdots\underline H_{s_{i_j}}\underline H_v
 =(z+z^{-1})\,
   \underline H_{s_{i_1}}\cdots\underline H_{s_{i_{j-1}}}\underline H_v.
\]
By positivity of the structure
constants, every $\underline H_y$ occurring in
$\underline H_{s_{i_1}}\cdots\underline H_{s_{i_{j-1}}}\underline H_v$
also occurs in $C^{(j)}\underline H_w$. Since
$\pi_J(C^{(j)}\underline H_w)=0$ and the nonzero
$\pi_J(\underline H_y)$ form a basis of $\mathcal M$,
$\pi_J(\underline H_y)=0$ for every such $y$.

Thus every nonzero term in
$\pi_J(C\underline H_w)$ arises from the
second case of \eqref{eq:hecke-simple-product},
whose coefficients belong to $\Z_{\ge0}$.
This proves the first assertion of \textup{(iii)}.

If $\ell(xw_Iw)=\ell(xw_I)+\ell(w)$,
Proposition~\ref{prop:hecke-multiplication} gives $h_{xw_I,w,xw_Iw}=1$.
\end{proof}

\begin{prop}\label{prop:vacuum-a-value}
One has $a(x)=a_I$ and $x\sim_Lw_I$.
\end{prop}

\begin{proof}
Let $\mathbf c$ be the two-sided cell of $x$.
Since $\mathcal S_I\subseteq\mathcal L(x^{-1})$,
Lemma~\ref{lem:parabolic-products}(iii) gives
\[
 h_{x,x^{-1},d_{\mathbf c}}(z)
 =P_I(z)h_{xw_I,x^{-1},d_{\mathbf c}},
 \qquad h_{xw_I,x^{-1},d_{\mathbf c}}\in\Z_{\ge0}.
\]
Proposition~\ref{prop:springer-coefficient}(i) gives
\[
 a(x)=\deg_z h_{x,x^{-1},d_{\mathbf c}}(z)=\deg_zP_I(z)=a_I.
\]
Since $x=(xw_I)w_I$ and $\ell(x)=\ell(xw_I)+a_I$,
one has $x\preceq_Lw_I$.
Proposition~\ref{prop:cell-properties}(iii) gives $x\sim_Lw_I$.
\end{proof}

\subsection{The two possible \texorpdfstring{$a$}{a}-values}

Let $\mathbf c_0$ be the two-sided cell of $w_I$.
By Proposition~\ref{prop:vacuum-a-value}, $x\in\mathbf c_0$.
Let $\{\mathbf c_\beta\}$ denote the two-sided cells satisfying
\[
 \OO_{\mathbf c_\beta}\subseteq\overline{\OO_{\mathbf c_0}},
 \qquad
 \operatorname{codim}_{\overline{\OO_{\mathbf c_0}}}
       \OO_{\mathbf c_\beta}=2.
\]

\begin{prop}\label{prop:two-a-values}
For $y\in X$, the following hold.
\begin{enumerate}
\item One has $a(y)\ge a_I$, with equality if and only if $y\sim_Lw_I$.
\item If $m_y>0$, then $a(y)\in\{a_I,a_I+1\}$.
Moreover,
\[
 a(y)=a_I\Longrightarrow y\in\mathbf c_0,\qquad
 a(y)=a_I+1\Longrightarrow y\in\bigcup_\beta\mathbf c_\beta.
\]
\end{enumerate}
\end{prop}

\begin{proof}
\textup{(i)} For $y\in X$,
\[
 y=(yw_I)w_I,\qquad \ell(y)=\ell(yw_I)+a_I
 \quad\Longrightarrow\quad y\preceq_Lw_I.
\]
Proposition~\ref{prop:cell-properties}(ii),(iii) then gives \textup{(i)}.

\smallskip
\noindent\textup{(ii)} If $a(y)=a_I$, part~\textup{(i)} gives $y\in\mathbf c_0$.
Suppose $m_y>0$ and $a(y)>a_I$.
Then $x<y$. Let $\mathbf c$ be the two-sided cell of $y$.
Proposition~\ref{prop:springer-coefficient}(ii)
and Lemma~\ref{lem:parabolic-products}(iii) give
\[
 m_y=[z^{a(y)-1}]
       \bigl(P_I(z)h_{xw_I,y^{-1},d_{\mathbf c}}\bigr),
 \qquad h_{xw_I,y^{-1},d_{\mathbf c}}\in\Z_{\ge0}.
\]
Since $\deg_zP_I=a_I$ and $m_y>0$, one has
$a_I<a(y)\le a_I+1$, hence $a(y)=a_I+1$ and
$m_y=h_{xw_I,y^{-1},d_{\mathbf c}}$.

For any $y\in X$ with $a(y)=a_I+1$, let $\mathbf c$ be its two-sided cell.
The relation $y\preceq_Lw_I$ and Theorem~\ref{thm:cell-orbit}(ii) give
$\OO_{\mathbf c}\subseteq\overline{\OO_{\mathbf c_0}}$.
By Theorem~\ref{thm:cell-orbit}(i),
\[
 \operatorname{codim}_{\overline{\OO_{\mathbf c_0}}}
     \OO_{\mathbf c}
 =2(a(y)-a_I)=2.\qedhere
\]
\end{proof}

\subsection{The orbit corresponding to \texorpdfstring{$w_I$}{wI}}
\label{sec:vacuum-orbit}

Let $W_{\mathrm{lin}}$ be the image of $W_I$ in $W$ under the projection
$t_\gamma w\mapsto w$. This projection restricts to an isomorphism
$\iota:W_I\xrightarrow{\sim}W_{\mathrm{lin}}$.
Write $\operatorname{sgn}$ for the one-dimensional representation of $W_I$
on which each simple reflection acts by $-1$, and for the corresponding
representation of $W_{\mathrm{lin}}$ under $\iota$.
\begin{defn}[{\cite[Section~4.7]{yun2016b}}]\label{def:truncated-induction}
The truncated induction $j_{W_I}^{W}(\operatorname{sgn})$ is the unique
irreducible $W$-submodule of $\operatorname{Sym}^{a_I}(\frakh^*)$
that contains the sign representation of $W_I$.
\end{defn}

We write $\one$ for the one-dimensional trivial representation
and for the constant local system of rank one.
The Springer correspondence used here sends the trivial
$W$-representation to the regular nilpotent orbit with the
constant local system.
The Richardson orbit of a parabolic subgroup $P\subseteq G^\vee$ is
the dense $G^\vee$-orbit in the image of the moment map
$T^*(G^\vee/P)\to\NN$.

\begin{prop}[{\cite[Proposition~4.8(1),(2)]{yun2016b}}]
\label{prop:springer-vacuum-orbit}
The following hold.
\begin{enumerate}
\item Under the Springer correspondence,
\[
 j_{W_I}^{W}(\operatorname{sgn})
 \longleftrightarrow(\OO_{\mathbf c_0},\one).
\]
\item If the standard parahoric subgroup determined by $I$
(Section~\ref{sec:extension-comparison}) is contained
in a special parahoric subgroup, then $\OO_{\mathbf c_0}$ is the
Richardson orbit of the corresponding parabolic subgroup of $G^\vee$.
\end{enumerate}
\end{prop}
At shifted level $p/r^\vee$, $\widehat W$ acts on $\frakh^*$ by
$w(\bar\xi)=\overline{w\xi}$. Denote its image by $\widetilde W$.
For a lattice $L\subset\frakh^*$, put $\widetilde T_L=\{\tilde t_\gamma:\gamma\in L\}$, where
$\tilde t_\gamma(u)=u+\gamma$. Under this action $t_\gamma$ translates
by $(p/r^\vee)\gamma$. Since $s_0s_{\vartheta_p}=t_{\vartheta_p^\vee}$,
the translation lattice of $\widetilde W$
is generated by the $W$-orbit of $(p/r^\vee)\vartheta_p^\vee$. Thus
\[
 \widetilde W=W\ltimes\widetilde T_\Gamma,\qquad
 \Gamma=\begin{cases}
 (p/r^\vee)Q^\vee,&r^\vee\mid p,\\
 pQ,&r^\vee\nmid p.
 \end{cases}
\]
The simple reflections act by
\begin{equation}\label{fg:eq:global-capacity-reflections}
 s_i(u)=u-(u,\alpha_i^\vee)\alpha_i
 \quad(i\in J),\qquad
 s_0(u)=u+\frac{2(p/r^\vee-(u,\vartheta_p))}
                         {(\vartheta_p,\vartheta_p)}\vartheta_p.
\end{equation}
Assume now that $\Phi$ is simply laced, and put
\[
 \Phi(p)=\{\alpha\in\Phi:p\mid\operatorname{ht}(\alpha)\},
 \qquad
 H_p=\{w\in W:w\rho-\rho\in pQ\}.
\]
Write $\Phi(p)^+=\Phi(p)\cap\Phi^+$.

One has
\[
 \operatorname{Stab}_{\widetilde W}(\rho)
 \cong H_p=W(\Phi(p)),\qquad
 xW_Ix^{-1}=\operatorname{Stab}_{\widetilde W}(\rho).
\]
Thus $H_p$ is conjugate in $W$ to $W_{\mathrm{lin}}$, and
$a_I=|\Phi(p)^+|$. Theorem~\ref{thm:cell-orbit}(i) gives
\[
 \dim\OO_{\mathbf c_0}=\dim\NN-2|\Phi(p)^+|.
\]
Proposition~\ref{prop:springer-vacuum-orbit}(i) yields
\begin{equation}\label{eq:orbit-from-root-subsystem}
 j_{H_p}^{W}(\operatorname{sgn})
 \longleftrightarrow(\OO_{\mathbf c_0},\one).
\end{equation}

In this case we also use the extended group
$\widetilde W_{\mathrm{ext}}=W\ltimes\widetilde T_{pP}$.
Its elements of length zero preserve $\overline{\mathcal A}_p$.
For $u\in\widetilde W_{\mathrm{ext}}$, write $u^{-1}=\tilde t_{p\lambda}v$
with $v\in W$ and $\lambda\in P$, and set
$\eta_u=\lambda+Q\in P/Q$.

\section{Reflection formulas}\label{sec:root-identities}

\subsection{The reflection operator}\label{sec:finite-reflection-sums}

For $\alpha\in\Phi$ and $r\in\R$, the reflection with respect to the
hyperplane $\{u:(u,\alpha)=r\}$ is
\[
 s_{\alpha,r}(u)=u-\frac{2((u,\alpha)-r)}{(\alpha,\alpha)}\alpha.
\]
We have $s_{-\alpha,-r}=s_{\alpha,r}$.
The reflections in $\widetilde W$ are uniquely of the form $s_{\alpha,r}$
($\alpha\in\Phi^+$) with
\begin{equation}\label{eq:root-periods}
 r\in\begin{cases}
 (p/r^\vee)\Z,&r^\vee\mid p,\\
 p\Z,&r^\vee\nmid p,\ \alpha\text{ long},\\
 (p/r^\vee)\Z,&r^\vee\nmid p,\ \alpha\text{ short}.
 \end{cases}
\end{equation}

For $T\subseteq Q\cap P_+$, let
$\Z[T]=\bigoplus_{\mu\in T}\Z[\mu]$
be the free abelian group on the symbols $[\mu]$, $\mu\in T$.
For $\xi\in\R\Phi$, let $\dom(\xi)$ be the unique point of
$W\xi$ in the closed dominant chamber.
A point $\xi\in\R\Phi$ is regular if
$(\xi,\beta)\ne0$ for every $\beta\in\Phi$.

\begin{defn}\label{def:reflection-operator}
The $\Z$-linear operator $\mathsf R$ on $\Z[Q\cap P_+]$ is defined by
\[
 \mathsf R[\mu]
 =\sum_{\substack{\alpha\in\Phi^+,\ s_{\alpha,r}\in\widetilde W\\
                  0<r<(\rho+\mu,\alpha)\\
                  s_{\alpha,r}(\rho+\mu)\text{ regular}}}
       \varepsilon_{\alpha,r}[\mu_{\alpha,r}].
\]
Here
\[
 \mu_{\alpha,r}=\dom(s_{\alpha,r}(\rho+\mu))-\rho,
 \qquad \varepsilon_{\alpha,r}=(-1)^{\ell(w_{\alpha,r})},
\]
with $w_{\alpha,r}\in W$ the unique element satisfying
$w_{\alpha,r} s_{\alpha,r}(\rho+\mu)=\dom(s_{\alpha,r}(\rho+\mu))$.
\end{defn}

Belkale and Fakhruddin \cite[Sections~2.1 and~5.9]{belkalefakhruddin2026}
define an operator $\mathcal J^\g_\kappa$ on Weyl characters by summing
over positive roots. Under $[\mu]\mapsto\chi_\mu$, their operator
$-\mathcal J^\g_{p/r^\vee}$ restricts to $\mathsf R$.

\begin{lem}\label{lem:root-decrease}
For every $\mu\in Q\cap P_+$,
$|\operatorname{supp}\mathsf R[\mu]|<\infty$ and $\mathsf R[0]=0$.
For every $\eta\in\operatorname{supp}\mathsf R[\mu]$,
\[
 \rho+\eta\in\widetilde W(\rho+\mu)\cap
       \operatorname{conv}(W(\rho+\mu)),\qquad
 \|\rho+\eta\|<\|\rho+\mu\|.
\]
\end{lem}
\begin{proof}
Finiteness follows from \eqref{eq:root-periods}.
Put $\lambda=\rho+\mu$. For a contributing reflection, set
$t=r/(\lambda,\alpha)\in(0,1)$. Then
\[
 s_{\alpha,r}\lambda=t\lambda+(1-t)s_\alpha\lambda,
 \qquad \rho+\eta\in\operatorname{conv}(W\lambda).
\]
Since $\lambda$ and $s_\alpha\lambda$ are distinct and have the same norm,
strict convexity of the Euclidean unit ball gives
$\|\rho+\eta\|<\|\lambda\|$.
Since $\|\rho+\eta\|\ge\|\rho\|$ for $\eta\in P_+$, this also gives
$\mathsf R[0]=0$.
\end{proof}

For $y\in X$ and $s_{\alpha,r}\in\widetilde W$ with $\alpha\in\Phi^+$,
we have
\[
 \ell(s_{\alpha,r}y)<\ell(y)
 \quad\Longleftrightarrow\quad
 0<r\le(y(\bar\Lambda),\alpha).
\]
Counting by \eqref{eq:root-periods} gives
\begin{equation}\label{eq:label-length}
 \ell(y)=\begin{cases}
 \displaystyle\sum_{\alpha\in\Phi^+}
 \left\lfloor\frac{r^\vee(y(\bar\Lambda),\alpha)}{p}\right\rfloor,
       &r^\vee\mid p,\\[4pt]
 \displaystyle\sum_{\alpha\in\Phi^+}
 \left\lfloor\frac{(y(\bar\Lambda),\alpha^\vee)}{p}\right\rfloor,
       &r^\vee\nmid p.
 \end{cases}
\end{equation}

\subsection{The reflection identity}
For finite Weyl groups and ordinary Kazhdan–Lusztig polynomials, Gabber and Joseph
\cite[\S\S\,2.2--2.3, pp.~280--281]{gabberjoseph1981} proved that
\[
 h'_{u,y}(1)=\sum_{\substack{t\text{ a reflection}\\u<tu\le y}}h_{tu,y}(1).
\]
They  also relate this identity to the Jantzen sum formula in
\cite[Section~4.10]{gabberjoseph1981}. 
We now pass to the antispherical module with right stabilizer $W_I$.
For $y\in X$, let
\[
 Q_y(z)=\sum_{\substack{v\in X\\v\le y}}
          n^J_{v,y}(z)[\mu_v].
\]
\begin{prop}\label{prop:reflection-identity}
For every $y\in X$,
\[
 \mathsf RQ_y(1)=Q_y'(1).
\]
\end{prop}

\begin{proof}
Recall that $F_v=\pi_J(H_{vw_I}\underline H_{w_I})$ for $v\in X$.
Differentiate with respect to $z$ in the bases $\{H_w:w\in\widehat W\}$
and $\{\pi_J(H_u):u\in{}^J\widehat W\}$, and specialize via
$\cH/(z-1)\cH\cong\Z[\widehat W]\cong\Z[\widetilde W]$, $H_w\mapsto w$. Write
$\pi_{J,1}=\pi_J|_{z=1}$ and identify $F_u(1)\leftrightarrow[\mu_u]$
($u\in X$).

Let $c=s_{i_1}\cdots s_{i_l}$ be a reduced expression in $\widehat W$.
Since $\overline{H_c}=\prod_{j=1}^l(H_{s_{i_j}}+z-z^{-1})$,
differentiating at $z=1$, we have
\[
 \left.\frac{d}{dz}(\overline{H_c}-H_c)\right|_{z=1}
 =2\sum_{j=1}^l s_{i_1}\cdots\widehat{s_{i_j}}\cdots s_{i_l}
 =2\sum_{\substack{\alpha\in\Phi^+,\ s_{\alpha,r}\in\widetilde W\\s_{\alpha,r}c<c}}
   s_{\alpha,r}c.
\]
For $v\in X$, put $c=vw_I$. Since $c\in\widehat W^I$ and
$c(\bar\Lambda)=\rho+\mu_v$ is strictly dominant, we have
$s_{\alpha,r}c<c\Longleftrightarrow 0<r<(\rho+\mu_v,\alpha)$ for
$\alpha\in\Phi^+$ and $s_{\alpha,r}\in\widetilde W$. Under
$F_u(1)\leftrightarrow[\mu_u]$,
\[
 \pi_{J,1}\left(s_{\alpha,r}c\sum_{b\in W_I}b\right)
 =\begin{cases}
 \varepsilon_{\alpha,r}[\mu_{\alpha,r}],
 &s_{\alpha,r}(\rho+\mu_v)\text{ regular},\\
 0,&\text{otherwise},
 \end{cases}
\]
since $w_{\alpha,r}s_{\alpha,r}c(\bar\Lambda)=u(\bar\Lambda)$ ($u\in X$) implies
$w_{\alpha,r}s_{\alpha,r}cW_I=uW_I$, whereas if
$(s_{\alpha,r}(\rho+\mu_v),\beta)=0$ ($\beta\in\Phi^+$) then
$(s_{\alpha,r}c)^{-1}s_\beta(s_{\alpha,r}c)\in W_I$ and
$\pi_{J,1}(s_\beta h)=-\pi_{J,1}(h)$.

Since $\overline{F_v}-F_v=\pi_J\bigl((\overline{H_c}-H_c)\underline H_{w_I}\bigr)$,
$\overline{H_c}-H_c\in(z-1)\cH$, and $\underline H_{w_I}(1)=\sum_{b\in W_I}b$,
Definition~\ref{def:reflection-operator} gives
\[
 \left.\frac{d}{dz}(\overline{F_v}-F_v)\right|_{z=1}
 =2\sum_{\substack{\alpha\in\Phi^+,\ s_{\alpha,r}\in\widetilde W\\s_{\alpha,r}c<c}}
   \pi_{J,1}\left(s_{\alpha,r}c\sum_{b\in W_I}b\right)
 =2\mathsf R[\mu_v].
\]
By Lemma~\ref{lem:parabolic-products}(i) and
$\overline{\underline H_y}=\underline H_y$,
\[
 \sum_{v\in X}n^J_{v,y}(z)F_v
 =\pi_J(\underline H_y)
 =\sum_{v\in X}n^J_{v,y}(z^{-1})\overline{F_v}.
\]
Since $\overline{F_v}(1)=F_v(1)$, differentiating at $z=1$ yields
\[
 2Q_y'(1)
 =\sum_{v\in X}n^J_{v,y}(1)
   \left.\frac{d}{dz}(\overline{F_v}-F_v)\right|_{z=1}
 =2\mathsf RQ_y(1).\qedhere
\]
\end{proof}

\subsection{Multiplicity criteria}

\begin{lem}\label{lem:root-stable-support}
Let $T\subseteq Q\cap P_+$ be finite, with
$\mathsf R\Z[T]\subseteq\Z[T]$. If $y\in X$ and $\mu_y\in T$,
then $Q_y(z)\in\Z[z][T]$.
\end{lem}

\begin{proof}
Otherwise, choose $v\in X$ with $\mu_v\notin T$ and $n^J_{v,y}\ne0$ such
that $\|\rho+\mu_v\|$ is maximal. Since $\mu_y\in T$, we have $v<y$. By
Lemma~\ref{lem:root-decrease} and $\mathsf R\Z[T]\subseteq\Z[T]$, we have
$\mu_v\notin\operatorname{supp}\mathsf RQ_y(1)$.
Proposition~\ref{prop:reflection-identity} therefore gives
$(n^J_{v,y})'(1)=0$, contrary to
$n^J_{v,y}\in z\Z_{\ge0}[z]\setminus\{0\}$.
\end{proof}

We also use the inversion formula in the proof of
Proposition~\ref{prop:gruber-extensions}. For
$\mathsf N=(n^J_{u,w}(z))_{u,w\in X}$, it gives
\begin{equation}\label{eq:inverse-kl-positivity}
 E_{u,w}(z):=(-1)^{\ell(u)+\ell(w)}(\mathsf N^{-1})_{u,w}
 =\sum_{j\ge0}\dim\Ext^j_{\mathcal O^{\mathfrak p_J}}
       (L_u,\nabla_w)z^j\in\Z_{\ge0}[z].
\end{equation}
Define $\mathsf E(z):=(E_{u,w}(z))=\mathsf N(-z)^{-1}$, so
\begin{equation}\label{eq:inverse-entry-recursion}
 E_{u,u}=1,\qquad
 E_{u,w}=\sum_{u\le v<w}
   (-1)^{\ell(w)-\ell(v)+1}E_{u,v}n^J_{v,w}\quad(u<w).
\end{equation}
For a finite $\mathsf R$-stable set of weights having labels in $X$,
Lemma~\ref{lem:root-stable-support} makes its span invariant under
$\mathsf N$, and hence under $\mathsf N^{-1}$. Thus the corresponding
inverse entries can be computed on this finite set.

\begin{prop}\label{prop:root-quotient-coefficient}
Let $\mu\in Q\cap P_+$, $T\subseteq Q\cap P_+$ be finite,
and $c\in\Z_{>0}$. Suppose that $0\notin T$, $\mu\notin T$,
$\mathsf R\Z[T]\subseteq\Z[T]$, and
\[
 \mathsf R[\mu]-c[0]\in\Z[T].
\]
\begin{enumerate}
\item There is a unique $y\in X\setminus\{x\}$ with
$\mu_y=\mu$, and
\[
 Q_y(z)\equiv[\mu]+n^J_{x,y}(z)[0]
 \pmod{\Z[z][T]},\qquad (n^J_{x,y})'(1)=c.
\]
\item If $c=1$, or if $c=2$ and
$\ell(y)-\ell(x)\in2\Z+1$, then
\[
 n^J_{x,y}(z)=cz,\qquad m_y=c.
\]
\end{enumerate}
\end{prop}

\begin{proof}
\textup{(i)} Since $0\in\operatorname{supp}\mathsf R[\mu]$ ($c>0$),
Lemma~\ref{lem:root-decrease} gives $\rho+\mu\in\widetilde W\rho$ and
$\mu\ne0$, so $\mu=\mu_y$ for a unique $y\in X\setminus\{x\}$. Applying
Lemma~\ref{lem:root-stable-support} to $T\cup\{0,\mu\}$ gives
$Q_y(z)\equiv[\mu]+n^J_{x,y}(z)[0]\pmod{\Z[z][T]}$. Since
$\mathsf R[0]=0$ and $\mathsf R\Z[T]\subseteq\Z[T]$, comparing the
coefficients of $[0]$ in $\mathsf RQ_y(1)=Q_y'(1)$
(Proposition~\ref{prop:reflection-identity}) gives $(n^J_{x,y})'(1)=c$.

\smallskip
\noindent\textup{(ii)} Since $n^J_{x,y}\in z\Z_{\ge0}[z]$, the equality
$(n^J_{x,y})'(1)=c$ gives $n^J_{x,y}(z)=z$ when $c=1$, and
$n^J_{x,y}(z)\in\{2z,z^2\}$ when $c=2$. When $c=2$ and
$\ell(y)-\ell(x)\in2\Z+1$, Proposition~\ref{prop:parabolic-kl} gives
$[z^2]n^J_{x,y}=0$. Hence $n^J_{x,y}(z)=cz$ and $m_y=[z]n^J_{x,y}=c$.
\end{proof}

\begin{lem}\label{lem:reflection-coefficient-criterion}
Let $\mu\in(Q\cap P_+)\setminus\{0\}$, and let
$T\subseteq Q\cap P_+$ be finite. Suppose that
$0\notin T$, $\mu\notin T$, and $\mathsf R\Z[T]\subseteq\Z[T]$.
Let
\[
 \widetilde Q(z)=[\mu]+
 \sum_{\substack{\eta\in Q\cap P_+\\\eta\notin T\cup\{\mu\}}}
       b_\eta(z)[\eta]
\]
be a finite sum, where $b_\eta(z)\in z\Z_{\ge0}[z]$ and
$b_0(z)\ne0$. Assume
\begin{equation}\label{eq:reflection-polynomial-test}
 \mathsf R\widetilde Q(1)\equiv
 \widetilde Q'(1)\pmod{\Z[T]}.
\end{equation}
\begin{enumerate}
\item One has $\operatorname{supp}\widetilde Q\subseteq\{\mu_v:v\in X\}$.
In particular, there is a unique $y\in X\setminus\{x\}$
with $\mu_y=\mu$.
\item Suppose $b_\eta'(1)\le2$ for every coefficient in the sum.
Whenever $b_\eta'(1)=2$ and $\eta=\mu_v$, assume that
\[
 b_\eta(-z)=(-1)^{\ell(y)-\ell(v)}b_\eta(z).
\]
Then
\[
 Q_y(z)\equiv\widetilde Q(z)\pmod{\Z[z][T]}.
\]
Consequently, $n^J_{x,y}(z)=b_0(z)$ and $m_y=[z]b_0(z)$.
\end{enumerate}
\end{lem}

\begin{proof}
\textup{(i)} Suppose some $\eta\in\operatorname{supp}\widetilde Q$
satisfies $\rho+\eta\notin\widetilde W(\rho+\mu)$, and choose such an $\eta$
with $\|\rho+\eta\|$ maximal. Lemma~\ref{lem:root-decrease} gives
$\eta\notin\operatorname{supp}\mathsf R\widetilde Q(1)$. Since
$\eta\notin T\cup\{\mu\}$, \eqref{eq:reflection-polynomial-test} gives
$b_\eta'(1)=0$, contrary to $b_\eta\in z\Z_{\ge0}[z]\setminus\{0\}$.
Since $b_0\ne0$, we obtain
\[
 \rho+\operatorname{supp}\widetilde Q
 \subseteq\widetilde W(\rho+\mu)=\widetilde W\rho,
\]
and the parametrization by $X$ in Section~\ref{sec:affine-labels} gives
\textup{(i)}.

\smallskip
\noindent\textup{(ii)} Put $b_\mu(z)=1$.
By \textup{(i)}, every weight in the finite set
$(\operatorname{supp}Q_y\cup\operatorname{supp}\widetilde Q)\setminus T$
has the form $\mu_v$ ($v\in X$). We prove $n^J_{v,y}(z)=b_{\mu_v}(z)$ on
this set by descending induction on $\|\rho+\mu_v\|$. For $v=y$, both
sides equal $1$.

For $v\in X\setminus\{y\}$ with $\mu_v\notin T$, assume
$n^J_{u,y}(z)=b_{\mu_u}(z)$ for all $u\in X$ with $\mu_u\notin T$ and
$\|\rho+\mu_u\|>\|\rho+\mu_v\|$. Lemma~\ref{lem:root-decrease} and
$\mathsf R\Z[T]\subseteq\Z[T]$ give
$\mu_v\notin\operatorname{supp}\mathsf R\bigl(Q_y(1)-\widetilde Q(1)\bigr)$,
so Proposition~\ref{prop:reflection-identity} and
\eqref{eq:reflection-polynomial-test} give
$(n^J_{v,y})'(1)=b_{\mu_v}'(1)\le2$. Hence
$n^J_{v,y}(z),b_{\mu_v}(z)\in\{0,z,2z,z^2\}$. They agree when
$b_{\mu_v}'(1)\in\{0,1\}$; when $b_{\mu_v}'(1)=2$, both lie in
$\{2z,z^2\}$, and since
$n^J_{v,y}(-z)=(-1)^{\ell(y)-\ell(v)}n^J_{v,y}(z)$ by
Proposition~\ref{prop:parabolic-kl}, the hypothesis on $b_{\mu_v}(-z)$
gives $n^J_{v,y}(z)=b_{\mu_v}(z)$.

By induction, $Q_y(z)\equiv\widetilde Q(z)\pmod{\Z[z][T]}$. Since
$0=\mu_x\notin T$, comparing coefficients of $[0]$ gives
$n^J_{x,y}(z)=b_0(z)$ and $m_y=[z]b_0(z)$.
\end{proof}

\part{Geometric upper bounds}

\section{Coherent realization and the parahoric algebra}\label{sec:geometric-realization}

\subsection{IC sheaves and first extensions}\label{sec:extension-comparison}
We pass to the split form of $G$ over an algebraic closure of a finite
field of characteristic different from a prime $\ell$, and identify the affine
Weyl group of $G((t))$ with $\widehat W$ as a Coxeter system.
Let $\mathcal I\subset G((t))$ be an Iwahori subgroup and
$\mathcal P_I\supset\mathcal I$ the standard parahoric subgroup
corresponding to $W_I$. Put
\[
 \Fl=G((t))/\mathcal I,\qquad
 \Fl_I=G((t))/\mathcal P_I,\qquad
 q_I:\Fl\longrightarrow\Fl_I.
\]
The morphism $q_I$ is smooth and proper of relative dimension $a_I$.

Let $\Bbbk=\overline{\mathbb Q}_{\ell}$.
Write $D^b_{\mathcal I}(\Fl,\Bbbk)$ for the
$\mathcal I$-equivariant constructible derived category
with finite Schubert support, and
$\Perv_{\mathcal I}(\Fl,\Bbbk)$ for its perverse heart.
We use the split mixed structures on the IC, standard and costandard
sheaves below \cite[Section~2]{arkhipov2009}. We compute extensions in
the geometric hearts, with the Frobenius action induced by the mixed
structures on their two arguments.

For $w\in\widehat W$, let
$j_w:\Fl_w\hookrightarrow\Fl$ be the corresponding
$\mathcal I$-orbit inclusion. Put
\[
 \begin{aligned}
 \IC_w&=j_{w,!*}\Bbbk_{\Fl_w}[\ell(w)],
 &\IC_w^0&=\IC_w(\ell(w)/2),\\
 \Delta_w^0
 &=j_{w,!}\Bbbk_{\Fl_w}[\ell(w)](\ell(w)/2),
 &\nabla_w^0
 &=j_{w,*}\Bbbk_{\Fl_w}[\ell(w)](\ell(w)/2).
 \end{aligned}
\]

Fix a square root of the Tate twist, with $(r)$
lowering Frobenius weights by $2r$. Thus $\IC_w^0$
is pure of weight zero. We write $(\cdot)_{\mathrm{wt}=1}$ for the subspace of Frobenius
weight one and $\mathsf H^j$ for cohomology objects.

\begin{lem}[{\cite{kazhdan1980};
\cite[Theorem~3.4.1 and Lemma~4.4.7]{beilinson1996}}]
\label{lem:ic-first-extensions}
For $u,w\in\widehat W$, the following hold.
\begin{enumerate}
\item One has
\(
 \dim\Ext^1_{\Perv_{\mathcal I}(\Fl,\Bbbk)}
 (\IC_u^0,\IC_w^0)
 =\mu(u,w)+\mu(w,u).
\)
\item The extension space in \textup{(i)} is pure
of Frobenius weight one.
\end{enumerate}
\end{lem}

\begin{lem}\label{lem:serre-weight-one}
Let $\mathscr Q$ be a Serre subquotient of
$\Perv_{\mathcal I}(\Fl,\Bbbk)$ with the induced
mixed structure. Suppose $\IC_u^0$ and $\IC_w^0$
have nonzero simple images $\overline{\IC}_u^0$ and $\overline{\IC}_w^0$ in $\mathscr Q$.
Then
\[
 \Ext^1_{\Perv_{\mathcal I}(\Fl,\Bbbk)}
 (\IC_u^0,\IC_w^0)
 \cong
 \Ext^1_{\mathscr Q}(\overline{\IC}_u^0,\overline{\IC}_w^0)_{\mathrm{wt}=1}.
\]
\end{lem}

\begin{proof}
Since every object has finite Schubert support, we may
restrict to a finite union of Schubert varieties.
Write $\mathscr Q=\mathscr B/\mathscr C$, where
$\mathscr C\subseteq\mathscr B$ are Serre subcategories of
$\Perv_{\mathcal I}(\Fl,\Bbbk)$.

Let $\mathscr A$ be the Serre subcategory generated by
the IC sheaves $\IC_v$ supported on this union.
The Schubert stratification satisfies condition $(*)$ of
\cite[Section~4.4]{beilinson1996} by
\cite[Theorem~2.2.1]{decataldo2018}.
Let $P$ be the direct sum of the projective covers of
the simple objects of $\mathscr A$
\cite[Lemma~4.4.6]{beilinson1996}.
Then $\Hom(P,-)$ induces an equivalence between
$\mathscr A$ and the category of finite-dimensional
right $A$-modules, where $A=\End(P)$.

By \cite[Theorem~4.4.4 and Lemma~4.4.8]{beilinson1996},
the projective covers admit mixed lifts with simple heads
of weight zero, inducing a grading
\[
 A=\bigoplus_{r\geq0}A_r,\qquad
 A_r=A_{\mathrm{wt}=-r},\qquad
 A_0=\prod_v\Bbbk e_v.
\]
Since $\mathcal I$ is connected, the forgetful functor
identifies the $\mathcal I$-equivariant perverse heart
with a full subcategory of $\mathscr A$ closed under
subquotients
\cite[Proposition~4.2.5 and Corollary~4.2.6.2]{beilinson1982}.
Since $\mathscr B$ is a full subcategory of $\mathscr A$
closed under subquotients and finite direct sums,
it is equivalent to the category of finite-dimensional
right $B$-modules for some quotient algebra $B$ of $A$.
The ideal
\[
 \ker(A\twoheadrightarrow B)
 =\bigcap_{M\in\mathscr B}\operatorname{Ann}_A(M)
\]
is stable under Frobenius action, hence homogeneous with respect
to the grading of $A$. Hence
\[
 B=\bigoplus_{r\geq0}B_r,\qquad
 B_0=\prod_{\IC_v\in\mathscr B}\Bbbk e_v.
\]
Let $S_v$ be the simple right $B$-module corresponding
to $e_v$, and let
\[
 \epsilon=\sum_{\IC_v\in\mathscr B,\,
                  \IC_v\notin\mathscr C}e_v.
\]
The Serre quotient $\mathscr Q$ is equivalent to the
category of finite-dimensional right $\epsilon B\epsilon$-modules,
with quotient functor $M\mapsto M\epsilon$.

Since
\[
 \Ext^1_B(S_u,S_w)
 \cong
 \left(
 e_u\frac{\operatorname{rad}B}{(\operatorname{rad}B)^2}e_w
 \right)^*
\]
and the radicals of both $B$ and $\epsilon B\epsilon$
are concentrated in positive degrees, we obtain
\[
 \begin{aligned}
 \Ext^1_B(S_u,S_w)_{\mathrm{wt}=1}
 &\cong(e_uB_1e_w)^*\\
 &=(e_u(\epsilon B\epsilon)_1e_w)^*\\
 &\cong
 \Ext^1_{\epsilon B\epsilon}
 (S_u\epsilon,S_w\epsilon)_{\mathrm{wt}=1}.
 \end{aligned}
\]
Since $\mathscr B$ is closed under extension,
Lemma~\ref{lem:ic-first-extensions}(ii) gives the assertion.
\end{proof}

\subsection{Whittaker averaging and parabolic pullback}
\label{sec:whittaker-parabolic}

Let $D^b_{\mathrm{Wh}}(\Fl,\Bbbk)$ be the
Iwahori--Whittaker category associated with the
prounipotent radical of the opposite Iwahori and the
pullback of a nondegenerate character of the opposite finite unipotent radical
under evaluation at $t=0$.
Write $\Perv_{\mathrm{Wh}}(\Fl,\Bbbk)$ for its perverse heart.
Normalize Whittaker averaging $\operatorname{Av}_{\mathrm{Wh}}$
so that $\operatorname{Av}_{\mathrm{Wh}}(\IC_1^0)$
is pure of weight zero.

\begin{prop}[{\cite[Theorem~2]{arkhipov2009}}]
\label{prop:whittaker-quotient}
Whittaker averaging is exact on perverse hearts, and
\[
 \ker\operatorname{Av}_{\mathrm{Wh}}
 =\langle\IC_w^0:w\notin{}^J\widehat W
   \rangle_{\mathrm{Serre}}.
\]
It induces an equivalence
\[
 \frac{\Perv_{\mathcal I}(\Fl,\Bbbk)}
 {\langle\IC_w^0:w\notin{}^J\widehat W
   \rangle_{\mathrm{Serre}}}
 \xrightarrow{\sim}
 \Perv_{\mathrm{Wh}}(\Fl,\Bbbk).
\]
For $w\in{}^J\widehat W$,
$\operatorname{Av}_{\mathrm{Wh}}(\IC_w^0)$
is simple and pure of weight zero.
\end{prop}

For $w\in{}^J\widehat W$, put
\[
 \mathcal F_w=\operatorname{Av}_{\mathrm{Wh}}(\IC_w^0),
 \qquad
 \nabla_w^{\mathrm{Wh}}
 =\operatorname{Av}_{\mathrm{Wh}}(\nabla_w^0).
\]
On graded Grothendieck groups,
$\operatorname{Av}_{\mathrm{Wh}}$ induces the projection
$\pi_J:\cH\to\mathcal M$, where $\mathcal H$ is the Hecke algebra and $\mathcal M$ is the anti-spherical module.

\begin{thm}\label{thm:multiplicity-first-extensions}
Let $y\in X\setminus\{x\}$, and let $\mathscr Q$
be a Serre subquotient of
$\Perv_{\mathrm{Wh}}(\Fl,\Bbbk)$ with the induced
mixed structure, in which $\mathcal F_x$ and
$\mathcal F_y$ have nonzero simple images $\overline{\mathcal F}_x$ and $\overline{\mathcal F}_y$.
Then
\[
 \begin{aligned}
 m_y
 &=\dim\Ext^1_{\Perv_{\mathcal I}(\Fl,\Bbbk)}
   (\IC_x^0,\IC_y^0)\\
 &=\dim\Ext^1_{\Perv_{\mathrm{Wh}}(\Fl,\Bbbk)}
   (\mathcal F_x,\mathcal F_y)_{\mathrm{wt}=1}\\
 &=\dim\Ext^1_{\mathscr Q}(\overline{\mathcal F}_x,\overline{\mathcal F}_y)_{\mathrm{wt}=1}.
 \end{aligned}
\]
\end{thm}

\begin{proof}
Proposition~\ref{prop:vacuum-labels}(iii) gives $x<y$, so
$m_y=\mu(x,y)$ and $\mu(y,x)=0$.
The assertion then follows from Lemmas~\ref{lem:ic-first-extensions}
and~\ref{lem:serre-weight-one} and
Proposition~\ref{prop:whittaker-quotient}.
\end{proof}

Write $D^b_{\mathrm{Wh}}(\Fl_I,\Bbbk)$ and
$\Perv_{\mathrm{Wh}}(\Fl_I,\Bbbk)$ for the
corresponding Whittaker categories. Since $q_I$
is smooth of relative dimension $a_I$, put
\[
 q_I^\dagger=q_I^*[a_I]=q_I^![-a_I](-a_I).
\]
The functor $q_I^\dagger(a_I/2)$ is perverse exact
and preserves Frobenius weight zero.
Let $\Gamma_I=q_I^!q_{I,!}$ be the monad of
$q_{I,!}\dashv q_I^!$, with counit
$\varepsilon:q_{I,!}q_I^!\to\id$.
Every $q_I^!K$ carries the natural $\Gamma_I$-action
\[
 q_I^!(\varepsilon_K)\colon
 \Gamma_I(q_I^!K)\longrightarrow q_I^!K.
\]

\begin{lem}\label{lem:partial-flag-extensions}
The following hold.
\begin{enumerate}
\item For $L,L'\in\Perv_{\mathrm{Wh}}(\Fl_I,\Bbbk)$,
the functor $q_I^\dagger$ induces isomorphisms
\[
 \Ext^r_{\Perv_{\mathrm{Wh}}(\Fl_I,\Bbbk)}(L,L')
 \xrightarrow{\sim}
 \Ext^r_{\Perv_{\mathrm{Wh}}(\Fl,\Bbbk)}
 (q_I^\dagger L,q_I^\dagger L')
 \qquad(r=0,1).
\]
In particular, $q_I^\dagger$ is fully faithful
and its essential image is closed under extensions.

\item For every $y\in X$,
$\mathcal F_y\in\operatorname{Im}(q_I^\dagger)$.

\item For $L,L'$ as in \textup{(i)}, both maps in an extension of
$q_I^\dagger L$ by $q_I^\dagger L'$
commute with the actions induced by the adjunction counit.
\end{enumerate}
\end{lem}

\begin{proof}
\textup{(i)}
By smooth and proper base change \cite[Theorem~20.2]{milne2013}, each
$R^j q_{I,*}\Bbbk$ is lisse, and its stalks are the $j$-th cohomology of the
fiber $\mathcal P_I/\mathcal I$. Since $\mathcal P_I/\mathcal I$ is connected
and paved by affine spaces via the Bruhat decomposition, the unit map
$\Bbbk \to R^0 q_{I,*}\Bbbk$ is an isomorphism and $R^1 q_{I,*}\Bbbk = 0$.
Because tensoring with lisse sheaves is perverse $t$-exact, we have
\[
 \operatorname{Cone}\bigl(L' \to L' \otimes^L Rq_{I,*}\Bbbk\bigr)
 \in {}^p D^{\ge 2}.
\]
For $r = 0, 1$, we obtain
\[
 \begin{aligned}
 \Hom(q_I^\dagger L, q_I^\dagger L'[r])
 &\cong \Hom(L, Rq_{I,*} q_I^* L'[r]) \\
 &\cong \Hom(L, L'[r] \otimes^L Rq_{I,*}\Bbbk) \\
 &\cong \Hom(L, L'[r]),
 \end{aligned}
\]
which follows from the fact that $\Hom(L, -)$ vanishes on ${}^p D^{\ge 1}$.

\smallskip
\noindent\textup{(ii)}
We have $yw_I \in \widehat W^I$ and $\ell(y) = \ell(yw_I) + a_I$. Since
intermediate extension commutes with smooth pullback
\cite[Proposition~4.2.5 and Lemma~4.2.6.1]{beilinson1982},
it follows that
\[
 q_I^\dagger(a_I/2)\IC_{yw_I,\Fl_I}^0 \cong \IC_y^0,
\]
where $\IC_{yw_I,\Fl_I}^0$ is the normalized IC sheaf on $\Fl_I$. Moreover,
since $q_I$ is equivariant, Whittaker averaging commutes with $q_I^*$ (and
hence with $q_I^\dagger$) by base change in the averaging formula
\cite[(37)]{arkhipov2009}. Applying Whittaker averaging to the isomorphism
above, we conclude that $\mathcal F_y \in \operatorname{Im}(q_I^\dagger)$.

\smallskip
\noindent\textup{(iii)}
This follows from \textup{(i)} and the naturality of the adjunction counit.
\end{proof}

\subsection{Coherent realization}\label{sec:coherent-comparison}

We now replace the complex group $G^\vee$ by the reductive group over $\Bbbk$
with the same root datum, retaining the notation $G^\vee$, $B^\vee$,
$\mathfrak g^\vee$, and $\NN$. Since $\operatorname{char}\Bbbk=0$, the
finite-dimensional algebraic representations and centralizer invariants of
$G^\vee$ over $\Bbbk$ agree with those over $\C$, and we compute them over
$\C$ in Sections~\ref{sec:type-a}--\ref{sec:type-g}.

Let $\mathfrak n_{B^\vee}$ be the nilradical of the Lie algebra of $B^\vee$.
The Springer resolution is
\[
 \widetilde\NN
 =\{(u,gB^\vee): \Ad(g^{-1})u\in\mathfrak n_{B^\vee}\},
 \qquad
 \pi\colon \widetilde\NN\longrightarrow\NN,
 \quad (u,gB^\vee)\longmapsto u.
\]
For a $G^\vee$-equivariant sheaf of algebras $\mathcal A$, we write
$\operatorname{Coh}^{G^\vee}(-,\mathcal A)$ for the category of
$G^\vee$-equivariant coherent right $\mathcal A$-modules.

\begin{prop}[{\cite[Theorem~3]{arkhipov2009};
\cite[Theorems~1.5.1(b) and~1.8.2]{bezrukavnikov2013a}}]
\label{prop:coherent-equivalences}
Let $\Phi_+\colon D^b_{\mathrm{Wh}}(\Fl,\Bbbk)\xrightarrow{\sim}
D^b\operatorname{Coh}^{G^\vee}(\widetilde\NN)$ be the inverse of the
Arkhipov--Bezrukavnikov equivalence, and let $\widetilde w_0$ be the
autoequivalence of $D^b\operatorname{Coh}^{G^\vee}(\widetilde\NN)$ induced
by the positive braid lift of the longest element of $W$. Set
$\Phi_-=\widetilde w_0^{-1}\circ\Phi_+$. Let $E_0$ be the equivariant
tilting generator for the fundamental alcove, with dual $E_0^*$, and put
$A=\pi_*\mathcal End(E_0^*)$. Then the composite functor
\[
 \Psi\colon D^b_{\mathrm{Wh}}(\Fl,\Bbbk)
 \xrightarrow[\sim]{\Phi_-}
 D^b\operatorname{Coh}^{G^\vee}(\widetilde\NN)
 \xrightarrow[\sim]{R\pi_*R\mathcal Hom(E_0^*,-)}
 D^b\operatorname{Coh}^{G^\vee}(\NN,A)
\]
is an equivalence.
\end{prop}

Here $A$ acts on $R\mathcal Hom(E_0^*,-)$ on the right by precomposition.
Since $\NN$ is affine, we also write $A$ for $\Gamma(\NN,A)$ when working
with its modules. Set
\[
 \mathscr P_A=\Psi(\Perv_{\mathrm{Wh}}(\Fl,\Bbbk)),
 \qquad K_y=\Psi(\mathcal F_y).
\]
If an Iwahori complex acts via the coherent convolution functor $F$ under
$\Phi_+$, then it acts via $\widetilde w_0^{-1}\circ F\circ\widetilde w_0$
under $\Phi_-$. For the braid generators, this is the transposed action of
\cite[Section~11.2, proof of Theorem~54]{bezrukavnikov2016}.

\begin{prop}\label{prop:coherent-perversity}
The following hold.
\begin{enumerate}
\item \cite[Theorem~6.2.1]{bezrukavnikov2013a}\textup{, }%
\cite[Theorem~54]{bezrukavnikov2016}
For each two-sided cell $\mathbf c$, let
$i_{\OO_{\mathbf c}}\colon\OO_{\mathbf c}\hookrightarrow\NN$ be the
inclusion of the corresponding nilpotent orbit. An object
$M\in D^b\operatorname{Coh}^{G^\vee}(\NN,A)$ belongs to $\mathscr P_A$
if and only if
\[
 \mathsf H^j(Li_{\OO_{\mathbf c}}^*M)=0 \quad (j>a(\mathbf c)),
 \qquad
 \mathsf H^j(Ri_{\OO_{\mathbf c}}^!M)=0 \quad (j<a(\mathbf c))
\]
for every $\mathbf c$. By $G^\vee$-equivariance, these vanishings may be
checked at the generic point of $\OO_{\mathbf c}$.

\item \cite[Theorem~4(a)]{bezrukavnikov2009}\textup{, }%
\cite[Theorem~55]{bezrukavnikov2016}
For every two-sided cell $\mathbf c$,
\[
 \Psi\bigl(
 \langle\mathcal F_y:
   y\in\mathbf c'\cap{}^J\widehat W,
   \ \mathbf c'\preceq_{LR}\mathbf c\rangle_{\mathrm{Serre}}
 \bigr)
 =
 \{M\in\mathscr P_A:
   \Supp M\subseteq\overline{\OO_{\mathbf c}}\}.
\]
In particular, $\Supp K_y=\overline{\OO_{\mathbf c}}$ for every
$y\in\mathbf c\cap{}^J\widehat W$.

\item \cite[Theorem~6.2.1 and Section~6.2.2]{bezrukavnikov2013a}\textup{, }%
\cite[Theorem~54]{bezrukavnikov2016}
For each two-sided cell $\mathbf c$, the simple objects of $\mathscr P_A$
with support $\overline{\OO_{\mathbf c}}$ are the intermediate extensions
of equivariantly simple $A|_{\OO_{\mathbf c}}$-modules placed in degree
$a(\mathbf c)$.
\end{enumerate}
\end{prop}
\begin{remark}
The same cohomological bounds, support characterization, and
intermediate-extension description hold for the $A$-bimodule complex
corresponding to an Iwahori IC sheaf; this follows by forgetting torus
equivariance, which preserves simple perverse sheaves and corresponds to
direct image along the closed embedding of Steinberg spaces in
\cite[(23), Theorems~54(c) and~55]{bezrukavnikov2016}.
\end{remark}
Set
\[
 \mathcal V
 =\NN\setminus(\overline{\OO_{\mathbf c_0}}\setminus\OO_{\mathbf c_0}),
 \qquad
 j\colon\OO_{\mathbf c_0}\hookrightarrow\mathcal V.
\]
Then $\mathcal V$ is open in $\NN$ and $j$ is a closed immersion. For each
$y\in X\cap\mathbf c_0$, let $M_y$ be the equivariantly simple
$A|_{\OO_{\mathbf c_0}}$-module determined by
\[
 K_y|_{\mathcal V}\cong j_*M_y[-a_I].
\]

\begin{prop}
\label{prop:coherent-convolution}
The following hold.
\begin{enumerate}
\item \cite[Theorems~1--2]{bezrukavnikov2016}
The monoidal equivalence
\[
 D^b_{\mathcal I}(\Fl,\Bbbk)
 \simeq
 \operatorname{DGCoh}^{G^\vee}
 (\widetilde\NN\times^L_{\gdual}\widetilde\NN)
\]
with the derived category of $G^\vee$-equivariant coherent sheaves on the
derived Steinberg variety is compatible with the right convolution action on
$D^b_{\mathrm{Wh}}(\Fl,\Bbbk)$. Specifically, if
$\mathcal F\in D^b_{\mathrm{Wh}}(\Fl,\Bbbk)$ and $C_{\mathcal K}$ is the
$A$-bimodule complex corresponding to
$\mathcal K\in D^b_{\mathcal I}(\Fl,\Bbbk)$, then
\[
 \Psi(\mathcal F\star\mathcal K)
 \cong
 \Psi(\mathcal F)\otimes_A^L C_{\mathcal K}.
\]

\item \cite[Proposition~1 and Remark~1]{arkhipov2009}\textup{, }%
\cite[Section~6.4.1]{bezrukavnikov2013a}
For the $\mathbb G_m$-action $z\cdot u=z^{-2}u$ on $\NN$,
the degree-$r$ morphisms between graded lifts are those that become
equivariant after twisting the target by $z\mapsto z^r$, and they have
Frobenius weight $r$. For each $y\in X\cap\mathbf c_0$, we equip
$K_y=\Psi(\mathcal F_y)$ with the graded lift corresponding to the
weight-zero Whittaker sheaf $\mathcal F_y=\operatorname{Av}_{\mathrm{Wh}}(\IC_y^0)$,
and $M_y$ with the graded lift induced via the restriction
$K_y|_{\mathcal V}\cong j_*M_y[-a_I]$.

\item \cite[Theorem~1(a),(b)]{gaitsgory2001}\textup{, }%
\cite[Sections~3.3.1--3.3.2, Proposition~3]{arkhipov2009}
For a finite-dimensional $G^\vee$-module $V$, let $Z_V$ be the
corresponding central perverse sheaf. Convolution with $Z_V$ is perverse
exact, and for $\mathcal F\in D^b_{\mathrm{Wh}}(\Fl,\Bbbk)$ we have
\[
 \Psi(\mathcal F\star Z_V)
 \cong\Psi(\mathcal F)\otimes V.
\]
For $e\in\OO_{\mathbf c_0}$ and a $G^\vee$-equivariant coherent
$A|_{\OO_{\mathbf c_0}}$-module $M$, write
$M_e=M\otimes_{\mathcal O_{\OO_{\mathbf c_0}}}\kappa(e)$. Passing to the
fiber at $e$, tensoring with $V$ becomes
\[
 M_e\longmapsto
 M_e\otimes
 \operatorname{Res}^{G^\vee}_{(G^\vee)^e}V,
\]
and the logarithm of monodromy $Z_V\to Z_V(-1)$ acts on the underlying
geometric fiber $M_e\otimes V$ by
\[
 m\otimes v\longmapsto m\otimes ev.
\]
\end{enumerate}
\end{prop}

\begin{prop}\label{cor:costandard-tilting}
For every $w\in\widehat W$, we have $\mathsf H^j(C_{\nabla_w^0})=0$ for all
$j>0$. Moreover, for every Whittaker tilting object $\mathcal T$, the complex
$\Psi(\mathcal T)$ is a projective right $A$-module concentrated in degree
zero.
\end{prop}

\begin{proof}
Set $D^{\le 0}:=\{M\in D^b\operatorname{Coh}^{G^\vee}(\mathcal N,A):\mathsf H^j(M)=0\text{ for all }j>0\}$.
For each $s\in\mathcal S$, right $t$-exactness of the transposed braid
action of $\nabla_s^0$ \cite[Section~11.2, proof of Theorem~54]{bezrukavnikov2016}
implies that $M\otimes_A^L C_{\nabla_s^0}\in D^{\le 0}$ whenever $M\in D^{\le 0}$.
Choose a reduced expression $w=s_{i_1}\cdots s_{i_r}$ ($s_{i_k}\in\mathcal S$), so that
$\nabla_w^0\cong\nabla_{s_{i_1}}^0*\cdots*\nabla_{s_{i_r}}^0$. Since $A\in D^{\le 0}$,
Proposition~\ref{prop:coherent-convolution}(i) yields
\[
  C_{\nabla_w^0}\cong A\otimes_A^L C_{\nabla_w^0}
  \cong\bigl(\cdots(A\otimes_A^L C_{\nabla_{s_{i_1}}^0})\cdots\bigr)\otimes_A^L C_{\nabla_{s_{i_r}}^0}
  \in D^{\le 0},
\]
and hence $\mathsf H^j(C_{\nabla_w^0})=0$ for all $j>0$.

For the second assertion, write $\operatorname{For}$ for forgetting $G^\vee$-equivariance, and let
$\mathsf{Ex}_+,\mathsf{Ex}_-\subset D^b\operatorname{Coh}(\widetilde{\mathcal N})$ be the exotic hearts
for the fundamental and opposite alcoves, respectively. By
\cite[Proposition~2.9]{bezrukavnikovmortonferguson2026}, we have
$\operatorname{For}(\Phi_+(\mathcal T))\in\operatorname{Proj}(\mathsf{Ex}_+)$. By
\cite[Section~1.8.1 and Theorem~1.8.2(a)(2),(e)]{bezrukavnikov2013a}, $\widetilde w_0^{-1}$ maps
$\mathsf{Ex}_+$ equivalently onto $\mathsf{Ex}_-$, which has projective generator $E_0^*$; hence we
obtain equivalences
\[
  \operatorname{Proj}(\mathsf{Ex}_+)
  \xrightarrow[\sim]{\;\widetilde w_0^{-1}\;}
  \operatorname{Proj}(\mathsf{Ex}_-)
  \xrightarrow[\sim]{\;R\pi_*R\mathcal Hom(E_0^*,-)\;}
  \operatorname{proj}(A)\subset\operatorname{Coh}(\mathcal N,A).
\]
Consequently,
\[
  \operatorname{For}\bigl(\Psi(\mathcal T)\bigr)
  \cong R\pi_*R\mathcal Hom\bigl(E_0^*,\widetilde w_0^{-1}\operatorname{For}(\Phi_+(\mathcal T))\bigr)
  \in\operatorname{proj}(A)\subset\operatorname{Coh}(\mathcal N,A),
\]
so $\Psi(\mathcal T)$ is a projective right $A$-module concentrated in degree $0$.
\end{proof}

\subsection{The parahoric algebra on the orbit closure}\label{sec:orbit-algebra}

The Schubert variety $\overline{\Fl}_{w_I}=\mathcal P_I/\mathcal I$
is smooth of dimension $a_I$. By proper base change for
$\Fl\times_{\Fl_I}\Fl$, right convolution with its constant sheaf is
isomorphic to $q_I^*q_{I,!}$. Since $q_I^!=q_I^*[2a_I](a_I)$, the
$A$-bimodule complex $C_I$ corresponding to $\IC_{w_I}[a_I](a_I)$
satisfies
\[
 \Gamma_I\cong(-)\star\IC_{w_I}[a_I](a_I),
 \qquad
 \Psi(\Gamma_I\mathcal F)
 \cong\Psi(\mathcal F)\otimes_A^L C_I.
\]
From the unit of the adjunction $q_{I,!}\dashv q_I^!$ and the monad
multiplication $q_I^!\varepsilon q_{I,!}$, we obtain bimodule morphisms
\[
 A\longrightarrow C_I,\qquad
 C_I\otimes_A^L C_I\longrightarrow C_I.
\]
For $K\in D^b_{\mathrm{Wh}}(\Fl_I,\Bbbk)$, the adjunction counit
induces a right $C_I$-action
\begin{equation}\label{eq:parahoric-realization}
 \Psi\bigl(q_I^!(\varepsilon_K)\bigr)\colon
 \Psi(q_I^!K)\otimes_A^L C_I\longrightarrow\Psi(q_I^!K).
\end{equation}
By naturality of the counit, $\Psi(q_I^!f)$ is $C_I$-linear for every
morphism $f\colon K\to K'$. Let
$Y=\overline{\OO_{\mathbf c_0}}_{\mathrm{red}}$, with closed immersion
$i_Y\colon Y\hookrightarrow\NN$ and ideal sheaf
$\mathscr I_Y\subset\mathcal O_{\NN}$.

\begin{lem}\label{lem:orbit-algebra}
The following hold.
\begin{enumerate}
\item We have $\mathsf H^j(C_I)=0$ for all $j\ne0$, and $C_I$ is an
associative unital algebra.

\item There exists a $G^\vee$-equivariant coherent
$\mathcal O_Y$-algebra $\Dalg_Y$, torsion-free over $\mathcal O_Y$, such
that
\[
 C_I\cong i_{Y,*}\Dalg_Y.
\]
For $\Dalg=\Dalg_Y|_{\OO_{\mathbf c_0}}$, the $A|_{\OO_{\mathbf c_0}}$-bimodule
$\Dalg$ is equivariantly simple, and
\[
 C_I|_{\mathcal V}\cong j_*\Dalg,\qquad
 A|_{\mathcal V}\twoheadrightarrow j_*\Dalg.
\]
\end{enumerate}
\end{lem}

\begin{proof}
\textup{(i)}
In $D^b_{\mathcal I}(\Fl,\Bbbk)$, $\IC_{w_I}[a_I](a_I)$ admits a Schubert
filtration with subquotients $\nabla_w^0[\ell(w)](\ell(w)/2)$ ($w\in W_I$).
Since $\ell(w)\ge 0$, Proposition~\ref{cor:costandard-tilting} yields
\[
  \mathsf H^j\bigl(C_{\nabla_w^0}[\ell(w)]\bigr)
  =\mathsf H^{j+\ell(w)}(C_{\nabla_w^0})=0
  \qquad(w\in W_I,\;j>0),
\]
whence $\mathsf H^{>0}(C_I)=0$.

By Proposition~\ref{prop:coherent-perversity}(i),(ii), $C_I[-a_I]$ is perverse
coherent with $\Supp C_I=Y$. Combining this with Theorem~\ref{thm:cell-orbit},
we obtain for every nilpotent orbit $\OO_{\mathbf c}\subseteq\NN$ that
  $\OO_{\mathbf c}\not\subseteq Y$ implies $Ri_{\OO_{\mathbf c}}^!C_I=0$,
   and that $\OO_{\mathbf c}\subseteq Y$ implies $a(\mathbf c)\ge a_I
  \ \text{ and }\
  \mathsf H^r(Ri_{\OO_{\mathbf c}}^!C_I)=0\,\bigl(r<a(\mathbf c)-a_I\bigr)$.
In particular, $\mathsf H^{<0}(Ri_{\OO_{\mathbf c}}^!C_I)=0$ for all
$\OO_{\mathbf c}\subseteq\NN$. \\Since the zero perversity on $[\NN/G^\vee]$
defines the standard coherent $t$-structure
\cite[Definition~3.2, Lemma~3.3, and Section~3.2]{arinkinbezrukavnikov2010},
we have $\mathsf H^{<0}(C_I)=0$, and thus $\mathsf H^j(C_I)=0$ for all
$j\neq 0$. Applying $\mathsf H^0$ to $A\to C_I$ and
$C_I\otimes_A^L C_I\to C_I$ yields
\[
  A\longrightarrow C_I,
  \qquad
  C_I\otimes_A C_I\cong \mathsf H^0(C_I\otimes_A^L C_I)\longrightarrow C_I,
\]
endowing $C_I$ with an associative unital algebra structure.

\smallskip
\noindent\textup{(ii)}
By Proposition~\ref{prop:coherent-perversity}(iii), $C_I[-a_I]$ is the
intermediate extension of $\Dalg_0[-a_I]$ for a nonzero equivariantly simple
$A|_{\OO_{\mathbf c_0}}$-bimodule $\Dalg_0$; in particular,
$C_I|_{\mathcal V}\cong j_*\Dalg_0$. For every orbit
$\OO_{\mathbf c}\subseteq Y\setminus\OO_{\mathbf c_0}$,
Theorem~\ref{thm:cell-orbit}(i) gives $a(\mathbf c)>a_I$. The bound
proved in~\textup{(i)} therefore implies $\mathsf H^0(Ri_{\OO_{\mathbf c}}^!C_I)=0$. Thus every
$G^\vee$-equivariant coherent subsheaf $K\subseteq C_I$ supported on
$Y\setminus\OO_{\mathbf c_0}$ vanishes.

Since $j\colon\OO_{\mathbf c_0}\hookrightarrow\mathcal V$ is closed with
ideal sheaf $\mathscr I_Y|_{\mathcal V}$, we have
$(\mathscr I_Y C_I)|_{\mathcal V}\cong\mathscr I_Y|_{\mathcal V}\cdot j_*\Dalg_0=0$.
This implies that $\mathscr I_Y C_I$ is supported on $Y\setminus\OO_{\mathbf c_0}$,
so $\mathscr I_Y C_I=0$. Hence $C_I\cong i_{Y,*}\Dalg_Y$ for a
$G^\vee$-equivariant coherent $\mathcal O_Y$-algebra $\Dalg_Y$.
The subsheaf $i_{Y,*}\operatorname{tors}_{\mathcal O_Y}(\Dalg_Y)\subseteq C_I$
is also supported on $Y\setminus\OO_{\mathbf c_0}$, so
$\operatorname{tors}_{\mathcal O_Y}(\Dalg_Y)=0$.
Restricting to $\mathcal V$ yields $C_I|_{\mathcal V}\cong j_*\Dalg$, where
$\Dalg=\Dalg_Y|_{\OO_{\mathbf c_0}}\cong\Dalg_0$ is equivariantly simple. For
the unit morphism $u\colon A|_{\mathcal V}\to j_*\Dalg$, we have
$1_{\Dalg}\in\Gamma(\mathcal V,\operatorname{im}(u))$, so
$0\neq\operatorname{im}(u)\subseteq j_*\Dalg$ is a $G^\vee$-equivariant
$A|_{\mathcal V}$-subbimodule; equivariant simplicity of $\Dalg$ forces
$\operatorname{im}(u)=j_*\Dalg$, i.e., $A|_{\mathcal V}\twoheadrightarrow j_*\Dalg$.
\end{proof}

\section{Multiplicities for \texorpdfstring{$a(y)=a_I$}{a(y)=a\_I}}
\label{sec:parahoric-multiplicity}
\label{sec:boundary-bounds}
\label{sec:centralizer-bounds}

\subsection{Reduction to \texorpdfstring{$\Dalg$}{D} on \texorpdfstring{$\OO_{\mathbf c_0}$}{Oc0}}
\label{sec:orbit-extension-transport}

By Proposition~\ref{prop:two-a-values}(i), we have
\[
 X\cap\mathbf c_0=\{y\in X:a(y)=a_I\}.
\]
Choose an $\mathfrak{sl}_2$-triple $(e,h,f)$ with $e\in\OO_{\mathbf c_0}$,
and put
\[
 F=Z_{G^\vee}(e,h,f),\qquad
 U=R_u\bigl((G^\vee)^e\bigr),
\]
so that $(G^\vee)^e=F\ltimes U$. Since $U$ is connected,
\[
 A_{G^\vee}(e)=(G^\vee)^e/\bigl((G^\vee)^e\bigr)^\circ\cong F/F^\circ.
\]

\begin{lem}\label{lem:orbit-fiber-algebra}
The following hold.
\begin{enumerate}
\item Let $\Omega$ be the set of isomorphism classes of simple right
$\Dalg_e$-modules, with representatives $S_i$ ($i\in\Omega$). Then
\[
 A_e\twoheadrightarrow\Dalg_e
 \cong\prod_{i\in\Omega}\End(S_i)^{\mathrm{op}},
\]
and $F$ acts transitively on $\Omega$.

\item For every $y\in X\cap\mathbf c_0$, we have
$M_y\in\operatorname{Coh}^{G^\vee}(\OO_{\mathbf c_0},\Dalg)$. Moreover,
\[
 \Hom_{\Dalg_e}(S_i,M_{x,e})\ne0 \qquad (i\in\Omega).
\]
\end{enumerate}
\end{lem}

\begin{proof}
\textup{(i)}
By Lemma~\ref{lem:orbit-algebra}(ii), the map $A_e\to\Dalg_e$ is surjective
and $\Dalg_e$ has no nonzero proper $(G^\vee)^e$-stable two-sided ideal.
In particular, $\rad\Dalg_e=0$, so $\Dalg_e$ is semisimple and
\[
 \Dalg_e\cong\prod_{i\in\Omega}\End(S_i)^{\mathrm{op}}.
\]
Since $(G^\vee)^e$-stable subsets of $\Omega$ correspond to
$(G^\vee)^e$-stable two-sided ideals of $\Dalg_e$, the group $(G^\vee)^e$
acts transitively on $\Omega$. Because $U$ is connected, it acts trivially
on $\Omega$, and hence $F$ acts transitively on $\Omega$.

\smallskip
\noindent\textup{(ii)}
By Lemma~\ref{lem:partial-flag-extensions}(ii) and
\eqref{eq:parahoric-realization}, the complex
$K_y|_{\mathcal V}\cong j_*M_y[-a_I]$ carries a right $j_*\Dalg$-action.
Taking $\mathsf H^{a_I}$ and restricting to $\OO_{\mathbf c_0}$, we obtain
a unital associative action
\[
 M_y\otimes_{A|_{\OO_{\mathbf c_0}}}\Dalg\longrightarrow M_y,
\]
so $M_y\in\operatorname{Coh}^{G^\vee}(\OO_{\mathbf c_0},\Dalg)$. Finally,
the set $\{i\in\Omega:\Hom_{\Dalg_e}(S_i,M_{x,e})\ne0\}$ is nonempty and
$F$-stable, so it equals $\Omega$ by \textup{(i)}.
\end{proof}

\begin{lem}\label{lem:orbit-first-extensions}
For $y\in X\cap\mathbf c_0$ with $y\ne x$, there is a natural isomorphism
\[
 \Ext^1_{\Perv_{\mathcal I}(\Fl,\Bbbk)}(\IC_x^0,\IC_y^0)
 \cong
 \Ext^1_{\Dalg,G^\vee}(M_x,M_y)_{\mathrm{wt}=1}.
\]
\end{lem}

\begin{proof}
By Proposition~\ref{prop:coherent-perversity}(ii) and restriction to the
open subscheme $\mathcal V\subset\NN$
\cite[Sections~6.2.2 and~6.4.1]{bezrukavnikov2013a}, the functor
$K\mapsto\mathsf H^{a_I}(K|_{\mathcal V})$ identifies the Serre subquotient
\[
 \{M\in\mathscr P_A:\Supp M\subseteq\overline{\OO_{\mathbf c_0}}\}\big/
 \{M\in\mathscr P_A:\Supp M\subseteq\overline{\OO_{\mathbf c_0}}\setminus\OO_{\mathbf c_0}\}
\]
with the category of $G^\vee$-equivariant coherent $A|_{\mathcal V}$-modules
supported on $\OO_{\mathbf c_0}$. By Proposition~\ref{prop:whittaker-quotient}
and Lemma~\ref{lem:serre-weight-one}, we therefore have
\[
 \Ext^1_{\Perv_{\mathcal I}(\Fl,\Bbbk)}(\IC_x^0,\IC_y^0)
 \cong
 \Ext^1_{A|_{\mathcal V},G^\vee}(j_*M_x,j_*M_y)_{\mathrm{wt}=1}.
\]
Since $A|_{\mathcal V}\twoheadrightarrow j_*\Dalg$ by
Lemma~\ref{lem:orbit-algebra}(ii), we have an injection
\[
 \Ext^1_{\Dalg,G^\vee}(M_x,M_y)_{\mathrm{wt}=1}
 \hookrightarrow
 \Ext^1_{A|_{\mathcal V},G^\vee}(j_*M_x,j_*M_y)_{\mathrm{wt}=1}.
\]
To prove surjectivity, consider an extension class on the right-hand side.
Under the preceding isomorphisms, it corresponds to a short exact sequence
\[
 0\longrightarrow\mathcal F_y\longrightarrow\mathcal E
 \longrightarrow\mathcal F_x\longrightarrow0
\]
in $\Perv_{\mathrm{Wh}}(\Fl,\Bbbk)$, whose morphisms commute with the
canonical $\Gamma_I$-actions by Lemma~\ref{lem:partial-flag-extensions}(iii).
Applying $\Psi$ and \eqref{eq:parahoric-realization}, restricting to
$\mathcal V$, and taking $\mathsf H^{a_I}$, we obtain an exact sequence
\[
 0\longrightarrow j_*M_y\longrightarrow P
 \longrightarrow j_*M_x\longrightarrow0
\]
together with a unital right $j_*\Dalg$-action
$P\otimes_{A|_{\mathcal V}}j_*\Dalg\to P$ compatible with the extension
maps. In particular, $P\ker(A|_{\mathcal V}\to j_*\Dalg)=0$, so the
extension comes from $\Ext^1_{\Dalg,G^\vee}(M_x,M_y)_{\mathrm{wt}=1}$.
\end{proof}

\subsection{Equivariant descent, multiplicity spaces, and \texorpdfstring{$\gdual^e(1)$}{g\^{}ve(1)}}
\label{sec:equivariant-descent}
\label{sec:centralizer-extensions}

Since $\OO_{\mathbf c_0}=G^\vee/(G^\vee)^e$, restriction to the fiber at $e$
defines an exact equivalence
\[
 \operatorname{Coh}^{G^\vee}(\OO_{\mathbf c_0},\Dalg)
 \xrightarrow{\sim}
 \operatorname{mod}_{\mathrm{fd}}^{(G^\vee)^e}(\Dalg_e),
 \qquad M\longmapsto M_e,
\]
with inverse $M\mapsto G^\vee\times^{(G^\vee)^e} M$.

Fix $i\in\Omega$, and let $F_i=\operatorname{Stab}_F(i)$.
The action of $F_i$ on $\End(S_i)^{\mathrm{op}}$ induces a homomorphism
$F_i\to\mathrm{PGL}(S_i)$. Define
\[
 \widetilde F_i
 =F_i\times_{\mathrm{PGL}(S_i)}
   \mathrm{GL}(S_i),
 \qquad
 1\longrightarrow\mathbb G_m
 \longrightarrow\widetilde F_i
 \longrightarrow F_i\longrightarrow1.
\]
The central $\mathbb G_m$ acts on $S_i$ by scalar multiplication; when
$|\Omega|=1$ (so that $\Omega=\{i\}$ and $F_i=F$), we write
$\widetilde F=\widetilde F_i$.

For $y\in X\cap\mathbf c_0$, set
\[
 V_y=\Hom_{\Dalg_e}(S_i,M_{y,e}),
\]
where $\Hom_{\Dalg_e}$ denotes homomorphisms of right $\Dalg_e$-modules
forgetting $(G^\vee)^e$-equivariance. Here $\widetilde F_i$ acts by
\[
 (\widetilde f\varphi)(s)
 =f\bigl(\varphi(\widetilde f^{-1}s)\bigr),
 \qquad \widetilde f\mapsto f\in F_i.
\]
Let $\chi(z)=z^{-1}$, and let $\operatorname{Rep}_\chi(\widetilde F_i)$
denote the category of finite-dimensional algebraic representations of
$\widetilde F_i$ with central character $\chi$ (and similarly for
$\widetilde F_i\ltimes U$). Writing $(M_{y,e})_i$ for the $S_i$-isotypic
component of $M_{y,e}$, we have
\[
 V_y\in\operatorname{Rep}_\chi(\widetilde F_i),
 \qquad
 S_i\otimes V_y\xrightarrow{\sim}(M_{y,e})_i,
 \quad s\otimes\varphi\longmapsto\varphi(s).
\]
The dual $S_i^*$ is a left $A_e$-module via $A_e\twoheadrightarrow\Dalg_e$,
with
\[
 (a\varphi)(s)=\varphi(sa),\qquad
 z|_{S_i^*}=z^{-1}\id\quad(z\in\mathbb G_m).
\]
For simple left $\Dalg_e$-modules, the corresponding central extensions are
identified via $z\mapsto z^{-1}$.

\begin{lem}\label{lem:equivariant-morita}
The following hold.
\begin{enumerate}
\item There is an exact equivalence
\[
 \operatorname{mod}_{\mathrm{fd}}^{(G^\vee)^e}(\Dalg_e)
 \xrightarrow{\sim}
 \operatorname{Rep}_\chi(\widetilde F_i\ltimes U),
 \qquad
 M\longmapsto\Hom_{\Dalg_e}(S_i,M).
\]

\item A representation
$V\in\operatorname{Rep}_\chi(\widetilde F_i\ltimes U)$ is simple if and
only if $U$ acts trivially on $V$ and $V|_{\widetilde F_i}$ is irreducible.
\end{enumerate}
\end{lem}

\begin{proof}
\textup{(i)}
Since $U$ is connected, it stabilizes the simple factor
$\operatorname{End}(S_i)^{\mathrm{op}}\subset\Dalg_e$, giving a homomorphism
$\rho_U\colon U\to\mathrm{PGL}(S_i)$. Because $U$ is unipotent, the projection
\[
  R_u\!\left(
  U\times_{\mathrm{PGL}(S_i)}\mathrm{GL}(S_i)
  \right)\xrightarrow{\;\sim\;}U
\]
inverts to a lift $\widetilde\rho_U\colon U\to\mathrm{GL}(S_i)$. Since
$\Hom_{\mathrm{alg}}(U,\mathbb G_m)=0$, the lift $\widetilde\rho_U$ is unique,
hence $\widetilde F_i$-equivariant, and combines with
$\widetilde F_i\to\mathrm{GL}(S_i)$ into a homomorphism
$\widetilde F_i\ltimes U\to\mathrm{GL}(S_i)$. Thus
$M\mapsto\Hom_{\Dalg_e}(S_i,M)$ defines an exact functor into
$\operatorname{Rep}_\chi(\widetilde F_i\ltimes U)$.

Conversely, for $V\in\operatorname{Rep}_\chi(\widetilde F_i\ltimes U)$, the
central $\mathbb G_m\subset\widetilde F_i$ acts on $S_i\otimes V$ via
$z\cdot\chi(z)=1$, so the $\widetilde F_i\ltimes U$-action descends to
$F_i\ltimes U$, yielding the exact functor
\[
  V\longmapsto \Ind_{F_i\ltimes U}^{(G^\vee)^e}(S_i\otimes V).
\]
For $M\in\operatorname{mod}_{\mathrm{fd}}^{(G^\vee)^e}(\Dalg_e)$, write
$M=\bigoplus_{j\in\Omega}M_j$ for its $\Dalg_e$-isotypic decomposition. Using
$F/F_i\xrightarrow{\sim}\Omega$ ($gF_i\mapsto g\cdot i$), $gM_i=M_{g\cdot i}$,
and the evaluation isomorphism
$S_i\otimes\Hom_{\Dalg_e}(S_i,M)\xrightarrow{\sim}M_i$, we obtain
\[
  \Ind_{F_i\ltimes U}^{(G^\vee)^e}\!\bigl(S_i\otimes\Hom_{\Dalg_e}(S_i,M)\bigr)
  \xrightarrow{\;\sim\;}
  \bigoplus_{gF_i\in F/F_i} gM_i
  =\bigoplus_{j\in\Omega}M_j=M.
\]
In the opposite direction, $(G^\vee)^e/(F_i\ltimes U)\cong F/F_i\cong\Omega$
gives $\bigl(\Ind_{F_i\ltimes U}^{(G^\vee)^e}(S_i\otimes V)\bigr)_i=S_i\otimes V$,
whence
\[
  \Hom_{\Dalg_e}\!\Bigl(S_i,\Ind_{F_i\ltimes U}^{(G^\vee)^e}(S_i\otimes V)\Bigr)
  =\Hom_{\Dalg_e}(S_i,S_i\otimes V)
  \cong V
\]
in $\operatorname{Rep}_\chi(\widetilde F_i\ltimes U)$. Thus the two functors
are mutually inverse exact equivalences.

\smallskip
\noindent\textup{(ii)}
Let $0\neq V\in\operatorname{Rep}_\chi(\widetilde F_i\ltimes U)$. Since
$U\trianglelefteq\widetilde F_i\ltimes U$ is unipotent, $0\neq V^U\subseteq V$
is a subobject in $\operatorname{Rep}_\chi(\widetilde F_i\ltimes U)$, so
simplicity of $V$ implies $V^U=V$. When $V^U=V$, the action factors through
$(\widetilde F_i\ltimes U)/U\cong\widetilde F_i$, whence
\[
  V\text{ simple in }\operatorname{Rep}_\chi(\widetilde F_i\ltimes U)
  \iff
  V^U=V\;\text{ and }\;V|_{\widetilde F_i}\text{ is irreducible.}
  \qedhere
\]
\end{proof}

For a two-sided cell $\mathbf c$, let
\[
 \cJ_{\mathbf c}
 =\bigoplus_{w\in\mathbf c}\Z t_w
\]
be Lusztig's asymptotic ring, with multiplication
\[
 t_ut_w
 =\sum_{y\in\mathbf c}
 [z^{a(\mathbf c)}]h_{u,w,y}(z)t_y.
\]
For $d,d'\in\mathcal D\cap\mathbf c$, we have
\[
 t_dt_{d'}=\delta_{d,d'}t_d,\qquad
 \sum_{d\in\mathcal D\cap\mathbf c}t_d=1
\]
\cite[Section~18.3]{lusztig2014}. Write $R(F)=K_0(\operatorname{Rep}(F))$.

\begin{prop}[{\cite[Theorem~4 and
Section~4.3]{bezrukavnikov2004b}}]
\label{prop:cell-multiplicity-basis}
The following hold.
\begin{enumerate}
\item The idempotent $t_{w_I}$ determines $\Omega$ and the extensions
$\widetilde F_i\to F_i$.

\item The idempotent $t_{d_{\mathbf c_0}}$ corresponds to an $F$-fixed
point with trivial central extension, and
\[
 t_{d_{\mathbf c_0}}\cJ_{\mathbf c_0}t_{d_{\mathbf c_0}}\cong R(F).
\]

\item The distinguished basis of
$t_{d_{\mathbf c_0}}\cJ_{\mathbf c_0}t_{w_I}$ corresponds to the
irreducible objects $V_y\in\operatorname{Rep}_\chi(\widetilde F_i)$.
For $V\in\operatorname{Rep}(F)$, the $R(F)$-action is given by
\[
 [V]\cdot[V_y]
 =[\operatorname{Res}_{F_i}^{F}V\otimes V_y],
\]
where $\operatorname{Res}_{F_i}^{F}V$ is pulled back to $\widetilde F_i$.
\end{enumerate}
\end{prop}

In the coherent realization of $\cJ_{\mathbf c_0}$
\cite[Proposition~8.25]{bezrukavnikov2023b},
\cite[Section~2.5, (3)]{bezrukavnikovdawydiakdobrovolska2023}, the
underlying $F$-set is the set of isomorphism classes of simple
$A_e$-modules with their projective stabilizer actions, and under
Propositions~\ref{prop:coherent-perversity}
and~\ref{prop:coherent-convolution}(i) each $t_w$ ($w\in\mathbf c_0$) is
represented by the $F$-equivariant $A_e$-bimodule
$\mathsf H^{a_I}(C_{\IC_w^0}|_{\mathcal V})\otimes_{\mathcal O_{\mathcal V}}\kappa(e)$.
For $w=w_I$, Lemmas~\ref{lem:orbit-algebra}(ii)
and~\ref{lem:orbit-fiber-algebra}(i) give
\[
  \mathsf H^{a_I}(C_{\IC_{w_I}^0}|_{\mathcal V})\otimes_{\mathcal O_{\mathcal V}}\kappa(e)
  \cong\Dalg_e\cong\prod_{i\in\Omega}\operatorname{End}(S_i)^{\mathrm{op}}
\]
as $F$-equivariant $A_e$-bimodules via $A_e\twoheadrightarrow\Dalg_e$.

If $y\sim_Rd_{\mathbf c_0}$ and $y\sim_Lw_I$, then by
Proposition~\ref{prop:cell-properties}(iv) we have
\[
 \mathcal L(y)=\mathcal L(d_{\mathbf c_0}),\qquad
 \mathcal R(y)=\mathcal R(w_I)=\mathcal S_I.
\]
Since $\mathcal L(d_{\mathbf c_0})\cap\mathcal S_J=\varnothing$, it follows
that $y\in{}^J\widehat W$ and $\ell(yw_I)=\ell(y)-a_I$, so $y\in X$.
Conversely, for any $y\in X\cap\mathbf c_0$, we have $y\sim_Lw_I$ by
Proposition~\ref{prop:two-a-values}(i), while $y\sim_Rd_{\mathbf c_0}$
because $d_{\mathbf c_0}$ lies in the right cell
$\mathbf c_0\cap{}^J\widehat W$. Thus
\[
 X\cap\mathbf c_0
 =\{y\in\widehat W:
       y\sim_Rd_{\mathbf c_0},\ y\sim_Lw_I\}.
\]
Put
\[
 \gdual^e(j)
 =\{v\in\gdual^e:[h,v]=jv\},
 \qquad
 \mathfrak u=\operatorname{Lie}U
 =\bigoplus_{j>0}\gdual^e(j).
\]
\begin{lem}\label{lem:unipotent-first-extensions}
Let $V$ and $W$ be irreducible objects of
$\operatorname{Rep}_\chi(\widetilde F_i)$, equipped with the trivial
$U$-action. Then
\[
 \Ext^1_{\operatorname{Rep}_\chi(\widetilde F_i\ltimes U)}(V,W)
 \cong
 \Hom_{\widetilde F_i}\bigl((\mathfrak u/[\mathfrak u,\mathfrak u])\otimes V,W\bigr).
\]
\end{lem}

\begin{proof}
Since $\widetilde F_i$ is linearly reductive, any extension
$0\to W\to E\to V\to 0$ in $\operatorname{Rep}_\chi(\widetilde F_i\ltimes U)$
splits over $\widetilde F_i$ as $E\cong W\oplus V$. Because $U$ is unipotent
acting trivially on $V$ and $W$ and $\operatorname{char}\Bbbk=0$, algebraic
$U$-actions on $W\oplus V$ extending those on $W$ and $V$ correspond
bijectively via differentiation to Lie algebra actions
\[
  x\cdot(w,v)=\bigl(b(x)(v),\,0\bigr),
  \qquad b\in\Hom_{\widetilde F_i}\bigl(\mathfrak u/[\mathfrak u,\mathfrak u],\Hom(V,W)\bigr).
\]
This map $b$ is independent of the $\widetilde F_i$-splitting, so tensor--Hom
adjunction yields
\[
  \operatorname{Ext}^1_{\operatorname{Rep}_\chi(\widetilde F_i\ltimes U)}(V,W)
  \cong\Hom_{\widetilde F_i}\bigl(\mathfrak u/[\mathfrak u,\mathfrak u],\Hom(V,W)\bigr)
  \cong\Hom_{\widetilde F_i}\bigl((\mathfrak u/[\mathfrak u,\mathfrak u])\otimes V,W\bigr).
  \qedhere
\]
\end{proof}

\begin{prop}[{\cite[Section~6.3.3,
property $(0^{***})$; Sections~6.4.1 and~6.4.4,
Lemma~(b)]{bezrukavnikov2013a}}]
\label{prop:canonical-orbit-grading}
Let $u,w\in X\cap\mathbf c_0$, and equip $M_u$ and $M_w$ with the gradings
induced by $\IC_u^0$ and $\IC_w^0$. For all $r\ne0$,
\[
 \Hom_{A_e}(M_{u,e},M_{w,e})_r
 =
 \Hom_{\Dalg_e}(M_{u,e},M_{w,e})_r=0.
\]
In particular, for the simple factor indexed by $i$,
\[
 \Hom(V_u,V_w)_r=0\qquad(r\ne0).
\]
\end{prop}

\begin{prop}\label{prop:orbit-multiplicities}
\label{prop:ordinary-centralizer-formula}
The following hold.
\begin{enumerate}
\item For $y\in X\cap\mathbf c_0$ with $y\ne x$,
\[
 m_y=
 \dim\Hom_{\widetilde F_i}(\gdual^e(1)\otimes V_x,V_y).
\]

\item We have
\[
 \sum_{y\in X\cap\mathbf c_0}m_y^2
 =
 \dim\End_{\widetilde F_i}(\gdual^e(1)\otimes V_x)
 -
 \bigl(\dim\Hom_{\widetilde F_i}(\gdual^e(1)\otimes V_x,V_x)\bigr)^2.
\]

\item If $|\Omega|=\dim V_x=1$, then $\widetilde F\to F$ splits and
\[
 \sum_{y\in X\cap\mathbf c_0}m_y^2
 =
 \dim\End_F(\gdual^e(1))
 -
 \bigl(\dim(\gdual^e(1))^F\bigr)^2.
\]
\end{enumerate}
\end{prop}

\begin{proof}
\textup{(i)}
Combining Theorem~\ref{thm:multiplicity-first-extensions},
Lemma~\ref{lem:orbit-first-extensions}, equivariant descent, and
Lemmas~\ref{lem:equivariant-morita} and~\ref{lem:unipotent-first-extensions},
we obtain
\[
  m_y
  =\dim\Ext^1_{\Dalg,G^\vee}(M_x,M_y)_{\mathrm{wt}=1}
  =\dim\Hom_{\widetilde F_i}
   (\mathfrak u/[\mathfrak u,\mathfrak u]\otimes V_x,V_y)_{\mathrm{wt}=1}.
\]
Let $\lambda\colon\mathbb G_m\to G^\vee$ be the cocharacter of $(e,h,f)$, and
decompose $\mathfrak u/[\mathfrak u,\mathfrak u]=\bigoplus_{j\ge 1}\mathfrak u/[\mathfrak u,\mathfrak u](j)$
into $\operatorname{ad} h$-eigenspaces; since
$[\mathfrak u,\mathfrak u]\subseteq\bigoplus_{j\ge 2}\gdual^e(j)$, we have
$\mathfrak u_{\mathrm{ab}}(1)=\gdual^e(1)$. Under $u\mapsto t^{-2}u$, the pair
$(\lambda(t),t)$ fixes $e$, acts by $t^j$ on $\mathfrak u_{\mathrm{ab}}(j)$,
and acts trivially on $\Hom(V_x,V_y)$ by
Proposition~\ref{prop:canonical-orbit-grading}. Thus $(\lambda(t),t)$ acts by
$t^{-j}$ on
$\Hom_{\widetilde F_i}(\mathfrak u/[\mathfrak u,\mathfrak u](j)\otimes V_x,V_y)
\cong\Hom_{\widetilde F_i}(\mathfrak u/[\mathfrak u,\mathfrak u](j),\Hom(V_x,V_y))$,
which corresponds to Frobenius weight $j$ via the Tate twist $(j/2)$
\cite[Section~6.4.1]{bezrukavnikov2013a}. Hence
\[
  \Hom_{\widetilde F_i}(\mathfrak u/[\mathfrak u,\mathfrak u]\otimes V_x,V_y)_{\mathrm{wt}=1}
  =\Hom_{\widetilde F_i}\bigl(\mathfrak u_{\mathrm{ab}}(1)\otimes V_x,V_y\bigr)
  =\Hom_{\widetilde F_i}\bigl(\gdual^e(1)\otimes V_x,V_y\bigr).
\]

\smallskip
\noindent\textup{(ii)}
By Proposition~\ref{prop:cell-multiplicity-basis}(iii),
$\{V_y:y\in X\cap\mathbf c_0\}$ is a complete set of simple objects of
$\operatorname{Rep}_\chi(\widetilde F_i)$. By semisimplicity, \textup{(i)},
and $m_x=0$,
\begin{align*}
  \dim\operatorname{End}_{\widetilde F_i}\bigl(\gdual^e(1)\otimes V_x\bigr)
  &=\sum_{y\in X\cap\mathbf c_0}
    \bigl(\dim\Hom_{\widetilde F_i}(\gdual^e(1)\otimes V_x,V_y)\bigr)^2\\
  &=\bigl(\dim\Hom_{\widetilde F_i}(\gdual^e(1)\otimes V_x,V_x)\bigr)^2
    +\sum_{y\in X\cap\mathbf c_0}m_y^2.
\end{align*}

\smallskip
\noindent\textup{(iii)}
Since $|\Omega|=\dim V_x=1$, we have $F_i=F$; the $\widetilde F$-action on
$V_x^*$ (with central character $\chi^{-1}(z)=z$) defines a retraction
$\widetilde F\to\mathbb G_m$, splitting $\widetilde F\to F$. Via the
equivalence
\[
  \operatorname{Rep}(F)\xrightarrow{\;\sim\;}
  \operatorname{Rep}_\chi(\widetilde F),
  \qquad V\longmapsto V\otimes V_x,
\]
and complete reducibility of $F$-modules, we obtain
\[
  \dim\operatorname{End}_{\widetilde F}\bigl(\gdual^e(1)\otimes V_x\bigr)
  =\dim\operatorname{End}_F\bigl(\gdual^e(1)\bigr),
\]
\[
  \dim\Hom_{\widetilde F}\bigl(\gdual^e(1)\otimes V_x,V_x\bigr)
  =\dim\Hom_F\bigl(\gdual^e(1),\Bbbk\bigr)
  =\dim\bigl(\gdual^e(1)\bigr)^F,
\]
and \textup{(iii)} follows directly from \textup{(ii)}.
\end{proof}

\subsection{Simplicity of \texorpdfstring{$M_{x,e}$}{Mx,e} and splitting criteria}
\label{sec:vacuum-criteria}
\label{sec:finite-root-vacuum}
We next establish criteria for the condition $|\Omega|=\dim V_x=1$ in
Proposition~\ref{prop:orbit-multiplicities}(iii). When $|\Omega|=1$, we set
\[
 R_\chi(F)=K_0\bigl(\operatorname{Rep}_\chi(\widetilde F)\bigr).
\]

\begin{prop}\label{prop:vacuum-simplicity}
The following hold.
\begin{enumerate}
\item Multiplication by $t_x$ induces a surjection
\[
 t_{w_I}\cJ_{\mathbf c_0}t_{w_I}
 \longrightarrow
 \bigoplus_{y\in X\cap\mathbf c_0}\Z t_y,
 \qquad h\longmapsto t_xh.
\]
When $|\Omega|=1$, this becomes
\[
 R(F)\twoheadrightarrow R_\chi(F),
 \qquad [W]\longmapsto[V_x\otimes W].
\]
In particular, $\dim V_x$ divides $\dim V$
for every $V\in\operatorname{Rep}_\chi(\widetilde F)$.

\item If $S_i$ admits an $F$-action compatible with its $\Dalg_e$-module
structure, then
\[
 |\Omega|=\dim V_x=1,
\]
the extension $\widetilde F\to F$ splits, and $M_{x,e}\cong S_i$ as right
$\Dalg_e$-modules.

\item The conclusions of \textup{(ii)} hold if $F$ is connected and
$[F,F]$ is simply connected.
\end{enumerate}
\end{prop}

\begin{proof}
\textup{(i)}
For $y\in X\cap\mathbf c_0$, it follows from
Proposition~\ref{prop:vacuum-labels}(iii) that
\[
 y=(xw_I)(w_Ix^{-1}y),
 \qquad
 \ell(y)=\ell(xw_I)+\ell(w_Ix^{-1}y).
\]
Consequently, $y\preceq_Lw_Ix^{-1}y\preceq_Rw_I$ and
$a_I\le a(w_Ix^{-1}y)\le a(y)=a_I$. By
Proposition~\ref{prop:cell-properties}(iii), we obtain
\[
 w_Ix^{-1}y\sim_Lw_I,\qquad
 w_Ix^{-1}y\sim_Rw_I,
\]
so $t_{w_Ix^{-1}y}\in t_{w_I}\cJ_{\mathbf c_0}t_{w_I}$. By
Lemma~\ref{lem:parabolic-products}(iii), we have
\[
 t_xt_{w_Ix^{-1}y}
 =t_y+
 \sum_{\substack{v\in X\cap\mathbf c_0\\v<y}}
 h_{xw_I,w_Ix^{-1}y,v}\,t_v.
\]
Surjectivity therefore follows by induction on $\ell(y)$.

When $|\Omega|=1$, this map is identified via
Proposition~\ref{prop:cell-multiplicity-basis} with multiplication by
$[V_x]$, namely $R(F)\twoheadrightarrow R_\chi(F)$,
$[W]\mapsto[V_x\otimes W]$. Thus, for every
$V\in\operatorname{Rep}_\chi(\widetilde F)$, there exists $\alpha\in R(F)$
such that $[V]=[V_x]\cdot\alpha$. Applying the dimension homomorphism to
$\Z$, we conclude that $\dim V_x$ divides $\dim V$.

\smallskip
\noindent\textup{(ii)}
Since $S_i$ carries an $F$-action compatible with its $\Dalg_e$-module
structure, $F$ stabilizes the simple factor $\End(S_i)^{\mathrm{op}}$ of
$\Dalg_e$. Thus $F_i=F$, and hence $\Omega=\{i\}$ by
Lemma~\ref{lem:orbit-fiber-algebra}(i). The $F$-action on $S_i$ defines a
splitting of $\widetilde F\to F$, so $\operatorname{Rep}_\chi(\widetilde F)$
contains a one-dimensional representation. By \textup{(i)}, we obtain
$\dim V_x=1$, and therefore $M_{x,e}\cong S_i\otimes V_x\cong S_i$ as
right $\Dalg_e$-modules.

\smallskip
\noindent\textup{(iii)}
Since $F$ is connected, it acts trivially on the finite set $\Omega$, so
$\Omega=\{i\}$ by Lemma~\ref{lem:orbit-fiber-algebra}(i). Because $[F,F]$
is simply connected, the extension $\widetilde F\to F$ splits by
\cite[Proposition~1.4]{kumar2006}. Pulling back the $\widetilde F$-action on
$S_i$ along a splitting equips $S_i$ with a compatible $F$-action, and the
conclusions follow from \textup{(ii)}.
\end{proof}
\begin{lem}\label{bc:lem:global-capacity-supported-projector}
Identify the Springer fiber $\mathcal B_e=\pi^{-1}(e)$ with its image in $G^\vee/B^\vee$.
\begin{enumerate}
\item Suppose $G^\vee$ is of classical type and fix an isomorphism $\Bbbk\simeq\C$.
Recall the sign representation $\operatorname{sgn}$ from Section~\ref{sec:vacuum-orbit}.
If the Springer action on Betti cohomology satisfies
\[
 \dim\Hom_{W_{\mathrm{lin}}}\bigl(\operatorname{sgn},H^*(\mathcal B_e,\Qnum)\bigr)=1,
\]
then $|\Omega|=1$.

\item Let $G^\vee_{\mathrm{sc}}$ be the simply connected cover of $G^\vee$,
with center $Z$ and weight lattice $P(G^\vee_{\mathrm{sc}})$.
Suppose that $T^*(G^\vee/P_K)\to Y$ is an isomorphism over $\OO_{\mathbf c_0}$
for a standard parabolic $P_K$ with $K\subseteq J$, and that
$u\in W\ltimes P(G^\vee_{\mathrm{sc}})$ satisfies
\[
 u\mathcal S_Iu^{-1}=\mathcal S_K,\qquad
 \ell(us)=\ell(u)+1\quad(s\in\mathcal S_I).
\]
Then $\Omega=\{i\}$, and $S_i^*$ and $S_i$ admit mutually dual
$(G^\vee_{\mathrm{sc}})^e$-actions compatible with their $\Dalg_e$-module structures.
The central character of $S_i^*$ is
\[
 \chi_Z(S_i^*)
 =\chi_Z(\mathcal O(-\rho^\vee))\,\chi_Z(\mathcal U_u^{-1}),
\]
where $\rho^\vee$ is the half sum of the positive roots of $G^\vee_{\mathrm{sc}}$
and $\mathcal U_u$ is the $G^\vee_{\mathrm{sc}}$-equivariant coherent
$A$-bimodule complex corresponding to $\Delta_u^0$.
\end{enumerate}
\end{lem}

\begin{proof}
\textup{(i)}
Put $V_{\Qnum}=K_0(A_e\text{-}\mathrm{mod}_{\mathrm{fd}})_{\Qnum}$ and write
$\sigma(w)[M]=[C_{\nabla_w^0}\otimes_A^L M]$ for the $\widehat W$-action.
By the Schubert filtration in the proof of Lemma~\ref{lem:orbit-algebra}(i),
the operator $\Pi_I[M]=|W_I|^{-1}[C_I\otimes_A^L M]=|W_I|^{-1}\sum_{w\in W_I}(-1)^{\ell(w)}\sigma(w)$.

We compute its rank on $H_*^{\mathrm{BM}}(\mathcal B_e,\Qnum)$.
Since $\widetilde w_0$ acts over $\NN$, the generators $E_0^*$ for $\Phi_-$
and $\widetilde w_0(E_0^*)$ for $\Phi_+$ give the same right $A$-module
realization (Proposition~\ref{prop:coherent-equivalences}). After passing
to dual modules, d\'evissage theorem gives
$V_{\Qnum}\cong K_0(\operatorname{Coh}(\mathcal B_e))_{\Qnum}$
\cite[Section~5.1.8]{bezrukavnikov2013a}.

By \cite[Corollary~18.3.2]{fulton1998}, the
Riemann--Roch transformation induces an isomorphism
\[
 \tau_{\mathcal B_e}\colon
 K_0(\operatorname{Coh}(\mathcal B_e))_{\Qnum}
 \xrightarrow{\sim}
 A_*(\mathcal B_e)_{\Qnum},
\]
where $A_*(\mathcal B_e)_{\Qnum}$ is the Chow group with rational coefficients.
By \cite[Sections~1.6--1.7 and Theorem~3.9]{deconcini1988},
the cycle class map
\[
 \mathrm{cl}_i\colon A_i(\mathcal B_e)_{\Qnum}
 \xrightarrow{\sim} H_{2i}^{\mathrm{BM}}(\mathcal B_e,\Qnum)
\]
is an isomorphism, and
$H_{2i+1}^{\mathrm{BM}}(\mathcal B_e,\Qnum)=0$.

Under this identification, put
\[
 F_m V_{\Qnum}=\bigoplus_{j\le m}H_j^{\mathrm{BM}}(\mathcal B_e,\Qnum)
 \qquad(m\in\Z).
\]
Write $v=t_\gamma w\in\widehat W$ with $w\in W$. For $c\in F_m V_{\Qnum}$,
\[
 \begin{aligned}
  \sigma(w)c &= w\cdot c,\\
  \sigma(t_\gamma)c &= \exp(c_1(\mathcal L_\gamma))\cap c
                  \equiv c \pmod{F_{m-2}V_{\Qnum}}.
 \end{aligned}
\]
Here $w\cdot c$ is the Springer action \cite[Theorem~1.3.2(b)]{bezrukavnikov2013a},
\cite[Proposition~2.13.7]{bezrukavnikovriche2012}. The second formula
uses the module property of $\tau_{\mathcal B_e}$
\cite[Theorem~18.3(2)]{fulton1998} for the line bundle $\mathcal L_\gamma$
corresponding to $t_\gamma$ \cite[Theorem~1.3.2(a)(ii)]{bezrukavnikov2013a}.
For $v=t_\gamma w\in W_I$, we thus have
\[
 \operatorname{gr}_m\sigma(v)=w\big|_{H_m^{\mathrm{BM}}(\mathcal B_e,\Qnum)},
 \qquad (-1)^{\ell(v)}=\operatorname{sgn}(w)=\det(w|_{\frakh^*}).
\]
Using $H_*^{\mathrm{BM}}(\mathcal B_e,\Qnum)\cong H^*(\mathcal B_e,\Qnum)^*$,
we obtain
\[
 \rank\Pi_I=\operatorname{tr}(\operatorname{gr}\Pi_I)
 =\dim\Hom_{W_{\mathrm{lin}}}\bigl(\operatorname{sgn},H^*(\mathcal B_e,\Qnum)\bigr)=1.
\]

In the convolution for $C_I\otimes_A^L C_I$, the intermediate fiber is
$\mathcal P_I/\mathcal I$. Its cohomology local systems are constant
because $\mathcal P_I$ is connected. After forgetting Tate twists, the
truncation filtration and Proposition~\ref{prop:coherent-convolution}(i)
give $\mathsf H^{j-2a_I}(C_I\otimes_A^L C_I)\cong
C_I\otimes H^j(\mathcal P_I/\mathcal I,\Bbbk)$, since $C_I$ is
concentrated in degree zero. On the stalk at $e$, the surjection
$A\to C_I$ of Lemma~\ref{lem:orbit-algebra}(ii) makes this isomorphism
right $C_I$-linear, so $\mathsf H^{j-2a_I}(C_I\otimes_A^L C_I)$ is a free
right $C_I$-module for every $j$. Tensoring over $C_I$ with $S_i^*$ gives
\[
 \Pi_I[S_i^*]=\frac{\chi(\mathcal P_I/\mathcal I)}{|W_I|}[S_i^*]
 =[S_i^*]\qquad(i\in\Omega).
\]
The classes $[S_i^*]$ are linearly independent in $V_{\Qnum}$ by
Lemma~\ref{lem:orbit-fiber-algebra}(i). Hence $1\le|\Omega|\le\rank\Pi_I=1$.

\smallskip
\noindent\textup{(ii)}
Work on the affine flag variety of the group dual to
$G^\vee_{\mathrm{sc}}$, with the normalizations of
Section~\ref{sec:extension-comparison}.
Consider the conjugation functor
\[
 \mathsf F_u(-)=
 \Delta_u^0\star(-)\star\nabla_{u^{-1}}^0.
\]
Since
\[
 \ell(uw)=\ell(u)+\ell(w)
         =\ell(uwu^{-1})+\ell(u)
 \qquad(w\in W_I),
\]
by \cite[Lemma~8]{arkhipov2009},
\[
 \mathsf F_u(\Delta_w^0)\cong\Delta_{uwu^{-1}}^0,
 \qquad
 \mathsf F_u(\nabla_w^0)\cong\nabla_{uwu^{-1}}^0.
\]
Hence $\mathsf F_u$ restricts to a perverse $t$-exact
equivalence between the subcategories indexed by $W_I$
and $W_K$
\cite[Section~2.0.2]{arkhipov2009}, and
\[
 \mathsf F_u(\IC_{w_I}^0)\cong\IC_{w_K}^0.
\]
Let $C_K$ be the bimodule corresponding to
$\IC_{w_K}[a_I](a_I)$.
By Proposition~\ref{prop:coherent-convolution}(i)
and \cite[Proposition~5.8 and Theorem~6.1]{bezrukavnikov2023b},
\[
 C_I\cong
 \mathcal U_u^{-1}\otimes_A^L C_K
 \otimes_A^L\mathcal U_u.
\]
Here $\mathcal U_u^{-1}$ is the inverse of $\mathcal U_u$
with respect to $\otimes_A^L$.
Let
\(
 \mathcal S_{K^\star}=w_0\mathcal S_Kw_0^{-1}\),
\(P=P_{K^\star}.
\)
Since
\[
 \Phi_-=\widetilde w_0^{-1}\circ\Phi_+,\qquad
 \widetilde w_0^{-1}\widetilde s\,\widetilde w_0
 =\widetilde{w_0sw_0^{-1}}
 \quad(s\in\mathcal S_J),
\]
the $\Phi_-$ kernel for $C_K$ coincides with the
$\Phi_+$ kernel for $\IC_{w_{K^\star}}[a_I](a_I)$
by Proposition~\ref{prop:coherent-equivalences}
and \cite[Proposition~5.8]{bezrukavnikov2023b}.

Let $\theta$ be the automorphism of $G^\vee$
induced by the involution $-w_0$.
Then $\theta(P_K)=P$.
Choose an $\mathfrak{sl}_2$-triple $(e,h,f)$
with $h$ dominant. Since $-h\in Wh$,
we have $-w_0h=h$. Hence it preserves
$\OO_{\mathbf c_0}$, and the moment map
\(
 \mu_P\colon T^*(G^\vee/P)\to Y
\)
is an isomorphism over $\OO_{\mathbf c_0}$.
Up to conjugacy, we may assume
$\mu_P^{-1}(e)=\{(P,e)\}$.
By equivariance of $\mu_P$,
\[
 F:=Z_{G^\vee}(e,h,f)\subseteq(G^\vee)^e\subseteq P.
\]
Thus the preimage $F_{\mathrm{sc}}$ of $F$ in
$G^\vee_{\mathrm{sc}}$ preserves both
$P/B^\vee$ and $e+\gdual^f$.
Let
\[
 \mathscr S_e=
 \bigl(\NN\cap(e+\gdual^f)\bigr)^\wedge_e,
 \qquad
 A_{\mathrm{sl}}=A|_{\mathscr S_e}.
\]
Restrict the bimodules to $\mathscr S_e$
\cite[Lemma~1.3.1(iii) and Theorems~1.3.2(a), 1.5.1(b)]
{bezrukavnikov2013a}, retaining their notation.
By transversality,
$\mathscr S_e\cap Y=\{e\}$, so
$C_I\cong\Dalg_e$ by Lemma~\ref{lem:orbit-algebra}(ii).

Since $\mu_P^{-1}(e)=\{(P,e)\}$, from
\cite[Lemmas~6.6(2), 6.7 and the proof of Lemma~6.7,
equation~(6.7)]{bezrukavnikov2023b}, we have
\[
 C_K\cong V_K\otimes_\Bbbk
V_K^{\vee},\]
 where $V_K=R\Gamma(P/B^\vee,
 E_0^*\otimes\mathcal O(-\rho^\vee))$.
Let
\(
 T=\mathcal U_u^{-1}\otimes_{A_{\mathrm{sl}}}^L V_K.
\)
We have
\(
 T^\vee\cong
 V_K^\vee\otimes_{A_{\mathrm{sl}}}^L\mathcal U_u.
\)
Hence
\[
 \Dalg_e
 \cong\mathcal U_u^{-1}\otimes_{A_{\mathrm{sl}}}^L
 (V_K\otimes_\Bbbk V_K^\vee)
 \otimes_{A_{\mathrm{sl}}}^L\mathcal U_u\cong T\otimes_\Bbbk T^\vee
\]
as $F_{\mathrm{sc}}$-equivariant
$A_{\mathrm{sl}}$-bimodule complexes.

Since $0\ne\Dalg_e$ is concentrated in degree zero,
the K\"unneth formula gives
\[
 T\cong M[-r],\qquad M=\mathsf H^r(T)\ne0.
\]
The bimodule isomorphism
$\Dalg_e\cong M\otimes_\Bbbk M^*$
implies that the $A_{\mathrm{sl}}$-action on $M$
factors through a faithful $\Dalg_e$-action.
Since
\(
 \dim\Dalg_e=(\dim M)^2,
\)
the action map
$\Dalg_e\to\End_\Bbbk(M)$ is an isomorphism.
Thus $\Omega=\{i\}$ and $M\cong S_i^*$.

The $F_{\mathrm{sc}}$-action on $M\cong S_i^*$
extends uniquely to $(G^\vee_{\mathrm{sc}})^e
=F_{\mathrm{sc}}\ltimes U$
by the proof of Lemma~\ref{lem:equivariant-morita}(i),
with the dual action on $S_i$.
Since $Z$ acts trivially on $E_0^*$, the definitions of
$V_K$ and $T$ give
\[
 \chi_Z(S_i^*)
 =\chi_Z(\mathcal O(-\rho^\vee))\,
  \chi_Z(\mathcal U_u^{-1}).
\]
\end{proof}

\begin{cor}\label{cor:induced-source-projector}
Let $P\subseteq G^\vee$ be parabolic with Levi $L$
and nilradical $\mathfrak u_P$, and let
$\OO_L\subseteq\operatorname{Lie}L$ be a nilpotent orbit.
Assume
\[
 e\in\mathfrak u_P+\OO_L,\qquad
 \dim L-\dim\OO_L=\dim(G^\vee)^e,\qquad F\subseteq P.
\]
\begin{enumerate}
\item The generalized Springer map
\[
 G^\vee\times^P
 (\overline{\OO_L}+\mathfrak u_P)
 \longrightarrow Y
\]
is an isomorphism over $\OO_{\mathbf c_0}$.

\item Suppose that $G^\vee$ is of classical type,
$W_{\mathrm{lin}}\subset W(L)$, and
$\Ind_{W_{\mathrm{lin}}}^{W(L)}\operatorname{sgn}$ contains
the Springer representation of $(\OO_L,\one)$
with multiplicity one, while all other constituents
correspond to orbits of dimension less than
$\dim\OO_L$. Then $|\Omega|=1$.
\end{enumerate}
\end{cor}

\begin{proof}
\textup{(i)}
For $e'\in\OO_{\mathbf c_0}\cap(\OO_L+\mathfrak u_P)$,
\[
 \dim P\cdot e'
 \ge\dim P-\dim(G^\vee)^e
 =\dim\OO_L+\dim\mathfrak u_P.
\]
Thus $P\cdot e'$ is open in the irreducible variety
$\OO_L+\mathfrak u_P$, so this intersection is a single $P$-orbit.
Moreover, for every nilpotent orbit $\OO'\subseteq\operatorname{Lie}L$
with $\dim\OO'<\dim\OO_L$,
\[
 \dim\Ind_L^{G^\vee}\OO'
 =\dim G^\vee-\dim L+\dim\OO'
 <\dim\OO_{\mathbf c_0}.
\]
The dimension equality at $e$ and the hypothesis $F\subseteq P$ give
\[
 \bigl((G^\vee)^e\bigr)^\circ\subseteq P,\qquad
 (G^\vee)^e=F\bigl((G^\vee)^e\bigr)^\circ\subseteq P.
\]
Hence the restriction over $\OO_{\mathbf c_0}$ is
\[
 G^\vee/(G^\vee)^e\xrightarrow{\sim}\OO_{\mathbf c_0}.
\]

\smallskip
\noindent\textup{(ii)}
By the dimension inequality in \textup{(i)}, only the constituent
corresponding to $(\OO_L,\one)$ contributes over $\OO_{\mathbf c_0}$.
Part \textup{(i)} and proper base change
\cite[Sections~2.12--2.13 and~3.3]{borho1983} give
\[
 \dim\Hom_{W_{\mathrm{lin}}}
 \bigl(\operatorname{sgn},H^*(\mathcal B_e,\Qnum)\bigr)=1.
\]
Lemma~\ref{bc:lem:global-capacity-supported-projector}(i) then gives $|\Omega|=1$.
\end{proof}

Let $\Pi(p)$ be the set of simple roots of $\Phi(p)$ determined by $\Phi^+$.

\begin{prop}\label{prop:finite-root-vacuum}
Assume that $\g$ is simply laced. Suppose $w\in W$ and $K\subseteq J$
satisfy
\[
 w(\Pi(p))=\{\alpha_j:j\in K\},\qquad
 (\rho,\beta)=p\quad(\beta\in\Pi(p)).
\]
If the moment map $T^*(G^\vee/P_K)\to Y$ is an isomorphism over
$\OO_{\mathbf c_0}$, then $|\Omega|=\dim V_x=1$.
\end{prop}

\begin{proof}
Since $\rho\in P$, we have $\tilde t_{-p\rho}\in\widetilde W_{\mathrm{ext}}$.
For every $\beta\in\Pi(p)$ with $w\beta=\alpha_j$, we have
\[
 (\tilde t_{-p\rho}w\xi,\alpha_j)=(\xi,\beta)-p.
\]
Because $x(\bar\Lambda)=\rho$ and
$\operatorname{Stab}_{\widetilde W}(\bar\Lambda)=W_I$, it follows that
\[
 (\tilde t_{-p\rho}wx)W_I(\tilde t_{-p\rho}wx)^{-1}=W_K.
\]
Choose $v_K\in W_K$ so that $u=v_K\tilde t_{-p\rho}wx$ carries the
positive simple roots of $W_I$ to those of $W_K$. Then
\[
 u\mathcal S_Iu^{-1}=\mathcal S_K,\qquad
 \ell(us)=\ell(u)+1\quad(s\in\mathcal S_I),
\]
and $\eta_u=[\rho]$ in $P/Q$. By
Lemma~\ref{bc:lem:global-capacity-supported-projector}(ii), we obtain
$\Omega=\{i\}$ and
\[
 \chi_Z(S_i^*)=[-\rho]+\eta_u=0\quad\text{in }P/Q.
\]
Thus $S_i^*$, and hence its dual $S_i$, admits a compatible
$(G^\vee)^e$-action. We conclude that $\dim V_x=1$ by
Proposition~\ref{prop:vacuum-simplicity}(ii).
\end{proof}

A nilpotent orbit is \emph{even} if its weighted Dynkin diagram has only
labels $0$ and $2$.

\begin{cor}\label{prop:conjugate-even-source}
Assume that $Z(G^\vee_{\mathrm{sc}})=1$ (so $G^\vee$ is simply connected).
Suppose $\OO_{\mathbf c_0}$ is even, and let $I_{\mathrm D}\subseteq J$ be
the set of nodes labeled $0$ in its weighted Dynkin diagram. If some
$w\in\widehat W$ sends the positive simple roots indexed by $I$ to those
indexed by $I_{\mathrm D}$, then
\[
 |\Omega|=\dim V_x=1.
\]
\end{cor}

\begin{proof}
Since $\OO_{\mathbf c_0}$ is even, the moment map
$T^*(G^\vee/P_{I_{\mathrm D}})\to Y$ of its weighted Dynkin parabolic is
an isomorphism over $\OO_{\mathbf c_0}$ \cite[Section~3.8]{borho1983}. By
our assumption on $w$, we have
\[
 w\mathcal S_Iw^{-1}=\mathcal S_{I_{\mathrm D}},\qquad
 \ell(ws)=\ell(w)+1\quad(s\in\mathcal S_I).
\]
Since $Z(G^\vee_{\mathrm{sc}})=1$, it follows from
Lemma~\ref{bc:lem:global-capacity-supported-projector}(ii) that
$\Omega=\{i\}$ and that $S_i$ admits a compatible $(G^\vee)^e$-action.
Applying Proposition~\ref{prop:vacuum-simplicity}(ii), we obtain
$\dim V_x=1$.
\end{proof}

\subsection{Highest weight bound in simply laced types}

\begin{prop}\label{prop:orbit-weight-bound}
Suppose $\g$ is simply laced. If $y\in X\cap\mathbf c_0$ and $m_y>0$,
then $0<\mu_y\le p\theta$.
\end{prop}

\begin{proof}
Set
\[
 \mathcal P=\operatorname{conv}(W(\rho+p\theta)),
 \qquad
 D_{\mathcal P}
 =\{w\in\widetilde W:w(\bar\Lambda)\in\mathcal P\}.
\]
Suppose $s_{\alpha,r}w<w$, and put $\xi=w(\bar\Lambda)$. If $r=0$, then
$s_{\alpha,r}\xi=s_\alpha\xi$. Otherwise, replacing $(\alpha,r)$ by
$(-\alpha,-r)$ if necessary, we may assume $r>0$. Then
$s_{\alpha,r}w<w$ gives $r\le(\alpha,\xi)$, and hence
\[
 s_{\alpha,r}\xi
 =\frac{r}{(\alpha,\xi)}\xi+
 \left(1-\frac{r}{(\alpha,\xi)}\right)s_\alpha\xi
 \in\operatorname{conv}(W\xi).
\]
Consequently, whenever $u\le w$, we have
$u(\bar\Lambda)\in\operatorname{conv}(Ww(\bar\Lambda))$. Since
$x(\bar\Lambda)=\rho$ and $\Phi=W\theta$, for every $u\le x$ and every
$\alpha\in\Phi\cup\{0\}$ we obtain
\[
 (\tilde t_{p\alpha}u)(\bar\Lambda)
 \in p\operatorname{conv}(W\theta)+\operatorname{conv}(W\rho)
 =\operatorname{conv}(W(\rho+p\theta))=\mathcal P.
\]
By \cite[Theorem~4(a)]{arkhipov2009}, the Hecke class of $Z_{\gdual}$ at
$z=1$ is
\[
 z_{\gdual}=\rank\gdual+\sum_{\alpha\in\Phi}\tilde t_{p\alpha}.
\]
Because $D_{\mathcal P}$ is closed under Bruhat order, it follows from
Definition~\ref{def:standard-kl} that
\[
 \underline H_x(1)z_{\gdual}
 \in\bigoplus_{w\in D_{\mathcal P}}\Z w
 =\bigoplus_{w\in D_{\mathcal P}}\Z\underline H_w(1).
\]
Since $[\mathfrak u,\gdual^e(j)]\subseteq\bigoplus_{r>j}\gdual^e(r)$, the
subspace $\bigoplus_{j\ge2}\gdual^e(j)$ is $(G^\vee)^e$-stable, and the
quotient
\[
 \gdual^e(1)
 \cong\frac{\mathfrak u}{\bigoplus_{j\ge2}\gdual^e(j)}
\]
has trivial $U$-action and occurs as a subquotient of the adjoint
$(G^\vee)^e$-module $\gdual$. By
Propositions~\ref{prop:orbit-multiplicities}(i)
and~\ref{prop:coherent-convolution}(iii), we have
\[
 0<m_y
 =[\gdual^e(1)\otimes V_x:V_y]
 \le[V_x\otimes\gdual:V_y]_{\widetilde F_i\ltimes U}
 =[\mathcal F_x\star Z_{\gdual}:\mathcal F_y].
\]
Since
$\underline H_x(1)z_{\gdual}\in\bigoplus_{w\in D_{\mathcal P}}\Z\underline H_w(1)$,
we deduce from Proposition~\ref{prop:whittaker-quotient} that
$y\in D_{\mathcal P}$, and hence
\[
 \rho+\mu_y=y(\bar\Lambda)\in\operatorname{conv}(W(\rho+p\theta)).
\]
Because $\mu_y$ is dominant, this implies $\mu_y\le p\theta$. Finally,
since $m_x=0<m_y$, we have $y\ne x$ and therefore $\mu_y\ne0$.
\end{proof}

\section{Multiplicities for \texorpdfstring{$a(y)=a_I+1$}{a(y)=a\_I+1} and combined bound}
\label{sec:vacuum-boundary}

\subsection{Projectivity on the orbit closure}

\begin{lem}\label{lem:vacuum-projectivity}
The following hold.
\begin{enumerate}
\item There exists an object $M_{x,Y}\in\operatorname{Coh}^{G^\vee}(Y,\Dalg_Y)$,
locally projective over $\Dalg_Y$ and torsion-free over $\mathcal O_Y$, such that
\[
 K_x\cong i_{Y,*}M_{x,Y}[-a_I],
 \qquad
 M_{x,Y}|_{\OO_{\mathbf c_0}}\cong M_x.
\]

\item For each $\mathbf c_\beta$ and $y\in X\cap\mathbf c_\beta$, the image of
$K_y$ in the corresponding Serre subquotient is $T_y[-a_I-1]$ for some
$T_y\in\operatorname{Coh}^{G^\vee}
(\OO_{\mathbf c_\beta},\Dalg_Y|_{\OO_{\mathbf c_\beta}})$.
For $e_\beta\in\OO_{\mathbf c_\beta}$, put
\[
 T_{y,e_\beta}
 =T_y\otimes_{\mathcal O_{\OO_{\mathbf c_\beta}}}\kappa(e_\beta).
\]
Then the $T_{y,e_\beta}$ ($y\in X\cap\mathbf c_\beta$) are pairwise
nonisomorphic simple objects of
\[
 \operatorname{mod}_{\mathrm{fd}}^{(G^\vee)^{e_\beta}}
 \bigl(\Dalg_Y\otimes_{\mathcal O_Y}\kappa(e_\beta)\bigr).
\]
\end{enumerate}
\end{lem}
\begin{proof}
\textup{(i)}
For $u\in{}^J\widehat W$, the Iwahori convolution $\IC_u^0\star\IC_{w_I}^0$
is a direct sum of $\IC_v^0[m](m/2)$ with
$m\equiv\ell(u)+a_I-\ell(v)\pmod 2$
\cite[Corollary~2.2.3 and Theorem~2.2.7]{decataldo2018}.
Whittaker averaging commutes with right convolution. By
Proposition~\ref{prop:whittaker-quotient}, it sends these summands to
$\mathcal F_v[m](m/2)$ for $v\in{}^J\widehat W$ and to zero otherwise.
For each surviving $v$ all shifts have the same parity, so their
contributions to the graded Grothendieck group have the same sign.
Comparing with Lemma~\ref{lem:parabolic-products}(ii)
and using $\Gamma_I\cong(-)\star\IC_{w_I}^0[a_I](a_I/2)$, we obtain
\[
 \Gamma_I(\mathcal F_u)=0 \quad (\ell(u)<\ell(xw_I)),
 \qquad
 \Gamma_I(\mathcal F_{xw_I})\cong\mathcal F_x[a_I](a_I/2).
\]

Choose a Whittaker tilting object $\mathcal T_{xw_I}$ surjecting onto
$\nabla_{xw_I}^{\mathrm{Wh}}$ whose kernel has a costandard filtration
with labels $u<xw_I$. Then $\mathcal F_{xw_I}$ occurs in
$\mathcal T_{xw_I}$ with multiplicity one, while every other composition
factor $\mathcal F_v$ satisfies $\ell(v)<\ell(xw_I)$. Forgetting Tate
twists, we therefore have
\[
 \Gamma_I(\mathcal T_{xw_I})
 \cong\Gamma_I(\mathcal F_{xw_I})
 \cong\mathcal F_x[a_I].
\]
Write $\mathcal F_x\cong q_I^\dagger L_x$ with $L_x$ perverse
by Lemma~\ref{lem:partial-flag-extensions}(ii). Since $q_I$ is smooth
and surjective, $q_I^\dagger$ is perverse $t$-exact and conservative.
Thus $q_{I,!}\mathcal T_{xw_I}$ is perverse, since its image under
$q_I^\dagger$ is $\Gamma_I(\mathcal T_{xw_I})[-a_I]\cong\mathcal F_x$.
By Lemma~\ref{lem:partial-flag-extensions}(i), the isomorphism descends
to $q_{I,!}\mathcal T_{xw_I}\cong L_x$. Its pullback by $q_I^!$ respects
the canonical $\Gamma_I$-actions by naturality of the counit.

By Proposition~\ref{cor:costandard-tilting}, $\Psi(\mathcal T_{xw_I})$ is a
projective right $A$-module in degree zero. Applying $\Psi$ and using
Proposition~\ref{prop:coherent-convolution}(i) and
Lemma~\ref{lem:orbit-algebra}, we obtain an isomorphism of right
$i_{Y,*}\Dalg_Y$-modules
\[
 \Psi(\mathcal T_{xw_I})\otimes_A i_{Y,*}\Dalg_Y
 \cong K_x[a_I].
\]
Thus $\mathsf H^j(K_x)=0$ for $j\ne a_I$, and we define
$M_{x,Y}\in\operatorname{Coh}^{G^\vee}(Y,\Dalg_Y)$ by
$i_{Y,*}M_{x,Y}=\mathsf H^{a_I}(K_x)$. By base change, $M_{x,Y}$ is
locally projective over $\Dalg_Y$, and hence torsion-free over
$\mathcal O_Y$ by Lemma~\ref{lem:orbit-algebra}(ii). Restricting to
$\OO_{\mathbf c_0}$, we have $M_{x,Y}|_{\OO_{\mathbf c_0}}\cong M_x$.

\smallskip
\noindent\textup{(ii)}
By Proposition~\ref{prop:coherent-perversity}(iii), the images of the
objects $K_y$ ($y\in X\cap\mathbf c_\beta$) are of the form $T_y[-a_I-1]$,
where the $T_y$ are pairwise nonisomorphic equivariantly simple
$A|_{\OO_{\mathbf c_\beta}}$-modules. On the complement of
$\overline{\OO_{\mathbf c_\beta}}\setminus\OO_{\mathbf c_\beta}$,
$K_y$ has a single cohomology sheaf in degree $a_I+1$. By
Lemma~\ref{lem:partial-flag-extensions}(ii), $K_y$ carries the action
in \eqref{eq:parahoric-realization}. Taking $\mathsf H^{a_I+1}$ of this
action and restricting to the orbit gives $T_y$ a compatible right
$\Dalg_Y|_{\OO_{\mathbf c_\beta}}$-action. Passing to fibers via
equivariant descent, we see that the $T_{y,e_\beta}$ are pairwise
nonisomorphic equivariantly simple $A_{e_\beta}$-modules. Since every
equivariant submodule or isomorphism over
$\Dalg_Y\otimes_{\mathcal O_Y}\kappa(e_\beta)$ is also one over
$A_{e_\beta}$, the assertion follows.
\end{proof}

\subsection{The boundary bound}
\label{sec:boundary-contribution}

\begin{thm}\label{thm:boundary-multiplicities}
Suppose $|\Omega|=\dim V_x=1$. If $Y$ is geometrically unibranch along
$\OO_{\mathbf c_\beta}$, then
\[
 \sum_{y\in X\cap\mathbf c_\beta}m_y^2\le1.
\]
\end{thm}

\begin{proof}
Fix $e_\beta\in\OO_{\mathbf c_\beta}$, and set
\[
 \mathcal R=\mathcal O_{Y,e_\beta},\qquad
 B=(\Dalg_Y)_{e_\beta},\qquad
 M=(M_{x,Y})_{e_\beta},\qquad
 K=\operatorname{Frac}(\mathcal R).
\]
Here $B$ and $M$ are the respective stalks at $e_\beta$.
Let $\mathfrak m$ be the maximal ideal of $\mathcal R$.
By Lemma~\ref{lem:vacuum-projectivity}(i), we have
$M\in\operatorname{proj}(B)$ and $M\hookrightarrow M\otimes_{\mathcal R}K$.
Since $|\Omega|=\dim V_x=1$, we have
\[
 B\otimes_{\mathcal R}K
 \cong\End_K(M\otimes_{\mathcal R}K)^{\mathrm{op}},
\]
and hence $E\otimes_{\mathcal R}K\cong K$ for the finite
$\mathcal R$-algebra $E=\End_B(M)$. Thus
\[
 \mathcal R\subseteq E\subseteq\overline{\mathcal R}\subseteq K,
\]
where $\overline{\mathcal R}$ is the integral closure of $\mathcal R$ in
$K$. Since $Y$ is geometrically unibranch along $\OO_{\mathbf c_\beta}$,
the ring $\overline{\mathcal R}$ is local; as $\overline{\mathcal R}$ is
integral over $E$, the ring $E$ is local as well. Put
\[
 B_0=B/\mathfrak mB
 \cong\Dalg_Y\otimes_{\mathcal O_Y}\kappa(e_\beta),
 \qquad M_0=M/\mathfrak mM.
\]
By Nakayama's lemma and base change for projective modules, we have
\[
 0\ne M_0\in\operatorname{proj}(B_0),\qquad
 \End_{B_0}(M_0)\cong E/\mathfrak mE.
\]
Because $E/\mathfrak mE$ is local, $M_0$ is an indecomposable projective
$B_0$-module with simple head $H_0=M_0/M_0\rad B_0$. Since $\rad B_0$ is
$(G^\vee)^{e_\beta}$-stable, the $(G^\vee)^{e_\beta}$-action on $M_0$
preserves $M_0\rad B_0$ and descends to $H_0$, so $H_0$ is simple in
$\operatorname{mod}_{\mathrm{fd}}^{(G^\vee)^{e_\beta}}(B_0)$.

Set $\mathcal W_\beta=\mathcal V\cup\OO_{\mathbf c_\beta}$. Since
$\OO_{\mathbf c_\beta}$ has codimension two in $Y$
(Theorem~\ref{thm:cell-orbit}) and nilpotent orbit dimensions are even,
$\mathcal W_\beta$ is open in $\NN$ and
$i_\beta\colon\OO_{\mathbf c_\beta}\hookrightarrow Y\cap\mathcal W_\beta$
is a closed immersion. By Lemma~\ref{lem:serre-weight-one}, for
$y\in X\cap\mathbf c_\beta$ we may compute weight-one extensions after
restricting to $\mathcal W_\beta$. Using
Lemmas~\ref{lem:partial-flag-extensions}(iii)
and~\ref{lem:vacuum-projectivity} together with
\eqref{eq:parahoric-realization}, we obtain
\[
 \begin{aligned}
 \Ext^1_{\Perv_{\mathcal I}(\Fl,\Bbbk)}(\IC_x^0,\IC_y^0)
 &\hookrightarrow
 \Hom_{\Dalg_Y|_{Y\cap\mathcal W_\beta},G^\vee}
 \bigl(M_{x,Y}|_{Y\cap\mathcal W_\beta},i_{\beta,*}T_y\bigr)\\
 &\cong
 \Hom_{B_0,(G^\vee)^{e_\beta}}(M_0,T_{y,e_\beta}).
 \end{aligned}
\]

By Lemma~\ref{lem:vacuum-projectivity}(ii), the modules $T_{y,e_\beta}$
($y\in X\cap\mathbf c_\beta$) are pairwise nonisomorphic simple objects of
$\operatorname{mod}_{\mathrm{fd}}^{(G^\vee)^{e_\beta}}(B_0)$. Since
$\rad B_0$ is $(G^\vee)^{e_\beta}$-stable and nilpotent, we have
$T_{y,e_\beta}\rad B_0=0$, so every morphism $M_0\to T_{y,e_\beta}$
factors through $H_0$. By Theorem~\ref{thm:multiplicity-first-extensions}
and Schur's lemma in
$\operatorname{mod}_{\mathrm{fd}}^{(G^\vee)^{e_\beta}}(B_0)$, it follows
that
\[
 m_y\le
 \dim\Hom_{B_0,(G^\vee)^{e_\beta}}(M_0,T_{y,e_\beta})
 =
 \dim\Hom_{B_0,(G^\vee)^{e_\beta}}(H_0,T_{y,e_\beta})
 =
 \begin{cases}
 1,&T_{y,e_\beta}\cong H_0,\\
 0,&T_{y,e_\beta}\not\cong H_0.
 \end{cases}
\]
Since at most one $T_{y,e_\beta}$ is isomorphic to $H_0$, we conclude
that $\sum_{y\in X\cap\mathbf c_\beta}m_y^2\le1$.
\end{proof}

\begin{remark}\label{rem:slodowy-unibranch}
The variety $Y$ is geometrically unibranch at $e_\beta\in\OO_{\mathbf c_\beta}$
if and only if its Slodowy slice at $e_\beta$ is irreducible
\cite[Section~2.4]{fu2017}.
\end{remark}

\subsection{Combined bound and exhaustion}

\begin{prop}\label{prop:total-multiplicity-bound}
Suppose $|\Omega|=\dim V_x=1$ and $Y$ is geometrically unibranch along
every $\OO_{\mathbf c_\beta}$, and set $R=\#\{\mathbf c_\beta\}$. Then
\[
 \sum_{y\in X}m_y^2
 \le\dim\End_F(\gdual^e(1))
 -\bigl(\dim(\gdual^e(1))^F\bigr)^2+R<\infty.
\]
In particular, $|S|<\infty$, $\dim H(N)<\infty$, and $N$ admits a finite
primitive filtration.
\end{prop}

\begin{proof}
By Proposition~\ref{prop:two-a-values}(ii), every $y\in X$ with $m_y>0$
lies either in $\mathbf c_0$ or in one of the cells $\mathbf c_\beta$.
Combining Proposition~\ref{prop:ordinary-centralizer-formula}(iii) with
Theorem~\ref{thm:boundary-multiplicities}, we obtain the stated bound.
Since $|S|\le\sum_{y\in X}m_y^2<\infty$, the remaining assertions follow
from Theorem~\ref{thm:generator-multiplicities}(ii).
\end{proof}

\begin{prop}\label{prop:exhaustion}
Let $\mathcal Y\subset X$ be a finite subset, and let $a_y\in\Z_{>0}$ for
each $y\in\mathcal Y$. Suppose that
\[
 a_y\le m_y\quad(y\in\mathcal Y),\qquad
 \sum_{y\in X}m_y^2\le\sum_{y\in\mathcal Y}a_y^2.
\]
Then $S=\mathcal Y$, and
\[
 m_y=
 \begin{cases}
 a_y,&y\in\mathcal Y,\\
 0,&y\notin\mathcal Y.
 \end{cases}
\]
\end{prop}

\begin{proof}
Since $m_y\in\Z_{\ge0}$ for all $y\in X$ and $a_y\le m_y$ for
$y\in\mathcal Y$, every inequality in
\[
 \sum_{y\in\mathcal Y}a_y^2
 \le\sum_{y\in\mathcal Y}m_y^2
 \le\sum_{y\in X}m_y^2
 \le\sum_{y\in\mathcal Y}a_y^2
\]
must be an equality. Hence $m_y=a_y>0$ for all $y\in\mathcal Y$ and
$m_y=0$ for all $y\notin\mathcal Y$, so $S=\mathcal Y$.
\end{proof}

\part{Classification}

\section{Type \texorpdfstring{$A$}{A}}\label{sec:type-a}
In the classification and the appendices, we write
$[a_1,\ldots,a_m]=\sum_{i=1}^m a_i e_i$ in the ambient coordinates
specified for each type, and we write partitions in parentheses. In either
notation, $a^j$ denotes $j$ consecutive entries equal to $a$. We omit
empty blocks and the exponent $1$, and we may omit trailing zeros in a
weight or zero parts in a partition.

For $\mu,\nu\in Q\cap P_+$, let $r_{\mu,\nu}$ be the coefficient of
$[\mu]$ in $\mathsf R[\nu]$, where $\mathsf R$ is the reflection operator
of Definition~\ref{def:reflection-operator}. For $j\ge1$, write
$R_j=\operatorname{Sym}^{j-1}\C^2$ for the $j$-dimensional irreducible
$\mathfrak{sl}_2$-module.

In type $A_{n-1}$ we have $\g=\mathfrak{sl}_n$, so that $n$ is the
dimension of the defining representation. We realize $\R\Phi$ as the
hyperplane $\sum_{i=1}^n u_i=0$ in $\R^n$ with its standard inner product,
where
\[
 \begin{gathered}
 \alpha_i=e_i-e_{i+1}\quad(1\le i<n),\qquad
 \rho_i=(n+1)/2-i,\\
 \theta=e_1-e_n,\qquad (r^\vee,h^\vee)=(1,n).
 \end{gathered}
\]

\begin{thm}\label{thm:type-a}
Let $\g=\mathfrak{sl}_n$ with $n\ge2$, and let $p,q,k$ satisfy
\eqref{eq:parameters}. For $2\le p<n$, write $n=ph+s$ with $h\ge1$ and
$0\le s<p$. Then $H(N)$ is given as follows.
\begingroup
\renewcommand{\arraystretch}{1.25}
\setlength{\LTpre}{4pt}
\setlength{\LTpost}{4pt}
\begin{longtable}{>{$}c<{$}|>{$}l<{$}}
\text{condition}&H(N)\\\hline
\endfirsthead
\text{condition}&H(N)\\\hline
\endhead
p\ge n&L_{(p-n+1)\theta}[q(p-n+1)]\\
\hline
3\le p<n,\ s=p-1&\begin{aligned}[t]&L_{[2,1^{p-2},0^{n-2p+1},(-1)^p]}[q(hp+1)]\\&\quad{}\oplus L_{[1^p,0^{n-2p+1},(-1)^{p-2},-2]}[q(hp+1)]\\&\quad{}\oplus L_{2\theta}[2q(h+1)]\end{aligned}\\
3\le p<n,\ 0\le s\le1&L_{[1^{s+1},0^{n-2s-2},(-1)^{s+1}]}[qh(s+1)]\\
4\le p<n,\ 2\le s\le p-2&\begin{aligned}[t]&L_{[1^{s+1},0^{n-2s-2},(-1)^{s+1}]}[qh(s+1)]\\&\quad{}\oplus L_{(p-s+1)\theta}[q(h+1)(p-s+1)]\end{aligned}\\
\hline
p=2,\ n\ge4,\ 2\mid n&L_\theta[qn/2]\\
p=2,\ 2\nmid n&L_{[2,0^{n-3},(-1)^2]}[qn]\oplus L_{[1^2,0^{n-3},-2]}[qn]
\end{longtable}
\endgroup
\end{thm}

\subsection{Nonzero multiplicities}

\begin{lem}\label{lem:type-a-coefficients}
For $2\le p<n$ and each irreducible summand $L_\mu[qd]$ in
Theorem~\ref{thm:type-a}, there is a unique $y\in X$ such that
\[
 (\mu_y,d_y)=(\mu,d),\qquad
 n^J_{x,y}(z)=z,\qquad m_y=1.
\]
\end{lem}

\begin{proof}
For $\mu\in Q\cap P_+$, adding $(n-1)/2$ to each coordinate of $\rho+\mu$
yields the strictly decreasing integer $n$-tuple
\[
  \Xi_\mu=(n-1+\mu_1,\,n-2+\mu_2,\,\ldots,\,\mu_n),
  \qquad
  \Xi_0=(n-1,n-2,\ldots,0).
\]
Set $M_\mu:=(\mu_n,\,n-1+\mu_1)\cap\Z\setminus\{n-i+\mu_i:1\le i\le n\}$.
A reflection $s_{\alpha,r}$ in Definition~\ref{def:reflection-operator}
selects entries $a>b$ of $\Xi_\mu$ and replaces $(a,b)\mapsto(b+r,a-r)$ at
their positions ($r\in p\Z$, $0<r<a-b$); the image is regular iff
\[
  \{b+r,\,a-r\}\subseteq(b,a)\cap M_\mu,
  \qquad b+r\neq a-r.
\]
Sorting into decreasing order determines $\varepsilon_{\alpha,r}$, and
swapping $b+r$ with $a-r$ reverses this sign. We now compute $\mathsf R[\mu]$
for the three families in Theorem~\ref{thm:type-a}.

\smallskip
\noindent\emph{Case 1: $\mu=\lambda_{s+1}$ ($0\le s\le p-2$).}
Set $\lambda_t:=[1^t,0^{n-2t},(-1)^t]$ ($1\le t\le\lfloor n/2\rfloor$) and
$\lambda_0:=0$. Then $\Xi_{\lambda_t}$ has entries
$\{-1,\ldots,n\}\setminus M_{\lambda_t}$ with $M_{\lambda_t}=\{t-1,\,n-t\}$.
Regularity forces $\{b+r,a-r\}=M_{\lambda_t}$, whence $a+b=n-1$ and
$b<t-1<n-t<a$, so $(a,b)=(n-j,j-1)$ ($0\le j<t$) with sorted image
$\Xi_{\lambda_j}$. For $(b+r,a-r)=(n-t,t-1)$ ($r=n+1-t-j$), each new entry
crosses $t-j-1$ unchanged entries and $n-t>t-1$, giving $2(t-j-1)$
inversions and sign $+1$; the reversed choice $(t-1,n-t)$ ($r=t-j$) has
sign $-1$. Writing $\indic{P}$ for the indicator of a condition $P$, we obtain
\[
  r_{\lambda_j,\lambda_t}
  =\indic{p\mid n+1-t-j}-\indic{p\mid t-j}
  \qquad(0\le j<t),
\]
and all other coefficients of $\mathsf R[\lambda_t]$ vanish. Set $t=s+1$, so $n+1-t-j=ph-j$.
If $0\le s\le p-2$, then $0<t-j<p$ and only $j=0$ contributes, which
implies $\mathsf R[\lambda_{s+1}]=[0]$. If $s=p-1$ and $h\ge2$, then
$t=p$ and $ph-j\equiv p-j\pmod p$, so the two indicators cancel for
every $j$ and $\mathsf R[\lambda_p]=0$.

\smallskip
\noindent\emph{Case 2: $s=p-1$ and $\mu=[2,1^{p-2},0^{n-2p+1},(-1)^p]$
(or $-w_0\mu$).}
Here $n=(h+1)p-1$, and $\Xi_\mu$ has entries
$\{-1,\ldots,n+1\}\setminus M_\mu$ with $M_\mu=\{p-1,\,hp,\,n\}$.
If $a<n+1$, then $a\le n-1$ forces $\{b+r,a-r\}=\{p-1,hp\}$, whence
\[
  hp<a\le n-1=(h+1)p-2,
  \qquad
  b=n-a\in\{1,\ldots,p-2\},
\]
contradicting $hp\in\{b+r,a-r\}$ with $r\in p\Z$ (which requires $p\mid a$
or $p\mid b$). Hence $a=n+1=(h+1)p$. Since $p\mid a-r\in M_\mu$, we obtain
$a-r=hp$, $r=p$, and $b+p\in\{n,p-1\}$, leaving two cases:
\begin{itemize}
\item $b=hp-1$ (occurring in $\Xi_\mu$ iff $h\ge2$, as $p-1\in M_\mu$):
$(n+1,hp-1)\mapsto(n,hp)$ is already decreasing (sign $+1$), yielding
$[\lambda_p]$;
\item $b=-1$: $(n+1,-1)\mapsto(p-1,hp)$ gives the entries of $\Xi_0$ with
$(hp-2)+(hp-1)+1=2hp-2$ inversions (sign $+1$), yielding $[0]$.
\end{itemize}
Thus
\[
 \mathsf R[\mu]=
 \begin{cases}
 [0],& h=1,\\
 [0]+[\lambda_p],& h\ge2.
 \end{cases}
\]
Since $\mu\mapsto-w_0\mu$
commutes with $\mathsf R$ and fixes $0$ and $\lambda_p$ ($h\ge2$), the same
formula holds for $-w_0\mu=[1^p,0^{n-2p+1},(-1)^{p-2},-2]$.

\smallskip
\noindent\emph{Case 3: $\mu=t\theta$ with $t=p-s+1\in\{2,\ldots,p-1\}$
($2\le s<p$).}
Put $A:=n-1+t=(h+1)p$. Then $\Xi_\mu=(A,n-2,\ldots,1,-t)$, so
$M_\mu=G_-\sqcup G_+$ where
\[
  G_-:=\{-t+1,\ldots,0\},
  \qquad
  G_+:=\{n-1,\ldots,A-1\}.
\]
For $a,b\in\{1,\ldots,n-2\}$, we have $(b,a)\cap M_\mu=\varnothing$. If
$a=A$ and $b\in\{1,\ldots,n-2\}$ (resp.\ $a\in\{1,\ldots,n-2\}$ and $b=-t$),
then $\{b+r,a-r\}\subseteq G_+$ (resp.\ $G_-$), forcing $r\le t<p$, a
contradiction. Hence $(a,b)=(A,-t)$. Since $(A-r)+(-t+r)=n-1$, one of
$A-r,-t+r$ lies in $G_-$ and the other in $G_+$. Because
$-t+r\in G_-$ implies $r\le t<p$, we must have
\[
  A-r\in G_- \iff A\le r\le A+t-1.
\]
As $A=(h+1)p$ and $t-1<p$, the unique multiple of $p$ in this interval is
$r=A$, giving $(A,-t)\mapsto(n-1,0)$ and the decreasing tuple $\Xi_0$;
thus $\mathsf R[t\theta]=[0]$.

\smallskip
In all three cases, $\mathsf R[\mu]\equiv[0]\pmod{\Z[T]}$ with
$T=\{\lambda_p\}$ (Case~2, $h\ge2$, where $\mathsf R[\lambda_p]=0$) and
$T=\varnothing$ otherwise. By
Proposition~\ref{prop:root-quotient-coefficient}, there is a unique
$y\in X$ with $\mu_y=\mu$, $n^J_{x,y}(z)=z$, and $m_y=1$. Finally,
\eqref{eq:highest-weights} yields
\[
  d_y=
  \begin{cases}
    h(s+1), & \mu=\lambda_{s+1},\\
    hp+1, & \mu\in\bigl\{[2,1^{p-2},0^{n-2p+1},(-1)^p],\,
                         [1^p,0^{n-2p+1},(-1)^{p-2},-2]\bigr\},\\
    (h+1)t, & \mu=t\theta.
  \end{cases}\qedhere
\]
\end{proof}

\subsection{Nilpotent orbits}

\begin{lem}\label{lem:type-a-bound}
For $2\le p<n$,
\[
 \sum_{y\in X}m_y^2
 \le
 \indic{s\le p-2}
 +2\indic{s=p-1}
 +\indic{s\ge2}.
\]
\end{lem}

\begin{proof}
We have $\Pi(p)=\{e_i-e_{i+p}:1\le i\le n-p\}$, with $(\rho,\beta)=p$ for
all $\beta\in\Pi(p)$. Permuting coordinates by their indices modulo $p$
identifies $\Pi(p)$ with the simple roots of a standard parabolic
$P_K\subset G^\vee$ whose Levi block sizes are $((h+1)^s,h^{p-s})$. By
Proposition~\ref{prop:springer-vacuum-orbit}(ii), $\OO_{\mathbf c_0}$ is its
Richardson orbit, with transpose partition
$((h+1)^s,h^{p-s})^{\mathrm t}=(p^h,s)$. Since $(G^\vee)^e$ is connected in
$G^\vee=\mathrm{PGL}_n$, the moment map $T^*(G^\vee/P_K)\to Y$ is an
isomorphism over $\OO_{\mathbf c_0}$, whence $|\Omega|=\dim V_x=1$ by
Proposition~\ref{prop:finite-root-vacuum}.

As an $\mathfrak{sl}_2$-module, $\C^n\cong(R_p\otimes\C^h)\oplus R_s$
(setting $R_0:=0$). For $a,b\ge1$, the decomposition
$\Hom(R_a,R_b)\cong\bigoplus_{k=0}^{\min(a,b)-1} R_{|a-b|+1+2k}$
implies that $R_2$ occurs in $\Hom(R_a,R_b)$ with multiplicity $\indic{|a-b|=1}$.
Hence
$\gdual^e(1)=\Hom_{\mathfrak{sl}_2}(R_2,\gdual)
=\Hom_{\mathfrak{sl}_2}(R_2,\End(\C^n))=0$ unless $s=p-1$. When $s=p-1$,
identifying
$F=(\mathrm{GL}_h\times\mathbb G_m)/\mathbb G_m\xrightarrow{\sim}\mathrm{GL}_h$
via $[(g,z)]\mapsto z^{-1}g$ yields
\[
  \gdual^e(1)\cong\Hom(\C,\C^h)\oplus\Hom(\C^h,\C)\cong\C^h\oplus(\C^h)^*
\]
as $F$-modules. Since $\C^h$ and $(\C^h)^*$ are irreducible with central
characters $t\mapsto t^{\pm 1}$ on $Z(\mathrm{GL}_h)\cong\mathbb G_m$, they
are nontrivial and nonisomorphic; therefore
\[
  (\gdual^e(1))^F=0,
  \qquad
  \dim\End_F(\gdual^e(1))=2\indic{s=p-1}.
\]
The
codimension-two boundary orbits $\OO_{\mathbf c_\beta}\subset Y$ correspond
to the partitions
\[
  \begin{array}{c|c}
    \text{condition} & \beta\\\hline
    2\le s\le p-1 & (p^h,s-1,1)\\
    0\le s\le p-2 & (p^{h-1},p-1,s+1),
  \end{array}
\]
whence $R=\indic{s\le p-2}+\indic{s\ge 2}$. By
\cite[Section~0.1]{kraft1979}, $Y$ is normal and hence geometrically
unibranch, so Proposition~\ref{prop:total-multiplicity-bound} gives
\[
  \sum_{y\in X}m_y^2
  \le\dim\End_F(\gdual^e(1))+R
  =\indic{s\le p-2}+2\indic{s=p-1}+\indic{s\ge 2}.\qedhere
\]
\end{proof}

\begin{proof}[Proof of Theorem~\ref{thm:type-a}]
When $p\ge n$, we have $(\rho,\theta)=n-1<p$, so the first row follows
from Proposition~\ref{prop:regular-alcove}. This covers all $p\ge2$ when
$n=2$.

Assume now that $2\le p<n$. In each row of the table, the listed highest
weights are pairwise distinct, and by Lemma~\ref{lem:type-a-coefficients}
each occurs for a unique label $y\in X$ with $m_y=1$. Since the number of
these summands coincides with the upper bound in
Lemma~\ref{lem:type-a-bound}, Proposition~\ref{prop:exhaustion} (with
$a_y=1$) shows that $m_y=0$ for every remaining label. The stated
decomposition of $H(N)$ now follows from
Theorem~\ref{thm:generator-multiplicities}(i).
\end{proof}

\section{Type \texorpdfstring{$B$}{B}}\label{sec:proof-type-b}

Let $e_1,\ldots,e_n$ be an orthonormal basis of $\R\Phi$. The simple roots are
\[
 \alpha_i=e_i-e_{i+1}\quad(i<n),\qquad \alpha_n=e_n.
\]
Then
\[
 \begin{gathered}
 \rho=[n-\tfrac12,n-\tfrac32,\ldots,\tfrac12],\qquad
 (r^\vee,h^\vee)=(2,2n-1),\\
 \theta=e_1+e_2,\qquad \theta_s=e_1.
 \end{gathered}
\]

\begin{thm}\label{thm:type-b}
Let $\g=\mathfrak{so}_{2n+1}$ with $n\ge2$, and let $p,q,k$ satisfy
\eqref{eq:parameters}. Then $H(N)$ is given as follows.
\begin{enumerate}[beginpenalty=10000]
\item Suppose $2\nmid p$; for $3\le p\le n$, write $n=ph+s$ with $h\ge1$ and $0\le s<p$.
\begingroup
\renewcommand{\arraystretch}{1.25}
\setlength{\LTpre}{4pt}
\setlength{\LTpost}{4pt}
\begin{longtable}{>{$}c<{$}|>{$}l<{$}}
\text{condition}&H(N)\\\hline
\endfirsthead
\text{condition}&H(N)\\\hline
\endhead
p\ge2n+1&L_{[p-2n+1]}[q(p-2n+1)]\\
\hline
p=2n-1,\ n\ge3&L_{[2^3]}[6q]\\
n+2\le p\le2n-3&\begin{aligned}[t]&L_{[2^{2n-p+2}]}[2q(2n-p+2)]\\&\quad{}\oplus L_{[(2p-2n+2)^2]}[8q(p-n+1)]\end{aligned}\\
p=n+1,\ n\ge4&L_{[3,2^{n-1}]}[q(2n+4)]\oplus L_{[4^2]}[16q]\\
p=3,\ n=2&L_{[3,2]}[8q]\\
\hline
7\le p\le n,\ (p+3)/2\le s\le p-2&\begin{aligned}[t]&L_{[2^{2s+2-p}]}[2q(2h+1)(2s+2-p)]\\&\quad{}\oplus L_{[(2p-2s+2)^2]}[8q(h+1)(p-s+1)]\end{aligned}\\
5\le p\le n,\ s=p-1&\begin{aligned}[t]&L_{[3,2^{p-2},1]}[q(4n+6-2p)]\\&\quad{}\oplus L_{[4^2]}[16q(h+1)]\end{aligned}\\
5\le p\le n,\ s=(p+1)/2&L_{[2^3]}[6q(2h+1)]\\
5\le p\le n,\ 1\le s\le(p-3)/2&\begin{aligned}[t]&L_{[p-2s+1]}[q(2h+1)(p-2s+1)]\\&\quad{}\oplus L_{[2^{2s+2}]}[8qh(s+1)]\end{aligned}\\
3\le p\le n,\ s=(p-1)/2&L_{[2]}[2q(2h+1)]\\
3\le p\le n,\ s=0&L_{[2^2]}[8qh]\\
p=3,\ h\ge1,\ s=2&L_{[3,2,1]}[4qn]
\end{longtable}
\endgroup

\item Suppose $4\mid p$; for $8\le p\le4n$, write $n=\frac p4h+s$ with $h\ge1$ and $0\le s<p/4$.
\begingroup
\renewcommand{\arraystretch}{1.25}
\setlength{\LTpre}{4pt}
\setlength{\LTpost}{4pt}
\begin{longtable}{>{$}c<{$}|>{$}l<{$}}
\text{condition}&H(N)\\\hline
\endfirsthead
\text{condition}&H(N)\\\hline
\endhead
p\ge4n+4&L_{[(p/2-2n+2)^2]}[q(p/2-2n+2)]\\
\hline
16\le p\le4n,\ 2\le s\le p/4-2&\begin{aligned}[t]&L_{[2^{2s+2}]}[2qh(s+1)]\\&\quad{}\oplus L_{[(p/2-2s+2)^2]}[q(h+1)(p/2-2s+2)]\end{aligned}\\
12\le p\le4n,\ h\ge2,\ s=p/4-1&\begin{aligned}[t]&L_{[3,2^{p/2-2},1]}[q(2n+3-p/2)]\\&\quad{}\oplus L_{[4^2]}[4q(h+1)]\end{aligned}\\
12\le p\le4n,\ h=1,\ s=p/4-1&L_{[3,2^{p/2-2}]}[q(p/2+1)]\oplus L_{[4^2]}[8q]\\
12\le p\le4n,\ s=1&\begin{aligned}[t]&L_{[2^4]}[4qh]\\&\quad{}\oplus L_{[p-1,1]}[q((p/2)(h+2)-1)]\end{aligned}\\
8\le p\le4n,\ s=0&L_{[2^2]}[2qh]\\
p=8,\ h\ge2,\ s=1&L_{[3,2^2,1]}[q(2n-1)]\oplus L_{[7,1]}[q(4h+7)]\\
p=8,\ h=1,\ s=1&L_{[3,2^2]}[5q]\oplus L_{[7,1]}[11q]\\
\hline
p=4&L_{[3,1]}[q(2n+1)]
\end{longtable}
\endgroup

\item Suppose $p\equiv2\pmod4$; for $6\le p\le2n$, write $n=\frac p2h+s$ with $h\ge1$ and $0\le s<p/2$.
\begingroup
\renewcommand{\arraystretch}{1.25}
\setlength{\LTpre}{4pt}
\setlength{\LTpost}{4pt}
\begin{longtable}{>{$}c<{$}|>{$}l<{$}}
\text{condition}&H(N)\\\hline
\endfirsthead
\text{condition}&H(N)\\\hline
\endhead
p\ge4n+2&L_{[(p/2-2n+2)^2]}[q(p/2-2n+2)]\\
\hline
p=4n-2&L_{[1^2]}[q]\\
p=4n-6,\ n\ge4&L_{[1^4]}[2q]\oplus L_{[4n-8]}[6q(n-2)]\\
2n+2\le p\le4n-10&\begin{aligned}[t]&L_{[1^{2n-p/2+1}]}[q(n-(p-2)/4)]\\&\quad{}\oplus L_{[(p-2n+2)^2]}[2q(p-2n+2)]\end{aligned}\\
\hline
18\le p\le2n,\ h\ge2,\ 2\le s\le(p-10)/4&\begin{aligned}[t]&L_{[1^{p/2}]}[q(n-(p-2)/4)]\\&\quad{}\oplus L_{[1^{p/2+2s+1}]}[q(2h-1)(s+(p+2)/4)]\\&\quad{}\oplus L_{[2^{2s+2}]}[4qh(s+1)]\\&\quad{}\oplus L_{[(p/2-2s+2)^2]}[q(2h+1)(p/2-2s+2)]\end{aligned}\\
18\le p\le2n,\ h=1,\ 2\le s\le(p-10)/4&\begin{aligned}[t]&L_{[1^{p/2}]}[q(n-(p-2)/4)]\\&\quad{}\oplus L_{[2^{2s+2}]}[4q(s+1)]\\&\quad{}\oplus L_{[(p/2-2s+2)^2]}[3q(p/2-2s+2)]\end{aligned}\\
14\le p\le2n,\ (p+10)/4\le s\le p/2-1&\begin{aligned}[t]&L_{[1^{2s-p/2+1}]}[q(2h+1)(s-(p-2)/4)]\\&\quad{}\oplus L_{[1^{p/2}]}[q(n-(p-2)/4)]\\&\quad{}\oplus L_{[(p-2s+2)^2]}[2q(h+1)(p-2s+2)]\end{aligned}\\
14\le p\le2n,\ h\ge2,\ s=(p-6)/4&\begin{aligned}[t]&L_{[1^{p/2}]}[q(n-(p-2)/4)]\\&\quad{}\oplus L_{[1^{p-2}]}[q(2h-1)(p-2)/2]\\&\quad{}\oplus L_{[4,2^{p/2-3}]}[q(h(p-2)+2)]\\&\quad{}\oplus L_{[5^2]}[5q(2h+1)]\end{aligned}\\
14\le p\le2n,\ h=1,\ s=(p-6)/4&\begin{aligned}[t]&L_{[1^{p/2}]}[q(p-2)/2]\oplus L_{[4,2^{p/2-3}]}[qp]\\&\quad{}\oplus L_{[5^2]}[15q]\end{aligned}\\
14\le p\le2n,\ h\ge2,\ s=1&\begin{aligned}[t]&L_{[1^{p/2}]}[q(n-(p-2)/4)]\\&\quad{}\oplus L_{[1^{p/2+3}]}[q(2h-1)(p+6)/4]\\&\quad{}\oplus L_{[2^4]}[8qh]\\&\quad{}\oplus L_{[p-1,1]}[q(p(h+1)-1)]\end{aligned}\\
14\le p\le2n,\ h=1,\ s=1&\begin{aligned}[t]&L_{[1^{p/2}]}[q(p+6)/4]\oplus L_{[2^4]}[8q]\\&\quad{}\oplus L_{[p-1,1]}[q(2p-1)]\end{aligned}\\
10\le p\le2n,\ s=(p+6)/4&\begin{aligned}[t]&L_{[1^4]}[2q(2h+1)]\\&\quad{}\oplus L_{[1^{p/2}]}[q(n-(p-2)/4)]\\&\quad{}\oplus L_{[p-2]}[q(2h+3)(p-2)/2]\end{aligned}\\
10\le p\le2n,\ h\ge2,\ s=(p-2)/4&\begin{aligned}[t]&L_{[1^{p/2}]}[q(n-(p-2)/4)]\\&\quad{}\oplus L_{[2,1^{p-2}]}[q((2h-1)p/2+2)]\\&\quad{}\oplus L_{[3^2]}[3q(2h+1)]\end{aligned}\\
10\le p\le2n,\ h=1,\ s=(p-2)/4&L_{[1^{p/2}]}[qp/2]\oplus L_{[3^2]}[9q]\\
10\le p\le2n,\ h\ge2,\ s=0&\begin{aligned}[t]&L_{[1^{p/2}]}[q(n-(p-2)/4)]\\&\quad{}\oplus L_{[1^{p/2+1}]}[q(2h-1)(p+2)/4]\\&\quad{}\oplus L_{[2^2]}[4qh]\end{aligned}\\
10\le p\le2n,\ h=1,\ s=0&L_{[1^{p/2}]}[q(p+2)/4]\oplus L_{[2^2]}[4q]\\
p=10,\ h\ge2,\ s=1&\begin{aligned}[t]&L_{[1^5]}[q(n-2)]\oplus L_{[1^8]}[4q(2h-1)]\\&\quad{}\oplus L_{[4,2^2]}[q(8h+2)]\oplus L_{[9,1]}[q(10h+9)]\end{aligned}\\
p=10,\ h=1,\ s=1&\begin{aligned}[t]&L_{[1^5]}[4q]\oplus L_{[4,2^2]}[10q]\\&\quad{}\oplus L_{[9,1]}[19q]\end{aligned}\\
6\le p\le2n,\ s=(p+2)/4&\begin{aligned}[t]&L_{[1^2]}[q(2h+1)]\\&\quad{}\oplus L_{[1^{p/2}]}[q(n-(p-2)/4)]\end{aligned}\\
p=6,\ h\ge2,\ s=1&\begin{aligned}[t]&L_{[1^3]}[q(n-1)]\oplus L_{[2,1^4]}[q(6h-1)]\\&\quad{}\oplus L_{[5,1]}[q(6h+5)]\end{aligned}\\
p=6,\ h=1,\ s=1&L_{[1^3]}[3q]\oplus L_{[5,1]}[11q]\\
p=6,\ h\ge2,\ s=0&\begin{aligned}[t]&L_{[1^3]}[q(n-1)]\oplus L_{[1^4]}[2q(2h-1)]\\&\quad{}\oplus L_{[4]}[q(4h+2)]\end{aligned}\\
p=6,\ h=1,\ s=0&L_{[1^3]}[2q]\oplus L_{[4]}[6q]\\
\hline
p=2&L_{[1]}[qn]
\end{longtable}
\endgroup
\end{enumerate}
\end{thm}

\subsection{Nonzero multiplicities}

In types $B$, $C$, and $D$, set
$S_\mu=\{|\rho_i+\mu_i|:1\le i\le n\}$ for $\mu\in Q\cap P_+$.
In the coordinates of each type, the reflection hyperplanes of
$\widetilde W$ are $\xi_i\pm\xi_j=r$ ($1\le i<j\le n$, $r\in p'\Z$),
together with $\xi_i=r$ ($1\le i\le n$, $r\in h_c\Z$) in types $B$ and
$C$. By \eqref{eq:root-periods}, the periods $p'$ and $h_c$ are
\begin{equation}\label{eq:classical-coordinate-periods}
 \begin{array}{c|ccc}
     &B&C&D\\\hline
  p' &p/\gcd(p,2)&p&p\\
  h_c&p/2&p/\gcd(p,2)&\text{--}
 \end{array}
\end{equation}
In type $C$, we have $(\xi,e_i\pm e_j)=\tfrac12(\xi_i\pm\xi_j)$, so $r$
is twice the value of $(\xi,e_i\pm e_j)$ on $\xi_i\pm\xi_j=r$.

On two shifted coordinates $a>b\ge0$, the reflections of
Definition~\ref{def:reflection-operator} across $\xi_i-\xi_j=r$ and
$\xi_i+\xi_j=r$ act by
\begin{equation}\label{eq:classical-coordinate-pairs}
 (a,b)\longmapsto
 \begin{cases}
 (b+r,a-r),&0<r<a-b,\\
 (r-b,r-a),&0<r<a+b,
 \end{cases}
 \qquad r\in p'\Z.
\end{equation}
In types $B$ and $C$, reflection across $\xi_i=r$ sends a shifted
coordinate $a>0$ to $2r-a$, where $r\in h_c\Z$ and $0<r<a$. In type $B$,
we have $S_0=\{\tfrac12,\tfrac32,\ldots,n-\tfrac12\}$.

\begin{lem}\label{bc:lem:type-b-elementary-anchors}
Suppose $p\equiv2\pmod4$. Every weight $[1^j]$ in
Theorem~\ref{thm:type-b}(iii) has a unique label $y\in X$ with
$\mu_y=[1^j]$ and $n^J_{x,y}(z)=z$.
\end{lem}

\begin{proof}
Put $p'=h_c=p/2$, which is odd. By Lemma~\ref{lem:root-decrease},
only weights of the form $[1^i]$ ($0\le i<j$, with $[1^0]=0$) can occur in
$\mathsf R[[1^j]]$. Since
$S_{[1^j]}=(S_0\setminus\{n+\tfrac12-j\})\cup\{n+\tfrac12\}$,
Lemma~\ref{bc:lem:bc-root-calculus}(i) gives
\[
 r_{[1^i],[1^j]}=
 \begin{cases}
 \indic{p'\mid 2n+1-i-j},&i\equiv j\pmod2,\\
 \indic{p'\mid j-i},&i\not\equiv j\pmod2
 \end{cases}
 \qquad(0\le i<j).
\]
In particular,
\[
 r_{0,[1^j]}=\indic{j=p'}+\indic{2\mid j,\,p'\mid2n+1-j}
 \qquad(0<j<p).
\]
This equals $1$ for every listed $j$ and for at most one $j$ of each
parity. If $i<j$ are two such indices, then one is $p'$ and the other is
even, so $j-i<p'$ and $i+j\equiv2n+1\pmod{p'}$. For $i<r\le j$,
\[
 \begin{cases}
 0<r-i<p',&r\not\equiv i\pmod2,\\
 2n+1-i-r\equiv j-r\pmod{p'},\quad 0<j-r<p',&r\equiv i\pmod2.
 \end{cases}
\]
Thus $r_{[1^i],[1^r]}=0$ throughout this range. For each listed $j$, the
weights $[1^k]$ with $0<k<j$ and $r_{0,[1^k]}=0$ therefore span an
$\mathsf R$-stable subgroup modulo which $\mathsf R[[1^j]]=[0]$.
Apply Proposition~\ref{prop:root-quotient-coefficient}.
\end{proof}

In the next two lemmas, assume that $2\nmid p$ or $4\mid p$.

\begin{lem}\label{lem:b-stable-weights}
The weights $[1^j]$ ($1\le j\le n$) span an $\mathsf R$-stable
subgroup. If $p'\ge3$ and $p'\mid2n+2$, then the weights $[a,1^b]$ with
$1\le a\le3$ and $0\le b<n$ also span an $\mathsf R$-stable subgroup.
\end{lem}

\begin{proof}
For $1\le a\le3$ and $0\le b<n$, write
\[
 S_{[a,1^b]}=(S_0\setminus\{z\})\cup\{w\},\qquad
 z=n-b-\tfrac12,\quad w=n+a-\tfrac12.
\]
By Lemma~\ref{lem:root-decrease}, every reflected coordinate has absolute
value at most $w$. When $a=1$, every nonzero weight occurring in
$\mathsf R[[1^{b+1}]]$ therefore has the form $[1^i]$.
For $a\le3$, a reflected weight
with two shifted coordinates greater than $n-\tfrac12$ could arise only
by sending $(n+\tfrac52,n-\tfrac12)$ to $(n+\tfrac32,n+\tfrac12)$ up to
sign, which would require $r=1$ or $2$ in
\eqref{eq:classical-coordinate-pairs}. Neither value is divisible by $p'$
when $p'\ge3$, so every nonzero weight in $\mathsf R[[a,1^b]]$ again has
the form $[a',1^{b'}]$ with $1\le a'\le3$ and $0\le b'<n$.

For the vacuum coefficient, Lemma~\ref{bc:lem:bc-root-calculus}(i) gives
\[
 E=S_0\setminus\{z\},\qquad d=(a+b)/2,\qquad m=n+(a-b-1)/2.
\]
Exactly one of $d,m$ is half-integral. If it belongs to $E$, the terms
cancel since $p'=2h_c$ is odd or $p'=h_c$ is even. Otherwise there are
two possibilities. If $d=z$, then $m=2d$ is odd. For odd $p'$,
$p'\mid2m$ if and only if $p'\mid2d$, and for even $p'$ neither $m$ nor
$2d$ is divisible by $p'$. If $m>n-\tfrac12$ is half-integral, then
$a-b=2$ and $d\in\{1,2\}$. Under the hypotheses $p'\ge3$ and
$p'\mid2n+2$, we have $2m=2n+1\notin p'\Z$ and $d\notin h_c\Z$. Thus the
vacuum coefficient vanishes. For $[1^{b+1}]$ we have $a=1$, so $a-b=2$ is impossible.
\end{proof}

\begin{lem}\label{lem:b-three-two-reflections}
Suppose $p'\ge3$, $p'\mid2n+2$, and $n\ge p'-1$. Put
$\mu=[3,2^{p'-2}]$ if $n=p'-1$, and $\mu=[3,2^{p'-2},1]$ otherwise.
Then $\mu=\mu_y$ for a unique $y\in X$, and $n^J_{x,y}(z)=z$.
\end{lem}

\begin{proof}
Let $T$ consist of the weights $[a,1^b]$ with $1\le a\le3$ and
$0\le b<n$, together with $[2^{p'}]$ when $n\ge p'$. By
Lemma~\ref{lem:b-stable-weights}, the weights $[a,1^b]$ span an
$\mathsf R$-stable subgroup. To apply
Proposition~\ref{prop:root-quotient-coefficient}, it suffices to show
that $\mathsf R[\mu]-[0]\in\Z[T]$ and, when $n\ge p'$, that
$\mathsf R[[2^{p'}]]$ lies in this subgroup.

For $n\ge p'$ we have
\[
 S_{[2^{p'}]}=(S_0\setminus\{u,u-1\})\cup\{w,w-1\},\qquad
 w=n+\tfrac32,\quad u=w-p'.
\]
A reflected weight with two entries above $n-\tfrac12$ retains $w,w-1$
by Lemma~\ref{lem:root-decrease}. Reflections preserve coordinate residues
modulo $p'$ up to sign by \eqref{eq:classical-coordinate-pairs} and
$2h_c\in p'\Z$. Thus both missing elements of $S_0$ are congruent to
$\pm u$. Since $p'\mid2n+2$, the largest two such elements are $u,u-1$,
so changing them would increase the shifted norm. The vacuum coefficient is
$\pm(\indic{p'\mid2n+2-p'}-1)=0$ by
Lemma~\ref{bc:lem:bc-root-calculus}(ii). All remaining terms have the
form $[a,1^b]$.

For $\mu$ we have
\[
 S_\mu=(S_0\setminus\{z,v\})\cup\{A,B\},\qquad
 A=n+\tfrac52,\quad B=n+\tfrac12,\quad z=A-p',\quad v=|B-p'|.
\]
By Lemma~\ref{lem:root-decrease}, a reflected weight with second part
greater than $1$ retains $B$ and either retains $A$ or replaces it by $B+1$.
Suppose first that $A$ is retained. If two lower entries $a>b$ change
to $z,v$, put $k=a-z$. In each of the three cases of
Lemma~\ref{bc:lem:bc-root-calculus}(ii),
$1\le k\le B-1-z=p'-3$, and the divisibility tests compare $k$ with
$k+1$ or $k+2$ modulo $p'$. Both indicators vanish.

For a single lower entry $a\mapsto c\in\{z,v\}$, we need
$c<a\le B-1$ and $a\equiv\pm c\pmod{p'}$. This leaves
\[
 \begin{array}{c|c|c}
 (a,c)&d&m\\ \hline
 (B-1,z)&(p'-3)/2&n+1-p'/2\\
 (v+1,v)\quad(n\ge p')&1/2&n+1-p'.
 \end{array}
\]
In the first row $p'>3$. For odd $p'$, $m$ belongs to the common set
$E$; for even $p'$, the only possible contribution is
$\sigma\indic{p'\mid m}(1-\indic{d\in E})$, and $p'\mid m$ implies
$d<v<z$, so $d\in E$. In the second row $d=\tfrac12\in E$.
Lemma~\ref{bc:lem:bc-root-calculus}(i) thus gives zero in both rows.

If $A$ is replaced by $B+1$, a single change has $d=\tfrac12$ and
$m=n+2$, with $p'\nmid 2m$ since $p'\mid2n+2$ and $p'\ge3$.
For a second change $b\mapsto c\in\{z,v\}$, part~\textup{(ii)} of the
same lemma requires $b=c\pm1$ or $b+c=1$. The only nonzero term uses
$b=z-1$, $c=z$, and $r=A-z=p'$, giving $[2^{p'}]$. At $n=p'-1$
the entry $z-1=\tfrac12$ is missing.

For the vacuum term, Lemma~\ref{bc:lem:bc-root-calculus}(ii) gives
\[
\begin{array}{c|c|c|c}
 &\text{relation}&\sigma&r_{0,\mu}\\ \hline
 n\ge p'&A-B=z-v&(-1)^{(p'-3)+(p'-2)}
   &-(\indic{p'\mid2n+3-p'}-1)=1\\
 n=p'-1&A-B=z+v&(-1)^{2(p'-3)}
   &-\indic{p'\mid p'+1}+\indic{p'\mid p'}=1 .
\end{array}
\]
Here $p'\mid2n+2$. Thus $\mathsf R[\mu]-[0]\in\Z[T]$, as required.
\end{proof}
\begin{prop}\label{prop:type-b-occurrence}
Every summand $L_\mu[qd]$ in Theorem~\ref{thm:type-b} has a unique label
$y\in X$ with $(\mu_y,d_y)=(\mu,d)$, $d\in\Z_{>0}$, and $m_y=1$. The
weights in each row are distinct.
\end{prop}

\begin{proof}
The rows in which $\rho$ lies in the open fundamental alcove follow from
Proposition~\ref{prop:regular-alcove}. Among the remaining rows, consider
first the rectangles $[a^2]$ ($2\le a\le p'-2$) and $[2^j]$
($2\le j\le p'-2$). These satisfy $p'\mid2n+a-2$ and $p'\mid2n+2-j$,
respectively, together with the parity conditions of
Lemma~\ref{bc:lem:elementary-reflection-sums}. Hence
$\mathsf R[\mu]=[0]$ for each such rectangle, and we obtain
$n^J_{x,y}(z)=z$ by Proposition~\ref{prop:root-quotient-coefficient}.

Suppose first that $2\nmid p$ or $4\mid p$. For the weight $[2^{p-1}]$
in the odd-$p$ cases, the only extra term in the calculation of
Lemma~\ref{bc:lem:elementary-reflection-sums}
removes $n+\tfrac32$ and retains $n+\tfrac12$, giving a weight $[1^j]$
with $1\le j\le n$. These weights span an $\mathsf R$-stable subgroup by
Lemma~\ref{lem:b-stable-weights}. For a listed weight $[a]$ with
$2\le a<p'\le n$, we have $2\mid a$, $p'\mid2n+a-1$, and
$S_{[a]}=(S_0\setminus\{n-\tfrac12\})\cup\{n+a-\tfrac12\}$.
Thus $\mathsf R[[a]]=[0]$ by Lemma~\ref{bc:lem:bc-root-calculus}.
For $p=4$, put
$\eta=[2,1^{\min(2,n-1)}]$. Modulo the span of $[1^j]$ ($1\le j\le n$), we
obtain from the same coordinate formula that
\[
 \mathsf R[[3,1]]\equiv[0]+[[2^2]]+[\eta],\qquad
 \mathsf R[[2^2]]\equiv[\eta],\qquad \mathsf R[\eta]\equiv0,
\]
so adjoining $[2^2]$ and $\eta$ to this span gives an
$\mathsf R$-stable subgroup modulo which $\mathsf R[[3,1]]\equiv[0]$.
Applying Proposition~\ref{prop:root-quotient-coefficient}, we obtain
$n^J_{x,y}(z)=z$ in all three cases. Among the remaining weights for
$2\nmid p$ or $4\mid p$, those beginning with $3,2^{p'-2}$ are covered by
Lemma~\ref{lem:b-three-two-reflections}, while $[(p-1)^2]$ (for
$2\nmid p$) and $[p-1,1]$ (for $4\mid p$) satisfy $n^J_{x,y}(z)=z$ by
Proposition~\ref{bcd:prop:reflection-polynomials}(i),(v).

Suppose now that $p\equiv2\pmod4$. The weights $[1^j]$ are covered by
Lemma~\ref{bc:lem:type-b-elementary-anchors}, while the remaining
nonrectangular weights and the weight $[p-2]$ appear among the
type-$B$ cases of Proposition~\ref{bcd:prop:reflection-polynomials}(ii)--(v),
where again $n^J_{x,y}(z)=z$.

In every case we thus have a unique $y\in X$ with $\mu_y=\mu$ and
$m_y=[z]n^J_{x,y}=1$. By \eqref{eq:highest-weights}, its degree is
$d_y=d_p(\mu)=p^{-1}\sum_i\mu_i(\mu_i+2n-2i+1)$, which agrees with the
table and belongs to $\Z_{>0}$. Finally, within each row of
Theorem~\ref{thm:type-b}, the weights are distinguished by their largest
part and their number of positive parts.
\end{proof}

\subsection{Nilpotent orbits}
The integral root datum determines the pair of groups
\[
 (G,G^\vee)=
 \begin{cases}
  (\mathrm{Spin}_{2n+1},\mathrm{PSp}_{2n}),
    &2\mid p,\\
  (\mathrm{Sp}_{2n},\mathrm{SO}_{2n+1}),
    &2\nmid p.
 \end{cases}
\]

\begin{prop}\label{prop:type-b-source-geometry}
The variety $Y$ is geometrically unibranch along every
$\OO_{\mathbf c_\beta}$. Omitting zero parts, the Jordan partition
$\lambda$ of $\OO_{\mathbf c_0}$ is as follows.
\begin{enumerate}[beginpenalty=10000]
\item If $2\nmid p$ and $n=ph+s$ with $h\ge0$ and $0\le s<p$, then
\[
 \lambda=
 \begin{cases}
  (p^{2h+1},2s-p,1),&(p+1)/2\le s\le p-1,\\
  (p^{2h},2s+1),&0\le s\le(p-1)/2.
 \end{cases}
\]

\item If $4\mid p$ and $n=\frac p4h+s$ with $h\ge0$ and $0\le s<p/4$,
then $\lambda=((p/2)^h,2s)$.

\item If $p\equiv2\pmod4$ and $n=\frac p2h+s$ with $h\ge0$ and
$0\le s<p/2$, then
\[
 \lambda=
 \begin{cases}
  (p/2+1,(p/2)^{2h},2s-p/2-1),
    &(p+2)/4\le s\le p/2-1,\\
  (p/2+1,(p/2)^{2h-2},p/2-1,2s),
    &h\ge1,\ 0\le s\le(p-2)/4,\\
  (2n),&h=0,\ 2\le s\le(p-2)/4.
 \end{cases}
\]
\end{enumerate}
\end{prop}

\begin{proof}
Set $p'=p/\gcd(p,2)$ as in \eqref{eq:classical-coordinate-periods}, and
write $n=p't+b$ with $t\ge0$ and $0\le b<p'$. In the sequence
$\tfrac12,\tfrac32,\ldots$ of shifted coordinates, for each
$1\le i\le\lfloor p'/2\rfloor$, the two residues
$\pm(i-\tfrac12)\pmod{p'}$ occur at positions $i$ and $p'+1-i$ of every
period of length $p'$. Among the first $n$ coordinates, the
corresponding $A$-block therefore has size
\[
 m_i=2t+\indic{i\le b}+\indic{p'+1-i\le b}.
\]
When $p'$ is even, these pairs exhaust all residues modulo $p'$. When
$p'$ is odd, there is also the residue $p'/2$, which is fixed by
negation and occurs $c_0=t+\indic{2b>p'}$ times. For odd $p$, it yields
a block of type $B_{c_0}$; for even $p$, we have $\Gamma=p'Q^\vee$, so
only an even number of coordinates in this block may undergo the sign
change $u_j\mapsto p'-u_j$, yielding a block of type $D_{c_0}$. (Blocks
of size zero are omitted.)

By Proposition~\ref{prop:classical-springer-bipartition}(i), these
blocks determine the Springer representation attached to
$\OO_{\mathbf c_0}$, and the inverse correspondence of
\cite[Propositions~3.4 and~4.4, Section~7.2]{juteau2021} yields the
stated partitions (including $(2,1^{2n-2})$ when $p=2$). Finally, by
Lemma~\ref{bc:lem:global-capacity-partition-boundaries}(i)--(iii),(v),
every codimension-two degeneration $\OO_{\mathbf c_\beta}$ has a normal
transverse slice in $Y$, so $Y$ is geometrically unibranch along each
$\OO_{\mathbf c_\beta}$ by Remark~\ref{rem:slodowy-unibranch}.
\end{proof}

\subsection{Centralizer representations}

In types $B$, $C$, and $D$, let $V$ be the defining module of the
orthogonal or symplectic group covering $G^\vee$, and set
$M_r=\Hom_{\mathfrak{sl}_2}(R_r,V)$. Then $\dim M_r$ is the multiplicity
of $r$ in the Jordan partition $\lambda$ of $e$; in particular, $M_r=0$
if $r$ does not occur in $\lambda$.

\begin{prop}\label{bc:prop:type-b-scalar-source}
\begin{enumerate}[beginpenalty=10000]
\item $|\Omega|=\dim V_x=1$.

\item $(\gdual^e(1))^F=0$ and
\[
 \sum_{y\in X\cap\mathbf c_0}m_y^2
 =\dim\End_F(\gdual^e(1)).
\]
\end{enumerate}
\end{prop}

\begin{proof}
\textup{(i)}
Let $m_i$ and $c_0$ be the block sizes from the proof of
Proposition~\ref{prop:type-b-source-geometry}; the positive $m_i$ are the
dimensions of the successive quotients of the isotropic flag. Suppose
first that $2\nmid p$ or $4\mid p$. For odd $p$, the remaining Levi
factor is $\mathrm{SO}_{2c_0+1}$ with partition $\beta=(1^{2c_0+1})$; for
$4\mid p$, all Levi factors are general linear and $\beta=\varnothing$.
In both cases, the partition $\lambda$ of $\OO_{\mathbf c_0}$ satisfies
\eqref{eq:classical-flag-rows}, so the moment map is an isomorphism over
$\OO_{\mathbf c_0}$ by Lemma~\ref{lem:classical-flag-source}.

When $p$ is odd, we have $n\notin I$, and the diagram automorphism
$\tau(u)=[p/2-u_n,\ldots,p/2-u_1]$ carries $I$ to the simple roots of
this finite Levi. On the central involution of $\mathrm{Spin}_{2n+1}$,
the two central characters entering
Lemma~\ref{bc:lem:global-capacity-supported-projector}(ii) satisfy
\begin{equation}\label{eq:spin-source-character}
 \chi_Z(\mathcal O(-\rho^\vee))(-1)
 =\chi_Z(\mathcal U_\tau^{-1})(-1)=-1.
\end{equation}
Their product is therefore trivial, so the $(G^\vee_{\mathrm{sc}})^e$-action
on $S_i$ descends to a compatible $F$-action.

When $4\mid p$, let $b_i$ be the unique integers satisfying
$|\rho_i-(p/2)b_i|<p/4$, and choose $\eta\in\{0,1\}$ with
$\eta\equiv\sum_i b_i\pmod2$. Since the coordinates $\rho_i$ are
half-integral, none of the folded coordinates equals $p/4$; hence
$\tau^\eta$, where $\tau(u)=[p/2-u_1,u_2,\ldots,u_n]$, carries $I$ to the
simple roots of the finite Levi. By
Lemma~\ref{bc:lem:global-capacity-supported-projector}(ii), the central
involution acts on $S_i$ as $(-1)^{n(n+1)/2+\eta}$. If $p/2\mid n$, each
full period of $p/2$ coordinates contributes $p/4$ to $\sum_i b_i$ modulo
$2$, so this central character is trivial. If $p/2\nmid n$, some
orthogonal multiplicity space $M_r$ has odd dimension; its determinant
evaluates to $-1$ on the central involution, so twisting $S_i$ by
$\det M_r$ if necessary yields a compatible action descending to $F$. In
both the $2\nmid p$ and $4\mid p$ cases,
Proposition~\ref{prop:vacuum-simplicity}(ii) now gives
$|\Omega|=\dim V_x=1$.

Suppose now that $p\equiv2\pmod4$, and write
\[
 n=\frac p2h+s,\qquad
 0\le s<p/2,\qquad
 c_0=h+\indic{s\ge(p+2)/4}.
\]
When $p=2$ or $c_0=0$, we have
\[
 F=\begin{cases}
 \mathrm{Sp}_{2n-2},&p=2,\\
 1,&c_0=0,
 \end{cases}
\]
so \textup{(i)} follows from Proposition~\ref{prop:vacuum-simplicity}(iii).
Assume henceforth that $p\ge6$ and $c_0\ge1$. The remaining Levi factor
is $\mathrm{Sp}_{2c_0}$, with Weyl subgroup $W(D_{c_0})$. For the blocks
$m_i$ and $\beta=(2,1^{2c_0-2})$, the partition in
Proposition~\ref{prop:type-b-source-geometry}(iii) satisfies
\eqref{eq:classical-flag-rows}, so $|\Omega|=1$ by
Lemma~\ref{lem:classical-flag-source}.

Put $j=p/2$. The Jordan block of size $j+1$ occurs once. Fixing it
pointwise selects a unique representative in each coset modulo
$\{\pm1\}$, so $M_{j+1}=\one$ on $F$. The only possible consecutive
sizes are $(j-1,j)$ and $(j,j+1)$ by
Proposition~\ref{prop:type-b-source-geometry}(iii). Hence
Lemma~\ref{bc:lem:bc-adjacent-row-centralizer} gives
\[
 F=\mathrm{Sp}(M_j)\times K,\qquad
 K=\prod_{\substack{0<r<j,\ 2\mid r\\M_r\ne0}}\mathrm O(M_r),
 \qquad \gdual^e(1)=M_j\otimes(\one\oplus M_{j-1}).
\]
If $s=0$ or $2s>j$, then $K$ is trivial or cyclic of order two.
The extension splits since $\mathrm{Sp}(M_j)$ is simply connected with
no nontrivial characters and a lift of a generator of $\Z/2\Z$ can be
rescaled to have order two. For $0<2s<j$ we have
\[
 (K,M_{j-1})=
 \begin{cases}
 ((\Z/2\Z)^2,\operatorname{sgn}),&2s<j-1,\\
 (\mathrm O_2,\C^2),&2s=j-1,
 \end{cases}
\]
where $\operatorname{sgn}$ is the sign character of the $\mathrm O(M_{j-1})$ factor.

In this range, if $h=1$, then $c_0=1$ and $I\subset J$. The
corresponding standard Levi subgroup is
\[
 \mathrm{GL}_1
 \times\mathrm{GL}_2^{(p-2)/4-s}
 \times\mathrm{GL}_3^s,
\]
which is the Dynkin Levi of the even orbit $(p/2+1,p/2-1,2s)$, so its
moment map is an isomorphism over $\OO_{\mathbf c_0}$. By
Lemma~\ref{bc:lem:global-capacity-supported-projector}(ii), $S_i$ admits
a compatible $(G^\vee_{\mathrm{sc}})^e$-action; restricting along the
section fixing the block of size $j+1$ yields a compatible $F$-action.

If $h\ge2$ and the extension $\widetilde F\to F$ were nonsplit, then
Lemma~\ref{lem:classical-source-column}(iii) would give multiplicity two
for the label of weight $[1^j]$, contradicting
Lemma~\ref{bc:lem:type-b-elementary-anchors}, where this multiplicity is
one. Thus $\widetilde F\to F$ splits in all cases, so $S_i$ admits a
compatible $F$-action and Proposition~\ref{prop:vacuum-simplicity}(ii)
yields $\dim V_x=1$.

\smallskip
\noindent\textup{(ii)}
When $2\nmid p$ or $4\mid p$, we have $\gdual^e(1)=0$ by
Lemma~\ref{bc:lem:bc-adjacent-row-centralizer}. For $p=2$, $\gdual^e(1)$
is the defining representation of $F=\mathrm{Sp}_{2n-2}$. In the
remaining cases with $\gdual^e(1)\ne0$, the element $-1\in\mathrm{Sp}(M_j)$
acts by $-1$ on $M_j$ and trivially on $\one\oplus M_{j-1}$ in
\textup{(i)}. Thus $(\gdual^e(1))^F=0$ in every case, and the stated
formula follows from Proposition~\ref{prop:orbit-multiplicities}(iii).
\end{proof}

\begin{proof}[Proof of Theorem~\ref{thm:type-b}]
Let $\lambda$ be the partition from
Proposition~\ref{prop:type-b-source-geometry}. Combining
Propositions~\ref{prop:type-b-source-geometry},
\ref{bc:prop:type-b-scalar-source}, and~\ref{prop:total-multiplicity-bound},
we obtain $\sum_{y\in X}m_y^2\le\dim\End_F(\gdual^e(1))+R$.

For odd $p$, all parts of $\lambda$ are odd, so $\gdual^e(1)=0$ and
$R$ counts the distinct parts greater than $1$ by
Lemma~\ref{bc:lem:global-capacity-partition-boundaries}(i).
At $p=2$ the minimal orbit gives $R=0$ and $\dim\End_F(\gdual^e(1))=1$.

For even $p\ge4$, let $u$ be the number of distinct positive even parts.
If all parts are even, then $\gdual^e(1)=0$ and $R=u$ by
Lemma~\ref{bc:lem:global-capacity-partition-boundaries}(ii).
Otherwise $j=p/2$ is the unique odd part, preceded by a single $j+1$.
The $u-1$ smaller even parts each give one boundary orbit, and the last
pair of $j$-rows gives another if $M_{j-1}=0$, by part~\textup{(iii)}
of the same lemma. Since $\gdual^e(1)=M_j\otimes(\one\oplus M_{j-1})$
and $M_{j-1}$ is nontrivial and irreducible when nonzero,
\[
 R=u-\indic{M_{j-1}\ne0},\qquad
 \dim\End_F(\gdual^e(1))=1+\indic{M_{j-1}\ne0}.
\]
Their sum is $u+1$, the number of distinct positive parts.

In every case, this upper bound matches the number of distinct summands
of multiplicity one produced by Proposition~\ref{prop:type-b-occurrence}.
By Proposition~\ref{prop:exhaustion}, no other labels contribute, and
Theorem~\ref{thm:generator-multiplicities}(i) yields the asserted
decomposition of $H(N)$.
\end{proof}

\section{Type \texorpdfstring{$C$}{C}}\label{sec:proof-type-c}

Choose an orthogonal basis $e_1,\ldots,e_n$ of $\R\Phi$ with
$(e_i,e_j)=\delta_{ij}/2$. The simple roots are
\[
 \alpha_i=e_i-e_{i+1}\quad(i<n),\qquad
 \alpha_n=2e_n.
\]
Then
\[
 \rho=[n,n-1,\ldots,1],\qquad
 (r^\vee,h^\vee)=(2,n+1),\qquad
 \theta=2e_1,\qquad \theta_s=e_1+e_2.
\]
\begin{thm}\label{thm:type-c}
Let $\g=\mathfrak{sp}_{2n}$ with $n\ge3$, and let $p,q,k$ satisfy
\eqref{eq:parameters}.
For $3\le p\le n$, write $n=ph+s$ with $h\ge1$ and $0\le s<p$. Then $H(N)$ is given as follows.
\begingroup
\renewcommand{\arraystretch}{1.25}
\setlength{\LTpre}{4pt}
\setlength{\LTpost}{4pt}
\begin{longtable}{>{$}c<{$}|>{$}l<{$}}
\text{condition}&H(N)\\\hline
\endfirsthead
\text{condition}&H(N)\\\hline
\endhead
p\ge2n+2,\ 2\mid p&L_{[p-2n]}[q(p-2n)/2]\\
p\ge2n+1,\ 2\nmid p&L_{[(p-2n+1)^2]}[q(p-2n+1)]\\
\hline
p=2n&L_{[2^3]}[3q]\\
p=2n-1,\ n\ge4&L_{[2^4]}[4q]\oplus L_{[4n-3,1]}[q(6n-4)]\\
n+3\le p\le2n-2&\begin{aligned}[t]&L_{[2^{2n-p+3}]}[q(2n-p+3)]\\&\quad{}\oplus L_{[(2p-2n+1)^2]}[2q(2p-2n+1)]\end{aligned}\\
p=n+2,\ n\ge4&L_{[4,2^{n-1}]}[q(n+3)]\oplus L_{[5^2]}[10q]\\
p=n+1&L_{[3^2]}[6q]\\
p=5,\ n=3&L_{[4,2^2]}[6q]\oplus L_{[9,1]}[14q]\\
\hline
8\le p\le n,\ 2\mid p,\ p/2+1\le s\le p-3&\begin{aligned}[t]&L_{[1^{2s+2}]}[2qh(s+1)]\\&\quad{}\oplus L_{[2^{2s-p+3}]}[q(2h+1)(2s-p+3)]\\&\quad{}\oplus L_{[(2p-2s+1)^2]}[2q(h+1)(2p-2s+1)]\end{aligned}\\
6\le p\le n,\ 2\mid p,\ s=p-2&\begin{aligned}[t]&L_{[1^{2p-2}]}[2qh(p-1)]\\&\quad{}\oplus L_{[4,2^{p-3}]}[q((2h+1)(p-1)+2)]\\&\quad{}\oplus L_{[5^2]}[10q(h+1)]\end{aligned}\\
6\le p\le n,\ 2\mid p,\ s=p/2&L_{[1^{p+2}]}[qh(p+2)]\oplus L_{[2^3]}[3q(2h+1)]\\
4\le p\le n,\ 2\mid p,\ s=p-1&L_{[2,1^{2p-2}]}[q(2ph+2)]\oplus L_{[3^2]}[6q(h+1)]\\
4\le p\le n,\ 2\mid p,\ 1\le s\le p/2-1&\begin{aligned}[t]&L_{[1^{2s+2}]}[2qh(s+1)]\\&\quad{}\oplus L_{[p-2s]}[q(2h+1)(p-2s)/2]\end{aligned}\\
4\le p\le n,\ 2\mid p,\ s=0&L_{[1^2]}[2qh]\\
p=4,\ h\ge1,\ s=2&L_{[1^6]}[6qh]\oplus L_{[4,2]}[q(6h+5)]\\
\hline
9\le p\le n,\ 2\nmid p,\ (p+3)/2\le s\le p-3&\begin{aligned}[t]&L_{[1^{2s+2}]}[2qh(s+1)]\\&\quad{}\oplus L_{[2^{2s-p+3}]}[q(2h+1)(2s-p+3)]\\&\quad{}\oplus L_{[(2p-2s+1)^2]}[2q(h+1)(2p-2s+1)]\end{aligned}\\
7\le p\le n,\ 2\nmid p,\ s=p-2&\begin{aligned}[t]&L_{[1^{2p-2}]}[2qh(p-1)]\\&\quad{}\oplus L_{[4,2^{p-3}]}[q((2h+1)(p-1)+2)]\\&\quad{}\oplus L_{[5^2]}[10q(h+1)]\end{aligned}\\
7\le p\le n,\ 2\nmid p,\ s=(p+1)/2&\begin{aligned}[t]&L_{[1^{p+3}]}[qh(p+3)]\oplus L_{[2^4]}[4q(2h+1)]\\&\quad{}\oplus L_{[2p-1,1]}[q(2ph+3p-1)]\end{aligned}\\
5\le p\le n,\ 2\nmid p,\ 2\le s\le(p-1)/2&\begin{aligned}[t]&L_{[1^{2s+2}]}[2qh(s+1)]\\&\quad{}\oplus L_{[(p-2s+1)^2]}[q(2h+1)(p-2s+1)]\end{aligned}\\
5\le p\le n,\ 2\nmid p,\ s=p-1&L_{[2,1^{2p-2}]}[q(2ph+2)]\oplus L_{[3^2]}[6q(h+1)]\\
p=5,\ h\ge1,\ s=3&\begin{aligned}[t]&L_{[1^8]}[8qh]\oplus L_{[4,2^2]}[q(8h+6)]\\&\quad{}\oplus L_{[9,1]}[q(10h+14)]\end{aligned}\\
3\le p\le n,\ 2\nmid p,\ s=1&L_{[1^4]}[4qh]\oplus L_{[2p-2]}[2q(h+1)(p-1)]\\
3\le p\le n,\ 2\nmid p,\ s=0&L_{[1^2]}[2qh]\\
p=3,\ h\ge1,\ s=2&L_{[2,1^4]}[q(6h+2)]\oplus L_{[5,1]}[q(6h+8)]\\
\hline
p=2,\ 2\mid n&L_{[1^2]}[qn]\\
p=2,\ 2\nmid n&L_{[2,1^2]}[2qn]
\end{longtable}
\endgroup
\end{thm}

We assume
\[
 n\ge3,\qquad 2\le p\le2n,\qquad n=ph+s,\qquad
 h\in\Z_{\ge0},\quad 0\le s<p.
\]

\subsection{Nonzero multiplicities}
Write $\lambda_a=[1^{2a}]$ for $0\le 2a\le n$, with $\lambda_0=0$.
In type $C$, we have $S_0=\{1,\ldots,n\}$.

\begin{lem}\label{bc:lem:type-c-first-row}
The following hold.
\begin{enumerate}[beginpenalty=10000]
\item For $1\le2a\le n$,
\[
 \mathsf R[\lambda_a]=\sum_{b=0}^{a-1}
 \bigl(\indic{p\mid n+1-a-b}-\indic{p\mid a-b}\bigr)[\lambda_b].
\]

\item Suppose $h\ge1$, and set
\[
 \mu=\begin{cases}
 [1^{2s+2}],&s\le p-2,\\
 [2,1^{2p-2}],&s=p-1.
 \end{cases}
\]
Then there is a unique $y\in X$ such that
\[
 \mu_y=\mu,\qquad n^J_{x,y}(z)=z.
\]
\end{enumerate}
\end{lem}

\begin{proof}
\textup{(i)}
For $\nu\in\operatorname{supp}\mathsf R[\lambda_a]$,
Lemma~\ref{lem:root-decrease} gives $\nu_1\le1$. Since $\nu\in Q$ and
the shifted norm strictly decreases, $\nu=\lambda_b$ with $0\le b<a$.
Now $S_{\lambda_a}=\{1,\ldots,n+1\}\setminus\{n+1-2a\}$, so in
Lemma~\ref{bc:lem:bc-root-calculus}(i) we have
\[
 d=a-b,\qquad m=n+1-a-b\in E,\qquad \sigma=-1.
\]
If $d\notin E$, then $d=n+1-2a$ and $m=2d$, so the term multiplied
by $\indic{d\in E}$ vanishes. The formula follows.

\smallskip
\noindent\textup{(ii)}
If $s\le p-2$, take $a=s+1$ in \textup{(i)}. Since $a<p$ and
$n+1-a=ph$, only $b=0$ contributes, and hence $\mathsf R[\lambda_a]=[0]$.

Suppose $s=p-1$, so $p\mid n+1$. Put $\eta_j=[2,1^{2j-2}]$
for $1\le j\le p$. If $\nu\in\operatorname{supp}\mathsf R[\eta_j]$,
Lemma~\ref{lem:root-decrease} gives
\[
 \nu_1\le2,\qquad \nu_1+\nu_2\le3,\qquad \sum_i\nu_i\le2j.
\]
Since $\nu\in Q$ and the shifted norm decreases, the possibilities are
$\lambda_b$ with $0\le b\le j$, $2b\le n$, and $\eta_i$ with $1\le i<j$.

Part~\textup{(i)} gives $r_{0,\lambda_b}=0$ for $b>0$. For $\eta_j$,
\[
 S_{\eta_j}=(S_0\setminus\{n+2-2j\})\cup\{n+2\},\qquad
 d=j,\quad m=n+2-j,\quad \sigma=1.
\]
At $j=1$, $m=n+1\notin E$ and $p\mid m$. For $2\le j\le p$,
$m\in E$ and $d\notin E$ implies $m=2d$. Thus
Lemma~\ref{bc:lem:bc-root-calculus}(i) gives
\[
 r_{0,\eta_j}=
 \begin{cases}
 0,&j=1,\\
 \indic{p\mid j}-\indic{p\mid n+2-j},&2\le j\le p
 \end{cases}
 =\indic{j=p}.
\]
The weights $[1^{2b}]$ with $1\le b\le\min(p,\lfloor n/2\rfloor)$
and $\eta_i$ with $1\le i<p$ therefore span an $\mathsf R$-stable subgroup modulo which
$\mathsf R[\eta_p]=[0]$. Apply Proposition~\ref{prop:root-quotient-coefficient}
in both cases.
\end{proof}

\begin{prop}\label{prop:type-c-occurrence}
For $2\le p\le2n$ and each summand $L_\mu[qd]$ in Theorem~\ref{thm:type-c},
there is a unique $y\in X$ with
\[
 (\mu_y,d_y)=(\mu,d),\qquad d\in\Z_{>0},\qquad m_y=1.
\]
In each row, the highest weights are pairwise distinct.
\end{prop}

\begin{proof}
For the weights $[1^{2s+2}]$ and $[2,1^{2p-2}]$ appearing in
Theorem~\ref{thm:type-c}, Lemma~\ref{bc:lem:type-c-first-row}(ii) yields
$n^J_{x,y}(z)=z$. For each rectangle $[2^j]$ with $j\le p-3$, we have
$2n+3-j\in p(2\Z+1)$; for each rectangle $[a^2]$ with $a\le p-2$, the
integer $2n+a-1$ is divisible by $p$ when $p$ is odd and by $2p$ when
$p$ is even. Thus $\mathsf R[\mu]=[0]$ for all of these rectangles by
Lemma~\ref{bc:lem:elementary-reflection-sums}. The weights $[(p-1)^2]$,
$[4,2^{p-3}]$, $[2p-2]$, and $[2p-1,1]$ occur among the type-$C$ cases of
Proposition~\ref{bcd:prop:reflection-polynomials}(i)--(iii),(v), where
again $n^J_{x,y}(z)=z$.

It remains to consider the weight $[a]$ with $p$ even, $a=p-2s$, and
$1\le s<p/2$. Here $a<p\le n$ and $S_{[a]}=\{1,\ldots,n-1,n+a\}$. If two
coordinates change, both new values must be at least $n$; since
$n+a<2n$ and the norm decreases, only the equal-sum case of
Lemma~\ref{bc:lem:bc-root-calculus}(ii) can contribute, and its two
differences lie strictly between $0$ and $p$, so the coefficient vanishes.
If only one coordinate changes, it must be $n+a\mapsto u$ with
$n\le u<n+a$. Its midpoint $m=(n+a+u)/2$ lies in
$[(h+\tfrac12)p,(h+1)p)$, so by Lemma~\ref{bc:lem:bc-root-calculus}(i)
the coefficient vanishes except at $m=(h+\tfrac12)p$, where $u=n$ and
the coefficient is $1$. Hence $\mathsf R[[a]]=[0]$.

Whenever $\mathsf R[\mu]=[0]$, Proposition~\ref{prop:root-quotient-coefficient}
produces a unique label $y\in X$ with $\mu_y=\mu$ and $n^J_{x,y}(z)=z$.
Thus $m_y=[z]n^J_{x,y}=1$ in every case. Substituting each weight into
\eqref{eq:highest-weights}, we obtain
$d_y=(2p)^{-1}\sum_i\mu_i(\mu_i+2n-2i+2)=d\in\Z_{>0}$. Finally, within
each row of Theorem~\ref{thm:type-c}, the weights are distinguished by
their largest part and their number of positive parts.
\end{proof}

\subsection{Nilpotent orbits}
The integral root datum determines the pair of groups
\[
 (G,G^\vee)=
 \begin{cases}
 (\mathrm{Sp}_{2n},\mathrm{SO}_{2n+1}),
   &2\mid p,\\
 (\mathrm{Spin}_{2n+1},\mathrm{PSp}_{2n}),
   &2\nmid p.
 \end{cases}
\]

\begin{prop}\label{prop:type-c-source-geometry}
The variety $Y$ is normal. Omitting zero parts, the Jordan partition
$\lambda$ of $\OO_{\mathbf c_0}$ is given by
\[
\begin{array}{c|c|c}
 &2s<p&2s\ge p\\\hline
 2\mid p &(p^{2h},2s+1)&(p^{2h},p-1,2s-p+1,1)\\
 2\nmid p&(p^{2h},2s)&(p^{2h},p-1,2s-p+1)
\end{array}
\]
For $p=2$, there is no codimension-two boundary orbit.
\end{prop}

\begin{proof}
Reduce $1,\ldots,n$ modulo $p$ up to sign into $[0,p/2]$, and let $v$ be
the resulting tuple in decreasing order. Each complete period of $p$
coordinates contributes one zero, two coordinates equal to each integer
$0<j<p/2$, and (when $p$ is even) one coordinate equal to $p/2$. Thus
zero occurs $h$ times, while the multiplicities $m_j$ of the positive
coordinates are
\[
 m_j=2h+\indic{j\le s}+\indic{p-j\le s}\quad(0<j<p/2),\qquad
 m_{p/2}=h+\indic{2s\ge p}\quad(2\mid p).
\]
For even $p$, we have $\bar\Lambda=v$. For odd $p$, the translation
lattice is $pQ$, and $\bar\Lambda=\tau^\eta(v)$, where
\[
 \tau(u)=[p-u_1,u_2,\ldots,u_n],\qquad
 \eta\in\{0,1\},\qquad
 \eta\equiv n(n+1)/2-\sum_{0<j<p/2}j m_j\pmod2.
\]
Indeed, since $Q$ consists of the integral vectors of even coordinate
sum, the parity of the translation needed to reach $v$ determines $\eta$.
Because $e_1-w(e_1)\in Q$ for every $w\in W$, the involution $\tau$
normalizes $\widetilde W$, so the stabilizers of $v$ and $\bar\Lambda$
have conjugate linear parts in $W$. By
Proposition~\ref{prop:classical-springer-bipartition}(i), these
coordinate blocks determine the Springer bipartition, and
\cite[Propositions~3.4 and~4.4, Section~7.2]{juteau2021} yields the
corresponding partition $\lambda$. By
Lemma~\ref{bc:lem:global-capacity-partition-boundaries}(iv),(v), the
transverse slices at the codimension-two boundary orbits are normal, and
no such orbit exists when $p=2$. Normality of $Y$ now follows from
\cite[Theorem~9.2(ii)]{kraft1982}.
\end{proof}

\subsection{Centralizer representations}

\begin{lem}\label{bc:lem:global-capacity-c-parabolic-source}%
\label{bc:lem:global-capacity-c-even-index}%
\label{bc:lem:global-capacity-c-even-line}
We have $|\Omega|=\dim V_x=1$.
\end{lem}

\begin{proof}
Consider an isotropic flag whose successive quotient dimensions are the
positive multiplicities $m_j$ ($0<j<p/2$) from the proof of
Proposition~\ref{prop:type-c-source-geometry}. Set
$\varepsilon=\indic{2s\ge p}$ and $m=2h+\varepsilon$. For the partition
$\lambda$ of Proposition~\ref{prop:type-c-source-geometry},
\eqref{eq:classical-flag-rows} holds with classical Levi factor $H$ and
nilpotent orbit partition $\beta$ in $H$ given by
\[
 (H,\beta)=
 \begin{cases}
 (\mathrm{Sp}_{2h},(1^{2h})),&2\nmid p,\\
 (\mathrm{SO}_{2m+1},(2^{2h},1^{1+2\varepsilon})),&2\mid p.
 \end{cases}
\]
By Lemma~\ref{lem:classical-flag-source}, the generalized Springer map
is an isomorphism over $\OO_{\mathbf c_0}$. (When $p=2$, the flag is
empty and this map is the identity.)

Suppose first that $p$ is odd. The element $\tau^\eta$ from the proof of
Proposition~\ref{prop:type-c-source-geometry} carries the simple
reflections indexed by $I$ to those of the finite Levi stabilizing $v$.
By Lemma~\ref{bc:lem:global-capacity-supported-projector}(ii), the
central involution acts on $S_i$ by
\[
 (-1)^{n(n+1)/2+\eta}=(-1)^{\sum_{0<j<p/2}j m_j}.
\]
When $s\in\{0,p-1\}$, all $m_j$ are even, so this central character is
trivial and the action descends to $F$. Otherwise, some even part of
$\lambda$ occurs with multiplicity one; the determinant of its orthogonal
multiplicity space evaluates to $-1$ on the central involution, so
twisting $S_i$ by this character if necessary yields a compatible
$F$-action.

Suppose next that $p$ is even and $h=0$. Then $p/2\le n<p$ and
$\beta=(1^3)$. The diagram automorphism
$\tau(u)=[p/2-u_n,\ldots,p/2-u_1]$ carries the simple reflections
indexed by $I$ to those of the finite Levi. Since
$G^\vee_{\mathrm{sc}}=\mathrm{Spin}_{2n+1}$, the two characters in
\eqref{eq:spin-source-character} cancel on the central involution, so
$S_i$ again admits a compatible $F$-action. In both of these cases,
$|\Omega|=\dim V_x=1$ follows from
Proposition~\ref{prop:vacuum-simplicity}(ii).

Assume now that $p$ is even and $h\ge1$. The subgroup of $W(H)$
determined by the coordinate blocks is $W(B_{m-h})\times W(B_h)$; taking
$b=h$ in Lemma~\ref{lem:classical-flag-source}, we obtain $|\Omega|=1$.
Write $F=\mathrm{Sp}(M_p)\times K$, where $\dim M_p=2h$.
If $2s<p$, the part $2s+1$ is the only odd part and occurs once.
Hence $K=\mathrm{SO}(M_{2s+1})=1$, and
Proposition~\ref{prop:vacuum-simplicity}(iii) applies.

If $2s\ge p$, the odd parts of $\lambda$ are $p-1$, $2s-p+1$, and $1$.
The sum $\bigoplus_{r\in\{p-1,\,2s-p+1,\,1\}}M_r$ is an orthogonal
space of dimension three. The subgroup of $\mathrm{SO}_3$ preserving
each $M_r$ is $K$, with $U=M_{p-1}$ in \eqref{eq:three-space-stabilizers}.
Since $p-1$ and $p$ are the only consecutive sizes,
Lemma~\ref{bc:lem:bc-adjacent-row-centralizer} gives
$\gdual^e(1)=M_p\otimes M_{p-1}$. A nonsplit extension would give
a label $y_A$ with $\mu_{y_A}=[1^p]$ and $m_{y_A}=1$ by
Lemma~\ref{lem:classical-source-column}(iii). But
Lemma~\ref{bc:lem:type-c-first-row}(i) gives
\[
 \mathsf R[[1^p]]=
 \begin{cases}
  [[1^{2s-p+2}]],&p/2\le s<p-1,\\
  0,&s=p-1,
 \end{cases}
 \qquad \mathsf R[[1^{2s-p+2}]]=0\quad(p/2\le s<p-1).
\]
The weight $[1^p]$ and the weights in $\operatorname{supp}\mathsf R[[1^p]]$ span an
$\mathsf R$-stable subgroup excluding $[0]$, so
Lemma~\ref{lem:root-stable-support} gives $m_{y_A}=0$. Thus the
extension splits, and Proposition~\ref{prop:vacuum-simplicity}(ii)
gives $\dim V_x=1$.
\end{proof}

\begin{proof}[Proof of Theorem~\ref{thm:type-c}]
For $p>2n$, we have $(\rho,\vartheta_p)<p/2$, so the first two rows
follow from Proposition~\ref{prop:regular-alcove}.

For $2\le p\le2n$, the only possible consecutive parts in the partition
$\lambda$ of Proposition~\ref{prop:type-c-source-geometry} are $p-1$ and $p$.
Hence Lemma~\ref{bc:lem:bc-adjacent-row-centralizer} gives
\[
 \gdual^e(1)\cong M_p\otimes M_{p-1},\qquad
 \gdual^e(1)\ne0\ \Longleftrightarrow\ h\ge1\ \text{and}\ 2s\ge p-2.
\]
When nonzero, the tensor product is irreducible on the classical cover since
$M_p$ is the defining symplectic module and $M_{p-1}$ is irreducible on
the orthogonal factor. It descends to $F$, with no invariants under the
symplectic factor. By
Lemma~\ref{bc:lem:global-capacity-c-parabolic-source} and
Proposition~\ref{prop:orbit-multiplicities}(iii),
\[
 \sum_{y\in X\cap\mathbf c_0}m_y^2=\indic{h\ge1,\,2s\ge p-2}.
\]

Adding the number of codimension-two boundary orbits from
Lemma~\ref{bc:lem:global-capacity-partition-boundaries}(iv) and applying
Proposition~\ref{prop:total-multiplicity-bound}, we obtain
\[
 \sum_{y\in X}m_y^2
 \le \indic{h\ge1}+\indic{1\le s\le p-2}+\indic{2s>p}.
\]
For odd $p$, the right-hand side counts the distinct positive parts of
$\lambda$; for even $p$, it counts the distinct parts greater than $1$.
In every row of Theorem~\ref{thm:type-c},
Proposition~\ref{prop:type-c-occurrence} produces the same number of
distinct summands of multiplicity one. By
Proposition~\ref{prop:exhaustion}, no other labels contribute, and
Theorem~\ref{thm:generator-multiplicities}(i) yields the stated
decomposition of $H(N)$.
\end{proof}

\section{Type \texorpdfstring{$D$}{D}}\label{sec:type-d}
Let $e_1,\ldots,e_n$ be an orthonormal basis of $\R\Phi$. The simple roots are
\[
 \alpha_i=e_i-e_{i+1}\quad(i<n),\qquad
 \alpha_n=e_{n-1}+e_n.
\]
The roots are $\pm e_i\pm e_j$ for $i<j$, and
\[
 \begin{gathered}
 \rho=[n-1,n-2,\ldots,1,0],\qquad
 \theta=e_1+e_2,\qquad (r^\vee,h^\vee)=(1,2n-2),\\
 P_+=\{\mu\in P:\mu_1\ge\cdots\ge\mu_{n-1}\ge|\mu_n|\}.
 \end{gathered}
\]
\begin{thm}\label{thm:type-d}
Let $\g=\mathfrak{so}_{2n}$ with $n\ge4$, and let $p,q,k$ satisfy
\eqref{eq:parameters}.
Write $n-1=ph+s$ with $0\le s<p$.
Then $H(N)$ is given as follows.
\begingroup
\renewcommand{\arraystretch}{1.25}
\setlength{\LTpre}{4pt}
\setlength{\LTpost}{4pt}
\begin{longtable}{>{$}c<{$}|>{$}l<{$}}
\text{condition}&H(N)\\\hline
\endfirsthead
\text{condition}&H(N)\\\hline
\endhead
p\ge2n-2&L_{[(p-2n+3)^2]}[q(p-2n+3)]\\
\hline
n<p<2n-2,\ 2\mid p&\begin{aligned}[t]&L_{[2(p-n+1)]}[2q(p-n+1)]\\&\quad{}\oplus L_{[1^{2n-p}]}[q(2n-p)/2]\end{aligned}\\
n+1<p<2n-2,\ 2\nmid p&\begin{aligned}[t]&L_{[2(p-n+1)]}[2q(p-n+1)]\\&\quad{}\oplus L_{[2^{2n-p+1}]}[q(2n-p+1)]\end{aligned}\\
n\le p\le n+1,\ 2\mid n&\begin{aligned}[t]&L_{[2(p-n+1)]}[2q(p-n+1)]\\&\quad{}\oplus\bigoplus_{\varepsilon=\pm1}L_{[(p-n+1)^{n-1},\,\varepsilon(p-n+1)]}[qn(p-n+1)/2]\end{aligned}\\
p=n,\ 2\nmid n&L_{[2]}[2q]\\
\hline
4\le p<n,\ 2\mid p,\ s=p-1&\begin{aligned}[t]&L_{[1^p]}[q(n-p/2)]^{\oplus2}\\&\quad{}\oplus L_{[2]}[2q(h+1)]\end{aligned}\\
6\le p<n,\ 2\mid p,\ p/2+1\le s\le p-2&\begin{aligned}[t]&L_{[1^p]}[q(n-p/2)]\\&\quad{}\oplus L_{[1^{2s-p+2}]}[q(2h+1)(s-p/2+1)]\\&\quad{}\oplus L_{[2(p-s)]}[2q(h+1)(p-s)]\end{aligned}\\
4\le p<n,\ 2\mid p,\ s=p/2&L_{[1^p]}[q(n-p/2)]\oplus L_{[1^2]}[q(2h+1)]\\
4\le p<n,\ 2\mid p,\ h\ge2,\ s=p/2-1&\begin{aligned}[t]&L_{[1^p]}[q(n-p/2)]\\&\quad{}\oplus L_{[2,1^{2p-2}]}[q((2h-1)p+2)]\\&\quad{}\oplus L_{[3^2]}[3q(2h+1)]\end{aligned}\\
4\le p<n,\ 2\mid p,\ h=1,\ s=p/2-1&L_{[1^p]}[qp]\oplus L_{[3^2]}[9q]\\
6\le p<n,\ 2\mid p,\ h\ge2,\ s=p/2-2&\begin{aligned}[t]&L_{[1^p]}[q(n-p/2)]\\&\quad{}\oplus L_{[1^{2p-2}]}[q(2h-1)(p-1)]\\&\quad{}\oplus L_{[4,2^{p-3}]}[q(2h(p-1)+2)]\\&\quad{}\oplus L_{[5^2]}[5q(2h+1)]\end{aligned}\\
6\le p<n,\ 2\mid p,\ h=1,\ s=p/2-2&\begin{aligned}[t]&L_{[1^p]}[q(p-1)]\oplus L_{[4,2^{p-3}]}[2qp]\\&\quad{}\oplus L_{[5^2]}[15q]\end{aligned}\\
8\le p<n,\ 2\mid p,\ h\ge2,\ 1\le s\le p/2-3&\begin{aligned}[t]&L_{[1^p]}[q(n-p/2)]\\&\quad{}\oplus L_{[1^{p+2s+2}]}[q(2h-1)(p/2+s+1)]\\&\quad{}\oplus L_{[2^{2s+3}]}[2qh(2s+3)]\\&\quad{}\oplus L_{[(p-2s+1)^2]}[q(2h+1)(p-2s+1)]\end{aligned}\\
8\le p<n,\ 2\mid p,\ h=1,\ 1\le s\le p/2-3&\begin{aligned}[t]&L_{[1^p]}[q(p/2+s+1)]\oplus L_{[2^{2s+3}]}[2q(2s+3)]\\&\quad{}\oplus L_{[(p-2s+1)^2]}[3q(p-2s+1)]\end{aligned}\\
6\le p<n,\ 2\mid p,\ h\ge2,\ s=0&\begin{aligned}[t]&L_{[1^p]}[q(n-p/2)]\\&\quad{}\oplus L_{[1^{p+2}]}[q(2h-1)(p/2+1)]\\&\quad{}\oplus L_{[2^3]}[6qh]\end{aligned}\\
6\le p<n,\ 2\mid p,\ h=1,\ s=0&L_{[1^p]}[q(p/2+1)]\oplus L_{[2^3]}[6q]\\
p=4,\ h\ge2,\ s=0&\begin{aligned}[t]&L_{[1^4]}[q(n-2)]\oplus L_{[1^6]}[3q(2h-1)]\\&\quad{}\oplus L_{[4,2]}[q(6h+2)]\end{aligned}\\
p=4,\ h=1,\ s=0&L_{[1^4]}[3q]\oplus L_{[4,2]}[8q]\\
\hline
3\le p<n,\ 2\nmid p,\ s=p-1&L_{[2]}[2q(h+1)]\\
5\le p<n,\ 2\nmid p,\ (p+1)/2\le s\le p-2&\begin{aligned}[t]&L_{[2^{2s-p+3}]}[q(2h+1)(2s-p+3)]\\&\quad{}\oplus L_{[2(p-s)]}[2q(h+1)(p-s)]\end{aligned}\\
3\le p<n,\ 2\nmid p,\ s=(p-1)/2&L_{[2^2]}[2q(2h+1)]\\
5\le p<n,\ 2\nmid p,\ s=(p-3)/2&\begin{aligned}[t]&L_{[3,2^{p-2},1]}[q(2hp+1)]\\&\quad{}\oplus L_{[4^2]}[4q(2h+1)]\end{aligned}\\
7\le p<n,\ 2\nmid p,\ 1\le s\le(p-5)/2&\begin{aligned}[t]&L_{[2^{2s+3}]}[2qh(2s+3)]\\&\quad{}\oplus L_{[(p-2s+1)^2]}[q(2h+1)(p-2s+1)]\end{aligned}\\
5\le p<n,\ 2\nmid p,\ s=0&L_{[2^3]}[6qh]\\
p=3,\ s=0&L_{[3,2,1]}[q(6h+1)]\\
\hline
p=2,\ 2\mid n&L_{[1^2]}[q(n-1)]^{\oplus2}\\
p=2,\ 2\nmid n&L_{[1^2]}[q(n-1)]\oplus L_{[2,1^2]}[2q(n-1)]
\end{longtable}
\endgroup
\end{thm}

For the remainder of this section, assume $2\le p<2n-2$ and use $h,s$ as
in Theorem~\ref{thm:type-d}.

\subsection{Nonzero multiplicities}
In type $D$, we have $S_0=\{0,\ldots,n-1\}$. Changing the sign of the last
coordinate fixes $\rho$ and commutes with $\mathsf R$, so we may assume
$\nu_n\ge0$ when applying \eqref{eq:classical-coordinate-pairs}. A
reflected point is regular if and only if its coordinates have distinct
absolute values. Its dominant representative is obtained by sorting these
absolute values in decreasing order and, when the last value is nonzero,
assigning it the sign determined by the parity of the number of negative
coordinates. Because sign changes in $W(D_n)$ are even, the determinant
of the Weyl group element equals the sign of the sorting permutation.

\begin{lem}\label{lem:type-d-reflection-coefficients}
Assume $\mu_n=0$ (equivalently, $0\in S_\mu$) and
$\|\rho+\mu\|<\|\rho+\nu\|$. Then $r_{\mu,\nu}$ is independent of the
sign of $\nu_n$.
\begin{enumerate}
\item If $S_\nu\setminus S_\mu=\{a\}$ and $S_\mu\setminus S_\nu=\{z\}$,
then
\[
 r_{\mu,\nu}=(-1)^{\#(S_\nu\cap(z,a))}
 \sum_{\substack{b\in S_\mu\cap S_\nu\\|a-2b|=z}}
 \bigl(\indic{p\mid a-b}-\indic{p\mid2b}\bigr).
\]
\item Suppose $S_\nu\setminus S_\mu=\{a,b\}$ and
$S_\mu\setminus S_\nu=\{z,w\}$, with $a>b$ and $z>w$. Set
\[
 \sigma=(-1)^{\#(S_\mu\cap S_\nu\cap(\min(a,z),\max(a,z)))+
              \#(S_\mu\cap S_\nu\cap(\min(b,w),\max(b,w)))}.
\]
Then
\[
 r_{\mu,\nu}=\sigma
 \begin{cases}
 \indic{p\mid z-b}-\indic{p\mid w-b},&a+b=z+w,\\
 \indic{p\mid b+z}-\indic{p\mid b+w},&a-b=z+w,\\
 \indic{p\mid b+z}-\indic{p\mid b-w},&a-b=z-w,\ w>0,\\
 0,&\text{otherwise}.
 \end{cases}
\]
\end{enumerate}
If $|S_\mu\setminus S_\nu|>2$, then $r_{\mu,\nu}=0$.
\end{lem}

\begin{proof}
\textup{(i)}
Since $\|\rho+\mu\|<\|\rho+\nu\|$, we have $z<a$, so any $b$ with
$|a-2b|=z$ satisfies $0<b<a$. The reflections preserving $|b|$ are the
sum reflections
\[
 \begin{aligned}
 r=a-b:&\quad(a,b)\longmapsto(a-2b,-b),\\
 r=2b:&\quad(a,b)\longmapsto(b,2b-a).
 \end{aligned}
\]
Moving the new absolute value $z$ into its sorted position crosses the
entries in $S_\nu\cap(z,a)$. Because the two image pairs differ by a
transposition and two sign changes, their contributions have opposite
signs, with common factor $(-1)^{\#(S_\nu\cap(z,a))}$. When $z=0$, the
same calculation applies with $b=a/2$.

\smallskip
\noindent\textup{(ii)}
When both absolute values change, a difference or sum reflection
satisfies one of the three displayed relations among $a,b,z,w$. Each
relation admits two assignments for the new pair, whose sorting signs
differ by a transposition, while the unchanged coordinates contribute
the common sign $\sigma$. When $w=0$, the norm inequality leaves only
$a-b=z$, with the two reflections
\[
 r=a:\quad(a,b)\longmapsto(z,0),\qquad
 r=b:\quad(a,b)\longmapsto(0,-z),
\]
recovering the second case of the formula. Finally, every reflection
alters at most two coordinates, so $r_{\mu,\nu}=0$ whenever
$|S_\mu\setminus S_\nu|>2$.
\end{proof}

For $0\le 2a\le n$, write $\lambda_a=[1^{2a}]$, with $\lambda_0=0$, and
put $F_p(t)=\indic{p\mid2t}-\indic{p\mid t}$. For every $p\ge2$, we have
\begin{equation}\label{eq:d-column-reflections}
 \mathsf R[\lambda_a]=\sum_{b=0}^{a-1}
 \bigl(F_p(a-b)+\indic{2a<n}F_p(n-a-b)\bigr)[\lambda_b].
\end{equation}
Indeed, by the convex hull and strict norm bounds of
Lemma~\ref{lem:root-decrease}, every weight in the support of
$\mathsf R[\lambda_a]$ has the form $\lambda_b=[1^{2b}]$ with $0\le b<a$.
Since $S_{\lambda_b}=\{0,\ldots,n\}\setminus\{n-2b\}$, the two possible
common coordinates in Lemma~\ref{lem:type-d-reflection-coefficients}(i)
are $a-b$ and $n-a-b$; they coincide when $2a=n$, accounting for the
indicator in the second term. If $a-b$ is missing from
$S_{\lambda_a}\cap S_{\lambda_b}$, then $a-b=n-2a$, whence
$n-a-b=2(a-b)$ and the corresponding difference of divisibility
indicators vanishes. Substituting into
Lemma~\ref{lem:type-d-reflection-coefficients}(i) yields
\eqref{eq:d-column-reflections}. Moreover, when $p$ is even and
$p\le n$, replacing $n-p$ by $n$ in $S_0$ shows via
\eqref{eq:label-length} that any $y\in X$ with $\mu_y=\lambda_{p/2}$
satisfies
\begin{equation}\label{eq:d-column-length}
 \ell(y)-\ell(x)=2(n-p)+(p-1)=2n-p-1.
\end{equation}

\begin{prop}\label{prop:type-d-coefficients}
Assume $3\le p<2n-2$, and let $L_\mu[qd]^{\oplus m}$ be a summand in
Theorem~\ref{thm:type-d}. Then there is a unique $y\in X$ with
\[
 (\mu_y,d_y)=(\mu,d),\qquad m_y=m.
\]
\end{prop}

\begin{proof}
For each listed weight $\mu$, \eqref{eq:highest-weights} gives
$d_p(\mu)=d$.

\smallskip
\noindent\emph{Weights of the form $[1^{2a}]$.}
Suppose $p=2P$. Each listed $\lambda_a=[1^{2a}]$ satisfies $0<a<p$ and
either $a=P$ or $a\equiv n-P\pmod p$. Since
$F_p(t)=\indic{t\equiv P\pmod p}$, the coefficient of $[0]$ in
\eqref{eq:d-column-reflections} equals $1$ unless both terms contribute;
the latter occurs precisely when $a=P$, $p\mid n$, and $n>p$, in which
case the coefficient is $2$. The only other possible nonzero term in
$\mathsf R[\lambda_a]$ is $[\lambda_b]$ with $b=s+1<P$, for which
\eqref{eq:d-column-reflections} gives $\mathsf R[\lambda_b]=0$. When
$p=n$, changing the sign of the last coordinate gives the same
reflection sum for $[1^n]$ and $[1^{n-1},-1]$.

\smallskip
\noindent\emph{Weights of the form $[2t]$, $[a^2]$, or $[2^j]$.}
Consider a listed weight $\mu=[2t]$, where $t=p-s$ and $2t<p$. Its
shifted set replaces $n-1$ in $S_0$ by $A=n-1+2t\equiv t\pmod p$. Since
the remaining coordinates already occupy $\{0,\ldots,n-2\}$, every
contributing reflection must move $A$. If two absolute values change,
both new values must be at least $n-1$. For an old pair $(A,b)$, one new
value is $|A-r|$ with $0<r<A+b$; because $r-A<b\le n-2$, this forces
$0<r\le2t<p$ (also when $b=0$), contradicting $p\mid r$. If only $A$
changes, say to $z\ge n-1$, the common coordinate in
Lemma~\ref{lem:type-d-reflection-coefficients}(i) must be
$d=(A-z)/2\le t$ (since $(A+z)/2>n-2$), and the coefficient
$\indic{p\mid A-d}-\indic{p\mid2d}$ equals $\indic{d=t}$. Thus only
$z=n-1$ survives, giving $\mathsf R[\mu]=[0]$.

For $[(p-2s+1)^2]$ ($2\le s\le\lfloor p/2\rfloor-1$) and the listed
$[2^j]$ ($2\le j\le\min(n-1,p-2)$), we have $\mathsf R[\mu]=[0]$ by
Lemma~\ref{bc:lem:elementary-reflection-sums}. When $n=j=p-1$, the
shifted coordinates of $[2^{p-1}]$ are $p,p-1,\ldots,2$, so only a sum
reflection at $r=p$ can contribute. For its image to be regular, the two
new absolute values must be $1$ and $0$, which selects the pair
$(p,p-1)$ with positive sorting sign, giving $\mathsf R[[2^{p-1}]]=[0]$.
Changing the sign of the last coordinate gives the same result for
$[2^{n-1},-2]$.

\smallskip
\noindent\emph{The odd-$p$ weights $[2^{p-1}]$ and $[3,2^{p-2},1]$.}
Suppose now that $p$ is odd and $n>p$, with either $\mu=[2^{p-1}]$ and
$p\mid n+1$, or $\mu=[3,2^{p-2},1]$ and $p\mid2n+1$. Let $T$ be the set
of nonzero weights $\eta\in Q\cap P_+$ satisfying
$\rho+\eta\in\operatorname{conv}(W(\rho+\mu))$ and
$\|\rho+\eta\|<\|\rho+\mu\|$. By Lemma~\ref{lem:root-decrease}, for
every $\eta\in T\cup\{\mu\}$, the only weight outside $T$ that can occur
in $\mathsf R[\eta]$ is $0$; it therefore suffices to show that
$r_{0,\eta}=\indic{\eta=\mu}$ for all $\eta\in T\cup\{\mu\}$.

The convex hull condition bounds the sum of the $m$ largest entries of
$S_\eta$ by the corresponding sum for $S_\mu$ for every $m$. In
particular, $\sum_i|\eta_i|\le\sum_i\mu_i$, and $S_\eta\setminus S_0$ is
either $\{n+k\}$ ($0\le k\le2$) or $\{n,n+k\}$ ($1\le k\le2$), with $k=1$
in the second case when $\mu=[2^{p-1}]$.

Suppose $S_\eta\setminus S_0=\{A\}$ with $A=n+k$, and write
$S_0\setminus S_\eta=\{z\}$. By
Lemma~\ref{lem:type-d-reflection-coefficients}(i), the common coordinate
$b$ satisfies $|A-2b|=z$. Thus $t=(A-z)/2$ must be integral and
$b\in\{t,A-t\}$. Since $p$ is odd, the contribution
$\indic{p\mid A-b}-\indic{p\mid b}$ changes sign under $b\mapsto A-b$.
The only exceptions to pairwise cancellation give
\[
\begin{array}{c|c|l}
 &\text{possible }b&\text{contribution}\\\hline
 z=0&A/2&0\\
 t=z&2z&\indic{p\mid z}-\indic{p\mid 2z}=0\\
 A-t\ge n&t=k&\indic{p\mid n}-\indic{p\mid k}=0 .
\end{array}
\]
Indeed, in the last row $z\le n-1$ gives $(k+1)/2\le t\le k\le2$,
so $t=k\in\{1,2\}$, and $p\nmid n$ in both families. Thus
$r_{0,\eta}=0$.

Suppose next that $S_\eta\setminus S_0=\{n,n+k\}$, and write $z>w$ for
the two elements of $S_0\setminus S_\eta$. Since $z+w<2n+k$,
Lemma~\ref{lem:type-d-reflection-coefficients}(ii) requires $z+w=k$ or
$z-w=k$. Because $k\le2$, the condition $z+w=k$ forces $w=0$ and hence
also $z-w=k$. Put $u=n-w$. Then $z=w+k\le n-1$ and
$\sum_i|\eta_i|=2u$, so $k+1\le u\le\sum_i\mu_i/2\le p<n$; in
particular, $w>0$. Up to the sorting sign $\sigma$, the vacuum
coefficient is
\[
 \indic{p\mid2n+k-u}-\indic{p\mid u}.
\]
For $\mu=[2^{p-1}]$, we have $k=1$, $2\le u\le p-1$, and $p\mid n+1$, so
only $u=p-1$ contributes. For $\mu=[3,2^{p-2},1]$, we have $u\le p$ and
$p\mid2n+1$, leaving only $(k,u)=(2,p)$. In both cases we recover
$S_\eta=S_\mu$; the two sorting intervals contain $u-k-1$ and $u-2$
common entries, respectively, giving $\sigma=(-1)^{k+1}$ and hence
$r_{0,\mu}=1$. Since the calculation uses only absolute coordinates, it
applies equally to weights with negative last coordinate.

\smallskip
Applying Proposition~\ref{prop:root-quotient-coefficient} now yields the
unique label $y\in X$ and multiplicity $m_y=m$ in all of the cases above
(when $[1^p]$ has multiplicity $2$, \eqref{eq:d-column-length} gives the
required odd length difference). Finally, for $[(p-1)^2]$, $[4,2^{p-3}]$,
and $[2,1^{2p-2}]$, we have $n^J_{x,y}(z)=z$ (including at $p=4$) by
Proposition~\ref{bcd:prop:reflection-polynomials}(i),(ii),(iv).
\end{proof}

\begin{lem}\label{lem:type-d-two}
Assume $p=2$.
\begin{enumerate}
\item There is a unique $y_1\in X$ such that
\[
 \mu_{y_1}=[1^2],\qquad
 d_{y_1}=n-1,\qquad
 m_{y_1}=1+\indic{2\mid n}.
\]

\item If $2\nmid n$, there is a unique $y_2\in X$ such that
\[
 \mu_{y_2}=[2,1^2],\qquad
 d_{y_2}=2(n-1),\qquad
 m_{y_2}=1.
\]
\end{enumerate}
\end{lem}

\begin{proof}
\textup{(i)}
By \eqref{eq:d-column-reflections}, we have
$\mathsf R[\lambda_1]=(1+\indic{2\mid n})[0]$, and
\eqref{eq:d-column-length} gives the odd length difference
$\ell(y_1)-\ell(x)=2n-3$. The claim therefore follows from
Proposition~\ref{prop:root-quotient-coefficient} and
\eqref{eq:highest-weights}.

\smallskip
\noindent\textup{(ii)}
Let $n\ge5$ be odd, and set $\alpha=[1^4]$, $\beta=[2]$, $\gamma=[1^2]$,
and $\mu=[2,1^2]$. By Lemma~\ref{lem:type-d-reflection-coefficients}, we
have
\[
 \begin{aligned}
 \mathsf R[\mu]&=[\alpha]+2[\beta]+[\gamma],&
 \mathsf R[\alpha]&=[\gamma]+[0],\\
 \mathsf R[\beta]&=[\gamma]-[0],&
 \mathsf R[\gamma]&=[0].
 \end{aligned}
\]
Each of $\alpha,\beta,\gamma,\mu$ is linked to $0$ by the displayed
coefficients, so Lemma~\ref{lem:root-decrease} gives a unique label
$y_\eta\in X$ for each. The five weights span an $\mathsf R$-stable
subgroup. By Lemma~\ref{lem:root-stable-support}, we may compare
coefficients on this set in Proposition~\ref{prop:reflection-identity}.
The coefficients of $[\gamma]$ for $\alpha,\beta$, and of
$[\alpha],[\beta]$ for $\mu$, give
\[
\begin{aligned}
 (n^J_{y_\gamma,y_\alpha})'(1)
  &=(n^J_{y_\gamma,y_\beta})'(1)=(n^J_{y_\alpha,y_\mu})'(1)=1,\\
 (n^J_{y_\beta,y_\mu})'(1)&=2.
\end{aligned}
\]
The three polynomials in the first line equal $z$. By
\eqref{eq:label-length},
$\ell(y_\mu)-\ell(y_\beta)=2n-5$ and
$\ell(y_\mu)-\ell(y_\gamma)=2n-4$, so parity gives
$n^J_{y_\beta,y_\mu}=2z$ (Proposition~\ref{prop:parabolic-kl}).
For $f=n^J_{y_\gamma,y_\mu}$ the coefficient of $[\gamma]$ gives
$f'(1)=1+1+2=4$. Positivity and even parity give
$f\in\{2z^2,z^4\}$, and \eqref{eq:inverse-entry-recursion} gives
\[
 E_{y_\gamma,y_\mu}=z\cdot z+z\cdot2z-f=3z^2-f
 \in\Z_{\ge0}[z]
\]
by \eqref{eq:inverse-kl-positivity}. Hence $f=2z^2$. The coefficient
of $[0]$ now gives $(n^J_{x,y_\mu})'(1)=1-2+f(1)=1$, so
$n^J_{x,y_\mu}=z$ and $m_{y_\mu}=1$.
Finally, \eqref{eq:highest-weights} gives $d_{y_\mu}=2(n-1)$.
\end{proof}

\subsection{Nilpotent orbits}

\begin{lem}\label{lem:type-d-orbits}
\begin{enumerate}[beginpenalty=10000]
\item The Jordan partition $\lambda$ of $\OO_{\mathbf c_0}$ is given by
\[
 \begin{array}{c|c|c}
    &2s<p&2s\ge p\\\hline
 2\mid p &(p+1,p^{2h-2},p-1,2s+1,1)&(p+1,p^{2h},2s-p+1)\\
 2\nmid p&(p^{2h},2s+1,1)&(p^{2h+1},2s-p+2)
 \end{array}
\]

\item Let $u$ be the number of distinct parts of $\lambda$ greater than $1$.
The number $R$ of codimension-two boundary orbits is
\[
 R=\begin{cases}
 u+\indic{2\mid n,\ p\in\{n,n+1\}},&\lambda\text{ has only odd parts},\\
 u-1-\indic{p-1\text{ occurs in }\lambda},&\lambda\text{ has an even part}.
 \end{cases}
\]
The variety $Y$ is geometrically unibranch along each of these orbits.
\end{enumerate}
\end{lem}

\begin{proof}
\textup{(i)}
Since $n-1=ph+s$, the coordinates $0,\ldots,n-1$ of $\rho$ reduce modulo
$p$ to $h$ complete periods followed by $0,\ldots,s$. Grouping these
coordinates by their residues modulo $p$ up to sign decomposes the
stabilizer root subsystem $\Phi(p)$ into the following mutually orthogonal factors:
\begin{itemize}
\item for each $0<j<p/2$, the coordinates with residue $\pm j\pmod p$
yield a factor of type $A_{m_j-1}$, where
\[
 m_j=2h+\indic{j\le s}+\indic{p-j\le s};
\]
\item the coordinates with residue $0\pmod p$ yield a factor of type
$D_{c_0}$, where $c_0=h+1$;
\item when $p$ is even, the coordinates with residue $p/2\pmod p$ yield a
second factor of type $D_{c_{p/2}}$, where $c_{p/2}=h+\indic{2s\ge p}$.
\end{itemize}
Applying Proposition~\ref{prop:classical-springer-bipartition}(ii) to
this decomposition and passing to the inverse Springer correspondence
\cite[Sections~5.2 and~7.3]{juteau2021} yields the stated partition
$\lambda$. (When $p$ is even and $h=0$, we have $c_0=c_{p/2}=1$, and the
two factors of type $D_1$ contribute $(3,1)$ in $\mathfrak{so}_4$.)

\smallskip
\noindent\textup{(ii)}
If all parts of $\lambda$ are odd,
Lemma~\ref{bc:lem:global-capacity-partition-boundaries}(i) gives one
boundary partition for each distinct part $a>1$, via $\mathsf U$ at
the next smaller part or $a\mapsto(a-2,1,1)$ at the last row.
Among these $u$ partitions, only $(n,n)$ can be very even. It occurs for
$\lambda=(n+1,n-1)$, with $2\mid n$ and $p\in\{n,n+1\}$. Both
$\mathrm{SO}_{2n}$-orbits lie in $Y$, since $\mathrm O_{2n}$ preserves
the orbit of $(n+1,n-1)$ and interchanges the two orbits of $(n,n)$.
Thus $R=u+\indic{2\mid n,\ p\in\{n,n+1\}}$.

If $\lambda$ has an even part, the same count on the odd rows below
$p$ gives $u-2$ partitions. This includes every degeneration increasing
the number of rows, by \cite[Proposition~3.2 and Section~3.4,
Table~I]{kraft1982}. For the remaining degenerations, cancel the common
first column and apply
Lemma~\ref{bc:lem:global-capacity-partition-boundaries}(iii). Restoring
the column gives one additional replacement, with $b$ the largest odd
part below $p$,
\[
 (p,p,b)\longmapsto(p-1,p-1,b+2)
 \qquad\text{if }p-b\ge3 .
\]
Every resulting partition retains the odd part $p+1$. Since
$p-b\ge3$ precisely when $p-1$ is absent,
\[
 R=u-2+\indic{p-1\text{ does not occur in }\lambda}
  =u-1-\indic{p-1\text{ occurs in }\lambda}.
\]

Finally, by Lemma~\ref{bc:lem:global-capacity-partition-boundaries}(v)
and the cancellation theorem \cite[Theorem~12.3]{kraft1982}, the
transverse slices of all these degenerations are normal, so $Y$ is
geometrically unibranch along each codimension-two boundary orbit by
Remark~\ref{rem:slodowy-unibranch}.
\end{proof}

\subsection{Centralizer representations}

\begin{lem}\label{lem:type-d-centralizers}
\begin{enumerate}
\item We have $|\Omega|=\dim V_x=1$.
\item For odd $p$, we have $\gdual^e(1)=0$. For even $p$, we have
\[
\begin{array}{c|c|c|c}
 &F&\dim M_p&\gdual^e(1)\\\hline
 2s\ge p&\mathrm{Sp}(M_p)&2h&M_p^{\oplus(1+\indic{s=p-1})}\\
 2s<p&\mathrm{Sp}(M_p)\times K&2h-2
   &M_p\otimes(\one\oplus M_{p-1})
\end{array}
\]
In the second row, the multiplicity spaces $M_r$ for the distinct
lengths $r$ among $p-1$, $2s+1$, and $1$ form an orthogonal
decomposition of $\C^3$, so $K$ is the stabilizer in
\eqref{eq:three-space-stabilizers} with $U=M_{p-1}$.
\end{enumerate}
\end{lem}

\begin{proof}
We first establish \textup{(ii)}. If $2\nmid p$, then $\lambda$ has no
consecutive part sizes, so $\gdual^e(1)=0$ by
Lemma~\ref{bc:lem:bc-adjacent-row-centralizer}. Assume $2\mid p$. Since
$-1\in Z(\mathrm{SO}_{2n})$ acts by $-1$ on the one-dimensional space
$M_{p+1}$, lifting each coset of $F$ to the unique element of
$Z_{\mathrm{SO}_{2n}}(e,h,f)$ acting trivially on $M_{p+1}$ gives
$M_{p+1}=\one$, $\gdual^e(1)=M_p\otimes(\one\oplus M_{p-1})$
(Lemma~\ref{bc:lem:bc-adjacent-row-centralizer}), and
$F\cong\mathrm{Sp}(M_p)\times K$. If $2s\ge p$, the only other odd part of
$\lambda$ is $2s-p+1$ (with multiplicity $1$), so $\det=1$ forces $K=1$ and
$M_{2s-p+1}=\one$, giving $F=\mathrm{Sp}(M_p)$ and
$\gdual^e(1)=M_p^{\oplus(1+\indic{s=p-1})}$. If $2s<p$, the remaining
distinct odd part sizes form $\{p-1,\,2s+1,\,1\}$, and
\[
  K=\Bigl\{(g_r)\in\prod_{r\in\{p-1,2s+1,1\}}\mathrm O(M_r):
    \prod_r\det(g_r)=1\Bigr\}.
\]

For \textup{(i)}, if $2\mid p$ and $2s\ge p$, then $F=\mathrm{Sp}(M_p)$ is
connected and simply connected (trivial if $h=0$), so $|\Omega|=\dim V_x=1$
by Proposition~\ref{prop:vacuum-simplicity}(iii).

In the remaining cases, take an isotropic flag whose successive quotient
dimensions are the positive $m_j$ ($0<j<p/2$) from
Lemma~\ref{lem:type-d-orbits}(i), together with $c_{p/2}=1$ when $2\mid p$
and $h=1$. Then $\lambda$ satisfies \eqref{eq:classical-flag-rows} with
remaining orthogonal Levi orbit partition
\[
  \beta=\begin{cases}
    (1^{2h+2}), & 2\nmid p,\text{ or }2\mid p\text{ and }h=1,\\
    (3,2^{2h-2},1^3), & 2\mid p\text{ and }h\ge 2,
  \end{cases}
\]
so the generalized Springer map is an isomorphism over $\OO_{\mathbf c_0}$
by Lemma~\ref{lem:classical-flag-source}.

If $\beta=(1^{2h+2})$, choose $u=(u_1,\ldots,u_n)\in(-p/2,p/2]^n$ with
$u_i\equiv\rho_i\pmod p$. Since $\#\{i:u_i=p/2\}\le 1$, we have
$u_i\pm u_j\ne\pm p$ ($i<j$), whence $\Phi(p)=\Phi\cap u^\perp$. Letting
$w\in W$ be of minimal length with $wu$ dominant, $w(\Pi(p))$ is the simple
root system of the standard Levi centralizing $wu$ (with the flag quotients
above). On each block $\{\pm j\}$ ($0<j<p/2$), the signed coordinates
$\pm\rho_i\equiv j\pmod p$ are consecutive terms of $j+p\Z$; on the
$0$-block $\{kp:0\le k\le h\}$, adjacent differences and (for $h\ge 1$) the
sum $p+0$ equal $p$; and a singleton at $p/2$ contributes no root. Thus
$(\rho,\gamma)=p$ for all $\gamma\in\Pi(p)$, and
Proposition~\ref{prop:finite-root-vacuum} gives $|\Omega|=\dim V_x=1$.

Finally, suppose $2\mid p$, $2s<p$, and $h\ge 2$. The remaining Levi factor
is $\mathrm{SO}_{4h+2}$ with Weyl subgroup $W(D_{h+1})\times W(D_h)$, so
Lemma~\ref{lem:classical-flag-source} ($b=h$) yields $|\Omega|=1$. By
\textup{(ii)} and Lemma~\ref{lem:classical-source-column}(iii), $
  \widetilde F\to F\text{ nonsplit}$
  implies that there is some $y_A\in X\text{ with }\mu_{y_A}=[1^p],\;m_{y_A}=2$,
contradicting $m_{y_A}=1$ from Proposition~\ref{prop:type-d-coefficients}
($p\ge 4$) and Lemma~\ref{lem:type-d-two}(i) ($p=2$, where $n=2h+1$ is odd).
Thus $\widetilde F\to F$ splits, and Proposition~\ref{prop:vacuum-simplicity}(ii)
gives $\dim V_x=1$.
\end{proof}

\begin{proof}[Proof of Theorem~\ref{thm:type-d}]
When $p\ge2n-2$, we have $(\rho,\theta)=2n-3<p$, so the first row
follows from Proposition~\ref{prop:regular-alcove}. Assume now that
$2\le p<2n-2$, let $\lambda$ be the partition from
Lemma~\ref{lem:type-d-orbits}(i), and let $u$ be the number of distinct
parts of $\lambda$ greater than $1$.

By Lemma~\ref{lem:type-d-centralizers}, $(\gdual^e(1))^F=0$.
If $\lambda$ has only odd parts, then $\gdual^e(1)=0$. Otherwise $p$
is even and $\gdual^e(1)=M_p\oplus(M_p\otimes M_{p-1})$, with $M_p\ne0$.
When $M_{p-1}\ne0$, both summands are irreducible, and they are
isomorphic precisely for $s=p-1$, when $M_{p-1}=\one$. Thus
\[
 \dim\End_F(\gdual^e(1))=
 \begin{cases}
  0,&\lambda\text{ has only odd parts},\\
  1+\indic{M_{p-1}\ne0}+2\indic{s=p-1},&\lambda\text{ has an even part}.
 \end{cases}
\]
Adding the boundary count $R$ from Lemma~\ref{lem:type-d-orbits}(ii) and
applying Proposition~\ref{prop:total-multiplicity-bound}, we obtain, for
both parities of $p$,
\[
 \sum_{y\in X}m_y^2
 \le u+\indic{2\mid n,\ p\in\{n,n+1\}}
      +2\indic{2\mid p,\ p<n,\ p\mid n}.
\]

In the rows of Theorem~\ref{thm:type-d} containing a $\pm$ sign, the two
choices of last coordinate give distinct highest weights. The only
repeated summand is $L_{[1^p]}[q(n-p/2)]$ when $p$ is even, $p<n$, and
$p\mid n$ (including $p=2$), which occurs with multiplicity two. In
every row, the sum of squares of the multiplicities produced by
Proposition~\ref{prop:type-d-coefficients} and Lemma~\ref{lem:type-d-two}
equals the upper bound above. By Proposition~\ref{prop:exhaustion}, no
other labels have positive multiplicity, and
Theorem~\ref{thm:generator-multiplicities}(i) yields the stated
decomposition of $H(N)$. Finally, by
Theorem~\ref{thm:generator-multiplicities}(iii), the minimum length of a
primitive filtration in this range is $u+\indic{2\mid n,\ p\in\{n,n+1\}}$.
\end{proof}

\section{Types \texorpdfstring{$E_6,E_7,E_8$}{E6, E7, E8}}\label{sec:type-e}

Let $e_1,\ldots,e_8$ be the standard orthonormal basis of $\R^8$. For
$n=6,7,8$, we take the Bourbaki simple roots
\[
 \alpha_1=\tfrac12(e_1+e_8-e_2-e_3-e_4-e_5-e_6-e_7),\qquad
 \alpha_2=e_1+e_2,\qquad
 \alpha_i=e_{i-1}-e_{i-2}\quad(3\le i\le n).
\]
In coordinates $u=[u_1,\ldots,u_8]$, the real span $\R\Phi$ is defined by
$u_6=u_7=-u_8$ in type $E_6$ and by $u_7=-u_8$ in type $E_7$. The highest
root, Weyl vector, and dual Coxeter number are given by
\[
\begin{array}{c|c|c|c}
 \g&\theta&\rho&h^\vee\\\hline
 E_6&\tfrac{1}{2}[1^{5},(-1)^{2},1]&[0,1,2,3,4,(-4)^{2},4]&12\\
 E_7&[0^{6},-1,1]&\tfrac{1}{2}[0,2,4,6,8,10,-17,17]&18\\
 E_8&[0^{6},1^{2}]&[0,1,2,3,4,5,6,23]&30
\end{array}
\]

\begin{thm}\label{thm:type-e67}\label{thm:type-e}\label{thm:type-e8}
Let $\g$ have type $E_6$, $E_7$, or $E_8$, and let $p,q,k$ satisfy
\eqref{eq:parameters}. Then $H(N)$ is given by the following tables.
\begin{enumerate}
\item Suppose $\g$ has type $E_6$.
\begingroup
\renewcommand{\arraystretch}{1.25}
\setlength{\LTpre}{4pt}
\setlength{\LTpost}{4pt}
\begin{longtable}{>{$}c<{$}|>{$}l<{$}}
\text{condition}&H(N)\\\hline
\endfirsthead
\text{condition}&H(N)\\\hline
\endhead
p\ge12&L_{(p-11)\theta}[q(p-11)]\\
\hline
9\le p\le11&L_{(p-8)[0^{4},1,(-1)^{2},1]}[2q(p-8)]\\
p=8&L_{[0^{2},1^{3},(-1)^{2},1]}[3q]\\
p=7&L_{\tfrac{1}{2}[1^{4},5,(-5)^{2},5]}[8q]\oplus L_{\tfrac{1}{2}[5^{2},7^{3},(-7)^{2},7]}[17q]\\
p=6&L_{[0^{4},1,(-1)^{2},1]}[3q]\oplus L_{4\theta}[10q]\\
p=5&\begin{aligned}[t]&L_{[0^{5},(-2)^{2},2]}[6q]\oplus L_{[0^{4},3,(-1)^{2},1]}[6q]\\&\quad{}\oplus L_{4\theta}[12q]\end{aligned}\\
p=4&L_{[1^{4},2,(-2)^{2},2]}[12q]\\
p=3&L_{\theta}[4q]\oplus L_{\tfrac{1}{2}[1^{2},3^{3},(-3)^{2},3]}[13q]\\
p=2&L_{[0^{2},1^{3},(-1)^{2},1]}[12q]
\end{longtable}
\endgroup
\item Suppose $\g$ has type $E_7$.
\begingroup
\renewcommand{\arraystretch}{1.25}
\setlength{\LTpre}{4pt}
\setlength{\LTpost}{4pt}
\begin{longtable}{>{$}c<{$}|>{$}l<{$}}
\text{condition}&H(N)\\\hline
\endfirsthead
\text{condition}&H(N)\\\hline
\endhead
p\ge18&L_{(p-17)\theta}[q(p-17)]\\
\hline
14\le p\le17&L_{(p-13)[0^{4},1^{2},-1,1]}[2q(p-13)]\\
p=13&L_{[-1,1^{5},-3,3]}[6q]\oplus L_{[0^{5},8,-4,4]}[12q]\\
p=12&L_{\tfrac{1}{2}[-1,1^{5},-3,3]}[3q]\oplus L_{[0^{5},6,-3,3]}[9q]\\
p=11&L_{[0^{5},4,-2,2]}[6q]\oplus L_{\tfrac{1}{2}[-1,1^{5},-21,21]}[27q]\\
p=10&L_{[0^{5},2,-1,1]}[3q]\oplus L_{8\theta}[20q]\\
p=9&L_{[0^{2},1^{4},-2,2]}[6q]\\
p=8&\begin{aligned}[t]&L_{[1^{6},-2,2]}[7q]\oplus L_{[0^{4},3^{2},-3,3]}[12q]\\&\quad{}\oplus L_{7\theta}[21q]\end{aligned}\\
p=7&L_{[0^{4},1^{2},-1,1]}[4q]\\
p=6&L_{[0^{5},2,-1,1]}[5q]\oplus L_{4\theta}[14q]\\
p=5&L_{[0^{4},1^{2},-3,3]}[14q]\\
p=4&L_{3\theta}[15q]\\
p=3&L_{\tfrac{1}{2}[1^{5},3,-3,3]}[14q]\oplus L_{\tfrac{1}{2}[-1,1^{5},-5,5]}[19q]\\
p=2&L_{\theta}[9q]\oplus L_{\tfrac{1}{2}[-1,1^{5},-3,3]}[18q]
\end{longtable}
\endgroup
\item Suppose $\g$ has type $E_8$.
\begingroup
\renewcommand{\arraystretch}{1.25}
\setlength{\LTpre}{4pt}
\setlength{\LTpost}{4pt}
\begin{longtable}{>{$}c<{$}|>{$}l<{$}}
\text{condition}&H(N)\\\hline
\endfirsthead
\text{condition}&H(N)\\\hline
\endhead
p\ge30&L_{(p-29)\theta}[q(p-29)]\\
\hline
24\le p\le29&L_{2(p-23)e_8}[2q(p-23)]\\
20\le p\le23&L_{(p-19)[0^{5},1^{2},2]}[3q(p-19)]\\
p=19&L_{[1^{7},5]}[8q]\oplus L_{[0^{5},1,18,19]}[47q]\\
p=18&L_{\tfrac{1}{2}[1^{7},5]}[4q]\oplus L_{16\theta}[40q]\\
15\le p\le17&L_{(p-14)[0^{4},1^{3},3]}[6q(p-14)]\\
p=14&L_{\tfrac{1}{2}[-1,1^{6},7]}[7q]\oplus L_{13\theta}[39q]\\
p=13&L_{[0^{5},2^{2},6]}[14q]\oplus L_{\tfrac{1}{2}[1^{7},25]}[29q]\\
p=12&L_{[0^{5},1^{2},2]}[5q]\oplus L_{8e_8}[18q]\\
p=11&L_{[0^{4},1^{3},9]}[24q]\\
p=10&L_{4e_8}[10q]\\
p=9&L_{\tfrac{1}{2}[1^{4},3^{3},11]}[19q]\oplus L_{[0^{6},6,8]}[30q]\\
p=8&L_{2e_8}[6q]\\
p=7&L_{\tfrac{1}{2}[1^{6},3,7]}[15q]\oplus L_{6\theta}[30q]\\
p=6&L_{4\theta}[22q]\\
p=5&L_{[0^{4},1^{3},3]}[18q]\\
p=4&L_{2e_8}[12q]\\
p=3&L_{[0^{5},1,2,3]}[31q]\\
p=2&L_{[0^{5},1^{2},2]}[30q]
\end{longtable}
\endgroup
\end{enumerate}
\end{thm}

The range $p\ge h^\vee$ is covered by Proposition~\ref{prop:regular-alcove};
we assume $2\le p<h^\vee$ until the proof of the theorem.

\subsection{Nonzero multiplicities}

In these coordinates,
\[
\begin{aligned}
 Q&=\R\Phi\cap
 \bigl\{u\in\Z^8\cup(\tfrac12+\Z)^8:\textstyle\sum_{j=1}^8 u_j\in2\Z\bigr\},\\
 P_+&=\{u\in\R\Phi:(u,\alpha_i)\in\Z_{\ge0}\ (i\in J)\},\\
 \Phi^+&=\{\alpha\in Q:\|\alpha\|^2=2,\ (\rho,\alpha)>0\}.
\end{aligned}
\]
By \eqref{fg:eq:global-capacity-reflections} and \eqref{eq:highest-weights},
\[
 s_i(u)=u-(u,\alpha_i)\alpha_i\quad(i\in J),\qquad
 s_0(u)=u+\bigl(p-(u,\theta)\bigr)\theta,\qquad
 d_p(\mu)=\frac{(\mu,\mu+2\rho)}{2p}.
\]

For fixed $p$ and $\mu\in Q\cap P_+$, let $C_\mu$ be the smallest subset
of $Q\cap P_+$ containing $\mu$ such that
$\operatorname{supp}\mathsf R[\eta]\subseteq C_\mu$ for every
$\eta\in C_\mu$. By Lemma~\ref{lem:root-decrease}, every reflection
contributing a nonzero term strictly decreases the shifted norm
$\|\rho+\eta\|$, so $C_\mu$ lies in a bounded subset of the lattice $Q$
and is finite. We will use the same notation $C_\mu$ in types $F_4$ and
$G_2$.

\begin{lem}\label{lem:type-e-coefficients}\label{lem:type-e67-coefficients}
Assume $2\le p<h^\vee$. For every summand $L_\mu[qd]$ in
Theorem~\ref{thm:type-e}, there is a unique $y\in X$ with
\[
 (\mu_y,d_y)=(\mu,d),\qquad n^J_{x,y}(z)=z,\qquad m_y=1.
\]
\end{lem}

\begin{proof}
Fix such a summand. Order $C_\mu=\{\eta_1,\ldots,\eta_m\}$ by
nondecreasing shifted norm $\|\rho+\eta_i\|$, breaking ties arbitrarily.
Evaluating Definition~\ref{def:reflection-operator} (with $r\in p\Z$) for
each weight $\mu$ in Theorem~\ref{thm:type-e} shows that $0\in C_\mu$,
and the degree formula above gives $d_p(\mu)=d$. Since $0$ and $\mu$ have
strictly minimal and maximal shifted norm in $C_\mu$, respectively, we
have $\eta_1=0$ and $\eta_m=\mu$. Because $0\in C_\mu$ and each
reflection preserves the $\widetilde W$-orbit of a shifted weight
(Lemma~\ref{lem:root-decrease}), every $\rho+\eta_i$ lies in
$\widetilde W\rho$; hence $\eta_i=\mu_{y_i}$ for a unique $y_i\in X$,
with $y_1=x$. By \eqref{eq:label-length}, their lengths are
\[
 \ell(y_i)=\sum_{\alpha\in\Phi^+}
       \left\lfloor\frac{(\rho+\eta_i,\alpha)}p\right\rfloor.
\]

Since each term of $\mathsf R[\eta_j]$ has smaller shifted norm,
$\Z[\{\eta_1,\ldots,\eta_j\}]$ is $\mathsf R$-stable. By
Lemma~\ref{lem:root-stable-support},
$\operatorname{supp}Q_{y_j}\subseteq\{\eta_1,\ldots,\eta_j\}$.
Comparing coefficients in Proposition~\ref{prop:reflection-identity} gives
\begin{equation}\label{eq:e-reflection-descent}
 n^J_{y_j,y_j}=1,\qquad
 (n^J_{y_i,y_j})'(1)=\sum_{i<k\le j}r_{\eta_i,\eta_k}n^J_{y_k,y_j}(1)
 \qquad(1\le i<j).
\end{equation}
For fixed $j$, take $i=j-1,\ldots,1$ in order. If $D$ is the right-hand
side of \eqref{eq:e-reflection-descent}, positivity and parity
(Proposition~\ref{prop:parabolic-kl}) give the following candidates for
$n^J_{y_i,y_j}$:
\[
 \left\{\sum_{a\ge1}m_a z^a \;\middle|\;
 m_a\in\Z_{\ge0},\quad \sum_{a\ge1}a m_a=D,\quad
 m_a=0\ \text{if }a\not\equiv\ell(y_j)-\ell(y_i)\pmod2\right\}.
\]
For $D=0$ the only candidate is $0$. If the set is empty, discard that branch.

For the pairs $(p,\mu)$ in Theorem~\ref{thm:type-e}, the recursion at
$j=m$ gives $n^J_{x,y_m}=z$ in $13$ of the $15$ cases in type $E_6$,
all $25$ cases in type $E_7$, and all $35$ cases in type $E_8$.
In the two remaining $E_6$ cases, $(p,d)=(3,13)$ and $(7,17)$, the
recursion allows both $0$ and $z$.

To exclude $0$, take $j=1,\ldots,m$ in order. For each
candidate column $j$, \eqref{eq:inverse-entry-recursion} gives
\[
 E_{y_j,y_j}=1,\qquad
 E_{y_i,y_j}=-\sum_{i\le k<j}E_{y_i,y_k}\,n^J_{y_k,y_j}(-z)
 \qquad(i=j-1,\ldots,1).
\]
By \eqref{eq:inverse-kl-positivity}, the actual inverse matrix satisfies
$E_{y_i,y_j}\in\Z_{\ge0}[z]$ for all $i<j$, so we discard any candidate
column violating this condition before proceeding to column $j+1$.
For each choice of the first $m-1$ columns that passes this test,
every candidate last column with $n^J_{x,y_m}=0$ gives one of the
following negative coefficients $[z^k]E_{y_i,y_m}$:
\[
\begin{array}{c|r|c|c|c}
 (p,d)&m&\eta_i&k&[z^k]E_{y_i,y_m}\\\hline
 (3,13)&8&0&5&-1\\
 (7,17)&28&[1^2,2^3,(-2)^2,2]&4&-1,\,-2
\end{array}
\]
In both cases this contradicts \eqref{eq:inverse-kl-positivity}. Hence
$n^J_{x,y_m}=z$ throughout, and $m_{y_m}=[z]n^J_{x,y_m}=1$ for every
summand in Theorem~\ref{thm:type-e}.
\end{proof}

\subsection{Nilpotent orbits}\label{sec:exceptional-orbit-data}
Section~\ref{sec:vacuum-orbit} and \eqref{eq:orbit-from-root-subsystem} give
\[
 \begin{gathered}
 \Phi(p)^+=\{\alpha\in\Phi^+:(\rho,\alpha)\in p\Z\},\qquad
 a_I=|\Phi(p)^+|,\\
 \dim\OO_{\mathbf c_0}=nh^\vee-2a_I,\qquad
 j_{H_p}^{W}(\operatorname{sgn})\longleftrightarrow(\OO_{\mathbf c_0},\one).
 \end{gathered}
\]
These relations determine $\dim\OO_{\mathbf c_0}$ directly from the root
subsystem $\Phi(p)$. To identify the Springer representation and the
Bala--Carter label of $\OO_{\mathbf c_0}$ in
Table~\ref{tab:exceptional-orbit-identification}, we apply
\cite[Section~4.5, Tables~9--11]{gao2023} with $n=p$ and exceptional
weight $\rho/p$. For an irreducible $W$-representation $\phi_{d,b}$, we
write $d=\dim\phi_{d,b}$ and
\[
 b=\min\{j\ge0:\Hom_W(\phi_{d,b},\operatorname{Sym}^j\frakh^*)\ne0\};
\]
primes distinguish distinct embeddings of a root subsystem, following
\cite{gao2023}.

\begin{longtable}{*{6}{>{$}c<{$}}}
\caption{Root subsystems and Springer orbits in exceptional types.}\label{tab:exceptional-orbit-identification}\\
G^\vee&p&\Phi(p)&j_{H_p}^{W}(\operatorname{sgn})&\text{label of }\OO_{\mathbf c_0}&\dim\OO_{\mathbf c_0}\\\hline
\endfirsthead
G^\vee&p&\Phi(p)&j_{H_p}^{W}(\operatorname{sgn})&\text{label of }\OO_{\mathbf c_0}&\dim\OO_{\mathbf c_0}\\\hline
\endhead
E_6&9\text{--}11&A_1&\phi_{6,1}&E_6(a_1)&70\\
&8&2A_1&\phi_{20,2}&D_5&68\\
&6,7&3A_1&\phi_{30,3}&E_6(a_3)&66\\
&5&A_2+2A_1&\phi_{60,5}&A_4+A_1&62\\
&4&2A_2+A_1&\phi_{80,7}&D_4(a_1)&58\\
&3&3A_2&\phi_{10,9}&2A_2+A_1&54\\
&2&A_5+A_1&\phi_{15,16}&3A_1&40\\
\hline
E_7&14\text{--}17&A_1&\phi_{7,1}&E_7(a_1)&124\\
&12,13&2A_1&\phi_{27,2}&E_7(a_2)&122\\
&10,11&(3A_1)'&\phi_{56,3}&E_7(a_3)&120\\
&9&(4A_1)''&\phi_{120,4}&E_6(a_1)&118\\
&8&A_2+2A_1&\phi_{189,5}&E_7(a_4)&116\\
&7&A_2+3A_1&\phi_{105,6}&A_6&114\\
&6&2A_2+A_1&\phi_{315,7}&E_7(a_5)&112\\
&5&A_3+A_2+A_1&\phi_{210,10}&A_4+A_2&106\\
&4&A_4+A_2&\phi_{210,13}&A_3+A_2+A_1&100\\
&3&A_5+A_2&\phi_{70,18}&2A_2+A_1&90\\
&2&A_7&\phi_{15,28}&4A_1&70\\
\hline
E_8&24\text{--}29&A_1&\phi_{8,1}&E_8(a_1)&238\\
&20\text{--}23&2A_1&\phi_{35,2}&E_8(a_2)&236\\
&18,19&3A_1&\phi_{112,3}&E_8(a_3)&234\\
&15\text{--}17&(4A_1)'&\phi_{210,4}&E_8(a_4)&232\\
&14&A_2+2A_1&\phi_{560,5}&E_8(b_4)&230\\
&12,13&A_2+3A_1&\phi_{700,6}&E_8(a_5)&228\\
&10,11&2A_2+2A_1&\phi_{1400,8}&E_8(a_6)&224\\
&9&A_3+A_2+A_1&\phi_{2240,10}&E_8(b_6)&220\\
&8&A_3+A_2+2A_1&\phi_{1400,11}&A_7&218\\
&7&A_4+A_2+A_1&\phi_{2835,14}&A_6+A_1&212\\
&6&A_4+A_3&\phi_{4480,16}&E_8(a_7)&208\\
&5&2A_4&\phi_{420,20}&A_4+A_3&200\\
&4&D_5+A_3&\phi_{840,26}&2A_3&188\\
&3&A_8&\phi_{175,36}&2A_2+2A_1&168\\
&2&D_8&\phi_{50,56}&4A_1&128
\end{longtable}

Two entries in Table~\ref{tab:exceptional-orbit-identification} correct
\texttt{arXiv:2307.00573v1} of \cite{gao2023}: in Table~9 at $n=4$, the
orbit $D_4(a_1)$ has dimension $58$ rather than $60$; in Table~11 at
$n=10,11$, the root subsystem is $2A_2+2A_1$ rather than $2A_2+2A_2$.
Across types $E_6$, $E_7$, and $E_8$, the orbit dimensions and root
counts $|\Phi(p)|$ agree with those tabulated by Arakawa, van Ekeren,
and Moreau \cite[Tables~5--7 of the arXiv version]{arakawavanekerenmoreau2022},
where their denominator $q$ corresponds to our $p$. The Bala--Carter
labels also agree except in type $E_8$ at $p=3$, where their Table~7
lists $2A_2+A_1$ with dimension $168$ in place of the $168$-dimensional
orbit $2A_2+2A_1$.

Table~\ref{tab:exceptional-boundaries} records the reductive centralizers
from \cite[Section~11, types $E_6$, $E_7$, and $E_8$]{lawther2011}
together with the codimension-two boundary orbits from
\cite[Section~13]{fu2017}, writing $\C^r$ for the Lie algebra of an
$r$-dimensional central torus. Here $R$ denotes the number of
codimension-two boundary orbits, and the penultimate column adds $R$ to
the endomorphism dimension from
Lemma~\ref{lem:exceptional-centralizer-data}.

\begingroup
\small
\setlength{\tabcolsep}{4pt}
\begin{longtable}{*{6}{>{$}c<{$}}>{$}l<{$}}
\caption{Reductive centralizers and boundary orbits of codimension two.}\label{tab:exceptional-boundaries}\\
G^\vee&p&\operatorname{Lie}F&A_{G^\vee}(e)&R&\begin{gathered}\dim\End_F(\gdual^e(1))\\+R\end{gathered}&\text{labels of }\OO_{\mathbf c_\beta}\\\hline
\endfirsthead
G^\vee&p&\operatorname{Lie}F&A_{G^\vee}(e)&R&\begin{gathered}\dim\End_F(\gdual^e(1))\\+R\end{gathered}&\text{labels of }\OO_{\mathbf c_\beta}\\\hline
\endhead
E_6&9\text{--}11&0&1&1&1&D_5\\
&8&\C&1&1&1&E_6(a_3)\\
&6,7&0&S_2&2&2&A_5;\ D_5(a_1)\\
&5&\C&1&1&3&A_4\\
&4&\C^2&S_3&1&1&A_3+A_1\\
&3&A_1&1&0&2&\varnothing\\
&2&A_1+A_2&1&0&1&\varnothing\\
\hline
E_7&14\text{--}17&0&1&1&1&E_7(a_2)\\
&12,13&0&1&2&2&E_6;\ E_7(a_3)\\
&10,11&0&S_2&2&2&E_6(a_1);\ D_6\\
&9&\C&S_2&1&1&E_7(a_4)\\
&8&0&S_2&3&3&A_6;\ D_5+A_1;\ D_6(a_1)\\
&7&A_1&1&1&1&E_7(a_5)\\
&6&0&S_3&2&2&D_6(a_2);\ E_6(a_3)\\
&5&A_1&1&1&1&A_4+A_1\\
&4&A_1&1&1&1&A_3+A_2\\
&3&2A_1&1&0&2&\varnothing\\
&2&C_3&1&0&2&\varnothing\\
\hline
E_8&24\text{--}29&0&1&1&1&E_8(a_2)\\
&20\text{--}23&0&1&1&1&E_8(a_3)\\
&18,19&0&S_2&2&2&E_7;\ E_8(a_4)\\
&15\text{--}17&0&S_2&1&1&E_8(b_4)\\
&14&0&S_2&2&2&E_7(a_1);\ E_8(a_5)\\
&12,13&0&S_2&2&2&E_8(b_5);\ D_7\\
&10,11&0&S_3&1&1&D_7(a_1)\\
&9&0&S_3&2&2&E_6(a_1)+A_1;\ A_7\\
&8&A_1&1&1&1&D_7(a_2)\\
&7&A_1&1&1&2&A_6\\
&6&0&S_5&1&1&E_7(a_5)\\
&5&A_1&1&0&1&\varnothing\\
&4&C_2&1&0&1&\varnothing\\
&3&C_2&1&0&1&\varnothing\\
&2&C_4&1&0&1&\varnothing
\end{longtable}
\endgroup

By \cite[Sections~8--10 and~13]{fu2017}, $Y$ is geometrically unibranch
along every codimension-two boundary orbit $\OO_{\mathbf c_\beta}$ in
Table~\ref{tab:exceptional-boundaries}. In particular, for the
degeneration $A_7>D_7(a_2)$ in type $E_8$, the transverse slice labeled
$(A_2^+)$ has normalization of type $A_2$ with a single point lying over
the origin \cite[Section~10.2, Table~11]{fu2017}.

\subsection{Centralizer representations}
Write $U_{2r}$ for the defining representation of $\mathrm{Sp}_{2r}$, and
set
\[
 \bigwedge^3_0U_{2r}
 =\ker\!\left(\bigwedge^3U_{2r}
 \xrightarrow{\text{contraction}}U_{2r}\right).
\]

\begin{lem}\label{lem:exceptional-centralizer-data}
The following hold.
\begin{enumerate}
\item The reductive centralizers $F$ and representations $\gdual^e(1)$
are given in the table below, with $\gdual^e(1)=0$ in all unlisted
cases. When $(\g,p)=(E_7,3)$, the summands of $\gdual^e(1)$ are written
as representations of the cover $\mathrm{SL}_2\times\mathrm{SL}_2\to F$.
\begingroup
\setlength{\tabcolsep}{\arraycolsep}
\begin{longtable}{>{$}c<{$}|>{$}c<{$}|>{$}l<{$}|>{$}c<{$}}
(\g,p)&F&\gdual^e(1)&\dim\End_F(\gdual^e(1))\\\hline
\endhead
(E_6,5)&\mathbb G_m&\chi\oplus\chi^{-1}&2\\
(E_6,3)&\mathrm{SL}_2&R_2\oplus R_4&2\\
(E_6,2)&\mathrm{SL}_2\times\mathrm{PGL}_3&R_2\boxtimes\mathfrak{sl}_3&1\\
\hline
(E_7,3)&\mathrm{SO}_3\times\mathrm{SL}_2&
 (R_3\boxtimes R_2)
 \oplus(\one\boxtimes R_4)&2\\
(E_7,2)&\mathrm{Sp}_6&U_6\oplus\bigwedge^3_0U_6&2\\
\hline
(E_8,8)&\mathrm{SL}_2&0&0\\
(E_8,7)&\mathrm{SL}_2&R_2&1\\
(E_8,5)&\mathrm{SL}_2&R_4&1\\
(E_8,4)&\mathrm{Sp}_4&U_4&1\\
(E_8,3)&\mathrm{Sp}_4&\operatorname{Sym}^3U_4&1\\
(E_8,2)&\mathrm{Sp}_8&\bigwedge^3_0U_8&1
\end{longtable}
\endgroup
In the $(E_6,5)$ row, $\chi$ denotes a primitive character of the torus
$F$.

\item In every case, $(\gdual^e(1))^F=0$ and $\dim\End_F(\gdual^e(1))$
is as listed in the table.
\end{enumerate}
\end{lem}

\begin{proof}
\textup{(i)}
Reading off the degree-$1$ components in \cite[Section~11, types $E_6$,
$E_7$, and $E_8$]{lawther2011} gives $\gdual^e(1)$ in each case. For
$(\g,p)=(E_6,5)$ (orbit~$14$, label $A_4+A_1$), the torus cocharacter
recorded there is three times a primitive cocharacter of $F$, so the
weights $\pm3$ on $\gdual^e(1)$ correspond to $\chi^{\pm1}$ for a
primitive character $\chi$ of $F$.

For every orbit in the table, $A_{G^\vee}(e)=1$, so $F$ is connected.
When $F$ is semisimple, the kernel of the action of its simply connected
cover on $\gdual$ is the intersection, over all degrees, of the kernels
of the central characters occurring in $\gdual^e$. For $(E_6,2)$
(orbit~$3$), this kernel is the center of the $\mathrm{SL}_3$ factor;
for $(E_7,3)$ (orbit~$13$), it is the kernel of
$\mathrm{SL}_2\to\mathrm{SO}_3$ on the first factor. In all remaining
semisimple cases, the center acts faithfully on $\gdual^e(1)$, except
for $(E_8,8)$ (orbit~$51$, label $A_7$), where $\gdual^e(1)=0$ and the
center acts faithfully on $\gdual^e(3)=R_2$.

\smallskip
\noindent\textup{(ii)}
In every row of the table, the irreducible summands of $\gdual^e(1)$ are
nontrivial and pairwise nonisomorphic. Hence $(\gdual^e(1))^F=0$, and
Schur's lemma gives $\dim\End_F(\gdual^e(1))$ as the number of summands.
\end{proof}

\begin{prop}\label{lem:exceptional-orbit-multiplicities}
For $2\le p<h^\vee$, the following hold.
\begin{enumerate}
\item We have $|\Omega|=\dim V_x=1$.

\item We have
\[
 \sum_{y\in X\cap\mathbf c_0}m_y^2=\dim\End_F(\gdual^e(1)),\qquad
 \sum_{y\in X}m_y^2\le\dim\End_F(\gdual^e(1))+R,
\]
with the upper bound given in Table~\ref{tab:exceptional-boundaries}.
\end{enumerate}
\end{prop}

\begin{proof}
\textup{(i)}
For the pairs listed in Table~\ref{tab:exceptional-finite-levi-checks},
the table verifies the root hypotheses of
Proposition~\ref{prop:finite-root-vacuum}, and it remains to check that
the moment map is an isomorphism over $\OO_{\mathbf c_0}$. In each
starred row, $P_K$ is the Dynkin parabolic
\cite[Tables~6--8]{degraaf2009}; in every unstarred row, Springer
induction identifies $\OO_{\mathbf c_0}$ as the Richardson orbit, and
connectedness of the centralizer gives $[(G^\vee)^e:P_K^e]=1$
\cite[Sections~3.8--3.9]{borho1983}. In both cases the moment map is an
isomorphism over $\OO_{\mathbf c_0}$, yielding $|\Omega|=\dim V_x=1$.

For $(E_6,3)$, $(E_7,2)$, and $(E_8,p)$ with $p\in\{2,3,4,5,8\}$, the
centralizer $F$ in Lemma~\ref{lem:exceptional-centralizer-data}(i) is
simply connected, so Proposition~\ref{prop:vacuum-simplicity}(iii) gives
$|\Omega|=\dim V_x=1$.

The only remaining pairs are $(E_6,2)$ and $(E_7,3)$. Both have
connected centralizers, so $|\Omega|=1$, and both satisfy $R=0$. By
Propositions~\ref{prop:two-a-values}(ii) and
\ref{prop:orbit-weight-bound}, every $y\in S$ satisfies
$0<\mu_y\le p\theta$. Among weights in $Q\cap P_+$ in this range,
integrality of $d_p(\mu_y)$ and oddness of $\ell(y)-\ell(x)$ in
\eqref{eq:label-length} leave only $\theta$ and the weights listed in
the corresponding row of Theorem~\ref{thm:type-e}. Since
$\mathsf R[\theta]=0$, Lemma~\ref{lem:root-stable-support} excludes
$\theta$, yielding $|S|\le1$ for $(E_6,2)$ and $|S|\le2$ for $(E_7,3)$.

Suppose $\widetilde F\to F$ is nonsplit. For $(E_6,2)$ let $U$ be
the defining $\mathrm{SL}_3$-module or its dual, chosen with the
required central character. For $(E_7,3)$ the defining module of the
first $\mathrm{SL}_2$ factor has the required character. The divisibility
in Proposition~\ref{prop:vacuum-simplicity}(i) determines $V_x$, and
Lemma~\ref{lem:exceptional-centralizer-data}(i) gives
\[
\begin{array}{c|c|l}
 (\g,p)&V_x&\gdual^e(1)\otimes V_x\\\hline
 (E_6,2)&\one\boxtimes U&R_2\boxtimes(\mathfrak{sl}_3\otimes U)\\
 (E_7,3)&R_2\boxtimes\one&
 ((R_2\oplus R_4)\boxtimes R_2)\oplus(R_2\boxtimes R_4).
\end{array}
\]
The irreducible summands of $\mathfrak{sl}_3\otimes U$ have dimensions
$3,6,15$. Thus in each row $\gdual^e(1)\otimes V_x$ has three pairwise
nonisomorphic irreducible summands distinct from $V_x$. By
Proposition~\ref{prop:orbit-multiplicities}(i), $|S|\ge3$, contradicting
the bounds above. Hence the extension splits, and
Proposition~\ref{prop:vacuum-simplicity}(ii) gives $\dim V_x=1$.

\smallskip
\noindent\textup{(ii)}
Combining part~\textup{(i)} with $(\gdual^e(1))^F=0$ from
Lemma~\ref{lem:exceptional-centralizer-data}(ii),
Proposition~\ref{prop:orbit-multiplicities}(iii) gives the stated
equality on $X\cap\mathbf c_0$. Since $Y$ is geometrically unibranch
along every codimension-two boundary orbit $\OO_{\mathbf c_\beta}$ in
Table~\ref{tab:exceptional-boundaries} (see
Section~\ref{sec:exceptional-orbit-data}),
Proposition~\ref{prop:total-multiplicity-bound} yields the upper bound
$\dim\End_F(\gdual^e(1))+R$.
\end{proof}

\begin{proof}[Proof of Theorem~\ref{thm:type-e}]
When $p\ge h^\vee$, we have $(\rho,\theta)=h^\vee-1<p$, so the first row
of each table follows from Proposition~\ref{prop:regular-alcove}.

For $2\le p<h^\vee$, each row of Theorem~\ref{thm:type-e} contains a
number of distinct summands equal to the upper bound
$\dim\End_F(\gdual^e(1))+R$ in
Proposition~\ref{lem:exceptional-orbit-multiplicities}(ii), and by
Lemma~\ref{lem:type-e-coefficients} each arises from a unique label
$y\in X$ with multiplicity $m_y=1$. By Proposition~\ref{prop:exhaustion}
(with $a_y=1$), no other labels have positive multiplicity, and
Theorem~\ref{thm:generator-multiplicities}(i) gives the asserted
decompositions of $H(N)$.
\end{proof}

\section{Type \texorpdfstring{$F_4$}{F4}}\label{sec:type-f}
Let $e_1,e_2,e_3,e_4$ be an orthonormal basis of $\R\Phi$, with simple roots
\[
 \alpha_1=e_2-e_3,\qquad \alpha_2=e_3-e_4,\qquad
 \alpha_3=e_4,\qquad \alpha_4=\tfrac12(e_1-e_2-e_3-e_4).
\]
Then $\rho=\tfrac12[11,5,3,1]$, $\theta=e_1+e_2$, $\theta_s=e_1$, and
$(r^\vee,h^\vee)=(2,9)$.

\begin{thm}\label{thm:type-f}
Let $\g$ have type $F_4$, and let $p,q,k$ satisfy \eqref{eq:parameters}.
Then $H(N)$ is given as follows.
\begingroup
\renewcommand{\arraystretch}{1.25}
\setlength{\LTpre}{4pt}
\setlength{\LTpost}{4pt}
\begin{longtable}{>{$}c<{$}|>{$}l<{$}}
\text{condition}&H(N)\\\hline
\endfirsthead
\text{condition}&H(N)\\\hline
\endhead
p\ge18,\ 2\mid p&L_{(p/2-8)\theta}[q(p/2-8)]\\
p\ge13,\ 2\nmid p&L_{(p-11)\theta_s}[q(p-11)]\\
\hline
p=16&L_{[6,3^{2}]}[9q]\\
p=14&L_{[4,2^{2}]}[6q]\\
p=12&L_{[2,1^{2}]}[3q]\\
p=11&L_{[6,2^{3}]}[12q]\\
p=10&L_{[2^{2}]}[4q]\oplus L_{[9]}[18q]\\
p=9&L_{[3,1^{3}]}[6q]\\
p=8&L_{\tfrac{1}{2}[3,1^{3}]}[3q]\\
p=7&L_{[3]}[6q]\oplus L_{[6^{2}]}[24q]\\
p=6&L_{[4]}[10q]\\
p=5&L_{[5,4,1]}[24q]\\
p=4&L_{[2,1^{2}]}[9q]\\
p=3&L_{[1]}[4q]\oplus L_{[3,2,1]}[20q]\\
p=2&L_{\tfrac{1}{2}[3,1^{3}]}[12q]
\end{longtable}
\endgroup
\end{thm}

\subsection{Nonzero multiplicities}

\begin{prop}\label{f:prop:positive-candidates}
Let $p\in\{2,\ldots,12,14,16\}$, and let $L_\mu[qd]$ be a summand in
the corresponding row of Theorem~\ref{thm:type-f}. Then there is a
unique $y\in X$ such that
\[
 (\mu_y,d_y)=(\mu,d),\qquad m_y=1.
\]
\end{prop}

\begin{proof}
Let $T=C_\mu\setminus\{0,\mu\}$ as in Section~\ref{sec:type-e}.
Except at $(p,d)=(7,24),(10,18),(3,20)$, Definition~\ref{def:reflection-operator}
and \eqref{eq:root-periods} give $r_{0,\mu}=1$ and $r_{0,\eta}=0$ for
every $\eta\in T$. Here $|T|=3,3,3,2,10,2$ for $p=16,14,11,6,5,4$,
respectively, and $T=\varnothing$ for the other entries under consideration.
By the strict decrease of the shifted norm (Lemma~\ref{lem:root-decrease}),
\[
 \mathsf R[\mu]\equiv[0]\pmod{\Z[T]},\qquad
 \mathsf R\Z[T]\subseteq\Z[T].
\]
Proposition~\ref{prop:root-quotient-coefficient} gives a unique $y\in X$
with $\mu_y=\mu$ and $n^J_{x,y}(z)=z$.

For $(p,d)=(7,24),(10,18)$, take $T=\varnothing$ and
$\eta=[4,2^2],\tfrac12[9,3^3]$, respectively. Then
\[
 \widetilde Q(z)=[\mu]+z([0]+[\eta]),\qquad
 \mathsf R([\mu]+[\eta])=[0]+[\eta].
\]
For $(p,d)=(3,20)$, put $a=[3,1]$, $b=[3,1^3]$, $c=\tfrac12[5,1^3]$
and $T=\{[1^2],[2,1^2]\}$. The reflection sum gives
$\mathsf R\Z[T]\subseteq\Z[T]$ and
\begin{align*}
 \widetilde Q(z)&=[\mu]+z([0]+[a]+[b])+z^2[c],\\
 \mathsf R([\mu]+[a]+[b]+[c])
 &\equiv[0]+[a]+[b]+2[c]\pmod{\Z[T]}.
\end{align*}
Since $\mathsf R[0]=0$, all three polynomials satisfy
\eqref{eq:reflection-polynomial-test}. Lemma~\ref{lem:reflection-coefficient-criterion}(i)
gives labels for their weights. The only coefficient with derivative $2$
at $z=1$ is that of $[c]$ at $(3,20)$. For $\mu_y=\mu$ and $\mu_v=c$,
\eqref{eq:label-length} gives $\ell(y)-\ell(v)=49-43=6$, as required for
$z^2$. Part~\textup{(ii)} of the same lemma yields $n^J_{x,y}(z)=z$
in all three cases.

Thus $m_y=[z]n^J_{x,y}=1$ in every row, and \eqref{eq:highest-weights}
gives $d_y=d$.
\end{proof}

\subsection{Nilpotent orbits and centralizers}\label{sec:type-f-nilpotent-orbits}

\begin{prop}\label{f:prop:source-geometry}
Let $p\in\{2,\ldots,12,14,16\}$. The following hold.
\begin{enumerate}
\item The orbit $\OO_{\mathbf c_0}$ and its codimension-two boundary
orbits $\OO_{\mathbf c_\beta}$ are given by
\[
\begin{array}{c|c|c|l}
p&a_I&\text{label of }\OO_{\mathbf c_0}&\text{labels of }\OO_{\mathbf c_\beta}\text{ and transverse surfaces}\\\hline
9,11,12,14,16&1&F_4(a_1)&F_4(a_2)\ [C_3]\\
7,10&2&F_4(a_2)&B_3\ [A_1],\ C_3\ [A_1]\\
8&3&B_3&F_4(a_3)\ [G_2]\\
5,6&4&F_4(a_3)&C_3(a_1)\ [A_1]\\
4&7&A_2+\widetilde A_1&\varnothing\\
3&6&\widetilde A_2+A_1&A_2+\widetilde A_1\ [m]\\
2&16&A_1&\varnothing
\end{array}
\]
Here the brackets record the transverse surface singularities in the
notation of \cite[Sections~1.7, 1.8.4, and~7.2]{fu2017}: $C_3$ and
$G_2$ denote the Kleinian singularity of type $D_4$ equipped with
diagram symmetry $S_2$ and $S_3$, respectively, and $m$ denotes the
nonnormal surface singularity. Moreover, $Y$ is geometrically unibranch
along every $\OO_{\mathbf c_\beta}$.

\item We have $|\Omega|=\dim V_x=1$.

\item We have
\[
 \sum_{y\in X\cap\mathbf c_0}m_y^2=
 \begin{cases}1,&p=2,3,4,\\
 0,&\text{otherwise},\end{cases}
 \qquad
 \sum_{y\in X}m_y^2\le
 \begin{cases}2,&p=3,7,10,\\
 1,&\text{otherwise}.\end{cases}
\]
\end{enumerate}
\end{prop}

\begin{proof}
\textup{(i)}
Conjugation by $x^{-1}$ identifies the reflections fixing $\rho$ with
those of $W_I$, so $a_I=\ell(w_I)$ equals the number of positive roots
$\alpha$ for which $(\rho,\alpha)$ lies in the lattice determined by
\eqref{eq:root-periods}. This produces the second column of the table.
By Theorem~\ref{thm:cell-orbit}(i), we have
$\dim\OO_{\mathbf c_0}=48-2a_I$, which uniquely determines the
Bala--Carter label in \cite[Section~11, type $F_4$]{lawther2011} except
at $p=3$ and $p=8$.

At $p=3$, the walls are $I=\{0,1,2,4\}$; after reversing the finite
Dynkin numbering, the omitted node has mark $3$, so
Proposition~\ref{prop:springer-vacuum-orbit}(i) and
\cite[Section~4.9, split $F_4$, $m=3$]{yun2016b} yield
$\OO_{\mathbf c_0}=\widetilde A_2+A_1$. At $p=8$, the walls
$I=\{1,2\}$ correspond to the Levi subgroup generated by the two short
simple roots of $G^\vee$; by
Proposition~\ref{prop:springer-vacuum-orbit}(ii), $\OO_{\mathbf c_0}$ is
its Richardson orbit, which has label $B_3$ by
\cite[Example~5.7]{fu2017}.

The final column is read off from the classification of minimal
degenerations and transverse slices in
\cite[Sections~6.2, 7, and~13]{fu2017}. Every Kleinian surface is
normal, while the normalization $\mathbb A^2\to m$ is bijective
\cite[Sections~1.8.4 and~3.2.1]{fu2017}; thus every slice in the table
is unibranch at the origin, and Remark~\ref{rem:slodowy-unibranch}
implies that $Y$ is geometrically unibranch along each
$\OO_{\mathbf c_\beta}$.

\smallskip
\noindent\textup{(ii)}
For $p=2,3,4$, the centralizer $F$ is connected, and its degree-$1$
module $\gdual^e(1)$ pulls back to $\bigwedge^3_0 U_6$ for
$\mathrm{Sp}_6$ at $p=2$ and to $R_4$ for $\mathrm{SL}_2$ at $p=3,4$
\cite[Section~11, type $F_4$, orbits~1, 8, and~6]{lawther2011}. In all
three cases the central involution acts by $-1$, so $F$ is simply
connected, and Proposition~\ref{prop:vacuum-simplicity}(iii) yields
$|\Omega|=\dim V_x=1$.

Every remaining orbit $\OO_{\mathbf c_0}$ is even. Let $I_{\mathrm D}$
be the set of zero nodes of its weighted Dynkin diagram, reversing the finite
numbering for even $p$. Folding $\rho$ by \eqref{fg:eq:global-capacity-reflections}
gives $I=I_{\mathrm D}$ except in the following rows. The indicated
$w$ sends $\{\beta_i:i\in I\}$ onto $\{\beta_i:i\in I_{\mathrm D}\}$:
\[
\begin{array}{c|c|c|l}
 p&I&I_{\mathrm D}&w\\\hline
 5&\{0,2,4\}&\{1,3,4\}&s_0s_4s_3s_2s_1\\
 11&\{0\}&\{3\}&(s_4s_3)(s_0s_4)\\
 14&\{1\}&\{2\}&s_1s_2\\
 16&\{0\}&\{2\}&(s_1s_2)(s_0s_1)
\end{array}
\]
In the first row $w$ sends $(\beta_0,\beta_2,\beta_4)$ to
$(\beta_4,\beta_1,\beta_3)$. The singleton rows follow from
$s_i s_j(\beta_i)=\beta_j$ along a single edge. Hence
Corollary~\ref{prop:conjugate-even-source} gives $|\Omega|=\dim V_x=1$.

\smallskip
\noindent\textup{(iii)}
By \textup{(ii)}, $\gdual^e(1)$ is irreducible and nontrivial for
$p=2,3,4$ and vanishes otherwise. Thus $(\gdual^e(1))^F=0$, and the
boundary orbits in \textup{(i)} give
\[
 \dim\End_F(\gdual^e(1))=\indic{p\in\{2,3,4\}},\qquad
 R=1+\indic{p\in\{7,10\}}-\indic{p\in\{2,4\}}.
\]
The assertions follow from Propositions~\ref{prop:ordinary-centralizer-formula}(iii)
and~\ref{prop:total-multiplicity-bound}.
\end{proof}

\begin{proof}[Proof of Theorem~\ref{thm:type-f}]
The first two rows follow from Proposition~\ref{prop:regular-alcove}.
For the remaining values of $p$,
Proposition~\ref{f:prop:positive-candidates} produces two distinct
summands of multiplicity $1$ when $p\in\{3,7,10\}$ and one summand of
multiplicity $1$ for every other $p$. In each row, the sum of their
squared multiplicities attains the upper bound of
Proposition~\ref{f:prop:source-geometry}(iii). Hence
Proposition~\ref{prop:exhaustion} rules out further labels, and
Theorem~\ref{thm:generator-multiplicities}(i) yields the asserted
decompositions of $H(N)$.
\end{proof}

\section{Type \texorpdfstring{$G_2$}{G2}}\label{sec:type-g}

Let $e_1,e_2,e_3$ be an orthogonal basis of $\R^3$ with
$(e_i,e_j)=\delta_{ij}/3$. We realize $\R\Phi$ as the plane
$\{\sum_{i=1}^3 u_i e_i : u_1+u_2+u_3=0\}$, with simple roots
\[
 \alpha_1=e_1-e_2,\qquad \alpha_2=-2e_1+e_2+e_3.
\]
Then
\[
 \rho=[-1,-2,3],\qquad
 \theta=[-1,-1,2],\qquad
 \theta_s=[0,-1,1],\qquad (r^\vee,h^\vee)=(3,4).
\]

\begin{thm}\label{thm:type-g}
Let $\g$ have type $G_2$, and let $p,q,k$ satisfy \eqref{eq:parameters}.
Then $H(N)$ is given as follows.
\begingroup
\renewcommand{\arraystretch}{1.25}
\setlength{\LTpre}{4pt}
\setlength{\LTpost}{4pt}
\begin{longtable}{>{$}c<{$}|>{$}l<{$}}
\text{condition}&H(N)\\\hline
\endfirsthead
\text{condition}&H(N)\\\hline
\endhead
p\ge12,\ 3\mid p&L_{(p/3-3)\theta}[q(p/3-3)]\\
p\ge7,\ 3\nmid p&L_{(p-5)\theta_s}[q(p-5)]\\
\hline
p=9&L_{[-1,-8,9]}[13q]\\
p=6&L_{[0,-4,4]}[6q]\\
3\le p\le5&L_{(p-2)[-1,-2,3]}[7q(p-2)]\\
p=2&L_{[0,-1,1]}[3q]
\end{longtable}
\endgroup
\end{thm}

\subsection{Nonzero multiplicities}

\begin{prop}\label{g:prop:positive-candidates}
Let $p\in\{2,3,4,5,6,9\}$, and let $L_\mu[qd]$ be the module in the
corresponding row of Theorem~\ref{thm:type-g}. Then there is a unique
$y\in X$ such that
\[
 (\mu_y,d_y)=(\mu,d),\qquad m_y=1.
\]
\end{prop}

\begin{proof}
As in Proposition~\ref{f:prop:positive-candidates}, set
$T=C_\mu\setminus\{0,\mu\}$. Evaluating the reflection sum of
Definition~\ref{def:reflection-operator} over the six positive roots
with the periods of \eqref{eq:root-periods} yields $|T|=0,2,1,5,1,5$
for $p=2,3,4,5,6,9$, respectively. In all six cases we have
$r_{0,\mu}=1$ and $r_{0,\eta}=0$ for every $\eta\in T$. For example, at
$p=3$ we have $\mu=\rho$ and
\[
 \mathsf R[\rho]=[0]+[\theta]+[\theta_s],\qquad
 \mathsf R[\theta]=[\theta_s],\qquad \mathsf R[\theta_s]=0.
\]
By the definition of $C_\mu$ and the strict decrease of the shifted norm
(Lemma~\ref{lem:root-decrease}), it follows that
$\mathsf R[\mu]-[0]\in\Z[T]$ and $\mathsf R\Z[T]\subseteq\Z[T]$.
Proposition~\ref{prop:root-quotient-coefficient} therefore gives a
unique $y\in X$ with $\mu_y=\mu$ and $n^J_{x,y}(z)=z$. Hence
$m_y=[z]n^J_{x,y}=1$, and substituting $\mu$ into
\eqref{eq:highest-weights} gives $d_y=d$.
\end{proof}

\subsection{Nilpotent orbits and centralizers}

\begin{prop}\label{g:prop:source-geometry}
Let $p\in\{2,3,4,5,6,9\}$. The following hold.
\begin{enumerate}
\item The orbit $\OO_{\mathbf c_0}$ and its codimension-two boundary
orbits $\OO_{\mathbf c_\beta}$ are given by
\[
\begin{array}{c|c|l}
p&\text{label of }\OO_{\mathbf c_0}&\text{labels of }\OO_{\mathbf c_\beta}\text{ and transverse surfaces}\\\hline
4,5,6,9&G_2(a_1)&\widetilde A_1\ [A_1]\\
3&A_1&\varnothing\\
2&\widetilde A_1&A_1\ [m]
\end{array}
\]
Here the entries in brackets record the transverse surface singularities,
with $m$ as in Section~\ref{sec:type-f-nilpotent-orbits}. Moreover, $Y$
is geometrically unibranch along every $\OO_{\mathbf c_\beta}$.

\item We have $|\Omega|=\dim V_x=1$.

\item We have
\[
 \sum_{y\in X\cap\mathbf c_0}m_y^2=\indic{p=3},\qquad
 \sum_{y\in X}m_y^2\le1.
\]
\end{enumerate}
\end{prop}

\begin{proof}
\textup{(i)}
Counting the reflections fixing $\rho$ as in
Proposition~\ref{f:prop:source-geometry}(i) gives $a_I=2$ for $p=2$,
$a_I=3$ for $p=3$, and $a_I=1$ for $p\in\{4,5,6,9\}$. The corresponding
orbit dimensions $12-2a_I$ are $8$, $6$, and $10$, which uniquely
determine the orbits $\widetilde A_1$, $A_1$, and $G_2(a_1)$,
respectively \cite[Section~11, type $G_2$]{lawther2011}. The
codimension-two boundary orbits and their transverse slices are listed
in \cite[Example~4.4.3 and Section~13]{fu2017}. Since the $A_1$ surface
is normal and the normalization of $m$ is bijective, both slices are
unibranch at the origin, and Remark~\ref{rem:slodowy-unibranch} shows
that $Y$ is geometrically unibranch along each $\OO_{\mathbf c_\beta}$.

\smallskip
\noindent\textup{(ii)}
For $p=2,3$, the centralizer $F$ is connected of type $A_1$. By
\cite[Section~11, type $G_2$, orbits~2 and~1]{lawther2011}, we have
$\gdual^e(1)=0$ and $\gdual^e(3)=R_2$ at $p=2$, while
$\gdual^e(1)=R_4$ at $p=3$. Since the central involution of
$\mathrm{SL}_2$ acts by $-1$ on both $R_2$ and $R_4$, we have
$F=\mathrm{SL}_2$ in both cases, and
Proposition~\ref{prop:vacuum-simplicity}(iii) yields
$|\Omega|=\dim V_x=1$.

For $p=4,5,6,9$ the orbit $G_2(a_1)$ is even, with weighted Dynkin
diagram $02$. In our numbering the set $I_{\mathrm D}$ of zero nodes and the
walls $I$ obtained from \eqref{fg:eq:global-capacity-reflections} are
\[
\begin{array}{c|cccc}
 p&4&5&6&9\\\hline
 I&\{1\}&\{0\}&\{2\}&\{0\}\\
 I_{\mathrm D}&\{1\}&\{1\}&\{2\}&\{2\}\\
 w&1&s_0s_1&1&s_0s_2
\end{array}
\]
In each column $w$ sends the simple root indexed by $I$ to the one
indexed by $I_{\mathrm D}$. Corollary~\ref{prop:conjugate-even-source}
gives $|\Omega|=\dim V_x=1$.

\smallskip
\noindent\textup{(iii)}
By \textup{(ii)}, $\gdual^e(1)=R_4$ at $p=3$ and vanishes otherwise.
Hence $(\gdual^e(1))^F=0$ and $\dim\End_F(\gdual^e(1))=\indic{p=3}$.
Since $R=1-\indic{p=3}$ by \textup{(i)}, the assertions follow from
Propositions~\ref{prop:ordinary-centralizer-formula}(iii)
and~\ref{prop:total-multiplicity-bound}.
\end{proof}

\begin{proof}[Proof of Theorem~\ref{thm:type-g}]
The first two rows follow from Proposition~\ref{prop:regular-alcove}.
For each remaining $p$, Proposition~\ref{g:prop:positive-candidates}
produces a summand of multiplicity $1$, which attains the upper bound
of Proposition~\ref{g:prop:source-geometry}(iii). Hence
Proposition~\ref{prop:exhaustion} rules out any further labels, and
Theorem~\ref{thm:generator-multiplicities}(i) yields the stated
decomposition of $H(N)$.
\end{proof}

\makeatletter
\renewcommand*{\toclevel@section}{0}
\makeatother
\appendix
\section{Calculations in types \texorpdfstring{$B$, $C$, and $D$}{B, C, and D}}
\label{app:classical-calculations}

We use the coordinates of Sections~\ref{sec:proof-type-b},
\ref{sec:proof-type-c}, and~\ref{sec:type-d}.

\subsection{Reflection coefficients and multiplicities}\label{sec:bc-coordinate-tools}

In types $B$ and $C$, the coordinates of $\rho+\mu$ are positive and
strictly decreasing, so $S_\mu$ determines $\mu$. We can therefore
compute the coefficient of $[\mu]$ in $\mathsf R[\nu]$ by determining
which reflections carry $S_\nu$ to $S_\mu$ after taking absolute values,
using the periods in \eqref{eq:classical-coordinate-periods}.

\begin{lem}\label{bc:lem:bc-root-calculus}
Suppose the root system has type $B$ or $C$.
\begin{enumerate}[beginpenalty=10000]
\item Suppose $S_\mu=E\cup\{z\}$ and $S_\nu=E\cup\{w\}$, where
$w>z>0$ and $w,z\notin E$. Put $d=(w-z)/2$, $m=(w+z)/2$, and
$\sigma=(-1)^{\#(E\cap(z,w))}$. Then
\[
\begin{aligned}
 r_{\mu,\nu}=\sigma\bigl(&\indic{m\in h_c\Z}-\indic{d\in h_c\Z}\\
 &+\indic{d\in E}(\indic{2d\in p'\Z}-\indic{m\in p'\Z})\\
 &+\indic{m\in E}(\indic{d\in p'\Z}-\indic{2m\in p'\Z})\bigr).
\end{aligned}
\]

\item Suppose $S_\mu\setminus S_\nu=\{z,w\}$ and
$S_\nu\setminus S_\mu=\{a,b\}$, with $z>w>0$, $a>b>0$, and
$a^2+b^2>z^2+w^2$. Put $E=S_\mu\cap S_\nu$ and
\[
 \sigma=(-1)^{\#(E\cap(\min(z,a),\max(z,a)))
              +\#(E\cap(\min(w,b),\max(w,b)))}.
\]
Then
\[
 r_{\mu,\nu}=\sigma
 \begin{cases}
 \indic{z-b\in p'\Z}-\indic{w-b\in p'\Z},&a+b=z+w,\\
 -\indic{b+z\in p'\Z}+\indic{b+w\in p'\Z},&a-b=z+w,\\
 \indic{b+z\in p'\Z}-\indic{b-w\in p'\Z},&a-b=z-w,\\
 0,&\text{otherwise}.
 \end{cases}
\]
Moreover, $r_{\mu,\nu}=0$ whenever $|S_\mu\setminus S_\nu|>2$.
\end{enumerate}
\end{lem}

\begin{proof}
\textup{(i)}
A reflection acting on a single coordinate must carry $w$ to either $z$
or $-z$, with wall parameters $m$ and $d$, respectively. Sorting the
absolute values introduces the sign $\sigma$, and the second image
requires an additional sign change, giving the first two terms of the
formula.

If the reflection acts on $w$ together with a coordinate of $E$, that
coordinate must reappear among the absolute values of the image pair. By
\eqref{eq:classical-coordinate-pairs}, the only possible coordinates in
$E$ are $d$ and $m$. Applying \eqref{eq:classical-coordinate-pairs} to
$(w,d)$ and $(w,m)$ with $r\in p'\Z$ gives the remaining two terms.
Each regular image contributes the determinant of the signed permutation
that carries it to the dominant chamber.

\smallskip
\noindent\textup{(ii)}
Since both $a$ and $b$ are removed, the reflection must act on the pair
$(a,b)$. When $a+b=z+w$, the first reflection in
\eqref{eq:classical-coordinate-pairs} sends $(a,b)$ to $(z,w)$ for
$r=z-b$ and to $(w,z)$ for $r=w-b$, giving the first case. For the
second reflection in \eqref{eq:classical-coordinate-pairs}, the two
image coordinates differ by $a-b$: if $a-b=z+w$, the images are $(z,-w)$
and $(w,-z)$; if $a-b=z-w$, they are $(z,w)$ and $(-w,-z)$. Sorting
with signs produces the second and third cases. The remaining
possibility $a+b=z-w$ is impossible since
\[
 a^2+b^2\le(a+b)^2=(z-w)^2<z^2+w^2.
\]
Finally, every reflection alters at most two coordinates, so
$r_{\mu,\nu}=0$ if $|S_\mu\setminus S_\nu|>2$.
\end{proof}

\begin{lem}\label{bc:lem:elementary-reflection-sums}
Suppose either $\mu=[a^2]$ with $2\le a\le p'-2$, or $\mu=[2^j]$ with
$2\le j\le\min(n,p'-2)$. Then $\mathsf R[\mu]=[0]$ under the following
conditions:
\[
\begin{array}{c|c|c}
 &\mu=[a^2]&\mu=[2^j]\\\hline
 B,\ 2\mid p
 &\tfrac p2\mid2n+a-2&2\mid j,\quad \tfrac p2\mid2n+2-j\\
 B,\ 2\nmid p
 &2\mid a,\quad p\mid2n+a-2&p\mid2n+2-j\\
 C,\ 2\mid p
 &2p\mid2n+a-1&2n+3-j\in p(2\Z+1)\\
 C,\ 2\nmid p
 &p\mid2n+a-1&2n+3-j\in p(2\Z+1)\\
 D&2n+a-3\in p(2\Z+1)
 &\substack{j<n,\ p\mid2n+1-j\\2p\mid2n+1-j\ \text{if }2\mid p}
\end{array}
\]
\end{lem}

\begin{proof}
We compute $\mathsf R[\mu]$ via Lemmas~\ref{bc:lem:bc-root-calculus}
and~\ref{lem:type-d-reflection-coefficients}. Set $b=\rho_1$, so that
$b=n-\tfrac12$, $n$, and $n-1$ in types $B$, $C$, and $D$, respectively.
In both families of weights,
\[
 S_\mu=(S_0\setminus\{u,u-1\})\cup\{w,w-1\},\qquad
 (u,w)=\begin{cases}(b,b+a),&\mu=[a^2],\\
 (b+2-j,b+2),&\mu=[2^j].\end{cases}
\]
Put $g=w-u$ and $M=w+u-1$. The hypotheses imply $g+1<p'$ and
$M\in p'\Z$. Since $S_\mu$ contains all coordinate-lattice points below
$u-1$, every newly inserted coordinate is at least $u-1$. In type $D$,
changing $0$ would therefore yield a new coordinate
$r\le w-(u-1)=g+1<p'$, which is impossible; hence $0$ is always
retained.

Suppose two absolute coordinates change from $A>C$ to $Z>T$. If
$A+C=Z+T$ or $A-C=Z+T$, the coefficient formulas require a multiple
of $p'$ among $A-T$ and
\[
 A-Z=\begin{cases}T-C,&A+C=Z+T,\\ T+C,&A-C=Z+T.\end{cases}
\]
In the first case $A>Z$ follows from the strict decrease in norm.
In both cases $0<A-Z<A-T\le g+1<p'$. Thus $A-C=Z-T$, and the norm
decrease gives $A>Z$ and $C>T\ge u-1$. The interval $(u,w-1)$ contains no coordinates of $S_\mu$ for $[a^2]$
and all coordinate-lattice points there for $[2^j]$. Thus $A-C=Z-T=1$.
For $0\le t\le g-2$, the possible replacements and their coefficients are
\[
\begin{array}{c|c|c|c}
 \mu&(A,C)&(Z,T)&\text{coefficient}\\\hline
 {[a^2]}&(w,w-1)&(u+t,u-1+t)&\indic{M+t\in p'\Z}-\indic{g-t\in p'\Z}\\
 {[2^j]}&(w-t,w-1-t)&(u,u-1)&\indic{M-t\in p'\Z}-\indic{g-t\in p'\Z}
\end{array}
\]
Since $g<p'$, only $t=0$ contributes, yielding coefficient $1$ at $[0]$.

Suppose next that only one absolute coordinate changes, and let $E$ be
the set of unchanged coordinates. The old and new coordinates differ by
at most $g+1<p'$, and their sum lies in $(M-p',M+p')$. Because $M$ is
the unique multiple of $p'$ in this interval, the only pairs that can
contribute are $(w,u-1)$ and $(w-1,u)$. Set $m=M/2$ and $d=(g\pm1)/2$.
Up to sign, the resulting coefficient is
\[
 \begin{cases}
 \indic{m\in h_c\Z}-\indic{m\in p'\Z}\indic{d\in E}-\indic{m\in E},&B,C,\\
 \indic{m\in p'\Z}\indic{d\in E}-\indic{m\in E},&D.
 \end{cases}
\]
If $m\in p'\Z$, then $m\ge p'>g+1$, so $d<u-1$ and $d\in E$.
Also $u<m<w-1$. For $[a^2]$ this gives $m\notin E$, and for $[2^j]$
it gives $m\in E$ exactly when $m$ belongs to the coordinate lattice.
With these observations, the parity conditions in the statement give
\[
 \begin{aligned}
 B,C:\quad&\indic{m\in h_c\Z}=\indic{m\in p'\Z}+\indic{m\in E},\\
 D:\quad&\indic{m\in p'\Z}=\indic{m\in E}.
 \end{aligned}
\]
Thus both single-coordinate coefficients vanish and $\mathsf R[\mu]=[0]$.
\end{proof}

\begin{prop}\label{bcd:prop:reflection-polynomials}
For each weight $\mu$ and parameter choice in the table below, there is
a unique $y\in X$ with $\mu_y=\mu$ and $n^J_{x,y}(z)=z$. Here
$r\in\Z_{\ge0}$, $T_4=\{\eta\in Q\cap P_+:0<\sum_i\eta_i\le4\}$,
weights with more than $n$ parts are omitted, and the ranks satisfy
$n\ge2,3,4$ in types $B$, $C$, and $D$, respectively.
\begingroup\small\setlength{\arraycolsep}{3pt}
\[
\begin{array}{cl|c|c|c|c|c}
 &\mu&\text{type}&p&\text{rank condition}&\text{restrictions}&T\\\hline
 \textup{(i)}&[(p'-1)^2]&B&p'&n=p'r+(p'+3)/2&p'\ge5\text{ odd}&\{[1^4]\}\\
 &&C&p'&n=p'r+p'/2+1&p'\ge4\text{ even}&T_4\\
 &&D&p'&n=p'r+2&p'\ge4,\ r\ge1&\{[1^4]\}\\\hline
 \textup{(ii)}&[4,2^{p'-3}]&B&2p'&n=p'r+(p'-3)/2&p'\ge5\text{ odd},\ r\ge1&\{[4]\}\\
 &&C&p'&n=p'r+p'-2&p'\ge4&T_4\\
 &&D&p'&n=p'r+p'/2-1&p'\ge4\text{ even},\ r\ge1&\{[4]\}\\\hline
 \textup{(iii)}&[2p'-2]&B&2p'&n=p'r+(p'+3)/2&p'\ge3\text{ odd}&\varnothing\\
 &&C&p'&n=p'r+1&p'\ge3\text{ odd},\ r\ge1&\varnothing\\\hline
 \textup{(iv)}&[2,1^{2p'-2}]&B&2p'&n=p'r+(p'-1)/2&p'\ge3\text{ odd},\ r\ge2&\{[2]\}\\
 &&D&p'&n=p'r+p'/2&p'\ge4\text{ even},\ r\ge2&\{[2]\}\\\hline
 \textup{(v)}&[2p'-1,1]&B&2p'&p'\mid2n-2&p'\ge3&\varnothing\\
 &&C&p'&p'\mid2n-1&p'\ge3\text{ odd}&\varnothing
\end{array}
\]
\endgroup
For type $D$ at $p=4$ in \textup{(i)} and~\textup{(ii)}, take
$T=\varnothing$; in \textup{(v)} at $p'=3$, take $T=\{[3,1],[2]\}$.
\end{prop}

\begin{proof}
Each polynomial $\widetilde Q(z)$ below has coefficient $z$ at $[0]$.
By Lemma~\ref{lem:reflection-coefficient-criterion}, it suffices to check
$\mathsf R\widetilde Q(1)\equiv\widetilde Q'(1)\pmod{\Z[T]}$, the
$\mathsf R$-stability of $\Z[T]$, and even length difference for each
term with coefficient $z^2$.

For \textup{(i)}--\textup{(iii)}, start with
$\widetilde Q(z)=[\mu]+z([0]+[\nu])$. Since $\mathsf R[0]=0$, its
remainder is $\mathsf R([\mu]+[\nu])-[0]-[\nu]$. We compute
\begin{equation}\label{eq:bcd-common-pairs}
\begin{array}{c|l|l}
 &\nu&\mathsf R\widetilde Q(1)-\widetilde Q'(1)\\\hline
 \textup{(i)}&[(p'-2)^2,1^2]&[[1^4]]+\indic{p'=4}[[2,1^2]]\\
 \textup{(ii)}&[2^{p'-1}]&[[4]]+\indic{p'=4}[[3,1]]\\
 \textup{(iii)}&[(p'-1)^2]&0
\end{array}
\end{equation}
Omit $[\nu]$ if $\nu$ has more than $n$ parts. This occurs only in
type $C$, where Lemma~\ref{bc:lem:bc-root-calculus} gives
$\mathsf R[\mu]=[0]+[[2,1^2]]$ for $(n,p)=(3,4)$ in \textup{(i)} and
$\mathsf R[\mu]=[0]+[[4]]$ for $n=p-2$, $p\ge5$ in \textup{(ii)}.
We may thus assume that $\nu$ has at most $n$ parts whenever we use $S_\nu$.

We use the same coordinate test throughout. Let $u$ be the largest
absolute value removed from the shifted set. If only one new value $z$
appears, then $z<u$ and $z\equiv\pm u\pmod{p'}$ by
\eqref{eq:classical-coordinate-periods} and \eqref{eq:classical-coordinate-pairs}.
If two new values $z>t$ appear, both are less than $u$, one equals
$|u-k|$ for $k\in p'\Z_{>0}$, and the other removed value belongs to
$\{z+t-u,u-z-t,u-z+t\}$. Lemmas~\ref{bc:lem:bc-root-calculus}
and~\ref{lem:type-d-reflection-coefficients} give the signed coefficients.

\smallskip
\noindent\emph{(i) $\mu=[(p'-1)^2]$.}
Put $c=\rho_1-1$. The coordinates common to $S_\mu$ and $S_\nu$ below
$c-2$ are $\rho_n,\ldots,c-3$. The remaining coordinates are
\[
\begin{array}{c|rrrr}
 \mu&c+p'&c+p'-1&c-1&c-2\\
 \nu&c+p'-1&c+p'-2&c&c-1
\end{array}
\]
For a change of two absolute values, $2c\in p'\Z$ and the gaps leave
$k=p',2c+p'$ and, for $\nu$ at $p'=4$, $k=2c$. At $k=2c+p'$, the two largest
coordinates contribute $[0]$ for $\mu$ and $[[1^4]]$ for $\nu$
(the latter changes just one absolute value if $p'=4$).
At $p'=4$ the additional wall $k=2c$ for $\nu$ contributes
$[[2,1^2]]$ from the pair $(c+2,c-1)$.

At $k=p'$, the larger removed coordinate is $c+p'$ for $\mu$ and
$c+p'-2$ for $\nu$. Write its partner as $|d|$, with $d>0$ for a
difference root and $d<0$ for a sum root. The gaps give
\[
 d=c-p'+j\ne0,\qquad
 \begin{cases}
 1\le j\le p'-2,&\mu,\\
 1\le j\le p'-3,&\nu,
 \end{cases}
\]
where $j=2$ is omitted for $\nu$ if $r=0$. For a common $d$, putting
$(c+p',c-2)$ or $(c+p'-2,c)$ first has even sorting sign in both
source tuples. Their images interchange $c$ and $c-2$, so the two
contributions cancel.

The unpaired term $j=p'-2$ for $\mu$ gives $+[\nu]$. When $r=0$, the
term $j=2$ for $\mu$ gives $-[[p'-2,2,1^2]]$ and is canceled by
$c+p'-2\mapsto c+2$ in $\nu$. The only remaining nonzero
single-coordinate contributions occur in type $D$ for even $p'$:
$c+p'\mapsto c$ in $\mu$ and $c+p'-2\mapsto c-2$ in $\nu$ give
$+[[p'-2]]$ and $-[[p'-2]]$.

\smallskip
\noindent\emph{(ii) $\mu=[4,2^{p'-3}]$.}
Put $v=\rho_1-p'+3$. The missing values below the largest coordinate are
\[
 \{v,v+1,v+p'-1,v+p'\}\quad\text{for }\mu,\qquad
 \{v-1,v\}\quad\text{for }\nu.
\]
Substitution in the coordinate formulas gives the following coefficients.
Here $m=p'$ in types $B,D$ when $r=1$, and $m=2p'-2$ otherwise.
\[
\begin{array}{c|rr}
 \eta&r_{\eta,\mu}&r_{\eta,\nu}\\\hline
 0&0&1\\
 \nu&1&0\\
 {[4]}&1&0\\
 {[3,1]}&\indic{p'=4}&0\\
 {[1^{p'-2}]}&\indic{\text{type }B\text{ or }D}&-\indic{\text{type }B\text{ or }D}\\
 {[1^m]}&-1&1
\end{array}
\]
In type $D$, removing $0$ would require two positive missing values
whose sum is present and one of which is divisible by $p'$. Only $v+1$
can be divisible by $p'$, for $\mu$ at $p'=4$. Its sum with any other
gap exceeds the largest coordinate, apart from $v+(v+1)=7$ at $r=1$,
which is itself missing. Thus $0$ stays in the shifted set. The last two rows of the table
cancel on addition, leaving $[0]+[\nu]+[[4]]+\indic{p'=4}[[3,1]]$.

\smallskip
\noindent\emph{The remainders in \textup{(i)} and \textup{(ii)}.}
When $T$ is a singleton, $\mathsf R$ annihilates its basis element. In type $C$, the convex hull bound
of Lemma~\ref{lem:root-decrease} shows that only $0$ can occur outside
$T_4$ in $\mathsf R[\xi]$ for $\xi\in T_4$.
By Lemma~\ref{bc:lem:bc-root-calculus}, this would require
\[
 p'\mid n,\quad p'\mid n-1,\quad p'\mid 2n+1,\quad\text{or}\quad
 2\mid p'\ \text{ and }\ n\equiv p'/2-1,p'/2-2\pmod{p'}.
\]
Neither rank condition satisfies any of these congruences. Hence
$\Z[T_4]$ is $\mathsf R$-stable.

In type $D$ at $p=4$, add $z[\xi]+z^2[\eta]$ to $\widetilde Q(z)$.
In each row below the remainder in \eqref{eq:bcd-common-pairs} is
$[\xi]+[\eta]$, and direct substitution gives $\mathsf R([\xi]+[\eta])=[\eta]$.
Thus the corrected polynomial satisfies \eqref{eq:reflection-polynomial-test}
with $T=\varnothing$. The last column gives the length difference for $[\eta]$.
\[
\begin{array}{c|c|c|c|c}
 &n&\xi&\eta&\text{length difference}\\\hline
 \textup{(i)}&4r+2&[2,1^2]&[1^4]&4r+2\\
 \textup{(ii)}&4r+1&[4]&[3,1]&4r
\end{array}
\]

\smallskip
\noindent\emph{(iii) $\mu=[2p'-2]$.}
Put $c=\rho_1-1$ and $a=c+2p'-1$. The two shifted sets agree below
$c$ and have top pairs $(a,c)$ and $(c+p',c+p'-1)$, respectively.
For a change of one absolute value, Lemma~\ref{bc:lem:bc-root-calculus}(i)
gives opposite contributions at $[p'-2]$ from $a\mapsto c+p'-1$ in
$\mu$ and $c+p'\mapsto c$ in $\nu$. Their coefficients are
$\indic{\text{type }B}$ and $-\indic{\text{type }B}$. All others vanish.

Suppose $(a,d)$ in $\mu$ is replaced by two new absolute values
$z>t>c$. Since $a-d>z-t$ and $0<a-z<a-t<2p'$, the two-coordinate
formula gives $k=p'$ and one new value is $a-p'=c+p'-1$.
For $d<c$, reflecting $(c+p',d)$ in $\nu$ at the same wall gives the
same weight with opposite sign, since the images interchange $c$ and $c+p'-1$.
This accounts for every pair involving a coordinate below $c$ in $\nu$,
since $(c+p'-1)-c<p'$.

For $d=c$ in $\mu$, the difference reflection gives $+[\nu]$, and
$|p'-c|\le c$ excludes the sum reflection. For the top pair in $\nu$,
the two new values $z>t$ are consecutive, with $c\le t<z\le c+p'-2$
and $p'\mid c+p'-1+z$. Thus $(z,t)=(c+1,c)$ gives $+[0]$, proving
$\mathsf R([\mu]+[\nu])=[\nu]+[0]$.

\smallskip
\noindent\emph{(iv) $\mu=[2,1^{2p'-2}]$.}
For this case and \textup{(v)}, take
\[
 \widetilde Q(z)=[\mu]+z([0]+[\alpha]+[\beta])+z^2[\gamma].
\]
Here $(\alpha,\beta,\gamma)=([2,1^{p'-2}],[1^{2p'}],[1^{p'}])$.
The coordinate formulas give
\[
\begin{aligned}
 \mathsf R[\mu]&=[\alpha]+[\beta]+[[2]],& \mathsf R[[2]]&=0,\\
 \mathsf R[\alpha]&=[\gamma]-[0],& \mathsf R[\beta]&=[\gamma]+[0],\\
 \mathsf R[\gamma]&=[0].
\end{aligned}
\]
Thus $\Z[T]$ is $\mathsf R$-stable for $T=\{[2]\}$, and
$\mathsf R\widetilde Q(1)-\widetilde Q'(1)=[[2]]$.
The length difference for $[\gamma]$ is $2p'(r-1)+2$.

\smallskip
\noindent\emph{(v) $\mu=[2p'-1,1]$.}
Take $(\alpha,\beta,\gamma)=([2p'-2,1^2],[p'^2],[p',p'-1,1])$.
Put $a=\rho_1$ and $E=\{\rho_n,\ldots,a-3\}$. We have $p'\mid 2a-1$,
and each shifted set consists of $E$ and three further coordinates:
\[
\begin{array}{c|rrr}
 \mu&a+2p'-1&a&a-2\\
 \alpha&a+2p'-2&a&a-1\\
 \beta&a+p'&a+p'-1&a-2\\
 \gamma&a+p'&a+p'-2&a-1
\end{array}
\]
For each $\xi=\mu,\alpha,\beta,\gamma$, the largest removed value $u$
belongs to the displayed triple. The new values must lie in
$[a-2,u)\setminus S_\xi$, since every smaller positive coordinate value
is already present. The difference roots at $k=p',2p'$ contribute
$[\alpha]+[\beta]+2[\gamma]$.

For the sum roots and the single-coordinate reflections, use the same
gaps. For instance, the sum reflection at $k=p'$ on the first two
coordinates for $\gamma$ gives $(2-a,-a,a-1)$. Sorting gives
$(a,a-1,a-2)$ with positive sign, hence $+[0]$. Adding the signed
coefficients for the four triples gives
\[
 \mathsf R\widetilde Q(1)-\widetilde Q'(1)=
 \begin{cases}
 0,&p'>3,\\
 2[[3,1]]-[[2]],&p'=3.
 \end{cases}
\]
At $p'=3$, the span of $[3,1]$ and $[2]$ is stable since
$\mathsf R[[3,1]]=[[2]]$ and $\mathsf R[[2]]=0$.
The triples for $\mu$ and $\gamma$ have the same sum and the same
residues modulo $p'$ up to permutation. Only the differences within
each triple contribute to \eqref{eq:label-length}. These are
$2p'-1,2p'+1,2$ for $\mu$ and $2,p'+1,p'-1$ for $\gamma$, giving
length difference $3-1=2$.

In every case Lemma~\ref{lem:reflection-coefficient-criterion} now gives
the unique $y\in X$ with $\mu_y=\mu$ and $n^J_{x,y}(z)=z$.
\end{proof}

\subsection{Springer representations and orbit degenerations}
\label{sec:classical-springer}
We group the coordinates of $\rho$ according to their residues up to
sign: $\rho_i$ and $\rho_j$ belong to the same block precisely when
\[
 \begin{cases}
 \rho_i\equiv\pm\rho_j\pmod{p/2},&\text{type }B,\ 2\mid p,\\
 \rho_i\equiv\pm\rho_j\pmod p,&\text{otherwise}.
 \end{cases}
\]
We choose the signs of the coordinate variables $z_j$ so that each
$A_{m_i-1}$-block acts by coordinate permutations.

\begin{prop}\label{prop:classical-springer-bipartition}
Each coordinate block determines a column of $\lambda^+$ and a column
of $\lambda^-$, with heights given by
\[
\begin{array}{c|cc}
 \text{block}&\lambda^+&\lambda^-\\ \hline
 A_{m_i-1}&\lceil m_i/2\rceil&\lfloor m_i/2\rfloor\\
 B_{c_0}\text{ or }C_{c_0}&0&c_0\\
 D_{c_0}&c_0&0
\end{array}
\]
In each partition, column heights are arranged in decreasing order and
zero columns are omitted; blocks with trivial Weyl group are included
with their full number of coordinates.
\begin{enumerate}[beginpenalty=10000]
\item In types $B$ and $C$, the bipartition $(\lambda^+,\lambda^-)$
labels $j_{W_I}^{W}(\operatorname{sgn})$.
\item In type $D$, we have $|\lambda^+|>|\lambda^-|$, and the unordered
pair $\{\lambda^+,\lambda^-\}$ labels $j_{W_I}^{W}(\operatorname{sgn})$.
\end{enumerate}
\end{prop}

\begin{proof}
We realize the induced representation inside the polynomial ring of $W$.
On each block, write $\Delta(z)=\prod_{j<k}(z_j-z_k)$ and
$z^2=(z_j^2)_j$. Let $f$ be the product of $\Delta(z)$ over the
$A$-blocks, $(\prod_j z_j)\Delta(z^2)$ over the $B$- and $C$-blocks, and
$\Delta(z^2)$ over the $D$-blocks. For every $v$ in the image of
$xW_Ix^{-1}=\operatorname{Stab}_{\widetilde W}(\rho)$ in $W$, we have
\[
 f\ne0,\qquad \deg f=a_I,\qquad v(f)=\det(v)f.
\]
Since this image is conjugate in $W$ to $W_{\mathrm{lin}}$,
Definition~\ref{def:truncated-induction} yields
$\C[W]f\cong j_{W_I}^{W}(\operatorname{sgn})$.

It remains to identify the bipartition labeling this module. On an
$A_{m_i-1}$-block, the exponents in the Vandermonde determinant
$\Delta(z)$ are $0,\ldots,m_i-1$; separating the even and odd exponents
produces columns of heights $\lceil m_i/2\rceil$ and
$\lfloor m_i/2\rfloor$, respectively. On a $B$- or $C$-block all
exponents are odd, while on a $D$-block all exponents are even. Hence
$f$ is a sum of Specht polynomials of shape $(\lambda^+,\lambda^-)$,
proving \textup{(i)}.

In type $D$, the coordinate $\rho_n=0$ lies in a $D$-block, so at least
one $D$-block is nonempty and
\[
 |\lambda^+|-|\lambda^-|
 =\sum_{D_c\text{-blocks}}c
  +\sum_i\bigl(\lceil m_i/2\rceil-\lfloor m_i/2\rfloor\bigr)>0.
\]
Because $\lambda^+\ne\lambda^-$, the $W(B_n)$-module labeled by
$(\lambda^+,\lambda^-)$ remains irreducible upon restriction to
$W(D_n)$, with label $\{\lambda^+,\lambda^-\}$.
\end{proof}

\begin{lem}\label{lem:classical-flag-source}
Let $P$ be the stabilizer of an isotropic flag whose successive
quotients have dimensions $m_i>0$. In its Levi subgroup $L$, take the
zero orbit in each $\mathrm{GL}_{m_i}$ factor and an orbit of partition
$\beta$ in the remaining classical factor $H$, and denote their product
by $\OO_L$. (In even orthogonal type, assume that $\beta$ has an odd
part.) If the partition $\lambda$ of $e$ satisfies
\begin{equation}\label{eq:classical-flag-rows}
 \lambda_k=\beta_k+2\#\{i:m_i\ge k\}\qquad(k\ge1),
\end{equation}
with parts extended by zero, then the generalized Springer map is an
isomorphism over the orbit of $e$.

Moreover, if $e\in\OO_{\mathbf c_0}$ and
$W_{\mathrm{lin}}=\prod_i S_{m_i}\times W'$ inside $W(L)$, then
$|\Omega|=1$ in the following cases:
\[
\begin{array}{c|c|c}
 H&W'&\beta\\\hline
 \mathrm{Sp}_{2c},\quad c\ge1&W(D_c)&(2,1^{2c-2})\\
 \mathrm{SO}_{2m+1},\quad m\ge2b,\ b\ge1
    &W(B_{m-b})\times W(B_b)&(2^{2b},1^{2m-4b+1})\\
 \mathrm{SO}_{2m},\quad m=2b+1,\ b\ge2
    &W(D_{b+1})\times W(D_b)&(3,2^{2b-2},1^3)
\end{array}
\]
Here $W(D_1)=1$, and the classical factors are taken up to central
isogeny.
\end{lem}

\begin{proof}
For each block size $a=m_i$, we have $\lambda_a-\lambda_{a+1}\ge2$, and
subtracting $2$ from the first $a$ parts of $\lambda$ removes that
block from \eqref{eq:classical-flag-rows}. By
\cite[Lemma~1.5.1]{namikawa2009}, each step has degree $1$ in any order;
the composite map is therefore birational, and hence an isomorphism over
the open orbit of $e$ by equivariance. In particular, the unique flag
over $e$ is fixed by $(G^\vee)^e$, and the dimension formula for
induction gives $\dim L-\dim\OO_L=\dim(G^\vee)^e$.

We now determine which Springer pairs on $L$ arise from
$\operatorname{Ind}_{W_{\mathrm{lin}}}^{W(L)}(\operatorname{sgn})$. On each general
linear factor, the sign character corresponds to the zero orbit. For
$H=\mathrm{Sp}_{2c}$, the two extensions of $\operatorname{sgn}_{W(D_c)}$ to $W(B_c)$
are $\operatorname{sgn}_{W(B_c)}$ and the inflation of
$\operatorname{sgn}_{S_c}$, whose
Springer pairs carry the trivial local system on the zero orbit and on
the orbit of $\beta=(2,1^{2c-2})$, respectively.

For the orthogonal factors, put $\nu_j=(2^j,1^{m-2j})$. Writing
$S^\nu$ for the Specht module of shape $\nu$, Pieri's formula gives
\[
 \Ind_{S_{m-b}\times S_b}^{S_m}
   (\operatorname{sgn}_{S_{m-b}}\boxtimes\operatorname{sgn}_{S_b})
 \cong\bigoplus_{j=0}^b S^{\nu_j}.
\]
In odd orthogonal type, $\Ind_{W'}^{W(B_m)}\one$ is the inflated
permutation representation on $b$-subsets. Twisting by $\operatorname{sgn}_{W(B_m)}$
and using the displayed decomposition gives the labels
$(\varnothing,\nu_j)$, each once, for $\Ind_{W'}^{W(B_m)}\operatorname{sgn}_{W'}$.

In even orthogonal type, a sign change in the first block normalizes
$W'$ and preserves $\operatorname{sgn}_{W'}$. Thus Mackey's formula gives
\[
 \operatorname{Res}^{W(B_m)}_{W(D_m)}
 \Ind_{W'}^{W(B_m)}\operatorname{sgn}_{W'}
 \cong\bigl(\Ind_{W'}^{W(D_m)}\operatorname{sgn}_{W'}\bigr)^{\oplus2}.
\]
For $a=b+1,b$, the two extensions of $\operatorname{sgn}_{W(D_a)}$ to $W(B_a)$ have
labels $((1^a),\varnothing)$ and $(\varnothing,(1^a))$. Inducing the
columns in the same component gives the shapes $\nu_j$ by Pieri's
formula. Columns in opposite components give $((1^{b+1}),(1^b))$ and
its interchange. Each pair of interchanged labels restricts to the
same irreducible $W(D_m)$-module. Hence $\Ind_{W'}^{W(D_m)}\operatorname{sgn}_{W'}$
has labels $\{\varnothing,\nu_j\}$ $(0\le j\le b)$ and
$\{(1^{b+1}),(1^b)\}$, each once.

By \cite[Sections~5.2 and~7.2--7.3]{juteau2021}, all of these Springer
pairs have trivial local systems. In odd orthogonal type,
$(\varnothing,\nu_j)$ corresponds to the orbit of partition
$(2^{2j},1^{2m-4j+1})$. In even orthogonal type, $\{\varnothing,\nu_0\}$
corresponds to the zero orbit, $\{\varnothing,\nu_j\}$ ($j\ge1$) to
$(3,2^{2j-2},1^{2m-4j+1})$, and $\{(1^{b+1}),(1^b)\}$ to $(2^{2b},1^2)$.
In both orthogonal cases, the partition for $j=b$ equals $\beta$ and
strictly dominates every other partition on the list. Consequently, the
Springer pair on $\OO_L$ occurs with multiplicity $1$ and trivial local
system, and Corollary~\ref{cor:induced-source-projector}(ii) yields
$|\Omega|=1$.
\end{proof}
For integers $a>b\ge0$ with $a\equiv b\pmod2$, define
\[
 \mathsf U(a,b)=
 \begin{cases}
 (a-1,b+1),&a-b=2,\\
 (a-2,b+2),&a-b\ge4.
 \end{cases}
\]
After applying this replacement to the indicated rows of a partition, we
omit zero parts and arrange the remaining parts in decreasing order.

\begin{lem}\label{bc:lem:global-capacity-partition-boundaries}
In \textup{(i)}--\textup{(iii)}, every even part (in the orthogonal
case) or odd part (in the symplectic case) preceding the modified rows
is assumed to have even multiplicity. Any resulting very even
orthogonal partition corresponds to two distinct special orthogonal
orbits.
\begin{enumerate}[beginpenalty=10000]
\item For an orthogonal partition whose parts are all odd, the
codimension-two degenerations are
\[
 (a,b)\longmapsto\mathsf U(a,b),\qquad
 a\longmapsto(a-2,1,1),
\]
where $(a,b)$ is a pair of adjacent unequal rows in the first
replacement and $a\ge3$ is the final row in the second.

\item For a symplectic partition whose parts are all even, the
codimension-two degenerations are
\[
 (a,b)\longmapsto\mathsf U(a,b),
\]
where $(a,b)$ is either a pair of adjacent unequal rows or the final
row paired with $b=0$.

\item Let $\lambda=(a+1,a^{2r},b_1,\ldots,b_t)$ be a symplectic
partition with $r\ge1$, $a\in2\Z+1$, and $b_i\in2\Z$ satisfying
$b_i<a$. Its codimension-two degenerations are obtained either by
applying $\mathsf U$ to a pair of adjacent unequal even rows among
$b_1,\ldots,b_t$ (or to $(b_t,0)$ when $t\ge1$), or via
\[
 (a,a,b)\longmapsto(a-1,a-1,b+2)\qquad (a-b\ge3),
\]
where $a,a$ are the last two odd rows and $b$ is the immediately
following even row (with $b=0$ if $t=0$).

\item For $p\ge2$, $h\ge0$, and $0\le s<p$, let $\lambda$ be given by
the partition formula in Proposition~\ref{prop:type-c-source-geometry}.
The number of codimension-two orbits in the orbit closure of $\lambda$
is
\[
 \indic{h\ge1,\,2s<p-2}+\indic{1\le s\le p-2}+\indic{2s>p}.
\]

\item The transverse slices to the degenerations in
\textup{(i)}--\textup{(iv)} are normal surfaces.
\end{enumerate}
\end{lem}

\begin{proof}
\textup{(i)--(iii)}
Cancel the common rows above the first change and, in the cases involving
$b$, the first $b$ columns \cite[Proposition~3.2]{kraft1982}.
Put $d=a-b$. The last column gives the case labels from Table~I
in Kraft and Procesi's paper \cite[Section~3.4]{kraft1982}.
\[
\begin{array}{l@{\qquad}l@{\qquad}c}
 \text{Original replacement} & \text{Reduced degeneration} & \text{Case in Table I}\\ \hline
 (a,b)\longmapsto\mathsf U(a,b),\ d=2
   & (2)\longmapsto(1^2) & \textup{(a)}\\
 (a,b)\longmapsto\mathsf U(a,b),\ d\ge4
   & (d)\longmapsto(d-2,2) & \textup{(b)}\\
 a\longmapsto(a-2,1^2)
   & (a)\longmapsto(a-2,1^2) & \textup{(c)}\\
 (a,a,b)\longmapsto(a-1,a-1,b+2)
   & (d^2)\longmapsto((d-1)^2,2) & \textup{(d)}
\end{array}
\]
The remaining codimension-two case~\textup{(e)} requires two equal
even rows in the reduced orthogonal partition.
In~\textup{(i)} and~\textup{(ii)} every row of an orthogonal reduction is
odd. In~\textup{(iii)} case~\textup{(e)} would require two equal odd
rows below the rows of length~$a$.

\smallskip
\noindent\textup{(iv)}
Write $R$ for the number of codimension-two orbits.
If $2s\ge p$, the part $p-1$ prevents any change to the $2h$ rows
of length $p$. Cancel these rows and, for even $p$, the first column.
The remaining even parts are
\[
 (a,b)=
 \begin{cases}
 (p-2,2s-p),&2\mid p,\\
 (p-1,2s-p+1),&2\nmid p.
 \end{cases}
\]
Applying \textup{(ii)} to $(a,b)$ and $(b,0)$ gives
\[
 R=\indic{a>b}+\indic{b>0}
  =\indic{s\le p-2}+\indic{2s>p}.
\]
If $2s<p$, the partition is $(p^{2h},b)$ with $b=2s+\indic{2\mid p}$.
A change confined to $b$ exists exactly when $s\ge1$, by
\textup{(i)} and~\textup{(ii)}. The only possible change involving $p$
is $(p,p,b)\longmapsto(p-1,p-1,b+2)$, by case~\textup{(d)}. Thus
\[
 R=\indic{s\ge1}+\indic{h\ge1,\,p-b\ge3}
  =\indic{s\ge1}+\indic{h\ge1,\,2s<p-2}.
\]

\smallskip
\noindent\textup{(v)}
The four reduced slices are normal surfaces
\cite[Section~14.2 and Proposition~15.4(b)]{kraft1982}.
Row and column cancellation preserves the transverse singularity up to
smooth equivalence \cite[Theorem~12.3]{kraft1982}.
\end{proof}

\subsection{Centralizer representations and their labels}
\label{sec:classical-centralizers}\label{sec:classical-source-labels}
\begin{lem}\label{bc:lem:bc-adjacent-row-centralizer}
Let $(e,h,f)$ be an $\mathfrak{sl}_2$-triple, and decompose the defining
representation of an orthogonal or symplectic cover of $G^\vee$ as
$V=\bigoplus_{r\ge1}R_r\otimes M_r$. As a representation of the reductive
centralizer of $(e,h,f)$ in that cover,
\[
 \gdual^e(1)\cong\bigoplus_{r\ge1}M_r\otimes M_{r+1}.
\]
\end{lem}

\begin{proof}
We have $\gdual^e(1)\cong\Hom_{\mathfrak{sl}_2}(R_2,\gdual)$.
In the orthogonal case $\gdual\cong\bigwedge^2 V$, and in the symplectic
case $\gdual\cong\operatorname{Sym}^2V$. In either square each pair
$r<s$ gives one summand
$(R_r\otimes R_s)\otimes(M_r\otimes M_s)$. The irreducible
summands of $R_r\otimes R_s$ have dimensions $s-r+1,s-r+3,\ldots,r+s-1$,
each with multiplicity one. Thus $R_2$ occurs precisely for $s=r+1$,
with multiplicity space $M_r\otimes M_{r+1}$. The square of each
individual $R_r\otimes M_r$ has only even $h$-weights. A scalar $-1$
acts by $-1$ on both $M_r$ and $M_{r+1}$, hence trivially on their
tensor product.
\end{proof}

For an orthogonal decomposition of $\C^3$, let $K\subseteq\mathrm{SO}_3$
be the subgroup preserving each summand. The possibilities for $K$ and
an irreducible summand $U$ of $\C^3$ are
\begin{equation}\label{eq:three-space-stabilizers}
 \begin{array}{c|c|c}
 \text{summand dimensions}&K&U\\\hline
 1+1+1&(\Z/2\Z)^2&\text{any nontrivial character}\\
 2+1&\mathrm O_2&\operatorname{Std},\ \det\\
 3&\mathrm{SO}_3&\C^3
 \end{array}
\end{equation}

\begin{lem}\label{lem:symplectic-vacuum-factor}\label{lem:small-projective-factor}
Suppose $|\Omega|=1$ and $F=\mathrm{Sp}(E)\times K$
with $E\ne0$, and let $\widetilde K$ be the inverse
image of $K$ in $\widetilde F$. Write
$R_\chi(K)=K_0(\operatorname{Rep}_\chi(\widetilde K))$.
\begin{enumerate}[beginpenalty=10000]
\item There is an irreducible $\rho_x\in\operatorname{Rep}_\chi(\widetilde K)$ such that
\[
 V_x=\one\otimes\rho_x,\qquad
 R_\chi(K)=R(K)\cdot[\rho_x].
\]
\item Suppose $\widetilde F\to F$ is nonsplit and $(K,U)$
is one of the pairs in \eqref{eq:three-space-stabilizers}. Then
$\dim\Hom_{\widetilde K}(U\otimes\rho_x,\rho_x)=1$.
\item In the nonsplit cases of \textup{(ii)}, we have
$\eta\otimes V_x\cong V_x$ for every algebraic character $\eta$ of $F$.
\end{enumerate}
\end{lem}

\begin{proof}
\textup{(i)}
Since the unique lift of $\mathrm{Sp}(E)$ commutes with
$\widetilde K$, we may write
$V_x=V_\lambda\otimes\rho_x$ for irreducible representations
$V_\lambda$ of $\mathrm{Sp}(E)$ and
$\rho_x\in\operatorname{Rep}_\chi(\widetilde K)$. Because
$\one\otimes\rho_x$ has the same central character as $V_x$, the
divisibility in Proposition~\ref{prop:vacuum-simplicity}(i) gives
\[
 \dim V_\lambda\dim\rho_x\mid\dim\rho_x
 \quad\Longrightarrow\quad V_\lambda=\one.
\]
For $W\in\operatorname{Rep}(F)$, the restriction of $V_x\otimes W$ to
$\widetilde K$ is $\rho_x\otimes W|_K$. Every representation of
$\widetilde K$ with central character $\chi$ extends to $\widetilde F$
by letting $\mathrm{Sp}(E)$ act trivially. The surjection in
Proposition~\ref{prop:vacuum-simplicity}(i) therefore gives
$R_\chi(K)=R(K)\cdot[\rho_x]$.

\smallskip
\noindent\textup{(ii)}
For the nontrivial multiplier of $(\Z/2\Z)^2$, there is a unique
irreducible projective representation $\rho_x$, satisfying
\[
 \dim\rho_x=2,\qquad \eta\otimes\rho_x\cong\rho_x
 \quad\bigl(\eta\in\Hom((\Z/2\Z)^2,\mathbb G_m)\bigr).
\]

For $\mathrm{O}_2=\mathbb G_m\rtimes(\Z/2\Z)$, let $R(t)$ lift
$t\in\mathbb G_m$ and let $T$ lift the nontrivial element of $\Z/2\Z$.
After rescaling $T$, we have
\[
 T^2=1,\qquad TR(t)T^{-1}=t^jR(t^{-1})
\]
for some $j\in\Z$. Changing the lift $R$ alters $j$ by an even integer,
so the extension $\widetilde K\to\mathrm{O}_2$ is
nonsplit precisely when $j$ is odd. In that case, the irreducible
projective representations $\rho_{k+1/2}$ ($k\ge0$) have torus weights
$-j/2\pm(k+1/2)$ and satisfy
$\det\otimes\rho_{k+1/2}\cong\rho_{k+1/2}$. Writing
$\rho_x=\rho_{k+1/2}$, part~\textup{(i)} implies that the character of
$\rho_x$ on the lifted torus divides that of $\rho_{1/2}$ in
$\Z[t^{\pm1}]$. Up to monomial factors, this says
$(1+t^{2k+1})\mid(1+t)$, forcing $k=0$. Comparing torus weights then
gives $\operatorname{Std}\otimes\rho_{1/2}\cong\rho_{3/2}\oplus\rho_{1/2}$.
Thus tensoring $\rho_x$ with either $\det$ or $\operatorname{Std}$
contains $\rho_x$ with multiplicity $1$.

Finally, for $\mathrm{SO}_3$, the irreducible representations of its
cover $\mathrm{SL}_2$ with nontrivial central character are $R_{2j+2}$
($j\ge0$). Proposition~\ref{prop:vacuum-simplicity}(i) yields
\[
 \dim\rho_x\mid2
 \quad\Longrightarrow\quad
 \rho_x\cong R_2,\qquad
 \C^3\otimes R_2\cong R_2\oplus R_4.
\]

\smallskip
\noindent\textup{(iii)}
Neither $\mathrm{Sp}(E)$ nor $\mathrm{SO}_3$ has a nontrivial algebraic
character, and $\Hom(\mathrm{O}_2,\mathbb G_m)=\{1,\det\}$. The claim
therefore follows from \textup{(i)} and the character twists in
\textup{(ii)}.
\end{proof}

Let $\widehat G^\vee\to G^\vee$ denote the cover
$\mathrm{Spin}_{2n+1}\to\mathrm{SO}_{2n+1}$ (type $B$, $2\nmid p$),
$\mathrm{Sp}_{2n}\to\mathrm{PSp}_{2n}$ (type $B$, $2\mid p$), the
identity map $\mathrm{SO}_{2n+1}\to\mathrm{SO}_{2n+1}$ (type $C$,
$2\mid p$), or $\mathrm{SO}_{2n}\to\mathrm{PSO}_{2n}$ (type $D$), and
let $\widehat F$ be the inverse image of $F$ in $\widehat G^\vee$. Since
$\widehat F$ acts on $\Dalg_e$ through $F$, passing to the cover
produces the same simple right $\Dalg_e$-modules. On finite weights, the
corresponding extended affine groups are
$W\ltimes\widetilde T_{(p/2)\Z^n}$ in type $B$ with $2\mid p$ and
$W\ltimes\widetilde T_{p\Z^n}$ in type $D$. Write $\cH_{\mathrm{ext}}$
for the Hecke algebra of the extended affine Weyl group of the chosen
cover; we use the Hecke and asymptotic bases across all components of
the affine flag variety. For $y\in X\cap\mathbf c_0$ and an element
$\tau$ of length zero satisfying $\tau\mathcal S_I\tau^{-1}=\mathcal S_I$,
let $V_{y\tau}$ denote the multiplicity space of the object labeled by
$y\tau$ in the coherent realization for the chosen cover. When
$|\Omega|=1$, the central extension of $\widehat F$ is
$\widehat F\times_F\widetilde F$ with central character $\chi$; for
$\tau=1$, we view $V_y$ as a representation via the projection
$\widehat F\times_F\widetilde F\to\widetilde F$.

\begin{lem}\label{lem:length-zero-corner}
Suppose $|\Omega|=1$, and let $\tau$ belong to the extended affine Weyl
group of the chosen cover with $\ell(\tau)=0$ and
$\tau\mathcal S_I\tau^{-1}=\mathcal S_I$. Then for every
$y\in X\cap\mathbf c_0$,
\[
 V_{y\tau}\cong V_y\otimes L_\tau,
\]
where $L_\tau$ is a one-dimensional $\widehat F$-representation whose
restriction to $\ker(\widehat F\to F)$ is trivial if $\tau\in\widehat W$
and nontrivial otherwise.
\end{lem}

\begin{proof}
Since $\tau$ normalizes $\mathcal S_I$, we have
$\mathcal S_I\subseteq\mathcal L(w_I\tau)\cap\mathcal L(w_I\tau^{-1})$.
Moreover, $\ell(\tau)=0$ implies
$\underline H_w\underline H_\tau=\underline H_{w\tau}$ for all
$w\in\widehat W$. The identities of Section~\ref{sec:hecke-parabolic}
therefore yield
\[
 \begin{aligned}
 \underline H_{w_I\tau}\underline H_{w_I\tau^{-1}}
 &=\underline H_{w_I\tau^{-1}}\underline H_{w_I\tau}
 =P_I(z)\underline H_{w_I},\\
 \underline H_y\underline H_{w_I\tau}
 &=P_I(z)\underline H_{y\tau}.
 \end{aligned}
\]
Extracting the coefficient of $z^{a_I}$ gives
\[
 t_{w_I\tau}t_{w_I\tau^{-1}}=t_{w_I}
 =t_{w_I\tau^{-1}}t_{w_I\tau},\qquad
 t_y t_{w_I\tau}=t_{y\tau}.
\]
Let $L_\tau$ and $L_{\tau^{-1}}$ be the irreducible representations
corresponding to $t_{w_I\tau}$ and $t_{w_I\tau^{-1}}$, respectively. The
first identity gives $L_\tau\otimes L_{\tau^{-1}}\cong\one$ in
$\operatorname{Rep}(\widehat F)$, so $L_\tau$ is one-dimensional, and
the second gives $V_{y\tau}\cong V_y\otimes L_\tau$. Under the coherent
realization, the component $\tau\widehat W$ of the affine flag variety
determines the character of $\ker(\widehat F\to F)$ on $L_\tau$, which
is trivial if and only if $\tau\in\widehat W$.
\end{proof}

\begin{lem}\label{bc:lem:global-capacity-central-length}
Assume $2\mid p$ in types $B$ and $C$, and let $V$ be the defining
representation of the cover $\mathrm{Sp}_{2n}$, $\mathrm{SO}_{2n+1}$,
or $\mathrm{SO}_{2n}$ in types $B_n$, $C_n$, and $D_n$, respectively.
If $\IC_y^0$ occurs in the $j$th graded piece of the centered monodromy
filtration on $\IC_u^0\star Z_{V}\star\Delta_{\tau^{-1}}^0$ with
$\ell(\tau)=0$, then
\[
 \ell(y)+|j|\le\ell(u)+\ell_V,\qquad
 \ell_V=\begin{cases}2n-1,&B_n,\\2n,&C_n,\\2n-2,&D_n.\end{cases}
\]
\end{lem}

\begin{proof}
Filter the extended affine Hecke algebra by length and degree: for
$M\ge0$, set
\[
 \begin{aligned}
 F_M\cH_{\mathrm{ext}}
 &=\operatorname{span}_{\Z}\{z^rH_w:|r|+\ell(w)\le M\}\\
 &=\operatorname{span}_{\Z}\{z^r\underline H_w:|r|+\ell(w)\le M\},
 \end{aligned}
\]
where $w$ ranges over the extended affine Weyl group. Equality of the
two spans follows from Definition~\ref{def:standard-kl} and
$\deg_z h_{u,w}=\ell(w)-\ell(u)$ for $u\le w$. Using
$H_s^2=(z^{-1}-z)H_s+1$ ($s\in\mathcal S$), induction on $\ell(w)$ shows
that $F_M\cH_{\mathrm{ext}}\cdot F_N\cH_{\mathrm{ext}}\subseteq F_{M+N}\cH_{\mathrm{ext}}$.

Let $\Theta_\eta$ be the Wakimoto element indexed by a weight $\eta$ of
the chosen cover, adopting the negative alcove convention of
\cite[Section~3.2]{arkhipov2009} as in
Proposition~\ref{prop:coherent-equivalences}. In the dual root datum we
have $\sum_{\alpha>0}|\langle\alpha,e_i\rangle|=\ell_V$, so
$\Theta_{\pm e_i}\in F_{\ell_V}\cH_{\mathrm{ext}}$ by
\cite[Corollary~4.1.1]{gortz2006}. Consequently,
\cite[Section~3.5 and Theorem~4]{arkhipov2009} yields
\[
 [Z_{V}]
 =\sum_{i=1}^n(\Theta_{e_i}+\Theta_{-e_i})
  +\begin{cases}1,&C_n,\\0,&B_n,D_n\end{cases}
 \in F_{\ell_V}\cH_{\mathrm{ext}}.
\]
Because $\ell(\tau)=0$, multiplication by $\underline H_{\tau^{-1}}$
preserves $F_\bullet\cH_{\mathrm{ext}}$, whence
\[
 [\IC_u^0\star Z_{V}\star\Delta_{\tau^{-1}}^0]
 \in F_{\ell(u)+\ell_V}\cH_{\mathrm{ext}}.
\]

Recall now that the monodromy filtration is centered at $0$
\cite[Sections~2.1.3--2.2.3 and Proposition~6]{gaitsgory2001}, with
$j$th graded piece pure of weight $j$
\cite[Theorem~5.1.2]{beilinson1993}; both properties are preserved by
convolution with $\Delta_{\tau^{-1}}^0$. Let $n_{y,j,\alpha}$ be the
multiplicity of the Frobenius eigenvalue $\alpha$ on the multiplicity
space of $\IC_y^0$ in the $j$th graded piece. Since purity separates
distinct weights, taking traces of the $m$th power of Frobenius in the
filtration bound above shows that
\[
 \ell(y)+|j|>\ell(u)+\ell_V
 \;\Longrightarrow\;
 \sum_\alpha n_{y,j,\alpha}\alpha^m=0\quad(m\ge1)
 \;\Longrightarrow\;
 n_{y,j,\alpha}=0\quad\text{for all }\alpha,
\]
where the final implication follows from the nonvanishing of the
Vandermonde determinant.
\end{proof}

\begin{lem}\label{lem:classical-source-column}
Assume $|\Omega|=1$. For parts \textup{(i)} and \textup{(ii)}, assume
further that $V_x$ is trivial on the symplectic factor and, in types
$B$ and $D$, that $\eta\otimes V_x\cong V_x$ for every algebraic
character $\eta$ of $F$. Let $M_j$ be the multiplicity space of the
Jordan blocks of size $j$, and write $n=jh+s$ in types $B$ and $C$, and
$n-1=jh+s$ in type $D$, under the conditions below:
\[
 \begin{array}{c|c|l}
 \text{type}&j&\text{condition}\\\hline
 B_n&p/2&p\ge6,\ p\equiv2\pmod4,\ h\ge2,\ 0\le s\le(p-2)/4\\
 C_n&p&2\mid p,\ h\ge1,\ 0\le s<p\\
 D_n&p&2\mid p,\ h\ge2,\ 0\le s<p/2
 \end{array}
\]
\begin{enumerate}[beginpenalty=10000]
\item There is a unique $y_A\in X\cap\mathbf c_0$ such that
$V_{y_A}\cong M_j\otimes V_x$.
\item We have $\mu_{y_A}=[1^j]$ and $\ell(y_A)-\ell(x)=\ell_V-j+1$,
with $\ell_V$ as in Lemma~\ref{bc:lem:global-capacity-central-length}.
\item The hypotheses on $V_x$ hold whenever $F=\mathrm{Sp}(M_j)\times K$,
$(K,U)$ is listed in \eqref{eq:three-space-stabilizers}, and
$\widetilde F\to F$ is nonsplit. If in addition
$\gdual^e(1)=M_j\otimes(\one^{\oplus d}\oplus U)$, then $m_{y_A}=d+1$.
\end{enumerate}
\end{lem}

\begin{proof}
\textup{(i)}
Because $M_j$ is the defining representation of the symplectic factor
and $V_x$ is trivial on that factor, $M_j\otimes V_x$ is irreducible.
Existence and uniqueness of $y_A\in X\cap\mathbf c_0$ therefore follow
from Proposition~\ref{prop:cell-multiplicity-basis}(iii).

\smallskip
\noindent\textup{(ii)}
We first establish the upper bound on $\ell(y_A)-\ell(x)$ via the
monodromy filtration on the defining representation $V$. Set
\[
 \tau(u)=
 \begin{cases}
 [p/2-u_1,u_2,\ldots,u_n],&B_n,\\
 u,&C_n,\\
 [p-u_1,u_2,\ldots,u_{n-1},-u_n],&D_n.
 \end{cases}
\]
Then $\ell(\tau)=0$, $\tau^2=1$, $\tau(\bar\Lambda)=\bar\Lambda$, and
$\tau\mathcal S_I\tau^{-1}=\mathcal S_I$. In types $B$ and $D$, the
subgroup of $\widehat F$ acting trivially on the unique largest Jordan
block provides a section of $\widehat F\to F$. By
Lemma~\ref{lem:length-zero-corner}, $V\otimes L_{\tau^{-1}}$ descends
to $F$ and differs from $V|_F$ by an algebraic character $\eta$
satisfying $\eta\otimes V_x\cong V_x$.

By Proposition~\ref{prop:coherent-convolution}(iii), monodromy acts via
$e$. On the summand $R_r\otimes M_r$ of $V$, the centered monodromy
filtration gives
\[
 \operatorname{gr}_k(R_r\otimes M_r)
 \cong
 \begin{cases}
 M_r,&k\in\{1-r,3-r,\ldots,r-1\},\\
 0,&\text{otherwise}.
 \end{cases}
\]
Every other Jordan block size in $V$ has parity opposite to $j$ in
types $B$ and $D$, and is strictly less than $p$ in type $C$. Hence
\[
 \operatorname{gr}_{\pm(j-1)}V\cong M_j.
\]
Combining Proposition~\ref{prop:canonical-orbit-grading} with
Lemma~\ref{bc:lem:global-capacity-central-length} therefore yields
\[
 \ell(y_A)-\ell(x)\le\ell_V-j+1.
\]

For the reverse inequality, put $w_A=(xw_I)^{-1}y_A$. As in the proof
of Proposition~\ref{prop:vacuum-simplicity}(i), we have
\[
 \begin{gathered}
 t_{w_A}\in t_{w_I}\cJ_{\mathbf c_0}t_{w_I},\qquad
 \ell(w_A)-a_I=\ell(y_A)-\ell(x),\\
 t_xt_{w_A}=t_{y_A}+\sum_{v<y_A}b_vt_v,
 \qquad b_v\in\Z_{\ge0}.
 \end{gathered}
\]
Because $V_{y_A}$ occurs in the tensor product corresponding to
$t_xt_{w_A}$ and the symplectic factor acts trivially on $V_x$ but
nontrivially on $V_{y_A}$, it must act nontrivially on the
representation corresponding to $t_{w_A}$. If some simple reflection
$s_i$ did not appear in a reduced expression for $w_A$, then
\[
 w_A\in W_{\{0,\ldots,n\}\setminus\{i\}},\qquad
 t_{w_A}^{\,r}\in
 \bigoplus_{w\in\mathbf c_0\cap W_{\{0,\ldots,n\}\setminus\{i\}}}\Z t_w
 \quad(r\ge1).
\]
This is impossible, as the right-hand side has finite rank whereas
tensor powers of a nontrivial symplectic representation have unbounded
highest weights. Thus every simple reflection occurs in a reduced
expression for $w_A$.

Let $z_*=\prod_{i\in\{0,\ldots,n\}\setminus I}s_i$, and let $w_*$ be
the longest element of $W_Iz_*W_I$. Since the nodes outside $I$ are
pairwise nonadjacent, the reflections in $z_*$ commute pairwise; because
every simple reflection appears in a reduced expression for $w_A$, the
product $z_*$ occurs as a subword of that expression. Maximality of
$w_A$ in $W_Iw_AW_I$ then gives $w_*\le w_A$. Set
\[
 a_*=\max\{\ell(w):w\in W_I\cap z_*W_Iz_*^{-1}\}.
\]
Since $W_I=\operatorname{Stab}_{\widetilde W}(\bar\Lambda)$, we have
\[
 W_I\cap z_*W_Iz_*^{-1}=\operatorname{Stab}_{W_I}(z_*\bar\Lambda).
\]
We compute this stabilizer on each block of equal coordinates in
$\bar\Lambda$. In type $B$, the block values are
$\tfrac12,\tfrac32,\ldots,p/4$, with the block at $p/4$ having root
system $D_c$, where $c$ is the size of the block. In types $C$ and $D$,
the values are $0,1,\ldots,p/2$. A block of size $c$ with value $0$ or $p/2$
has root system $C_c$ in type $C$ and $D_c$ in type $D$.
Each of the remaining blocks of size $c$ has root system $A_{c-1}$. On an $A_{c-1}$-block,
the coordinates of $z_*\bar\Lambda-\bar\Lambda$ are $[1,0^{c-2},-1]$;
on a $C_c$- or $D_c$-block, a single coordinate shifts by $\pm1$. This
yields the stabilizers below, where the last column records the
resulting decrease in the number of positive roots on each block:
\[
 \begin{array}{c|c|c}
 \text{block}&\operatorname{Stab}(z_*\bar\Lambda)&\text{decrease}\\\hline
 A_{c-1}\ (c\ge2)&S_{c-2}&2c-3\\
 C_c\ (c\ge1)&W(C_{c-1})&2c-1\\
 D_c\ (c\ge2)&W(D_{c-1})&2c-2
 \end{array}
\]
The parameter hypotheses give the indicated block sizes, with
$W(C_0)=W(D_1)=\{1\}$. Write $N_A,N_C,N_D$ for the numbers of blocks
of each type. Their sizes sum to $n$, so $|I|=n-N_A$ and
$\ell(z_*)=n+1-|I|=1+N_A$. Summing the last column gives
$a_I-a_*=2n-3N_A-N_C-2N_D$. Since $z_*\in{}^I\widehat W^I$, we obtain
\[
\begin{array}{c|c|c}
 & (N_A,N_C,N_D)&\ell(w_*)-a_I=(a_I-a_*)+\ell(z_*)\\\hline
 B_n&((p-2)/4,0,1)&2n-p/2\\
 C_n&(p/2-1,2,0)&2n-p+1\\
 D_n&(p/2-1,0,2)&2n-p-1
\end{array}
\]
In each case the last column equals $\ell_V-j+1$. Since $w_*\le w_A$ and
$\ell(w_A)-a_I=\ell(y_A)-\ell(x)\le\ell_V-j+1$, equality must hold
throughout; in particular, $\ell(y_A)-\ell(x)=\ell_V-j+1$ and
$w_A=w_*$.

Because $y_A(\bar\Lambda)=xz_*(\bar\Lambda)$ and $x(\bar\Lambda)=\rho$,
the weight $\mu_{y_A}$ is a signed permutation of
$z_*\bar\Lambda-\bar\Lambda$. By the block calculation above, this
difference has two entries of absolute value $1$ on each $A$-block, one
on each $C$- or $D$-block, and all other entries $0$. Summing over the
blocks yields exactly $j$ nonzero entries. In type $D$, where $j=p<n$,
the last coordinate of the dominant representative vanishes. Hence
$\mu_{y_A}=[1^j]$ in all three types.

\smallskip
\noindent\textup{(iii)}
By Lemma~\ref{lem:small-projective-factor}(i),(iii), we have
$V_x=\one\otimes\rho_x$ and $\eta\otimes V_x\cong V_x$ for every
algebraic character $\eta$ of $F$. Applying
Proposition~\ref{prop:orbit-multiplicities}(i), Schur's lemma, and
Lemma~\ref{lem:small-projective-factor}(ii) then gives
\[
 m_{y_A}=d+\dim\Hom_{\widetilde K}(U\otimes\rho_x,\rho_x)=d+1,
\]
where $\widetilde K$ is the inverse image of $K$ in $\widetilde F$.
\end{proof}

\section{Finite Levi calculations in exceptional types}
\label{sec:exceptional-finite-levi-certificates}
We verify the root-system hypotheses of
Proposition~\ref{prop:finite-root-vacuum} for the pairs $(\g,p)$ listed
in Table~\ref{tab:exceptional-finite-levi-checks}. In the coordinates of
Section~\ref{sec:type-e} (with trailing zeros omitted), each row
specifies a weight $v_p\in\R\Phi$ and a subset $K\subseteq J$ satisfying
\[
 \Phi(p)=\{\alpha\in\Phi:(v_p,\alpha)=0\},\qquad
 (\dom(v_p),\alpha_i^\vee)=\indic{i\notin K}\qquad(i\in J).
\]
Let $w\in W$ be the element of minimal length carrying $v_p$ to
$\dom(v_p)$. The two displayed equalities identify $w\Phi(p)$ with the
standard Levi root subsystem generated by $\{\alpha_i:i\in K\}$. By the
minimality of $\ell(w)$, $w$ maps $\Phi(p)^+$ to the positive roots of
this subsystem, so $w(\Pi(p))=\{\alpha_i:i\in K\}$. A direct coordinate
check in each row further shows that $(\rho,w^{-1}\alpha_i)=p$ for every
$i\in K$, establishing both root-system conditions used in
Proposition~\ref{lem:exceptional-orbit-multiplicities}(i). A star marks
the rows in which $P_K$ is the Dynkin parabolic of $\OO_{\mathbf c_0}$.

\begingroup
\small
\setlength{\tabcolsep}{4pt}
\begin{longtable}{>{$}c<{$}|>{$}r<{$}|>{$}l<{$}|>{$}c<{$}}
\caption{Weights determining the embedded finite Levi subsystems.}\label{tab:exceptional-finite-levi-checks}\\
\g&p&\text{$v_p$ in the $e_i$ basis}&K\\\hline
\endfirsthead
\g&p&\text{$v_p$ in the $e_i$ basis}&K\\\hline
\endhead
E_6&11&\tfrac{1}{3}[0,3,6,9,12,10^{2},-10]&\{6\}\\
E_6&10&\tfrac{1}{3}[0,3,6,9,12,8^{2},-8]&\{5\}\\
E_6&9&[0,1,2,3,4,2^{2},-2]&\{4\}\\
E_6&8&\tfrac{1}{3}[0,3,6,9,12,4^{2},-4]&\{2,3\}\\
E_6&7&[-3,1,0,-2,2]&\{2,3,5\}^{*}\\
E_6&6&[-3,-2,-1,0,1,(-1)^{2},1]&\{2,3,5\}^{*}\\
E_6&5&\tfrac{1}{6}[15,-9,-3,3,9,1^{2},-1]&\{1,2,3,5\}\\
E_6&4&[0,1,-2,-1]&\{1,2,3,5,6\}^{*}\\
\hline
E_7&17&\tfrac{1}{2}[-1,3,5,9,11,15]&\{4\}\\
E_7&16&\tfrac{1}{2}[0,2,4,6,8,10,15,-15]&\{1\}\\
E_7&15&\tfrac{1}{2}[0,2,4,6,8,10,13,-13]&\{3\}\\
E_7&14&\tfrac{1}{2}[0,2,4,6,8,10,11,-11]&\{4\}\\
E_7&13&\tfrac{1}{2}[0,2,4,6,8,10,9,-9]&\{2,5\}\\
E_7&12&\tfrac{1}{2}[0,2,4,6,8,10,7,-7]&\{4,6\}\\
E_7&11&\tfrac{1}{2}[4,-8,2,0,10,6,1,-1]&\{2,3,5\}^{*}\\
E_7&10&\tfrac{1}{2}[4,0,8,6,2,10,1,-1]&\{2,3,5\}^{*}\\
E_7&9&\tfrac{1}{2}[-9,-7,-5,-3,-1,1^{2},-1]&\{2,3,5,7\}^{*}\\
E_7&8&\tfrac{1}{2}[-8,-6,-4,-2,0,2,-1,1]&\{2,3,5,6\}^{*}\\
E_7&7&\tfrac{1}{2}[-7,-5,-3,-1,1,3,-3,3]&\{1,2,3,5,7\}\\
E_7&6&\tfrac{1}{2}[6,-4,-2,0,2,4,1,-1]&\{1,2,3,5,6\}^{*}\\
E_7&5&[0,1,2,-2,-1,0,-1,1]&\{1,2,3,5,6,7\}\\
E_7&4&\tfrac{1}{2}[0,2,-4,-2,0,2,-1,1]&\{1,2,3,4,6,7\}\\
\hline
E_8&29&\tfrac{1}{2}[1,3,7,11,13,17,21,-21]&\{4\}\\
E_8&28&[0,1,2,3,8,9,18,-9]&\{8\}\\
E_8&27&\tfrac{1}{2}[1,3,7,11,15,19,23,-15]&\{4\}\\
E_8&26&[0,1,2,3,4,5,20,-3]&\{6\}\\
E_8&25&[0,2,4,6,8,10,12,-4]&\{4\}\\
E_8&24&[0,1,2,3,4,5,18,-1]&\{4\}\\
E_8&23&[0,2,4,5,7,9,11]&\{4,7\}\\
E_8&22&\tfrac{1}{2}[-11,-9,-7,-5,-3,13,31,-9]&\{5,8\}\\
E_8&21&\tfrac{1}{2}[-21,-17,-13,-9,-5,-1,3,-13]&\{4,7\}\\
E_8&20&\tfrac{1}{2}[-15,-13,-11,-9,-7,-5,17,-9]&\{4,6\}\\
E_8&19&\tfrac{1}{2}[-19,-15,-11,-7,-3,1,5,-3]&\{2,3,5\}^{*}\\
E_8&18&\tfrac{1}{2}[-21,-9,3,-13,-1,-5,7,-5]&\{2,3,5\}^{*}\\
E_8&17&\tfrac{1}{2}[-15,-11,-9,-5,-3,1,7^{2}]&\{2,3,5,7\}^{*}\\
E_8&16&[-1,-2,4,3,0,6,5,-7]&\{2,3,5,7\}^{*}\\
E_8&15&[0,1,2,3,4,5,6,-7]&\{2,3,5,7\}^{*}\\
E_8&14&[0,1,2,3,4,5,6,-5]&\{2,3,5,6\}^{*}\\
E_8&13&[4,0,-3,1,5,2,6,-1]&\{2,3,5,6,8\}^{*}\\
E_8&12&[0,1,2,3,4,5,6,-1]&\{2,3,5,6,8\}^{*}\\
E_8&11&[0,2,4,-5,-3,-1,1,2]&\{1,2,3,5,6,8\}^{*}\\
E_8&10&[-5,-4,-3,-2,-1,0,1,-2]&\{1,2,3,5,6,8\}^{*}\\
E_8&9&\tfrac{1}{2}[-9,-7,-5,-3,-1,1,3,1]&\{1,2,3,5,6,7\}^{*}\\
E_8&7&\tfrac{1}{2}[7,-3,1,5,-5,-1,3,1]&\{1,2,3,5,6,7,8\}\\
E_8&6&[0,1,2,-3,-2,-1,0,-1]&\{1,2,3,4,6,7,8\}^{*}
\end{longtable}
\endgroup

\makeatletter
\def\sectionname{}
\makeatother
\section*{Statements and Declarations}

\medskip
\noindent\textbf{Competing interests.}
The authors have no relevant financial or non-financial interests to disclose.

\medskip
\noindent\textbf{Data availability.}
Data sharing is not applicable to this article, as no datasets were generated
or analysed during the current study.

\medskip
\noindent\textbf{Declaration.} During the preparation of this article, the authors used ChatGPT (OpenAI) for mathematical discussion and assistance with calculations. The authors take full responsibility for the mathematical arguments, calculations, and conclusions presented here.

\end{document}